\pdfoutput=1 %
\documentclass[11pt]{amsart}

\usepackage[a4paper,margin=2.8cm]{geometry}
\usepackage{cite}%

\usepackage[T1]{fontenc}
\usepackage{lmodern}
\usepackage{amsmath,amssymb,amsthm,mathtools}
\usepackage{enumitem}
\usepackage{microtype}
\usepackage{graphicx}
\usepackage{xcolor}
\usepackage{booktabs}
\usepackage[colorlinks=true,linkcolor=blue!50!black,citecolor=green!35!black,%
  urlcolor=blue!50!black,hypertexnames=false]{hyperref}

\numberwithin{equation}{section}

\theoremstyle{plain}
\newtheorem{theorem}{Theorem}[section]
\newtheorem{proposition}[theorem]{Proposition}
\newtheorem{lemma}[theorem]{Lemma}
\newtheorem{corollary}[theorem]{Corollary}
\theoremstyle{definition}
\newtheorem{definition}[theorem]{Definition}
\newtheorem{example}[theorem]{Example}
\theoremstyle{remark}
\newtheorem{remark}[theorem]{Remark}

\newcommand{\cE}{\mathcal{E}}
\newcommand{\cH}{\mathcal{H}}
\newcommand{\cD}{\mathcal{D}}
\newcommand{\cP}{\mathcal{P}}
\newcommand{\R}{\mathbb{R}}
\newcommand{\C}{\mathbb{C}}

\DeclareMathOperator{\supp}{supp}
\DeclareMathOperator{\sgn}{sgn}

\hypersetup{pdftitle={Finite-time blowup for Maxwell's equations with active retarded
  material laws},
  pdfauthor={Runan He}}

\newcommand{\paperabstract}{%
\begin{abstract}
We study Maxwell's equations in homogeneous media with linear and cubic retarded material laws
given by real, causal kernel functions, as in the time-harmonic theory of surface plasmon
polaritons. We consider an active cubic kernel of strength $\kappa$ built from Debye relaxation
factors and any linear response in a class which contains the Drude law. We first prove local
well-posedness of the Cauchy problem with zero history, with an $L^\infty$ blowup criterion. We
then construct, for every prescribed time, smooth, compactly supported, divergence-free data of
finite energy such that the solution blows up before that time, and no later than the spatially
homogeneous solution with which it coincides in a backward light cone. Without linear dispersion,
we give explicit solutions in which the electric field and polarization diverge, while the
displacement and magnetic field stay constant. This blowup is a constitutive runaway, unlike the
shocks of the instantaneous Kerr law. The singular solutions are constructed from quasi-static,
non-oscillatory fields with $\kappa|\mathcal{E}|^2$ of order one. Activity is necessary for this
mechanism. For passive linear and cubic responses, an energy identity bounds every spatially
homogeneous solution with zero history by its initial value, and for the passive Debye kernel
without linear dispersion we prove global well-posedness in planar geometry. Without linear
dispersion, a Lorentz-type kernel which is Kerr-focusing above resonance also produces
finite-energy blowup. Hence the mechanism is governed by activity and the softening static
response, and the Kerr coefficient at the operating frequency is irrelevant to it.
\end{abstract}}

\begin{document}

\title[Blowup for Maxwell's equations with active retarded laws]{Finite-time blowup for Maxwell's
equations\\ with active retarded material laws}
\author{Runan He}
\address{Instituto de Ciencias Matem\'aticas (ICMAT), CSIC--UAM--UC3M--UCM,
C/ Nicol\'as Cabrera 13--15, Campus de Cantoblanco, 28049 Madrid, Spain}

\paperabstract

\maketitle

\section{Introduction}\label{sec:intro}

\subsection{Motivation}\label{subsec:intro-motivation}
In a dielectric without free charges, the electric field $\cE$, the magnetic field $\cH$ and the
displacement $\cD=\varepsilon_0\cE+\cP$ satisfy Maxwell's equations, and the medium is described by the
relation between the polarization $\cP$ and $\cE$. In perturbative nonlinear optics, $\cP$ is a causal,
time-invariant functional of the past of $\cE$, which is expanded in a Volterra series of multilinear
response functions (see \cite[Ch.~2]{ButcherCotter1990}, \cite[\S\S1.1, 1.6]{Boyd2008}). In isotropic
centrosymmetric media, the leading nonlinear term is cubic. The response functions are real and vanish
for negative time arguments. In the frequency domain, this corresponds to analyticity in the upper
half-plane and to the Kramers--Kronig relations \cite{LandauLifshitz1984,Hutchings1992}. The
instantaneous Kerr law is an idealization of a fast response. Bound-electronic nonlinearities are
almost instantaneous, while the nuclear contributions are delayed \cite{Hellwarth1977}. For example,
the Raman response of silica contains a damped oscillation \cite{StolenGordonTomlinsonHaus1989},
\cite[Ch.~2]{Agrawal2019}, the finite response time of the Kerr effect is modeled by Debye relaxation
\cite{ZiolkowskiJudkins1993}, and the thermal cubic response of metals is retarded on picosecond scales
\cite{ConfortiDellaValle2012,BoydShiDeLeon2014}. Linear dispersion is described by Drude laws for
metals and by Lorentz laws for dielectrics (see \cite{Maier2007,CassierJolyKachanovska2017}).

Retarded laws are routinely used in time-domain simulations. The finite-difference time-domain (FDTD)
method implements them by auxiliary differential equations (ADE), for linear dispersion as well as for
Kerr and Raman nonlinearities (see \cite{TafloveHagness2005,GreeneTaflove2006}). The augmented systems
of this paper, in which a filtered field satisfies an ordinary differential equation at every point,
are ADE formulations of this kind. Instabilities at strong fields have been reported for time-domain
models with softening oscillator polarizations \cite{VarinBartEmmsBrabec2015,Varin2018}.
Media without an external energy supply are passive, i.e.\ they cannot return more energy than they
have received. For linear laws, passivity means that $\omega\mapsto\omega\hat\varepsilon(\omega)$ has
the Herglotz property \cite{CassierJolyKachanovska2017}, which implies
$\operatorname{Im}\hat\chi^{(1)}(\omega)\ge0$ for $\omega>0$ with the convention
$\mathrm e^{-\mathrm i\omega t}$ \cite[Ch.~IX]{LandauLifshitz1984}. Energy-stable time-domain schemes
are based on the corresponding energy identities \cite{BokilChengJiangLi2017}. However, active media
are also important. Gain compensates plasmonic losses in amplifiers and spasers
\cite{BeriniDeLeon2012,Stockman2011}, and parity--time ($\mathcal{PT}$) symmetric structures combine
balanced gain and loss \cite{ElGanainy2018}.

Surface plasmon polaritons (SPPs) are surface waves at metal--dielectric interfaces. They confine
light below the diffraction limit \cite{Maier2007}, and their strong fields enhance nonlinear effects
\cite{KauranenZayats2012}. For the cubic retarded law \eqref{eq:const} below with real and causal
kernel functions, Dohnal and He \cite{DH24} construct transverse magnetic SPPs at interfaces of
dispersive media by bifurcation from simple isolated eigenvalues of the linear operator pencil, and
they obtain real frequencies for $\mathcal{PT}$-symmetric materials (see \cite[Theorem~1.2]{DH24}).
The transverse electric case is studied in \cite{DohnalRomani2021}. The analysis of these works is
time-harmonic. In this paper, we show that the class of kernels of the time-harmonic theory is too
large for a global theory in the time domain. More precisely, this class contains active cubic
responses for which smooth data of finite energy lead to finite-time blowup. Our results suggest
passivity (or saturation) of the linear and cubic responses as a candidate for the missing structural
hypothesis. Whether this hypothesis is sufficient is open, and so is global existence for small data.

Our main results are as follows. We consider the Cauchy problem with zero history for a Debye-type
cubic kernel with nonlinear gain and for any linear response in a class which contains the Drude law.
For this problem, we prove local well-posedness with an $L^\infty$ blowup criterion, and we construct
smooth, compactly supported, divergence-free data of finite energy for which the solutions blow up
before any prescribed time (Theorem~\ref{thm:intro-finite}). In a backward light cone, these solutions
coincide with a spatially homogeneous solution. As in the explicit solutions of
Proposition~\ref{thm:intro-explicit}, $\cD$ and $\cH$ stay constant in this homogeneous solution while
$\cE$ grows, i.e.\ the constitutive relation runs away. For the passive sign of the same kernel and
without linear dispersion, we show that an energy identity excludes this mechanism and that planar
problems are globally well-posed (Theorem~\ref{thm:intro-sign}). More generally, passive linear and
cubic responses exclude spatially homogeneous blowup from zero history
(Remark~\ref{rem:general-passivity}). We also show that a Lorentz-type kernel, which is Kerr-focusing
above resonance but active with a softening static response, produces blowup, again without linear
dispersion (Theorem~\ref{thm:intro-lorentz}). Hence the mechanism is governed by activity and by the
static response, while the Kerr coefficient at the operating frequency is irrelevant to it.

\subsection{Model and hypotheses}\label{subsec:intro-model}
As in \cite{DH24}, we consider Maxwell's equations without free charges,
\begin{equation}\label{eq:max}
\partial_t\cD=\nabla\times\cH,\qquad \mu_0\partial_t\cH=-\nabla\times\cE,\qquad
\nabla\cdot\cD=\nabla\cdot\cH=0,
\end{equation}
for real fields $\cE,\cH,\cD$ of $(x,t)\in\R^3\times\R$, subject to the constitutive law
\begin{equation}\label{eq:const}
\begin{aligned}
\cD(x,t)={}&\varepsilon_0\cE(x,t)+\varepsilon_0\int_{\R}\chi^{(1)}(x,t-s)\,\cE(x,s)\,ds\\
&+\varepsilon_0\int_{\R^3}\chi^{(3)}(x,t-s_1,t-s_2,t-s_3)\\
&\qquad\times\big(\cE(x,s_2)\cdot\cE(x,s_3)\big)\cE(x,s_1)\,d(s_1,s_2,s_3).
\end{aligned}
\end{equation}
Here $\varepsilon_0,\mu_0>0$ are the vacuum permittivity and permeability,
$c_0:=(\varepsilon_0\mu_0)^{-1/2}$, and $x=(x_1,x_2,x_3)$ is written as $(x,y,z)$ in \cite{DH24}. In
\cite[p.~2]{DH24}, the kernels $\chi^{(1)}:\R^4\to\R$ and $\chi^{(3)}:\R^6\to\R$ are assumed to be
real-valued functions which vanish if one of their time arguments is negative, i.e.\ the kernels are
real and causal. We define the transforms $\hat f(\omega):=\int_\R f(t)\mathrm e^{\mathrm i\omega t}\,dt$
and
$\hat\chi^{(3)}(\omega_1,\omega_2,\omega_3):=\int_{\R^3}\chi^{(3)}(\tau)
\mathrm e^{\mathrm i(\omega_1\tau_1+\omega_2\tau_2+\omega_3\tau_3)}\,d\tau$. Then the ansatz
$(\cE,\cH,\cD)=(E,H,D)\mathrm e^{-\mathrm i\omega t}+\text{c.c.}$, with the third harmonics neglected,
leads to the time-harmonic law (3b) of \cite{DH24}, up to the ordering of the frequency arguments
(see Remark~\ref{B:rem-3b}). In \cite{DH24}, it is assumed for simplicity that the coefficients
$\hat\chi^{(3)}(-\omega,\omega,\omega)$, $\hat\chi^{(3)}(\omega,-\omega,\omega)$
and $\hat\chi^{(3)}(\omega,\omega,-\omega)$ of this law coincide, and we denote their common value by
$\hat\chi^{(3)}(\omega)$. Under this assumption, the law (3b) of \cite{DH24} reads
\[
D=\varepsilon_0\big(1+\hat\chi^{(1)}(\omega)\big)E
+\varepsilon_0\hat\chi^{(3)}(\omega)\big(2|E|^2E+(E\cdot E)\overline E\big).
\]

In this paper, all kernels are independent of $x$, and the main cubic kernels are factorized, i.e.\
$\chi^{(3)}(\tau)=\sigma\kappa\,g(\tau_1)g(\tau_2)g(\tau_3)$ with $\sigma=\pm1$, $\kappa>0$ and a causal
filter $g$. The cubic term of \eqref{eq:const} is then $\sigma\varepsilon_0\kappa|y|^2y$ with the
filtered field $y=g*\cE$, where $(g*\cE)(t):=\int_{-\infty}^tg(t-s)\cE(s)\,ds$. Hence the cubic term is
a memoryless cubic function of the output of a linear filter, as in the cascade structure of nonlinear
system theory (see \cite[\S1.4]{Rugh1981}). We use the Debye filter
$g(\tau)=\gamma\mathrm e^{-\gamma\tau}$ and the damped oscillation
$g(\tau)=\sin(\Omega\tau)\mathrm e^{-\beta\tau}$ ($\tau\ge0$). The transforms of both filters are
rational, which is typical for cubic susceptibilities \cite[p.~3]{DH24}. We call a material law
\emph{genuinely retarded} if its kernels are functions without Dirac parts, as in \cite{DH24}. The
retarded Kerr laws of optics (Raman, Kerr--Debye, thermal), i.e.\
$\cP_{\rm NL}(t)=\varepsilon_0\cE(t)\int h(t-s)|\cE(s)|^2\,ds$ (see \cite[Ch.~2]{Agrawal2019},
\cite{ZiolkowskiJudkins1993,ConfortiDellaValle2012}), are also retarded, but their kernels
$\delta_0(\tau_1)h(\tau_2)\delta_0(\tau_2-\tau_3)$ contain Dirac factors. The instantaneous Kerr law,
which we treat for comparison, has Dirac kernels only. The cubic response of the classical anharmonic
oscillator has an output factor at $\omega_1+\omega_2+\omega_3$ \cite[\S1.4]{Boyd2008} and is not
factorized (see Remark~\ref{rem:lorentz-oscillator} for the oscillator model itself). Note that an
instantaneous background susceptibility $\chi_\infty\delta_0$ with $1+\chi_\infty>0$ only rescales
$\varepsilon_0$, $c_0$, $\kappa$ and $\chi^{(1)}$ (see Remarks~\ref{B:rem-K1} and~\ref{C:rem:interp}).
Hence we omit it.

\subsection{Solution concepts}\label{subsec:intro-concepts}
As \eqref{eq:const} involves the whole past of $\cE$, a time-dependent solution either exists for all
past times or has a prescribed history. \emph{Eternal solutions} are classical solutions of
\eqref{eq:max}--\eqref{eq:const} on $\R^3\times(-\infty,T)$ (see Definition~\ref{thm:prelim-eternal}).
In the \emph{Cauchy problem with zero history}, denoted by (CP), the fields are switched on at $t=0$,
i.e.\ $\cE:=0$ for $t<0$, $(\cE,\cH)(\cdot,0)=(\cE_0,\cH_0)$, $\cD$ is defined by \eqref{eq:const}, and
\eqref{eq:max} is required for $t>0$ (see Definition~\ref{B:def-CP}). If a solution of (CP) is extended
by zero, then it solves \eqref{eq:max}--\eqref{eq:const} on $\R^3\times\R$ in the sense of
distributions, with the additional impulsive, divergence-free currents $-\varepsilon_0\cE_0\,\delta(t)$
and $-\mu_0\cH_0\,\delta(t)$ (see Proposition~\ref{B:prop-impulse}). For $\cH_0=0$, this solution
describes the field which is excited by an electric current pulse in a medium at rest. In the
\emph{initial--history problem}, the field is prescribed for $t<t_0$ and \eqref{eq:max} is required for
$t>t_0$ (see Definition~\ref{C:def:sol}). The retarded laws of this paper lead to
\emph{amplitude blowup}, i.e.\ $\limsup_{t\uparrow T}\sup_x|\cE(x,t)|=\infty$, while the instantaneous
Kerr law leads to \emph{gradient blowup} (shock formation) with bounded fields.

\subsection{Main results}\label{subsec:intro-results}
Our main cubic kernel is the factorized Debye kernel with a minus sign, i.e.\
$\chi^{(3)}(x,\tau)=-\kappa\gamma^3\mathrm e^{-\gamma(\tau_1+\tau_2+\tau_3)}$ for
$\tau\in[0,\infty)^3$ and $\chi^{(3)}(x,\tau)=0$ otherwise, where $\kappa,\gamma>0$ (see hypothesis
\eqref{B:eq-K3}). For the linear kernel, we assume \hyperref[B:def-K1]{\textup{(K1)}} of
Definition~\ref{B:def-K1}, i.e.\ $\chi^{(1)}(x,\tau)=\chi_1(\tau)$, where $\chi_1(\tau)=0$ for $\tau<0$
and $\chi_1|_{(0,T)}\in W^{1,1}(0,T)$ for every $T>0$. This assumption holds for Debye and Lorentz
kernels and for the Drude kernel $\chi_1(\tau)=\omega_p^2\gamma_D^{-1}(1-\mathrm e^{-\gamma_D\tau})$,
$\tau\ge0$ ($\chi_1(\tau)=\omega_p^2\tau$ if $\gamma_D=0$). Note that the Drude kernel is not integrable
on $(0,\infty)$, and that its Fourier--Laplace transform is the Drude law
$-\omega_p^2/(\omega^2+\mathrm i\gamma_D\omega)$, which is used for metals in \cite[(8)]{DH24} (see
Lemma~\ref{B:lem-examples}).

\begin{theorem}[Finite-energy blowup with zero history]\label{thm:intro-finite}
Assume \eqref{B:eq-K3} and \hyperref[B:def-K1]{\textup{(K1)}}, and let $e_2:=(0,1,0)$.
\begin{enumerate}[label=\textup{(\alph*)},leftmargin=*]
\item \textup{(}Local well-posedness.\textup{)} Let $s\ge3$. For divergence-free
$\cE_0,\cH_0\in H^s(\R^3;\R^3)$, \textup{(CP)} has a unique maximal solution $(\cE,\cH)$ in the
class $C([0,T_{\max});H^s)\cap C^1([0,T_{\max});H^{s-1})$. It depends locally Lipschitz
continuously on the data in $C([0,T'];H^s)$ for every $T'<T_{\max}$, it coincides with every classical
solution of \textup{(CP)} with the same data on their common interval of existence, and if
$T_{\max}<\infty$, then $\limsup_{t\uparrow T_{\max}}\|\cE(t)\|_{L^\infty}=\infty$.
\item \textup{(}Blowup before a prescribed time.\textup{)} Let $T_0>0$, and let $e_0$ satisfy the
explicit largeness condition \eqref{B:eq-e0cond} of Theorem~\ref{B:thm-homblow}, which holds for all
$e_0$ above a threshold $e_*(\kappa,\gamma,\chi_1,T_0)$. Then for every $R>c_0T_0$ there are
divergence-free data $\cE_0\in C_c^\infty(\R^3;\R^3)$ with $\cE_0=e_0e_2$ on $\{|x|<R\}$, and
$\cH_0=0$, whose maximal solution blows up before $T_0$: $T_{\max}<T_0$ and
$\limsup_{t\uparrow T_{\max}}\|\cE(t)\|_{L^\infty}=\infty$, and no classical solution with these data
exists beyond $T_{\max}$. For $t<T_{\max}$, $\cE(t)$ and $\cH(t)$ lie in $H^m$ for every $m$; the
fields have compact support and finite energy and satisfy $\nabla\cdot\cD=\nabla\cdot\cH=0$. For
$0\le t<T_{\max}$ and $|x|<R-c_0t$ one has $\cE(x,t)=e(t)e_2$, $\cH(x,t)=0$ and
$\cD(x,t)=\varepsilon_0e_0e_2$, where $e(t)e_2$ is the electric field of the spatially homogeneous
solution of \textup{(CP)} with data $(e_0e_2,0)$, given by the Volterra system \eqref{B:eq-V} of
Section~\ref{subsec:blowup-hom}; it blows up at a time
$T_{\rm hom}\in[T_{\max},T_0)$, with $e(t)\sim\kappa^{-1/2}(2\gamma(T_{\rm hom}-t))^{-3/2}$ as
$t\uparrow T_{\rm hom}$.
\end{enumerate}
\end{theorem}

For the detailed statements and the proofs, we refer to Theorems~\ref{B:thm-lwp}, \ref{B:thm-homblow}
and~\ref{B:thm-main} and Corollary~\ref{B:cor-uniq}. Condition \eqref{B:eq-e0cond} requires
$e_0\ge2\sqrt2\,e_{\rm crit}(\Lambda(T_0))$ and $e_0>(4\pi/(3\sqrt3\,\gamma T_0))^{3/2}\kappa^{-1/2}$,
where $e_{\rm crit}(\Lambda)=\frac23(1+\Lambda)^{3/2}(3\kappa)^{-1/2}$ and $\Lambda(T_0)$ is an explicit
norm of $\chi_1$ in $W^{1,1}(0,T_0)$ (see Definition~\ref{B:def-K1}). Hence \eqref{B:eq-e0cond} holds
for every $e_0>e_*$, where $e_*$ is the larger of these two bounds. Under this condition, the
homogeneous solution blows up before an explicit time $T_1<T_0$, and we need only $R>c_0T_1$ in
Theorem~\ref{B:thm-main}. For $\chi_1\equiv0$, the homogeneous threshold is sharp, i.e.\ for $e_0\neq0$
the homogeneous solution blows up if and only if $|e_0|>e_{\rm crit}(0)=\frac23(3\kappa)^{-1/2}$ (see
Theorem~\ref{B:thm-sharp}).

\begin{proposition}[Explicit blowup solutions]\label{thm:intro-explicit}
Let $\chi^{(1)}\equiv0$ and let $\chi^{(3)}$ be given by \eqref{B:eq-K3}. For every $T\in\R$ and every
unit vector $a\in\R^3$, the fields
\[
\cE(x,t)=\kappa^{-1/2}\big(1-\mathrm e^{2\gamma(t-T)}\big)^{-3/2}a,\qquad \cH(x,t)=0
\]
form a classical solution of \eqref{eq:max}--\eqref{eq:const} on $\R^3\times(-\infty,T)$ with
$\cD\equiv0$: the cubic polarization equals $-\varepsilon_0\cE$. The amplitude $|\cE(x,t)|$ increases
strictly, tends to $\kappa^{-1/2}$ as $t\to-\infty$, and satisfies
$|\cE(x,t)|\sim\kappa^{-1/2}(2\gamma(T-t))^{-3/2}$ as $t\uparrow T$, uniformly in $x$.
\end{proposition}

Proposition~\ref{thm:intro-explicit} is contained in Theorem~\ref{B:thm-eternal}, and
Proposition~\ref{B:prop-family} gives such solutions with $\cD\equiv\varepsilon_0d\,a$ for every
$d\in\R$. These solutions have infinite energy, and eternal solutions are not unique (see
Remark~\ref{B:rem-B1}). We use them to exhibit the mechanism of the blowup. The
kernel \eqref{B:eq-K3} is the member with $\sigma=-1$ of the family
$\chi^{(3)}_\sigma(\tau):=\sigma\kappa\gamma^3\mathrm e^{-\gamma(\tau_1+\tau_2+\tau_3)}$
($\tau\in[0,\infty)^3$), $\chi^{(3)}_\sigma:=0$ otherwise, where $\sigma\in\{+1,-1\}$. In the
time-harmonic setting, $\chi^{(3)}_{-1}$ is Kerr-defocusing with nonlinear gain, while
$\chi^{(3)}_{+1}$ is Kerr-focusing with nonlinear absorption (see Proposition~\ref{B:prop-chi3hat} and
Section~\ref{subsec:sign-energy}). The following theorem shows that the sign $\sigma$ decides whether
the kernel is passive.

\begin{theorem}[Passive and active sign]\label{thm:intro-sign}
Let $\chi^{(1)}\equiv0$ and $\chi^{(3)}=\chi^{(3)}_\sigma$.
\begin{enumerate}[label=\textup{(\alph*)},leftmargin=*]
\item \textup{(}Energy balance.\textup{)} Let $\cE\in C^1_c(\R;\R^3)$ be a nonzero field at a fixed
point of space, and let $\cD$ be given by \eqref{eq:const}. For $\sigma=+1$ the work
$\int_{-\infty}^t\cE\cdot\cD'\,ds$ is nonnegative for every $t\in\R$ \textup{(}passivity\textup{)},
while for $\sigma=-1$ the net work $\int_\R\cE\cdot\cD'\,ds$ is negative.
\item \textup{(}No ODE-type blowup for $\sigma=+1$.\textup{)} Let $\sigma=+1$. Every spatially
homogeneous classical solution with bounded history \textup{(}Definition~\ref{C:def:sol}\textup{)}
extends to a global, bounded solution that converges to an equilibrium, and every spatially
homogeneous eternal solution with bounded past is constant. If $T<\infty$ and
$(\cE,\cH,y)\in C^1(\R^3\times[0,T))$ solves \eqref{eq:max} with $\cD=\varepsilon_0(\cE+\kappa|y|^2y)$
together with $\partial_ty=\gamma(\cE-y)$, then $\sup_{t<T}\int_B(|\cE|^2+|\cH|^2+|y|^4)\,dx<\infty$
for every ball $B$.
\item \textup{(}Planar global well-posedness for $\sigma=+1$.\textup{)} Let $\sigma=+1$. For
transversely polarized fields depending only on $(x_1,t)$, the augmented system has a unique global
solution $U\in C([0,\infty);H^1)\cap C^1([0,\infty);L^2)$ for all data $U(0)\in H^1$, with
$\|U(t)\|_{H^1}\le C(1+t)^3$, where $C$ depends only on $\varepsilon_0$, $\mu_0$, $\kappa$, $\gamma$
and $\|U(0)\|_{H^1}$; the planar initial--history problem for \eqref{eq:max}--\eqref{eq:const} with a
history in $C_b((-\infty,0];H^1(\R;\R^2))$ and initial values in $H^1$ has a unique global strong
solution.
\end{enumerate}
\end{theorem}

For the detailed statements and the proofs, we refer to Corollaries~\ref{C:cor:passive}
and~\ref{C:cor:noball}, Proposition~\ref{C:prop:homplus} and Theorem~\ref{C:thm:1D}. For zero history,
homogeneous blowup is also excluded for all passive linear and cubic responses, for example for a Drude
law with $\gamma_D\ge0$ together with $\chi^{(3)}_{+1}$ (see Remark~\ref{rem:general-passivity}).
Whether the passive sign admits singular solutions in two or three dimensions is open (see
Remark~\ref{C:rem:open}).

\begin{theorem}[A Lorentz-type kernel]\label{thm:intro-lorentz}
Let $\Omega,\beta,\kappa>0$, $\nu:=(\Omega^2+\beta^2)^{1/2}$, $g(\tau):=\sin(\Omega\tau)\mathrm
e^{-\beta\tau}$ for $\tau\ge0$ and $g(\tau):=0$ for $\tau<0$. Let $\chi^{(1)}\equiv0$ and
$\chi^{(3)}_L(\tau):=-\kappa\,g(\tau_1)g(\tau_2)g(\tau_3)$, a real, causal, continuous and integrable
kernel.
\begin{enumerate}[label=\textup{(\alph*)},leftmargin=*]
\item The three coefficients of \textup{(3b)} in \cite{DH24} coincide and equal
$-\kappa|\hat g(\omega)|^2\hat g(\omega)$, where $\hat g(\omega)=\Omega/(\nu^2-\omega^2-2\mathrm i\beta\omega)$.
Their real part is positive \textup{(}Kerr-focusing\textup{)} if and only if $|\omega|>\nu$, their
imaginary part is negative for $\omega>0$ \textup{(}nonlinear gain\textup{)}, and the static
coefficient is $\hat\chi^{(3)}_L(0,0,0)=-\kappa\Omega^3/\nu^6<0$.
\item Let $d_c:=2\nu^3/(3\Omega\sqrt{3\Omega\kappa})$, $d>d_c$ and $n\in S^2$, and let $y$ solve the
softening Duffing equation $y''+2\beta y'+\nu^2y=\Omega(d+\kappa y^3)$ with $y(0)=y'(0)=0$. Then $y$
blows up at a time $T^*<\infty$, with $(T^*-t)y(t)\to(2/(\Omega\kappa))^{1/2}$, and the fields
$\cE:=0$ for $t<0$, $\cE(x,t):=(d+\kappa y(t)^3)n$ for $0\le t<T^*$, $\cH\equiv0$ form a classical
solution with zero history on $(0,T^*)$, with $\cD=\varepsilon_0dn$ for $0\le t<T^*$ and, uniformly in
$x$, $|\cE(x,t)|\sim\kappa(2/(\Omega\kappa))^{3/2}(T^*-t)^{-3}$ as $t\uparrow T^*$. For every
$d\neq d_c$ there are also eternal, spatially homogeneous solutions with this blowup rate, which leave
an unstable equilibrium.
\item Localizing these solutions by finite speed of propagation yields solutions of the
initial--history problem with smooth, compactly supported data satisfying the divergence constraints,
of finite energy, which blow up in $L^\infty$ at some $T_{\max}\le T^*$.
\end{enumerate}
\end{theorem}

For the detailed statements and the proofs, we refer to Lemma~\ref{C:lem:lorentz},
Theorems~\ref{C:thm:eternal} and~\ref{C:thm:switch}, and Proposition~\ref{C:rem:local}. The blowup in
Theorem~\ref{thm:intro-lorentz} is non-oscillatory, and it is governed by the activity of
$\chi^{(3)}_L$ and by its negative, softening static coefficient. With the opposite overall sign, the
homogeneous equation becomes a hardening Duffing equation, and all its solutions are global and
bounded forward in time (see Remark~\ref{C:rem:interp}). Hence this example shows that the Kerr
coefficient at the operating frequency is irrelevant to the mechanism. However, it does not show that
quasi-monochromatic data at a focusing frequency blow up. In fact, just above $\nu$ the cubic response
is dominated by gain, i.e.\
$|\operatorname{Im}\hat\chi^{(3)}_L/\operatorname{Re}\hat\chi^{(3)}_L|=2\beta|\omega|/(\omega^2-\nu^2)\to\infty$
as $|\omega|\downarrow\nu$.

\emph{The instantaneous Kerr law.} For comparison, we also consider the law
$\cD=\varepsilon_0(\varepsilon_r+\chi_3|\cE|^2)\cE$, where the kernels are Dirac measures. In this case,
Maxwell's equations are quasilinear, and smooth plane waves form shocks (see Appendix~\ref{sec:kerr}).
Theorem~\ref{A:thmA} gives the explicit lifespan $T^*$ of plane waves, which is exact in one dimension,
the pointwise and $L^2$ blowup rates of the gradient and, for $\chi_3>0$, finite-energy breakdown in
three dimensions at some $T_{\max}\le T^*$. The formation of shocks for plane waves is classical (see
\cite{Lax1964,John1974,Majda1984,Bloom1986}). The localization and the $L^2$ and $H(\mathrm{curl})$
blowup results for Kerr-type laws are due to D'Ancona, Nicaise and Schnaubelt \cite{DAncona2018}, and
Remark~\ref{A:rem-DNS} lists the points in which our results are sharper.

\subsection{Discussion of the results}\label{subsec:intro-discussion}\label{subsec:intro-mechanism}%
\label{subsec:intro-contribution}\label{subsec:intro-scope}
\emph{Contribution.} To the best of our knowledge, Theorems~\ref{thm:intro-finite}
and~\ref{thm:intro-lorentz} and Proposition~\ref{thm:intro-explicit} are the first finite-time blowup
results for Maxwell's equations with genuinely retarded nonlinear material laws. In addition,
Theorem~\ref{thm:intro-finite} allows linear dispersion, including the Drude law. The previous theory
for retarded nonlinear laws consists of local results and of global results for globally Lipschitz or
dissipative nonlinearities, for relaxation models with a Dirac factor, and for oscillator and
Maxwell--Bloch models (see Section~\ref{subsec:intro-literature}). So far, singularity formation for
the Maxwell system has been established only for instantaneous laws
\cite{Bloom1986,ChristodoulouPerez2016,DAncona2018}, while blowup for a system of ordinary differential
equations derived from a Maxwell--Debye model is studied in \cite{HaynesTurner2007}. In our results,
the blowup occurs under the standing hypotheses of the time-harmonic theory, with real, causal and
integrable cubic kernels which satisfy the simplifying assumption of \cite{DH24} exactly. Hence these
hypotheses alone do not guarantee global solvability of the time-dependent problem.

\emph{What is classical.} Our method is to transplant the blowup of a spatially homogeneous solution
into a backward light cone by finite speed of propagation. This method goes back to Keller
\cite{Keller1957}, and the localization of the shocks in Appendix~\ref{sec:kerr} follows
\cite{DAncona2018}. The new part is the implementation of this method for the retarded Maxwell system.
For this implementation, we use the switch-on with zero history by an impulsive, divergence-free
current, as in the current-driven setting of \cite{BabinFigotin2003}, a local theory with finite speed
of propagation for the system with memory, and a Volterra comparison argument for the Drude memory. The
role of passivity is also new. Bresch and Schnaubelt \cite{BreschSchnaubelt2026} treat lower
regularity, while we here develop the local theory in $H^s$ with $s\ge3$. The reasons are that the
Drude kernel is not integrable and does not belong to the class of \cite{BreschSchnaubelt2026}, that
the switch-on with zero history requires the recovery of the divergence constraints, and that the
localization needs a self-contained $L^\infty$ blowup criterion.

\emph{Mechanism.} For spatially homogeneous fields, \eqref{eq:max} implies that $\cD$ and $\cH$ are
constant, and \eqref{eq:const} becomes a Volterra equation for $\cE$ at fixed $\cD$. For
$\chi^{(1)}\equiv0$ and $\cD=\varepsilon_0d\,a$, this equation reduces to
$y'=\gamma(\kappa y^3-y+d)$. If $d$ exceeds the maximum
$e_{\rm crit}(0)$ of the static constitutive curve $\cD/\varepsilon_0=v-\kappa v^3$ over $v\ge0$, then
no static state can be reached from zero history, and the field tends to infinity in finite time,
while $\cD$ and $\cH$ stay constant (see Remark~\ref{B:rem-interp}). Hence the singularity is a runaway
of the constitutive inversion $\cD\mapsto\cE$, and it is neither a focusing singularity nor a
propagation singularity. We use Maxwell's equations only through finite speed of propagation. In the
backward light cone of Theorem~\ref{thm:intro-finite}, $\cD$ and $\cH$ are constant up to
$T_{\max}\le T_{\rm hom}$ (see Remark~\ref{B:rem-main}).

\emph{Activity and passivity.} Both blowup kernels are active. More precisely, every nonzero field
with zero history does negative work on the cubic polarization of $\chi^{(3)}_{-1}$ (see
Lemma~\ref{B:lem-work}), and $\chi^{(3)}_L$ is not passive (see Remark~\ref{C:rem:interp}). In the
time-harmonic setting, this activity is nonlinear gain. Activity is necessary for the mechanism. In
fact, for passive linear and cubic responses, the work identity bounds spatially homogeneous solutions
of (CP) by their data (see Remark~\ref{rem:general-passivity}). This excludes the homogeneous blowup
from zero history which we use in Theorems~\ref{thm:intro-finite} and~\ref{thm:intro-lorentz}(b), while
it does not exclude blowup of other types. Nonlinear gain is part of the
$\mathcal{PT}$-symmetric setting of \cite[Theorem~1.2]{DH24}, where
$\hat\chi^{(3)}(x,\omega)=\overline{\hat\chi^{(3)}(-x,\omega)}$, so that
$\operatorname{Im}\hat\chi^{(3)}(\cdot,\omega)$ is odd in $x$. In a lossy host such as a Drude metal, a
negative $\operatorname{Im}\hat\chi^{(3)}$ also describes saturable absorption \cite{BoydShiDeLeon2014}.
Related instabilities are known in physics, for example the finite-time blowup for the subcritical
complex Ginzburg--Landau equation without saturation \cite{AransonKramer2002} and the instability of
plasmonic systems in which the losses are fully compensated by gain \cite{Stockman2011}.

\emph{Static response versus Kerr coefficient.} In the time-harmonic theory, $\hat\chi^{(3)}$ appears
only at the frequency triples of (3b), while the homogeneous blowup is governed by the softening static
constitutive relations, with the static coefficients $-\kappa$ of \eqref{B:eq-K3} and
$-\kappa\Omega^3/\nu^6$ of $\chi^{(3)}_L$
(see Remarks~\ref{B:rem-interp} and~\ref{C:rem:interp}). The degenerate self-action coefficient
$\hat\chi^{(3)}(\omega,\omega,-\omega)$ satisfies no Kramers--Kronig relation as a function of $\omega$
(see \cite[\S1.7]{Boyd2008}, \cite{Hutchings1992}). Hence causality does not relate the sign of this
coefficient at the operating frequency to the static response. As a result, the Kerr-defocusing kernel
$\chi^{(3)}_{-1}$ and the kernel $\chi^{(3)}_L$, which is Kerr-focusing above resonance, both lead to
blowup.

\emph{Physical regime.} The singular solutions are quasi-static fields with $\kappa|\cE|^2$ of order
one. More precisely, the explicit solutions satisfy $\kappa|\cE|^2>1$, condition \eqref{B:eq-e0cond}
implies $\kappa e_0^2\ge\frac{32}{27}$, and for $\chi_1\equiv0$ the sharp homogeneous threshold is
$\kappa e_0^2>\frac4{27}$ (see Remark~\ref{B:rem-main}). However, in planar geometry, carrier pulses
below this threshold with the carrier frequencies $0.58\gamma$ and $2\gamma$ are also observed
numerically to blow up (see Appendix~\ref{subsec:numerics-pulses}). For the electronic response of
fused silica, we have $n_2\approx2.7\cdot10^{-20}\,\mathrm{m^2/W}$ \cite{Milam1998}, i.e.\
$|\hat\chi^{(3)}|\approx2\cdot10^{-22}\,\mathrm{m^2/V^2}$ by \cite[(A.2)]{BoydShiDeLeon2014}. After the
rescaling of Remark~\ref{B:rem-K1}(i) by the background permittivity $n_0^2\approx2.1$, the condition
$\kappa|\cE|^2=1$ then corresponds to $|\cE|\approx10^{11}\,\mathrm{V/m}$. This is a sizable fraction
of the atomic field $5\cdot10^{11}\,\mathrm{V/m}$, at which the perturbative expansion breaks down
\cite[\S1.1]{Boyd2008}. For gold, the same condition corresponds to about
$1$--$2\cdot10^9\,\mathrm{V/m}$ for the electronic response and to
$4\cdot10^6$--$8\cdot10^7\,\mathrm{V/m}$ for the thermal response
\cite{BoydShiDeLeon2014,ConfortiDellaValle2012}. Cubic laws are third-order truncations of the material
response. Oscillator models with a potential that has bounded derivatives up to order three and
two-level Maxwell--Bloch models are globally solvable \cite{JolyMetivierRauch1996,DonnatRauch1996},
while the textbook softening oscillator is not (see Remark~\ref{rem:lorentz-oscillator}). The singular
solutions are a property of this widely used class of models and are relevant for its analysis and
simulation. They are not a prediction of physical field singularities. In addition, factorized kernels
filter the field and not the intensity. By Proposition~\ref{B:prop-chi3hat}, we have
$|\hat\chi^{(3)}(\omega)|=\kappa\gamma^3(\gamma^2+\omega^2)^{-3/2}
\approx\kappa(\gamma/\omega)^3$ for $\gamma\ll\omega$. Hence, unlike the Raman, Kerr--Debye and thermal
laws, a slow factorized kernel hardly acts on an optical carrier. The relevant regime for such a
kernel is $\gamma\gtrsim\omega$, where the kernel regularizes the instantaneous defocusing Kerr law
(see Remark~\ref{B:rem-interp}). Note also that \eqref{B:eq-K3} is not a model of thermal defocusing
media. The slow index change of such media is a retarded Kerr law, which is driven by the linear
absorption that heats the medium \cite{ConfortiDellaValle2012}. The medium as a whole is passive,
while a defocusing Kerr--Debye law by itself is active (see Section~\ref{subsec:mechanisms}).

\emph{Scope of the finite-energy results.} The finite-energy solutions are switched on at $t=0$ by an
impulsive current. In Theorem~\ref{thm:intro-lorentz}(c), they may also start from a localized history
which does not solve \eqref{eq:max} at earlier times (see Remark~\ref{thm:lorentz-scope}). We prove
only $T_{\max}\le T_{\rm hom}$ (respectively $T_{\max}\le T^*$). Equality would locate the singularity
in the backward light cone. Whether equality holds is open, and so is the stability of the ODE-type
blowup (see Section~\ref{subsec:disc-open}).

\subsection{Related work}\label{subsec:intro-literature}
\emph{Instantaneous nonlinear laws.} Let $\cD=\mathcal N(\cE)$ with a smooth map $\mathcal N$ such
that its Jacobian is symmetric and uniformly positive definite. Then Maxwell's equations form a
quasilinear symmetric hyperbolic system, which is locally well-posed in $H^s$ for large $s$ with a
$W^{1,\infty}$ continuation criterion (see \cite{Kato1975,Majda1984,BenzoniGavageSerre2007}). Domains
with perfectly conducting boundaries and interfaces are studied in
\cite{Spitz2019,SchnaubeltSpitz2022}, and the two-dimensional problem at low regularity is studied in
\cite{SchippaSchnaubelt2022}. Global smooth solutions are known for small data. On $\R^3$, they are
obtained for certain Kerr-type laws \cite{Racke2015} and for special structures such as uniaxial
permittivities \cite{LucenteZiliotti2000} and the Maxwell--Born--Infeld system \cite{Speck2012}. On
bounded domains, they are obtained with conductivity or absorbing boundaries
\cite{LasieckaPokojovySchnaubelt2019,PokojovySchnaubelt2020,NuttSchnaubelt2024}.

\emph{Retarded and dispersive laws.} Linear dispersive models and their causality, passivity and
energy theory are surveyed in \cite{CassierJolyKachanovska2017}, and evolutionary equations with
causal material laws are surveyed in \cite{SeifertTrostorffWaurick2022}. For nonlinear
retarded laws, Babin and Figotin \cite{BabinFigotin2003} construct solutions in inhomogeneous media as
power series in solutions of the linear problem, for excitations which are not too large. Bresch and
Schnaubelt \cite{BreschSchnaubelt2026} prove local well-posedness on $\R^3$ in low regularity, with
Strichartz estimates and a blowup criterion in the corresponding norms. Their kernels have no Dirac
parts and are bounded and integrable on $[0,\infty)^n$ together with their first derivatives. They
also observe that such laws make the Maxwell system semilinear. Dohnal,
Ionescu-Tira and Waurick \cite{DohnalIonescuTiraWaurick2024} treat interfaces of dispersive media
with retarded nonlinear polarizations as evolutionary equations. They prove global well-posedness for
globally Lipschitz nonlinearities and local or small-data results for cubic nonlinearities. Hornung
\cite{Hornung2018} obtains global solutions of a stochastic Maxwell system with linear memory and an
instantaneous dissipative Kerr-type term in the time-differentiated law, where the retarded nonlinear
part is neglected.

\emph{Relaxation, oscillator and two-level models.} In the Kerr--Debye model, the nonlinear
susceptibility relaxes toward $\chi_3|\cE|^2$, and this model converges to the Kerr model as the
relaxation time tends to zero \cite{HanouzetHuynh2000,CarbouHanouzet2009JHDE}. In one space dimension,
the Kerr--Debye model forms no shocks \cite{CarbouHanouzet2006CRAS} and has global smooth solutions for
all $H^2$ data with nonnegative initial susceptibility \cite{CarbouHanouzetNatalini2009}. Global smooth
solutions also exist for a two-dimensional transverse electric initial--boundary value problem
\cite{CarbouHanouzet2009JHDE} and for small data in three dimensions \cite{Kanso2011}, and relaxation
shock profiles are studied in \cite{AregbaDriolletHanouzet2011}. The related Maxwell--Debye system is
locally well-posed \cite{Bidegaray1998}, and finite-time blowup for an ODE system derived from this
system is studied in \cite{HaynesTurner2007}, numerically and by a Sundman transformation. Maxwell's
equations coupled to anharmonic oscillators are globally solvable if the potential has bounded
derivatives up to order three \cite{JolyMetivierRauch1996}, and the field decays locally for many
potentials \cite{Jochmann2000}. The Maxwell--Bloch equations of two- and $N$-level media are also
globally solvable \cite{DonnatRauch1996,Dumas2005}.

\emph{Singularity formation.} Shock formation for one-dimensional genuinely nonlinear hyperbolic
systems is due to Lax \cite{Lax1964} and John \cite{John1974} (see \cite{Alinhac1995} for blowup
mechanisms of hyperbolic equations). For hyperbolic equations with fading memory, as in nonlinear
viscoelasticity, smooth solutions with large data still form shocks
\cite{MalekMadaniNohel1985,Dafermos1986}. For instantaneous nonlinear dielectrics, Bloom
\cite{Bloom1986} proves nonexistence of global smooth fields and the development of shocks, and
Christodoulou and Perez \cite{ChristodoulouPerez2016} describe the formation of shocks of
electromagnetic plane waves in nonlinear crystals. For Kerr-type laws, D'Ancona,
Nicaise and Schnaubelt \cite{DAncona2018} prove $L^2$ blowup of derivatives in
one dimension and on a cube, and a conditional non-continuation result on $\R^3$. For dielectrics with
memory of Maxwell--Hopkinson type, Bloom \cite{Bloom1981,Bloom1981ApplAnal} obtains growth estimates
and nonexistence of globally bounded solutions by logarithmic convexity and concavity arguments.
The comparison with a spatially homogeneous blowup solution, which is localized by finite speed of
propagation, goes back to Keller \cite{Keller1957} for semilinear wave equations. Other classical
blowup arguments can be found in \cite{Glassey1973,Levine1974,John1979}. For
semilinear wave equations with subconformal or conformal power nonlinearity, every blowup solution
blows up at the rate of the associated ODE \cite{MerleZaag2003,MerleZaag2005}, and the profile is known
in one space dimension \cite{MerleZaag2007}. In three space dimensions, the homogeneous blowup is
stable under small radial perturbations \cite{DonningerSchoerkhuber2012,DonningerSchoerkhuber2014}.
Stable ODE-type blowup is also known for some quasilinear wave equations \cite{Speck2020}. Homogeneous
fields with linear memory are governed by nonlinear Volterra equations, and we refer to
\cite{RobertsLasseigneOlmstead1993,Roberts1998,Brunner2017} for the blowup of such equations.

\emph{Coherent structures.} The linear spectral background of the time-harmonic SPPs of
\cite{DohnalRomani2021,DH24} is analyzed in \cite{BrownDohnalPlumWood2025}. Besides these SPPs,
time-harmonic reductions of nonlinear Maxwell equations have ground states of curl--curl problems
\cite{BartschDohnalPlumReichel2016}. Exact time-dependent solutions include traveling breathers in
waveguides with cubic laws, including retarded laws
\cite{OhremReichel2025,OhremReichel2026,Ohrem2026}, and polychromatic localized waves with complex
frequencies for retarded laws \cite{DohnalHanischHe2025}.

\subsection{Organization and notation}\label{subsec:intro-organization}
Concerning the outline of this paper, Section~\ref{sec:prelim} fixes the setting. In
Section~\ref{sec:explicit}, we construct the explicit solutions. Section~\ref{sec:cauchy} contains the
local theory of (CP), and Section~\ref{sec:blowup} proves the finite-energy blowup. In
Sections~\ref{sec:sign} and~\ref{sec:lorentz}, we study the passive and active signs and the
Lorentz-type kernel, respectively. Section~\ref{sec:disc} discusses the results and lists open
problems. Appendices~\ref{app:cauchy} and~\ref{app:lorentz} contain proofs, Appendix~\ref{sec:kerr}
treats the Kerr law, and Appendix~\ref{app:numerics} contains numerical illustrations, which are not
used in the proofs. Throughout, real time-dependent fields are denoted by $\cE,\cH,\cD$ and complex
time-harmonic amplitudes by $E,H,D$, as in \cite{DH24}. We cite the equations of \cite{DH24} in the
form ``(3b) in \cite{DH24}''. In Appendix~\ref{sec:kerr}, $E$ and $H$ also denote plane-wave
components. Further notation is fixed in Section~\ref{subsec:prelim-conv}.
\section{Setting: model, kernels and solution concepts}\label{sec:prelim}

In this section, we fix the framework of Sections~\ref{sec:explicit}--\ref{sec:blowup}. We introduce
the hypotheses \textup{(K3)} and \textup{(K1)}, reduce the cubic memory term to a filtered field
(Lemma~\ref{B:lem-factor}), prove the work identity (Lemma~\ref{B:lem-work}), define the solution
concepts and compute the time-harmonic coefficients of \textup{(K3)}
(Proposition~\ref{B:prop-chi3hat}).

\subsection{Conventions}\label{subsec:prelim-conv}\label{B:subsec-conv}
We use the notation of Section~\ref{subsec:intro-model} for \eqref{eq:max}--\eqref{eq:const}. We
write $e_1,e_2,e_3$ for the standard basis of $\R^3$, $B(x_0,r)$ for the open ball, and
$a\cdot b:=\sum_ja_jb_j$ for the bilinear dot product, also for complex vectors, so that
$|a|^2=a\cdot\overline a$. Fields are real valued unless stated otherwise. The Fourier transform in
space is $\mathcal Ff(\xi):=\int_{\R^3}f(x)\mathrm{e}^{-\mathrm{i}x\cdot\xi}\,dx$, and
$\langle\xi\rangle:=(1+|\xi|^2)^{1/2}$. For $h\in L^1_{\rm loc}([0,\infty))$ and $f$ defined on
$[0,T)$, with scalar, vector or Banach-space values, the causal convolution is
$(h\star f)(t):=\int_0^th(t-s)f(s)\,ds$, $0\le t<T$. We freely use standard facts on Lebesgue and
Bochner integrals (Fubini--Tonelli, differentiation under the integral sign, vector-valued integrals),
and refer to \cite{Folland1999} and \cite[Ch.~1]{ArendtBattyHieberNeubrander2001} for them. We write
$H^s:=H^s(\R^3;\R^3)$ for the real Sobolev space. For $s\ge3$, we have $H^s\hookrightarrow C^1_b$ and
$H^{s-1}\hookrightarrow C_b$ by Sobolev's embedding theorem, as
$\int\langle\xi\rangle^{2|\alpha|-2s}\,d\xi<\infty$ for $s>|\alpha|+3/2$. We always use these continuous
representatives. Note also that point evaluation is a bounded linear functional on $H^s$ for $s>3/2$.

\subsection{The kernels}\label{subsec:prelim-kernels}
All kernels in Sections~\ref{sec:prelim}--\ref{sec:blowup} are independent of $x$. We set
$k_\gamma(\tau):=\gamma\mathrm{e}^{-\gamma\tau}$ for $\tau\ge0$ and $k_\gamma(\tau):=0$ for $\tau<0$.
This function is the Debye relaxation kernel with rate $\gamma>0$.

\begin{definition}[Hypothesis \textup{(K3)}]\label{thm:prelim-K3}
Let $\kappa>0$ and $\gamma>0$. The cubic kernel is
\begin{equation}\label{B:eq-K3}\tag{K3}
\chi^{(3)}(x,\tau_1,\tau_2,\tau_3)=-\kappa\,k_\gamma(\tau_1)k_\gamma(\tau_2)k_\gamma(\tau_3),
\end{equation}
that is, $\chi^{(3)}=-\kappa\gamma^3\mathrm{e}^{-\gamma(\tau_1+\tau_2+\tau_3)}$ if
$\tau_1,\tau_2,\tau_3\ge0$ and $\chi^{(3)}=0$ otherwise.
\end{definition}

The kernel \eqref{B:eq-K3} is real valued, causal and independent of $x$, and it lies in $L^1(\R^3)$
with $\int\chi^{(3)}=-\kappa$. Hence it satisfies the hypotheses of \cite{DH24} recalled in
Section~\ref{sec:intro}. The overall sign of the kernel determines whether the cubic response is
active or passive (see Section~\ref{subsec:prelim-work}).

\begin{definition}[Hypothesis \textup{(K1)}]\label{B:def-K1}
The linear kernel $\chi^{(1)}(x,\tau)=\chi_1(\tau)$ does not depend on $x$, $\chi_1(\tau)=0$ for
$\tau<0$, and $\chi_1|_{(0,T)}\in W^{1,1}(0,T)$ for every $T>0$. We use the representative that is
absolutely continuous on $[0,\infty)$, write $\chi_1(0)$ for its value at $0$ (the right limit; a jump
at $\tau=0$ is allowed) and $\chi_1'\in L^1_{\rm loc}([0,\infty))$ for its a.e.\ derivative, so that
$\chi_1(\tau)=\chi_1(0)+\int_0^\tau\chi_1'(r)\,dr$ for $\tau\ge0$. In particular,
$\chi_1\in L^\infty(0,T)$ for every $T>0$. With $\gamma$ from \eqref{B:eq-K3} we set
\begin{gather*}
K(T):=|\chi_1(0)|+\|\chi_1'\|_{L^1(0,T)}+\gamma,\\
\Lambda(T):=\|\chi_1\|_{L^1(0,T)}+\gamma^{-1}\|\chi_1'\|_{L^1(0,T)}+\gamma^{-1}|\chi_1(0)| .
\end{gather*}
Both functions are nondecreasing in $T$.
\end{definition}

The standard dispersion laws satisfy \textup{(K1)}. The proof of the following lemma consists of
elementary Fourier integrals and is given in Appendix~\ref{app:cauchy}.

\begin{lemma}[Drude, Debye and Lorentz kernels]\label{B:lem-examples}
The following kernels satisfy \textup{(K1)}, and so do finite sums of them.
\begin{enumerate}[label=\textup{(\alph*)},leftmargin=*]
\item \emph{Drude.} For $\omega_p>0$ and $\gamma_D\in\R\setminus\{0\}$ let
$\chi_1(\tau):=\frac{\omega_p^2}{\gamma_D}(1-\mathrm{e}^{-\gamma_D\tau})$ for $\tau\ge0$; for
$\gamma_D=0$ let $\chi_1(\tau):=\omega_p^2\tau$. Then $\chi_1(0)=0$,
$\chi_1'(\tau)=\omega_p^2\mathrm{e}^{-\gamma_D\tau}$, and for $\omega\in\C$ with
$\operatorname{Im}\omega>\max\{0,-\gamma_D\}$ the integral $\hat\chi_1(\omega)$ converges absolutely
and
\begin{equation}\label{eq:prelim-drude}
\hat\chi_1(\omega)=-\frac{\omega_p^2}{\omega^2+\mathrm{i}\gamma_D\omega},
\end{equation}
which is \textup{(8)} in \cite{DH24}.
\item \emph{Debye.} For $\Delta\chi\in\R$ and $\tau_D>0$, the kernel
$\chi_1(\tau):=\frac{\Delta\chi}{\tau_D}\mathrm{e}^{-\tau/\tau_D}$ \textup{(}$\tau\ge0$\textup{)} has
$\chi_1(0)=\Delta\chi/\tau_D$ and $\hat\chi_1(\omega)=\Delta\chi/(1-\mathrm{i}\omega\tau_D)$ for
$\operatorname{Im}\omega>-1/\tau_D$.
\item \emph{Lorentz.} Let $\omega_0>\gamma_L/2\ge0$ and $\Omega_L:=(\omega_0^2-\gamma_L^2/4)^{1/2}$.
The kernel
$\chi_1(\tau):=\omega_p^2\Omega_L^{-1}\mathrm{e}^{-\gamma_L\tau/2}\sin(\Omega_L\tau)$ \textup{(}$\tau\ge0$\textup{)}
has $\chi_1(0)=0$ and $\hat\chi_1(\omega)=\omega_p^2/(\omega_0^2-\omega^2-\mathrm{i}\gamma_L\omega)$ for
$\operatorname{Im}\omega>-\gamma_L/2$.
\end{enumerate}
\end{lemma}

\begin{remark}\label{B:rem-K1}
(i) Hypothesis \textup{(K1)} excludes an instantaneous part $\chi_\infty\delta_0(\tau)$, which is not
a function. Hence the constant susceptibilities used for dielectrics in \cite{DH24} are not covered
literally. Such a part with $1+\chi_\infty>0$ adds $\varepsilon_0\chi_\infty\cE$ to \eqref{eq:const}.
The resulting law has the form \eqref{eq:const} with $\varepsilon_0$, $\chi^{(1)}$ and $\chi^{(3)}$
replaced by $\varepsilon_0(1+\chi_\infty)$, $\chi^{(1)}/(1+\chi_\infty)$ and
$\chi^{(3)}/(1+\chi_\infty)$, respectively. For \eqref{B:eq-K3}, this means that $\kappa$ is replaced
by $\kappa/(1+\chi_\infty)$. Correspondingly, $c_0$ becomes
$(\varepsilon_0(1+\chi_\infty)\mu_0)^{-1/2}$. Therefore, such a background permittivity only rescales
the constants. The results below hold with the rescaled constants, and we state them for
$\chi_\infty=0$.

(ii) \emph{The Drude law on the real axis.} Like \textup{(8)} in \cite{DH24},
Lemma~\ref{B:lem-examples}(a) allows $\gamma_D\le0$, and this causes no difficulty for the
zero-history problem. If $\gamma_D\ge0$, then $\chi_1\notin L^1(\R)$, and for real $\omega\ne0$ the
right-hand side of \eqref{eq:prelim-drude} is the boundary value
$\lim_{\eta\downarrow0}\hat\chi_1(\omega+\mathrm{i}\eta)$. For $\gamma_D>0$, the Fourier transform of
$\chi_1$ in $\mathcal S'(\R)$ is the principal value of \eqref{eq:prelim-drude} plus
$\pi\omega_p^2\gamma_D^{-1}\delta_0$. If $\gamma_D<0$, then $\chi_1$ grows like
$\mathrm{e}^{|\gamma_D|\tau}$, and $\hat\chi_1(\omega)$ converges absolutely only for
$\operatorname{Im}\omega>|\gamma_D|$. In this case, the right-hand side of \eqref{eq:prelim-drude} has
a pole at $\mathrm{i}|\gamma_D|$. On the real axis, it is the meromorphic continuation from that
half-plane, and it is not the Fourier transform of the causal kernel. These facts are proved in
Appendix~\ref{app:cauchy}.

(iii) For every $\gamma_D\in\R$ and every continuous field $\cE$ with zero history, the linear
polarization $\cP_1:=\varepsilon_0\chi_1\star\cE$ of the Drude kernel is $C^2$, with
$\partial_t\cP_1=\varepsilon_0\chi_1'\star\cE$ and
$\partial_t^2\cP_1=\varepsilon_0\omega_p^2\cE-\gamma_D\partial_t\cP_1$. To see this, we apply
Lemma~\ref{B:lem-leibniz} to $\chi_1$ (with $\chi_1(0)=0$) and to
$\chi_1'=\omega_p^2\mathrm{e}^{-\gamma_D\tau}$, which also satisfies \textup{(K1)}. In addition, we
have $\cP_1(0)=\partial_t\cP_1(0)=0$. Thus the linear memory term in \eqref{eq:const} is the causal
solution operator of the Drude oscillator.

(iv) The linear memory integral in \eqref{eq:const} converges absolutely only for histories with
$\int_{-\infty}^t|\chi_1(t-s)|\,|\cE(x,s)|\,ds<\infty$. For a Drude kernel, we have $\chi_1(0)=0$ and
$\chi_1'>0$, and hence $\chi_1\ge\chi_1(1)>0$ on $[1,\infty)$ for every $\gamma_D\in\R$. Therefore,
this condition fails for every field with $|\cE(x,s)|\ge c>0$ on a half-line $(-\infty,t_1]$. For
$\gamma_D>0$, we also have $\chi_1\le\omega_p^2/\gamma_D$, and for locally integrable $\cE(x,\cdot)$
the condition means $\int_{-\infty}^{t-1}|\cE(x,s)|\,ds<\infty$. For $\gamma_D=0$ and $\gamma_D<0$, the
weight $\chi_1(t-s)$ grows linearly and exponentially, respectively, as $s\to-\infty$. Zero history is
admissible for every $\gamma_D$.
\end{remark}

\subsection{The filtered field and the cubic term}\label{subsec:prelim-filter}
For a field $\cE$ we put, whenever the integral converges absolutely,
\begin{equation}\label{B:eq-y}
y(x,t):=\gamma\int_{-\infty}^t\mathrm{e}^{-\gamma(t-s)}\cE(x,s)\,ds=\int_\R k_\gamma(t-s)\cE(x,s)\,ds .
\end{equation}
For a field with zero history, i.e.\ $\cE(x,s)=0$ for $s<0$, we have
$y(x,\cdot)=k_\gamma\star\cE(x,\cdot)$. If $\cE$ is also continuous, then the filtered field is the
solution of the relaxation equation $\partial_ty=\gamma(\cE-y)$ with $y(x,0)=0$ (see
Lemma~\ref{B:lem-work}).

\begin{lemma}[Factorization of the cubic term]\label{B:lem-factor}
Let $\cE(x,\cdot):\R\to\R^3$ be measurable, and let $(x,t)$ satisfy
\begin{equation}\label{B:eq-abs}
\int_{-\infty}^t\mathrm{e}^{-\gamma(t-s)}\,|\cE(x,s)|\,ds<\infty .
\end{equation}
Then the integrand of the cubic term of \eqref{eq:const},
$f(s):=\chi^{(3)}(x,t-s_1,t-s_2,t-s_3)\big(\cE(x,s_2)\cdot\cE(x,s_3)\big)\cE(x,s_1)$ with
$s=(s_1,s_2,s_3)$, belongs to $L^1(\R^3;\R^3)$, and
\begin{equation}\label{B:eq-factor}
\varepsilon_0\int_{\R^3}f(s)\,ds=-\varepsilon_0\kappa\,|y(x,t)|^2y(x,t).
\end{equation}
Condition \eqref{B:eq-abs} holds in particular if $\cE(x,\cdot)$ is bounded on $(-\infty,t]$, or if
$t\ge0$, $\cE(x,s)=0$ for $s<0$ and $\cE(x,\cdot)\in L^1(0,t)$.
\end{lemma}

\begin{proof}
Fix $(x,t)$ and suppress $x$. The function $f$ is measurable. By using
$|\cE(s_2)\cdot\cE(s_3)|\le|\cE(s_2)|\,|\cE(s_3)|$, we obtain
$|f(s)|\le\kappa\prod_{j=1}^3k_\gamma(t-s_j)|\cE(s_j)|$. By Tonelli's theorem, we have
\[
\int_{\R^3}|f(s)|\,ds\le\kappa\Big(\int_\R k_\gamma(t-\sigma)|\cE(\sigma)|\,d\sigma\Big)^3
=\kappa\gamma^3\Big(\int_{-\infty}^t\mathrm{e}^{-\gamma(t-\sigma)}|\cE(\sigma)|\,d\sigma\Big)^3,
\]
which is finite by \eqref{B:eq-abs}.
The $i$-th component is
$f_i(s)=-\kappa\sum_{l=1}^3\big[k_\gamma(t-s_1)\cE_i(s_1)\big]\big[k_\gamma(t-s_2)\cE_l(s_2)\big]
\big[k_\gamma(t-s_3)\cE_l(s_3)\big]$. Each summand is a product of three functions of one variable,
and each of these functions is integrable by \eqref{B:eq-abs}. Hence Fubini's theorem gives
$\int f_i\,ds=-\kappa\sum_ly_i(t)y_l(t)^2=-\kappa|y(t)|^2y_i(t)$. If $|\cE|\le C$ on $(-\infty,t]$,
then the integral in \eqref{B:eq-abs} is at most $C/\gamma$. In the second case, it is at most
$\|\cE\|_{L^1(0,t)}$.
\end{proof}

\subsection{Work identity; passive and active responses}\label{subsec:prelim-work}
Let $\cE,\cH,\cP$ be $C^1$ fields such that $\cD=\varepsilon_0\cE+\cP$ and $\cH$ satisfy the two
evolution equations in \eqref{eq:max}. Note that
$\cE\cdot\partial_t\cD+\mu_0\cH\cdot\partial_t\cH=\cE\cdot\nabla\times\cH-\cH\cdot\nabla\times\cE
=-\nabla\cdot(\cE\times\cH)$. Hence Poynting's identity
\begin{equation}\label{eq:prelim-poynting}
\partial_t\Big(\frac{\varepsilon_0}{2}|\cE|^2+\frac{\mu_0}{2}|\cH|^2\Big)+\nabla\cdot(\cE\times\cH)
=-\cE\cdot\partial_t\cP
\end{equation}
holds. Thus $\cE\cdot\partial_t\cP$ is the power density transferred from the field to the medium.
By Lemma~\ref{B:lem-factor}, the cubic part of the polarization defined by \eqref{eq:const} and
\eqref{B:eq-K3} is $\cP_{\rm NL}=-\varepsilon_0\kappa|y|^2y$. The next lemma gives the work done on
this cubic polarization by a field with zero history.

\begin{lemma}[Work done on the cubic polarization]\label{B:lem-work}
In this lemma $\kappa\in\R\setminus\{0\}$ may have either sign. Fix $x$, let $0<T\le\infty$, and let
$\cE=\cE(x,\cdot)$ be continuous on $[0,T)$ with $\cE(s)=0$ for $s<0$. Let
$y(t)=\gamma\int_0^t\mathrm{e}^{-\gamma(t-s)}\cE(s)\,ds$ be the filtered field \eqref{B:eq-y}, and let
$\cP_{\rm NL}(t):=-\varepsilon_0\kappa|y(t)|^2y(t)$ for $0\le t<T$ and $\cP_{\rm NL}(t):=0$ for $t<0$;
by Lemma~\ref{B:lem-factor}, $\cP_{\rm NL}(t)$ is the cubic term of \eqref{eq:const} at $(x,t)$. Then
$y\in C^1([0,T))$, $y(0)=0$, $y'=\gamma(\cE-y)$, $\cP_{\rm NL}\in C^1((-\infty,T))$, and for
$0\le t<T$
\begin{equation}\label{B:eq-work}
W(t):=\int_0^t\cE(s)\cdot\cP_{\rm NL}'(s)\,ds
=-\varepsilon_0\kappa\Big[\frac34|y(t)|^4+\frac1\gamma\int_0^t\big(|y|^2|y'|^2+2(y\cdot y')^2\big)\,ds\Big].
\end{equation}
Consequently, if $\kappa>0$, then $W(t)\le0$, and for $0<t<T$, $W(t)<0$ unless $\cE\equiv0$ on
$[0,t]$; if $\kappa<0$, then $W(t)\ge0$.
\end{lemma}

\begin{proof}
As $\mathrm{e}^{\gamma t}y(t)=\gamma\int_0^t\mathrm{e}^{\gamma s}\cE(s)\,ds$ with a continuous
integrand, we have $y\in C^1([0,T))$, $y(0)=0$ and $y'=\gamma(\cE-y)$. By the chain rule, we obtain
$\cP_{\rm NL}\in C^1([0,T))$ with $\cP_{\rm NL}'=-\varepsilon_0\kappa\big(|y|^2y'+2(y\cdot y')y\big)$,
and this derivative vanishes at $t=0$. As also $\cP_{\rm NL}(0)=0$, we get
$\cP_{\rm NL}\in C^1((-\infty,T))$.
Note that $|y|^2y'+2(y\cdot y')y=M(y)y'$ and $|y|^2|y'|^2+2(y\cdot y')^2=y'\cdot M(y)y'$, with
$M(y)=|y|^2I+2\,y\otimes y$. Inserting $\cE=y+\gamma^{-1}y'$, we get
\begin{equation}\label{eq:prelim-alg}
\cE\cdot M(y)y'=\tfrac34\big(|y|^4\big)'+\gamma^{-1}\,y'\cdot M(y)y',
\end{equation}
and integration over $[0,t]$ yields \eqref{B:eq-work}. The bracket in \eqref{B:eq-work} is
nonnegative, which gives the stated signs. If $W(t)=0$ for some $t>0$, then the continuous
nonnegative integrand vanishes on $[0,t]$. Hence $(|y|^2)'=2y\cdot y'=0$ there, so that
$|y|^2\equiv|y(0)|^2=0$ and $\cE=y+\gamma^{-1}y'\equiv0$ on $[0,t]$.
\end{proof}

Following the terminology for linear media (see \cite{Willems1972} for dissipative dynamical systems
in general), we call a cubic response \emph{passive} if the work $W(t)$ done on it is nonnegative for
every input with zero history and every $t$, and \emph{active} otherwise. By Lemma~\ref{B:lem-work},
the kernel \eqref{B:eq-K3} with $\kappa>0$ is active in the strongest sense. More precisely, every
nonzero field with zero history does negative work on the cubic polarization, i.e.\ it receives net
energy from the cubic response. The same formula with $\kappa<0$, i.e.\ the kernel $\chi^{(3)}_{+1}$
of Section~\ref{sec:sign} with $|\kappa|$ in place of $\kappa$, is passive (see
Corollary~\ref{C:cor:passive}). In Sections~\ref{sec:explicit}--\ref{sec:blowup}, we consider the case
$\kappa>0$.

\subsection{Solution concepts}\label{subsec:prelim-sol}
We use the following two notions of solution. Initial--history problems with general histories are
considered in Section~\ref{sec:sign} (see Definition~\ref{C:def:sol}).

\begin{definition}[Eternal classical solutions]\label{thm:prelim-eternal}
Let $T\in(-\infty,\infty]$. A \emph{classical solution of \eqref{eq:max}--\eqref{eq:const} on
$\R^3\times(-\infty,T)$} is a pair $\cE,\cH\in C^1(\R^3\times(-\infty,T);\R^3)$ such that for every
$(x,t)$ all integrals in \eqref{eq:const} converge absolutely, the field $\cD$ defined by
\eqref{eq:const} lies in $C^1(\R^3\times(-\infty,T);\R^3)$, and \eqref{eq:max} holds pointwise on
$\R^3\times(-\infty,T)$. Such solutions are called \emph{eternal}.
\end{definition}

In \eqref{eq:const}, we extend $\cE$ to $s\ge T$ arbitrarily. By the causality of the kernels, the
integrals at times $t<T$ do not depend on the extension.

\begin{definition}[Problem \textup{(CP)}]\label{B:def-CP}
Let $s\ge3$, $T\in(0,\infty]$ and $\cE_0,\cH_0\in H^s$. A \emph{solution of \textup{(CP)} on $[0,T)$}
is a pair $(\cE,\cH)\in\big(C([0,T);H^s)\cap C^1([0,T);H^{s-1})\big)^2$ with
$(\cE,\cH)(0)=(\cE_0,\cH_0)$ such that, after extending $\cE(\cdot,t):=0$ for $t<0$,
\begin{enumerate}[label=\textup{(\alph*)},leftmargin=*]
\item for every $(x,t)\in\R^3\times[0,T)$ the integrals in \eqref{eq:const} converge absolutely;
\item the field $\cD$ defined by \eqref{eq:const} satisfies $\cD|_{[0,T)}\in C^1([0,T);H^{s-1})$;
\item the relations \eqref{eq:max} hold for every $t\in(0,T)$, the two evolution equations in
$H^{s-1}$ and the divergence conditions in $H^{s-2}$.
\end{enumerate}
More generally, a \emph{classical solution of \textup{(CP)} on $\R^3\times[0,T)$} with data
$(\cE_0,\cH_0)$ is a pair $\cE,\cH\in C^1(\R^3\times[0,T);\R^3)$ with $(\cE,\cH)(\cdot,0)=(\cE_0,\cH_0)$
such that, with $\cE:=0$ for $t<0$, the field $\cD$ defined by \eqref{eq:const} lies in
$C^1(\R^3\times[0,T))$ and \eqref{eq:max} holds pointwise on $\R^3\times(0,T)$. Here
$C^1(\R^3\times[0,T))$ means one-sided time derivatives at $t=0$, with all first derivatives
continuous up to $t=0$; no integrability in $x$ is required.
\end{definition}

For a classical solution of \textup{(CP)}, the integrals in \eqref{eq:const} converge absolutely by
Lemma~\ref{B:lem-factor} (second case) and by $\chi_1\in L^1(0,t)$. These integrals vanish for
$t\le0$, so that $\cD(\cdot,t)=0$ for $t<0$ and $\cD(\cdot,0)=\varepsilon_0\cE_0$. The jump of $\cD$ at
$t=0$ is the switching on, and \eqref{eq:max} is imposed only for $t>0$. Conditions (a) and (b) hold
automatically in the stated regularity class (see Steps~0 and~1 of the proof of
Theorem~\ref{B:thm-equiv}). We keep them to make the meaning of \eqref{eq:const} explicit.
We do not assume that the data are divergence free. However, divergence-free data are necessary for
a solution to exist, since $\nabla\cdot\cD(t)\to\varepsilon_0\nabla\cdot\cE_0$ as $t\downarrow0$ (see
Theorem~\ref{B:thm-equiv}(a) and Proposition~\ref{B:prop-impulse}). Every solution of \textup{(CP)}
on $[0,T)$ is a classical solution of \textup{(CP)} on $\R^3\times[0,T)$ (see
Theorem~\ref{B:thm-equiv}). In Sections~\ref{sec:cauchy} and~\ref{sec:blowup}, ``classical'' refers
to this notion.

\begin{proposition}[The switched-on problem as an impulsively driven system]\label{B:prop-impulse}
Let $T\in(0,\infty]$ and let $(\cE,\cH)$ be a classical solution of \textup{(CP)} on
$\R^3\times[0,T)$ with data $(\cE_0,\cH_0)$. Extend $\cE$, $\cH$ and $\cD$ by $0$ to $t<0$. Then
$\nabla\cdot\cE_0=\nabla\cdot\cH_0=0$, the field $\cD$ is given by \eqref{eq:const} at every
$(x,t)\in\R^3\times(-\infty,T)$, and in the sense of distributions on $\R^3\times(-\infty,T)$
\begin{equation}\label{B:eq-impulse}
\partial_t\cD=\nabla\times\cH-\mathcal J,\qquad \mu_0\partial_t\cH=-\nabla\times\cE-\mathcal K,\qquad
\nabla\cdot\cD=\nabla\cdot\cH=0,
\end{equation}
with the impulsive currents $\mathcal J:=-\varepsilon_0\cE_0\otimes\delta_0$ and
$\mathcal K:=-\mu_0\cH_0\otimes\delta_0$, where $\delta_0$ is the Dirac measure at $t=0$. Both currents
are divergence free. Conversely, if $\cE,\cH\in C^1(\R^3\times[0,T))$ vanish for $t<0$, the field $\cD$
defined by \eqref{eq:const} lies in $C^1(\R^3\times[0,T))$, and \eqref{B:eq-impulse} holds with
$\cE_0:=\cE(\cdot,0)$ and $\cH_0:=\cH(\cdot,0)$, then $(\cE,\cH)$ is a classical solution of
\textup{(CP)} on $\R^3\times[0,T)$.
\end{proposition}

\begin{proof}
For $t<0$, all integrands in \eqref{eq:const} vanish, so that the field defined by \eqref{eq:const} is
$0$ there. At $t=0$, the memory integrals vanish, and hence $\cD(\cdot,0)=\varepsilon_0\cE_0$. As
$\cD\in C^1(\R^3\times[0,T))$ and $\nabla\cdot\cD=0$ on $\R^3\times(0,T)$, we let $t\downarrow0$ and
obtain $\varepsilon_0\nabla\cdot\cE_0=\nabla\cdot\cD(\cdot,0)=0$. Similarly, $\nabla\cdot\cH_0=0$. Let
$\psi\in C_c^\infty(\R^3\times(-\infty,T);\R^3)$. Note that $\cD(x,\cdot)$ is $C^1$ on $[0,T)$ and
vanishes for $t<0$. By integrating by parts in $t$ and in $x$ and using
$\partial_t\cD=\nabla\times\cH$ for $t>0$, we obtain
\begin{align*}
\langle\partial_t\cD-\nabla\times\cH,\psi\rangle&=-\iint\cD\cdot\partial_t\psi-\iint\cH\cdot(\nabla\times\psi)\\
&=\int_{\R^3}\cD(x,0)\cdot\psi(x,0)\,dx=\langle-\mathcal J,\psi\rangle .
\end{align*}
The same computation with $\mu_0\cH$ in place of $\cD$ and $\mu_0\partial_t\cH=-\nabla\times\cE$ for
$t>0$ gives the second relation. For scalar $\phi\in C_c^\infty(\R^3\times(-\infty,T))$, we have
$-\iint\cD\cdot\nabla\phi=\int_0^T\!\!\int(\nabla\cdot\cD)\phi\,dx\,dt=0$, and similarly for $\cH$.
Moreover, $\nabla\cdot\mathcal J=-\varepsilon_0(\nabla\cdot\cE_0)\otimes\delta_0=0$ and
$\nabla\cdot\mathcal K=0$. Conversely, we test \eqref{B:eq-impulse} with $\psi$ supported in
$\R^3\times(0,T)$, where $\mathcal J=\mathcal K=0$, and obtain \eqref{eq:max} on $\R^3\times(0,T)$ in
the sense of distributions. As all terms are continuous functions there, \eqref{eq:max} holds
pointwise.
\end{proof}

\subsection{Time-harmonic coefficients}\label{subsec:prelim-harmonic}
The time-harmonic law (3b) in \cite{DH24} (see Section~\ref{subsec:intro-model}) involves the
coefficients $\hat\chi^{(3)}(-\omega,\omega,\omega)$, $\hat\chi^{(3)}(\omega,-\omega,\omega)$ and
$\hat\chi^{(3)}(\omega,\omega,-\omega)$. Dohnal and He \cite{DH24} assume for simplicity that these
coefficients coincide. For \eqref{B:eq-K3}, this holds exactly.

\begin{proposition}[Time-harmonic coefficients of \textup{(K3)}]\label{B:prop-chi3hat}
Let $\chi^{(3)}$ be given by \eqref{B:eq-K3}.
\begin{enumerate}[label=\textup{(\alph*)},leftmargin=*]
\item For $\omega_j\in\C$ with $\operatorname{Im}\omega_j>-\gamma$, $j=1,2,3$, the integral
$\hat\chi^{(3)}(\omega_1,\omega_2,\omega_3)$ converges absolutely and equals
$-\kappa\prod_{j=1}^3\gamma/(\gamma-\mathrm{i}\omega_j)$.
\item For real $\omega$ the three coefficients in \textup{(3b)} of \cite{DH24} coincide:
\begin{multline*}
\hat\chi^{(3)}(-\omega,\omega,\omega)=\hat\chi^{(3)}(\omega,-\omega,\omega)=\hat\chi^{(3)}(\omega,\omega,-\omega)\\
=-\frac{\kappa\gamma^3(\gamma+\mathrm{i}\omega)}{(\gamma^2+\omega^2)^2}=:\hat\chi^{(3)}(\omega).
\end{multline*}
Hence the simplifying assumption of \cite{DH24} holds exactly, and \textup{(3b)} of \cite{DH24}
becomes
\begin{equation}\label{eq:prelim-3b}
D=\varepsilon_0\big(1+\hat\chi_1(\omega)\big)E+\varepsilon_0\hat\chi^{(3)}(\omega)\big(2|E|^2E+(E\cdot E)\overline E\big).
\end{equation}
\item \textup{(}Kerr-defocusing.\textup{)} For all $\omega\in\R$,
$\operatorname{Re}\hat\chi^{(3)}(\omega)=-\kappa\gamma^4(\gamma^2+\omega^2)^{-2}<0$ and
$\operatorname{Im}\hat\chi^{(3)}(\omega)=-\kappa\gamma^3\omega(\gamma^2+\omega^2)^{-2}$; thus
\eqref{B:eq-K3} is Kerr-defocusing at every frequency in the sense of
Definition~\ref{thm:lorentz-focusing}. As $\gamma\to\infty$, $\hat\chi^{(3)}(\omega)\to-\kappa$, the
instantaneous defocusing Kerr coefficient.
\item \textup{(}Nonlinear gain.\textup{)} Let $\omega\in\R\setminus\{0\}$, $E\in\C^3\setminus\{0\}$,
$P:=\hat\chi^{(3)}(\omega)\big(2|E|^2E+(E\cdot E)\overline E\big)$, and consider the real fields
$\cE(t):=E\mathrm{e}^{-\mathrm{i}\omega t}+\text{c.c.}$ and
$\cP_{\rm NL}(t):=\varepsilon_0P\mathrm{e}^{-\mathrm{i}\omega t}+\text{c.c.}$ Then the mean power
transferred to the cubic polarization over one period is
\begin{align*}
\frac{|\omega|}{2\pi}\int_0^{2\pi/|\omega|}\cE\cdot\partial_t\cP_{\rm NL}\,dt
&=2\omega\varepsilon_0\operatorname{Im}\hat\chi^{(3)}(\omega)\big(2|E|^4+|E\cdot E|^2\big)\\
&=-\frac{2\varepsilon_0\kappa\gamma^3\omega^2}{(\gamma^2+\omega^2)^2}\big(2|E|^4+|E\cdot E|^2\big)<0 .
\end{align*}
\end{enumerate}
\end{proposition}

\begin{proof}
(a) The integrand factorizes, and
$\int_0^\infty\gamma\mathrm{e}^{-(\gamma-\mathrm{i}\omega_j)\tau}\,d\tau=\gamma/(\gamma-\mathrm{i}\omega_j)$,
since $\operatorname{Re}(\gamma-\mathrm{i}\omega_j)=\gamma+\operatorname{Im}\omega_j>0$.
(b), (c) Each of the three arguments contains $\omega$ twice and $-\omega$ once, and the product in
(a) is symmetric. Hence all three values are equal to
$-\kappa\gamma^3\big[(\gamma+\mathrm{i}\omega)(\gamma-\mathrm{i}\omega)^2\big]^{-1}$. By using
$(\gamma+\mathrm{i}\omega)(\gamma-\mathrm{i}\omega)=\gamma^2+\omega^2$ and
$(\gamma-\mathrm{i}\omega)^{-1}=(\gamma+\mathrm{i}\omega)/(\gamma^2+\omega^2)$, we obtain the stated
formula, its real and imaginary parts and the limit $\gamma\to\infty$. Inserting this formula into
(3b) of \cite{DH24}, we get \eqref{eq:prelim-3b}.
(d) We have
$\cE\cdot\partial_t\cP_{\rm NL}=\varepsilon_0\big(E\mathrm{e}^{-\mathrm{i}\omega t}+\overline E\mathrm{e}^{\mathrm{i}\omega t}\big)
\cdot\big(-\mathrm{i}\omega P\mathrm{e}^{-\mathrm{i}\omega t}+\mathrm{i}\omega\overline P\mathrm{e}^{\mathrm{i}\omega t}\big)$.
The terms with $\mathrm{e}^{\pm2\mathrm{i}\omega t}$ have mean zero over a period, so the mean equals
$\mathrm{i}\omega\varepsilon_0(E\cdot\overline P-\overline E\cdot P)=2\omega\varepsilon_0\operatorname{Im}(\overline E\cdot P)$.
Note that $\overline E\cdot P=\hat\chi^{(3)}(\omega)\big(2|E|^4+|E\cdot E|^2\big)$, as
$\overline E\cdot\overline E=\overline{E\cdot E}$. Together with (c), this gives the last expression.
\end{proof}

With the convention $\mathrm{e}^{-\mathrm{i}\omega t}$ of \cite{DH24}, the inequality
$\operatorname{Im}\hat\chi_1(\omega)>0$ for $\omega>0$ means absorption, as for the Drude law with
$\gamma_D>0$. By (d), the cubic response with the kernel \eqref{B:eq-K3} transfers energy to the field
on average at every nonzero frequency (nonlinear gain). The corresponding statement in the time domain
is the work identity of Lemma~\ref{B:lem-work}.

\begin{remark}[Ordering of the frequency arguments]\label{B:rem-3b}
In \eqref{eq:const}, the free vector is in the slot $s_1$. With this slot order, the
coefficients of $|E|^2E$ and $(E\cdot E)\overline E$ in the $\mathrm{e}^{-\mathrm{i}\omega t}$ part of
the cubic term are $\hat\chi^{(3)}(\omega,-\omega,\omega)+\hat\chi^{(3)}(\omega,\omega,-\omega)$ and
$\hat\chi^{(3)}(-\omega,\omega,\omega)$, respectively (see Lemma~\ref{C:lem:harmonics}), while (3b) in
\cite{DH24} corresponds to the free vector in the slot $s_3$ (see
Lemma~\ref{C:lem:harmonics}(c)). The two forms coincide under the simplifying assumption of
\cite{DH24}. They also coincide for the kernels \eqref{B:eq-K3}, $\chi^{(3)}_\sigma$ and
$\chi^{(3)}_L$ of this paper, which are symmetric in $(\tau_1,\tau_2,\tau_3)$. For the products of
Proposition~\ref{C:prop:debye}, Corollary~\ref{C:cor:polar} covers both forms.
\end{remark}
\section{Explicit blowup solutions}\label{sec:explicit}\label{B:subsec-B1}

In this section, we assume that $\chi^{(1)}\equiv0$ and that $\chi^{(3)}$ is the kernel
\eqref{B:eq-K3}. We construct explicit, spatially homogeneous eternal solutions (see
Definition~\ref{thm:prelim-eternal}). Their electric field blows up at a prescribed time $T$ like
$(T-t)^{-3/2}$, while $\cH\equiv0$ and $\cD$ is constant.

\begin{theorem}[Explicit blowup solutions]\label{B:thm-eternal}
Let $\chi^{(1)}\equiv0$, let $\chi^{(3)}$ be given by \eqref{B:eq-K3}, let $T\in\R$, and let
$a\in\R^3$ with $|a|=1$. For $(x,t)\in\R^3\times(-\infty,T)$ define
\begin{equation}\label{B:eq-eternal}
\cE(x,t):=\kappa^{-1/2}\big(1-\mathrm{e}^{2\gamma(t-T)}\big)^{-3/2}a,\qquad \cH(x,t):=0 .
\end{equation}
Then the following hold.
\begin{enumerate}[label=\textup{(\alph*)},leftmargin=*]
\item For every $(x,t)$ with $t<T$ all integrals in \eqref{eq:const} converge absolutely,
$y(x,t)=\kappa^{-1/2}\big(1-\mathrm{e}^{2\gamma(t-T)}\big)^{-1/2}a$, and $\cD(x,t)=0$.
\item $(\cE,\cH)$ is a classical solution of \eqref{eq:max}--\eqref{eq:const} on
$\R^3\times(-\infty,T)$, and $\cE\in C^\infty(\R^3\times(-\infty,T))$.
\item The map $t\mapsto|\cE(x,t)|$ is strictly increasing, $|\cE(x,t)|\to\kappa^{-1/2}$ as
$t\to-\infty$, and, uniformly in $x$,
\[
\lim_{t\uparrow T}\frac{|\cE(x,t)|}{\kappa^{-1/2}\big(2\gamma(T-t)\big)^{-3/2}}=1;
\]
in particular, $\|\cE(t)\|_{L^\infty}\to\infty$ as $t\uparrow T$.
\item \textup{(}Only $\cE$ and the polarization blow up; activity.\textup{)} $\cD\equiv0$ and
$\cH\equiv0$; the cubic term of \eqref{eq:const}, $\cP_{\rm NL}:=-\varepsilon_0\kappa|y|^2y$, equals
$-\varepsilon_0\cE$; and for $t_1<t<T$
\[
\int_{t_1}^t\cE(x,s)\cdot\partial_s\cP_{\rm NL}(x,s)\,ds=-\frac{\varepsilon_0}{2}\big(|\cE(x,t)|^2-|\cE(x,t_1)|^2\big)<0 .
\]
Thus the field does negative work on the medium: the growth of $\cE$ is fed by the active cubic
response.
\end{enumerate}
\end{theorem}

\begin{proof}
Put $u(t):=1-\mathrm{e}^{2\gamma(t-T)}$ for $t<T$. Then $u\in C^\infty$, $0<u<1$,
$u'=-2\gamma(1-u)<0$, $u(t)\to1$ as $t\to-\infty$ and $u(t)\to0$ as $t\uparrow T$. Let
$e(t):=\kappa^{-1/2}u(t)^{-3/2}$ and $Y(t):=\kappa^{-1/2}u(t)^{-1/2}$, so that $\cE=e(t)a$.

\emph{Step 1: two identities.} We first note that $\kappa Y^3=e$. We also have
$Y'=-\frac12\kappa^{-1/2}u^{-3/2}u'=\gamma\kappa^{-1/2}(1-u)u^{-3/2}$ and
$\gamma(e-Y)=\gamma\kappa^{-1/2}\big(u^{-3/2}-u^{-1/2}\big)=\gamma\kappa^{-1/2}u^{-3/2}(1-u)$. Hence
\begin{equation}\label{B:eq-Yode}
Y'=\gamma(e-Y)\qquad\text{on }(-\infty,T).
\end{equation}

\emph{Step 2: $Y$ is the filtered field.} As $u$ is decreasing, $e$ is positive and increasing.
Hence $0<e(s)\le e(t)$ for $s\le t$, and \eqref{B:eq-abs} holds. By \eqref{B:eq-Yode}, we have
$\frac{d}{ds}\big(\mathrm{e}^{\gamma s}Y(s)\big)=\gamma\mathrm{e}^{\gamma s}e(s)$, and hence
$\mathrm{e}^{\gamma t}Y(t)-\mathrm{e}^{\gamma r}Y(r)=\gamma\int_r^t\mathrm{e}^{\gamma s}e(s)\,ds$ for
$r<t<T$. As $r\to-\infty$, we have $Y(r)\to\kappa^{-1/2}$ and thus $\mathrm{e}^{\gamma r}Y(r)\to0$,
while the right-hand side converges by monotone convergence. Therefore,
$y(x,t)=\gamma\int_{-\infty}^t\mathrm{e}^{-\gamma(t-s)}e(s)\,ds\;a=Y(t)a$.

\emph{Step 3: $\cD\equiv0$ and \eqref{eq:max}.} The linear memory integral vanishes, as
$\chi^{(1)}\equiv0$. By Lemma~\ref{B:lem-factor} and $|a|=1$, the cubic term equals
$-\varepsilon_0\kappa Y^3a$. Hence $\cD=\varepsilon_0(e-\kappa Y^3)a=0$ by Step~1. It follows that
$\partial_t\cD=0=\nabla\times\cH$ and $\mu_0\partial_t\cH=0=-\nabla\times\cE$, since $\cE$ does not
depend on $x$, and both divergences vanish. We also have $\cE\in C^\infty$, as $u\in C^\infty$ and
$u>0$.

\emph{Step 4: asymptotics.} The function $e$ is strictly increasing, and $e(t)\to\kappa^{-1/2}$ as
$t\to-\infty$, with $e(t)-\kappa^{-1/2}\sim\frac32\kappa^{-1/2}\mathrm{e}^{2\gamma(t-T)}$. For
$t\uparrow T$, we use $u(t)=1-\mathrm{e}^{-2\gamma(T-t)}$ and $(1-\mathrm{e}^{-z})/z\to1$ as
$z\downarrow0$, and obtain $u(t)/(2\gamma(T-t))\to1$ and
$e(t)\big/\big(\kappa^{-1/2}(2\gamma(T-t))^{-3/2}\big)=\big(u(t)/(2\gamma(T-t))\big)^{-3/2}\to1$. The
quotient does not depend on $x$.

\emph{Step 5: activity.} By Steps~1 and~3, we have
$\cP_{\rm NL}=-\varepsilon_0\kappa Y^3a=-\varepsilon_0e\,a=-\varepsilon_0\cE$. Hence
$\cE\cdot\partial_s\cP_{\rm NL}=-\varepsilon_0ee'=-\frac{\varepsilon_0}{2}(e^2)'$, and integrating this
identity gives the stated formula. The integral is negative, as $e>0$ is strictly increasing.
\end{proof}

The solution \eqref{B:eq-eternal} is the member with $\cD\equiv0$ of a one-parameter family indexed by
the constant displacement.

\begin{proposition}[Spatially homogeneous solutions with constant $\cD$]\label{B:prop-family}
Let $\chi^{(1)}\equiv0$, let $\chi^{(3)}$ be given by \eqref{B:eq-K3}, let $d\in\R$ and $|a|=1$, and
let $v_+(d)$ be the largest real zero of $g_d(v):=\kappa v^3-v+d$. For every $T\in\R$ there is a
unique $Y\in C^\infty((-\infty,T);(v_+(d),\infty))$ with $Y'=\gamma g_d(Y)$ and $Y(t)\to\infty$ as
$t\uparrow T$; it is increasing, and $Y(t)\downarrow v_+(d)$ as $t\to-\infty$. With
$e:=d+\kappa Y^3$, the pair $\cE:=e(t)a$, $\cH:=0$ is a classical solution of
\eqref{eq:max}--\eqref{eq:const} on $\R^3\times(-\infty,T)$ with $y=Y(t)a$ and
$\cD\equiv\varepsilon_0d\,a$, and $e(t)\sim\kappa^{-1/2}\big(2\gamma(T-t)\big)^{-3/2}$ as $t\uparrow T$.
For $d=0$ one has $v_+(0)=\kappa^{-1/2}$ and
$Y=\kappa^{-1/2}\big(1-\mathrm{e}^{2\gamma(t-T)}\big)^{-1/2}$, which is Theorem~\ref{B:thm-eternal}.
\end{proposition}

\begin{proof}
Note that $g_d$ is a real cubic with positive leading coefficient. Hence $v_+:=v_+(d)$ exists and
$g_d>0$ on $(v_+,\infty)$. For $v>v_+$, put $\Psi(v):=\gamma^{-1}\int_v^\infty dw/g_d(w)$. The integral
converges at $\infty$, as $g_d(w)\ge\kappa w^3/2$ for large $w$. The function $\Psi$ is smooth with
$\Psi'=-1/(\gamma g_d)<0$, and $\Psi(v)\to0$ as $v\to\infty$. We also have $\Psi(v)\to\infty$ as
$v\downarrow v_+$. To show this, we set $C_d:=\max_{[v_+,v_++1]}|g_d'|$. Then
$0<g_d(w)\le C_d(w-v_+)$ on $(v_+,v_++1]$, so that $\int_{v_+}^{v_++1}dw/g_d(w)=\infty$. Thus
$\Psi:(v_+,\infty)\to(0,\infty)$ is a decreasing smooth bijection. Define $Y(t):=\Psi^{-1}(T-t)$.
Differentiating $\Psi(Y(t))=T-t$, we get $Y'=\gamma g_d(Y)>0$. Moreover, $Y(t)\to\infty$ as
$t\uparrow T$ and $Y(t)\downarrow v_+$ as $t\to-\infty$. If $Z$ is another such solution, then
$(\Psi\circ Z)'=-1$ and $\Psi(Z(t))\to0$ as $t\uparrow T$. Hence $\Psi(Z(t))=T-t$ and $Z=Y$.

With $e:=d+\kappa Y^3$, we get $Y'=\gamma(\kappa Y^3-Y+d)=\gamma(e-Y)$. As $Y\in(v_+,Y(t)]$ on
$(-\infty,t]$, $e$ is bounded there and \eqref{B:eq-abs} holds. Hence Step~2 of the proof of
Theorem~\ref{B:thm-eternal} applies with dominated instead of monotone convergence, where
$\mathrm{e}^{\gamma r}Y(r)\to0$ as $r\to-\infty$ since $Y$ is bounded there. We thus obtain $y=Ya$. By
Lemma~\ref{B:lem-factor}, we have $\cD=\varepsilon_0(e-\kappa Y^3)a=\varepsilon_0da$, which is
constant. Hence $\partial_t\cD=0=\nabla\times\cH$, $\nabla\times\cE=0=\mu_0\partial_t\cH$, and both
divergences vanish.

We now prove the asymptotics. Given $\eta\in(0,1)$, there is $v_\eta$ with
$(1-\eta)\kappa w^3\le g_d(w)\le(1+\eta)\kappa w^3$ for $w\ge v_\eta$, and hence
$\frac1{1+\eta}\le2\gamma\kappa v^2\Psi(v)\le\frac1{1-\eta}$ for $v\ge v_\eta$. With $v=Y(t)$ and
$\Psi(Y(t))=T-t$, we obtain $Y(t)\sim(2\gamma\kappa(T-t))^{-1/2}$, and therefore
$e=d+\kappa Y^3\sim\kappa^{-1/2}(2\gamma(T-t))^{-3/2}$. For $d=0$, the function
$g_0(v)=v(\kappa v^2-1)$ has the zeros $0,\pm\kappa^{-1/2}$. The substitution $w=Y^{-2}$ turns
$Y'=\gamma(\kappa Y^3-Y)$ into $w'=2\gamma w-2\gamma\kappa$, so that
$w=\kappa+C\mathrm{e}^{2\gamma t}$. The condition $w(t)\to0$ as $t\uparrow T$ gives
$C=-\kappa\mathrm{e}^{-2\gamma T}$, which is \eqref{B:eq-eternal}.
\end{proof}

\begin{remark}[Scope of the explicit solutions]\label{B:rem-B1}
(i) \emph{Infinite energy.} The solutions of Theorem~\ref{B:thm-eternal} and
Proposition~\ref{B:prop-family} are spatially constant, and hence they lie in no $L^p(\R^3)$,
$p<\infty$. We obtain solutions of finite energy by localization in Section~\ref{sec:blowup}.

(ii) \emph{Origin.} As $t\to-\infty$, the solution \eqref{B:eq-eternal} converges exponentially, with
rate $2\gamma$, to the static field $\cE\equiv\kappa^{-1/2}a$, $\cH\equiv0$. This static field is
itself a classical solution on $\R^3\times\R$ with $y\equiv\kappa^{-1/2}a$ and $\cD\equiv0$. For
time-independent fields $\cE\equiv va$, \eqref{eq:const} gives the static constitutive curve
$\cD=\varepsilon_0(v-\kappa v^3)a$. Its slope $1-3\kappa v^2$ equals $-2$ at $v=\kappa^{-1/2}$. Hence
the static state lies beyond the turning point $v=(3\kappa)^{-1/2}$, on the decreasing branch of the
curve. For the reduced dynamics $Y'=\gamma(\kappa Y^3-Y)$, the static state is an unstable equilibrium
with linearization $2\gamma$, and \eqref{B:eq-eternal} is its unstable orbit, which tends to
$+\infty$.

(iii) \emph{Non-uniqueness of eternal solutions.} The static fields $\cE\equiv0$ and
$\cE\equiv\pm\kappa^{-1/2}a$, the solutions \eqref{B:eq-eternal} for every $T$, and the decaying
heteroclinic solutions $\cE=\kappa^{-1/2}\big(1+\mathrm{e}^{2\gamma(t-T)}\big)^{-3/2}a$ (the case $C>0$
in the proof above) all have $\cH\equiv0$ and $\cD\equiv0$. Hence, in the eternal formulation,
$(\cD,\cH)$ does not determine $\cE$, and Theorem~\ref{B:thm-eternal} is not a statement about a
well-posed initial value problem, while the Cauchy problem with zero history is locally well-posed in
$H^s$ (see Theorem~\ref{B:thm-lwp}).

(iv) \emph{Amplitude.} By Theorem~\ref{B:thm-eternal}(a),(c), we have $\kappa|\cE|^2>1$ and
$\kappa|y|^2>1$ for all $t<T$, and $\cP_{\rm NL}=-\varepsilon_0\cE$ cancels the vacuum term exactly.
These solutions lie outside the small-amplitude range of a cubic truncation (see
Remark~\ref{B:rem-main}).

(v) \emph{Linear dispersion.} In Theorem~\ref{B:thm-eternal}, we use $\chi^{(1)}\equiv0$. With a Drude
kernel, the linear integral in \eqref{eq:const} diverges along \eqref{B:eq-eternal}, where
$|\cE|\ge\kappa^{-1/2}$ (see Remark~\ref{B:rem-K1}(iv)). Therefore, we treat Drude dispersion in the
zero-history setting of Sections~\ref{sec:cauchy} and~\ref{sec:blowup}.
\end{remark}
\section{The Cauchy problem with zero history}\label{sec:cauchy}\label{B:subsec-B2}

In this section, we develop the local theory of \textup{(CP)} under \textup{(K1)} and \textup{(K3)}.
By adding the filtered field $y$ as an unknown, we turn \textup{(CP)} into a semilinear hyperbolic
system with the vacuum Maxwell operator as its principal part (see Theorem~\ref{B:thm-equiv}). Bresch
and Schnaubelt \cite{BreschSchnaubelt2026} observe that retarded laws with differentiable kernels make
the Maxwell system semilinear, and they prove local well-posedness in lower regularity. However, we
here need a separate theory for the following reasons. The Drude kernel is not integrable and lies
outside their class of kernels. In \textup{(CP)}, the fields are switched on and are not continuous
across the initial time, so that $\cE$ and $\cD$ jump at $t=0$ and the divergence constraints have to
be recovered from the data. In addition, for amplitude blowup we need a self-contained blowup
criterion in $L^\infty$. We prove local well-posedness in $H^s$, $s\ge3$, with such a criterion
(Theorem~\ref{B:thm-lwp}), and finite speed of propagation and uniqueness for classical solutions
(Theorem~\ref{B:thm-fsp}, Corollary~\ref{B:cor-uniq}). Routine proofs are given in
Appendix~\ref{app:cauchy}.

\subsection{The augmented system}\label{subsec:cauchy-aug}
We write $X^r:=(H^r)^3$ for triples $U=(\cE,\cH,y)$. Throughout, we use the following Leibniz rule,
which is proved in Appendix~\ref{app:cauchy}.

\begin{lemma}[Leibniz rule for causal convolutions]\label{B:lem-leibniz}
Let $\mathcal B$ be a Banach space and $T>0$, and let $h\in L^1(0,T)$ and
$f\in C([0,T];\mathcal B)$. Then $h\star f\in C([0,T];\mathcal B)$, and
$\|(h\star f)(t)\|\le\|h\|_{L^1(0,t)}\max_{[0,t]}\|f\|$ for $0\le t\le T$. If $\chi_1$ satisfies
\textup{(K1)}, then $\chi_1\star f\in C^1([0,T];\mathcal B)$, $(\chi_1\star f)(0)=0$, and
\begin{equation}\label{B:eq-leibniz}
(\chi_1\star f)'(t)=\chi_1(0)f(t)+(\chi_1'\star f)(t),\qquad 0\le t\le T .
\end{equation}
\end{lemma}

We set
\begin{equation}\label{B:eq-F}
F(\cE,y):=\kappa\gamma\big[|y|^2(\cE-y)+2\big(y\cdot(\cE-y)\big)y\big],
\end{equation}
so that $\kappa\big(|y|^2\partial_ty+2(y\cdot\partial_ty)y\big)=F(\cE,y)$ whenever
$\partial_ty=\gamma(\cE-y)$. The \emph{augmented system} for $U=(\cE,\cH,y)$ is
\begin{equation}\label{B:eq-A}
\begin{aligned}
\varepsilon_0\partial_t\cE&=\nabla\times\cH-\varepsilon_0\chi_1(0)\cE-\varepsilon_0(\chi_1'\star\cE)
+\varepsilon_0\kappa\big(|y|^2\partial_ty+2(y\cdot\partial_ty)y\big),\\
\mu_0\partial_t\cH&=-\nabla\times\cE,\qquad \partial_ty=\gamma(\cE-y),
\end{aligned}
\tag{Aug}
\end{equation}
where $(\chi_1'\star\cE)(x,t)=\int_0^t\chi_1'(t-\tau)\cE(x,\tau)\,d\tau$. The last term of the first equation
equals $\varepsilon_0F(\cE,y)$. No derivative of $\cE$ or $\cH$ occurs in the nonlinearity, and
$\partial_t\cE$ appears only on the left. As the cubic response is retarded, the system
\eqref{B:eq-A} is \emph{semilinear}, i.e.\ its principal part is the vacuum Maxwell operator, and the
memory field $y$ satisfies an ordinary differential equation at each point.

\begin{theorem}[Equivalence with the augmented system]\label{B:thm-equiv}
Assume \textup{(K1)}, \textup{(K3)}, $s\ge3$, $T\in(0,\infty]$ and $\cE_0,\cH_0\in H^s$.
\begin{enumerate}[label=\textup{(\alph*)},leftmargin=*]
\item Let $(\cE,\cH)$ solve \textup{(CP)} on $[0,T)$, and put
$y(t):=\gamma\int_0^t\mathrm{e}^{-\gamma(t-\tau)}\cE(\tau)\,d\tau$. Then $\nabla\cdot\cE_0=\nabla\cdot\cH_0=0$,
$y\in C^1([0,T);H^s)$, and $U:=(\cE,\cH,y)\in C([0,T);X^s)\cap C^1([0,T);X^{s-1})$ satisfies
\eqref{B:eq-A} in $H^{s-1}$ for all $t\in[0,T)$, with $U(0)=(\cE_0,\cH_0,0)$.
\item Conversely, let $U=(\cE,\cH,y)\in C([0,T);X^s)\cap C^1([0,T);X^{s-1})$ satisfy \eqref{B:eq-A}
on $[0,T)$ with $U(0)=(\cE_0,\cH_0,0)$ and $\nabla\cdot\cE_0=\nabla\cdot\cH_0=0$. Then
$y(t)=\gamma\int_0^t\mathrm{e}^{-\gamma(t-\tau)}\cE(\tau)\,d\tau$, $(\cE,\cH)$ solves \textup{(CP)} on $[0,T)$, and
$\nabla\cdot\cD(t)=\nabla\cdot\cH(t)=0$ for all $t\in[0,T)$.
\end{enumerate}
In both cases, for $t\in[0,T)$,
\begin{equation}\label{B:eq-Dformula}
\cD(t)=\varepsilon_0\cE(t)+\varepsilon_0(\chi_1\star\cE)(t)-\varepsilon_0\kappa|y(t)|^2y(t),
\end{equation}
$\cD\in C([0,T);H^s)\cap C^1([0,T);H^{s-1})$, $(\cE,\cH)$ is a classical solution of \textup{(CP)}
on $\R^3\times[0,T)$ in the sense of Definition~\ref{B:def-CP}, $y,\cD\in C^1(\R^3\times[0,T))$, and
\eqref{eq:max} holds pointwise on $\R^3\times[0,T)$, with one-sided time derivatives at $t=0$. The
divergences $\nabla\cdot\cD$ and $\nabla\cdot\cH$ are conserved, whereas $\nabla\cdot\cE(t)$ need not
vanish for $t>0$ (Remark~\ref{B:rem-divE}).
\end{theorem}

\begin{proof}
\emph{Step 0: pointwise form of \eqref{eq:const}.} Let $\cE\in C([0,T);H^s)$, extended by $0$ to
$t<0$, and fix $x\in\R^3$ and $t\in[0,T)$. The map $r\mapsto\cE(x,r)$ is continuous on $[0,t]$ and
vanishes for $r<0$. Hence $\int_\R\chi_1(t-r)\cE(x,r)\,dr=\int_0^t\chi_1(t-r)\cE(x,r)\,dr$, and this
integral converges absolutely, as $\chi_1\in L^1(0,t)$. In addition, \eqref{B:eq-abs} holds, and by
Lemma~\ref{B:lem-factor} the cubic integral equals $-\varepsilon_0\kappa|y(x,t)|^2y(x,t)$ with
$y(x,t)=\gamma\int_0^t\mathrm{e}^{-\gamma(t-r)}\cE(x,r)\,dr$. Note that point evaluation is a bounded
functional on $H^s$ and commutes with Bochner integrals. Hence these pointwise integrals are the
values at $x$ of the $H^s$-valued integrals $(\chi_1\star\cE)(t)$ and $y(t)$. We thus obtain
\eqref{B:eq-Dformula} as an identity of functions, together with (a) of Definition~\ref{B:def-CP}.

\emph{Step 1: regularity of the pieces.} We apply Lemma~\ref{B:lem-leibniz} on each $[0,T']$, $T'<T$,
with $\mathcal B=H^s$. We first obtain $\chi_1\star\cE\in C^1([0,T);H^s)$ with derivative
$\chi_1(0)\cE+\chi_1'\star\cE$. We then note that the kernel $k_\gamma$ satisfies \textup{(K1)} with
$k_\gamma(0)=\gamma$ and $k_\gamma'=-\gamma k_\gamma$. Hence $y=k_\gamma\star\cE\in C^1([0,T);H^s)$,
$y(0)=0$ and $y'=\gamma\cE-\gamma k_\gamma\star\cE=\gamma(\cE-y)$. As $s>3/2$, the space $H^s$ is a
Banach algebra. Hence the trilinear map $\mathsf B(a,b,c):=(a\cdot b)c$ is continuous
$(H^s)^3\to H^s$, and therefore $C^\infty$. By the chain rule, we have
$|y|^2y=\mathsf B(y,y,y)\in C^1([0,T);H^s)$ with $(|y|^2y)'=2(y\cdot y')y+|y|^2y'$. Therefore, for
$\cE\in C([0,T);H^s)\cap C^1([0,T);H^{s-1})$, the field $\cD$ of \eqref{B:eq-Dformula} lies in
$C([0,T);H^s)\cap C^1([0,T);H^{s-1})$, and
\begin{equation}\label{B:eq-dtD}
\partial_t\cD=\varepsilon_0\partial_t\cE+\varepsilon_0\chi_1(0)\cE+\varepsilon_0\chi_1'\star\cE
-\varepsilon_0\kappa\big(|y|^2\partial_ty+2(y\cdot\partial_ty)y\big).
\end{equation}

\emph{Step 2: proof of (a).} On $(0,T)$, $\partial_t\cD=\nabla\times\cH$ and \eqref{B:eq-dtD} give the
first equation of \eqref{B:eq-A}. As both sides are continuous in $H^{s-1}$ on $[0,T)$, this equation
also holds at $t=0$. The second equation is the second relation of \eqref{eq:max}, and the third was
shown in Step~1. For the divergences, we have $\nabla\cdot\cD(t)=0$ for $t\in(0,T)$ and
$\cD\in C([0,T);H^{s-1})$, and $\nabla\cdot:H^{s-1}\to H^{s-2}$ is continuous. Hence
$0=\nabla\cdot\cD(0)=\varepsilon_0\nabla\cdot\cE_0$. In the same way, we obtain $\nabla\cdot\cH_0=0$.

\emph{Step 3: proof of (b).} Let $\tilde y:=k_\gamma\star\cE$. Both $y$ and $\tilde y$ are $C^1$
solutions in $H^{s-1}$ of $z'=\gamma(\cE-z)$, $z(0)=0$. Their difference $w$ satisfies
$(\mathrm{e}^{\gamma t}w)'=0$ and $w(0)=0$, and hence $y=\tilde y$. We define $\cD$ by
\eqref{eq:const}. Then Step~0 gives \eqref{B:eq-Dformula}, and Step~1 together with \eqref{B:eq-A}
gives $\partial_t\cD=\nabla\times\cH$ on $[0,T)$. The second relation of \eqref{eq:max} is the second
equation of \eqref{B:eq-A}. In addition, we have
$\partial_t(\nabla\cdot\cD)=\nabla\cdot(\nabla\times\cH)=0$ in $H^{s-2}$, so that
$\nabla\cdot\cD(t)=\nabla\cdot\cD(0)=\varepsilon_0\nabla\cdot\cE_0=0$. Similarly,
$\partial_t\nabla\cdot\cH=-\mu_0^{-1}\nabla\cdot\nabla\times\cE=0$ gives $\nabla\cdot\cH(t)=\nabla\cdot\cH_0=0$.

\emph{Step 4: classical regularity.} We have $\cE\in C([0,T);H^s)\cap C^1([0,T);H^{s-1})\subset
C([0,T);C^1_b)\cap C^1([0,T);C_b)$. As $H^{s-1}\hookrightarrow C_b$, the $H^{s-1}$-derivative is the
pointwise time derivative, and continuity in $t$ with values in $C_b$ implies joint continuity. Hence
$\cE\in C^1(\R^3\times[0,T))$, and the same holds for $\cH$, $y$ and $\cD$ (note that
$\cD\in C([0,T);H^s)$). The relations \eqref{eq:max} hold in $H^{s-1}$ for $t>0$, by
Definition~\ref{B:def-CP}(c) in case (a) and by Step~3 in case (b). Here the divergences lie in
$H^{s-1}$, as $\cD(t),\cH(t)\in H^s$. At $t=0$, the relations hold by continuity of both sides in
$H^{s-1}$. As both sides are continuous functions, \eqref{eq:max} holds pointwise on
$\R^3\times[0,T)$. By \eqref{B:eq-Dformula}, $\cD$ is the field defined by \eqref{eq:const}. Hence
$(\cE,\cH)$ is a classical solution of \textup{(CP)} on $\R^3\times[0,T)$.
\end{proof}

\begin{remark}[$\nabla\cdot\cE$ is not conserved]\label{B:rem-divE}
Let $\chi_1\equiv0$, let $\cE_0,\cH_0\in H^s$ be divergence free, and let $(\cE,\cH)$ solve
\textup{(CP)} on $[0,T)$ (such solutions exist by Theorem~\ref{B:thm-lwp}). Then
$t^{-3}\nabla\cdot\cE(t)\to\kappa\gamma^3\,\cE_0\cdot\nabla|\cE_0|^2$ in $H^{s-1}$ as $t\downarrow0$.
To show this, we note that \eqref{B:eq-Dformula} and $\nabla\cdot\cD(t)=0$ give
$\nabla\cdot\cE(t)=\kappa\nabla\cdot(|y|^2y)(t)$. As
$\int_0^tk_\gamma=1-\mathrm{e}^{-\gamma t}\le\gamma t$, we have
\[
\|y(t)-\gamma t\cE_0\|_{H^s}\le\gamma t\max_{\tau\in[0,t]}\|\cE(\tau)-\cE_0\|_{H^s}
+\big(\gamma t-1+\mathrm{e}^{-\gamma t}\big)\|\cE_0\|_{H^s}=o(t),
\]
and hence $y(t)/t\to\gamma\cE_0$ in $H^s$. As $\mathsf B$ is continuous on $(H^s)^3$, it follows that
$t^{-3}|y|^2y=\mathsf B(y/t,y/t,y/t)\to\gamma^3|\cE_0|^2\cE_0$ in $H^s$. We then apply
$\nabla\cdot:H^s\to H^{s-1}$ and use the identity
$\nabla\cdot(|\cE_0|^2\cE_0)=\cE_0\cdot\nabla|\cE_0|^2$, which holds as $\nabla\cdot\cE_0=0$. This
proves the claim. The limit is not zero in general. For $\cE_0:=\nabla\times(0,0,\psi)$ with
$\psi=(x_1+\frac12x_2^2)\theta$, $\theta\in C_c^\infty(\R^3)$, $\theta=1$ on $B(0,1)$, and
$\cH_0:=0$, the limit equals $-2\kappa\gamma^3x_2$ on $B(0,1)$. Hence $\nabla\cdot\cE(t)\ne0$ for
small $t>0$, while $\nabla\cdot\cD\equiv0$.
\end{remark}

\subsection{The free Maxwell group}\label{subsec:cauchy-group}
On $X^r$, we use the norm
\[
\|U\|_r^2:=(2\pi)^{-3}\int_{\R^3}\langle\xi\rangle^{2r}|\mathcal FU(\xi)|_w^2\,d\xi,\qquad
|V|_w^2:=\varepsilon_0|V_1|^2+\mu_0|V_2|^2+\varepsilon_0|V_3|^2
\]
for $V=(V_1,V_2,V_3)\in(\C^3)^3$. This norm is equivalent to the standard norm. We set
$\mathfrak MU:=(\varepsilon_0^{-1}\nabla\times\cH,\,-\mu_0^{-1}\nabla\times\cE,\,0)$. This defines a
bounded operator $X^r\to X^{r-1}$ with
$\mathcal F(\mathfrak MU)(\xi)=\mathfrak m(\xi)\mathcal FU(\xi)$, where
\[
\mathfrak m(\xi)V:=\big(\varepsilon_0^{-1}\mathrm{i}\xi\times V_2,\,-\mu_0^{-1}\mathrm{i}\xi\times V_1,\,0\big).
\]
The next two lemmas are standard (cf.\ \cite[Ch.~4]{Pazy1983}). For completeness, we give short
proofs in Appendix~\ref{app:cauchy}.

\begin{lemma}[Maxwell group]\label{B:lem-group}
Define $G(t)$ by $\mathcal F(G(t)U)(\xi):=\mathrm{e}^{t\mathfrak m(\xi)}\mathcal FU(\xi)$. Then for every
$r\in\R$:
\begin{enumerate}[label=\textup{(\alph*)},leftmargin=*]
\item $G(t)$ is an isometry of $X^r$ onto itself that preserves real-valued fields, $G(0)=I$ and
$G(t+\tau)=G(t)G(\tau)$;
\item $t\mapsto G(t)U\in X^r$ is continuous for every $U\in X^r$;
\item for $U\in X^r$, the map $t\mapsto G(t)U$ belongs to $C^1(\R;X^{r-1})$, and
$\frac{d}{dt}G(t)U=\mathfrak MG(t)U=G(t)\mathfrak MU$.
\end{enumerate}
\end{lemma}

\begin{lemma}[Duhamel formula]\label{B:lem-duhamel}
Let $r\in\R$, $T>0$, $U_0\in X^r$, $Q\in C([0,T];X^r)$, and
$U(t):=G(t)U_0+\int_0^tG(t-\tau)Q(\tau)\,d\tau$. Then $U\in C([0,T];X^r)\cap C^1([0,T];X^{r-1})$ and
$U'=\mathfrak MU+Q$ in $X^{r-1}$. Conversely, if $V\in C([0,T];X^r)\cap C^1([0,T];X^{r-1})$ satisfies
$V'=\mathfrak MV+Q$ on $[0,T]$ and $V(0)=U_0$, then $V=U$.
\end{lemma}

\subsection{Product estimates and the nonlinearity}\label{subsec:cauchy-nonlin}
Let $\mathsf B(a,b,c):=(a\cdot b)c$ for $\R^3$-valued fields $a,b,c$. The following estimates are
classical, and we derive their consequences in Appendix~\ref{app:cauchy}.

\begin{lemma}[Product estimates]\label{B:lem-moser}\leavevmode
\begin{enumerate}[label=\textup{(P\arabic*)},leftmargin=*]
\item For $s>3/2$: $\|fg\|_{H^s}\le C_s\|f\|_{H^s}\|g\|_{H^s}$.
\item \textup{(}Moser, Kato--Ponce\textup{)} For $s\ge0$ and $f,g\in H^s\cap L^\infty(\R^3)$:
$\|fg\|_{H^s}\le C_s\big(\|f\|_{L^\infty}\|g\|_{H^s}+\|f\|_{H^s}\|g\|_{L^\infty}\big)$.
\end{enumerate}
Consequently, for $s\ge0$,
\[
\|\mathsf B(a,b,c)\|_{H^s}\le C\big(\|a\|_\infty\|b\|_\infty\|c\|_{H^s}+\|a\|_\infty\|b\|_{H^s}\|c\|_\infty
+\|a\|_{H^s}\|b\|_\infty\|c\|_\infty\big).
\]
Moreover, the function $F$ of \eqref{B:eq-F} satisfies, for $s>3/2$ and $H^s$-norms of
$\cE,\tilde\cE,y,\tilde y$ bounded by $\rho$,
\begin{equation}\label{B:eq-FLip}
\|F(\cE,y)-F(\tilde\cE,\tilde y)\|_{H^s}\le C_1\kappa\gamma\,\rho^2\big(\|\cE-\tilde\cE\|_{H^s}+\|y-\tilde y\|_{H^s}\big),
\end{equation}
and, for $s\ge0$,
\begin{equation}\label{B:eq-Ftame}
\|F(\cE,y)\|_{H^s}\le C_2\kappa\gamma\big(\|\cE\|_\infty+\|y\|_\infty\big)^2\big(\|\cE\|_{H^s}+\|y\|_{H^s}\big).
\end{equation}
The constants $C$, $C_1$, $C_2$ depend only on $s$.
\end{lemma}

For $U=(\cE,\cH,y)\in C([0,T];X^s)$, we define the causal nonlinearity
\begin{equation}\label{B:eq-N}
\mathcal N(U)(t):=\Big(-\chi_1(0)\cE(t)-(\chi_1'\star\cE)(t)+F(\cE(t),y(t)),\ 0,\ \gamma(\cE(t)-y(t))\Big).
\end{equation}
Dividing the first equation of \eqref{B:eq-A} by $\varepsilon_0$ and the second by $\mu_0$, we see
that \eqref{B:eq-A} is the equation $U'=\mathfrak MU+\mathcal N(U)$. By Lemma~\ref{B:lem-leibniz} and
the continuity of $F$ on $(H^s)^2$, $\mathcal N$ maps $C([0,T];X^s)$ into itself. The nonlinearity is
also \emph{causal}, i.e.\ $\mathcal N(U)(t)$ depends only on $U|_{[0,t]}$. By
Lemma~\ref{B:lem-leibniz}, \eqref{B:eq-FLip}, \eqref{B:eq-Ftame} and the equivalence of
$\|\cdot\|_s$ with the standard norm, there is a constant $C_*$, depending only on $s$,
$\varepsilon_0$ and $\mu_0$, such that for $s>3/2$, $\Theta>0$ and $U,V\in C([0,\Theta];X^s)$ with
$\max_{[0,\Theta]}\|U\|_s,\max_{[0,\Theta]}\|V\|_s\le\rho'$ we have
\begin{equation}\label{B:eq-NLip}
\|\mathcal N(U)(t)-\mathcal N(V)(t)\|_s\le C_*\big(K(\Theta)+\kappa\gamma\rho'^2\big)\max_{[0,t]}\|U-V\|_s,
\qquad t\in[0,\Theta],
\end{equation}
and $\|(F(\cE,y),0,0)\|_s\le C_*\kappa\gamma\big(\|\cE\|_\infty+\|y\|_\infty\big)^2\|U\|_s$ for all
$U=(\cE,\cH,y)\in X^s$. As $\mathcal N(0)=0$, \eqref{B:eq-NLip} also gives a bound for
$\|\mathcal N(U)(t)\|_s$.

\subsection{Local well-posedness}\label{subsec:cauchy-lwp}

\begin{theorem}[Local well-posedness and blowup criterion]\label{B:thm-lwp}
Assume \textup{(K1)}, \textup{(K3)} and $s\ge3$. For every $U_0\in X^s$ there are
$T_{\max}=T_{\max}(U_0)\in(0,\infty]$ and a unique
$U\in C([0,T_{\max});X^s)\cap C^1([0,T_{\max});X^{s-1})$ with $U'=\mathfrak MU+\mathcal N(U)$ on
$[0,T_{\max})$ and $U(0)=U_0$. Moreover:
\begin{enumerate}[label=\textup{(\alph*)},leftmargin=*]
\item every solution in this class on some $[0,T)$ with the same data satisfies $T\le T_{\max}$ and
coincides with $U$ on $[0,T)$;
\item \textup{(}blowup criterion\textup{)} if $T_{\max}<\infty$, then
$\limsup_{t\uparrow T_{\max}}\|\cE(t)\|_{L^\infty}=\infty$;
\item if $U_0=(\cE_0,\cH_0,0)$ with $\nabla\cdot\cE_0=\nabla\cdot\cH_0=0$, then $(\cE,\cH)$ is a
solution of \textup{(CP)} on $[0,T_{\max})$ and a classical solution of \textup{(CP)} on
$\R^3\times[0,T_{\max})$; every solution of \textup{(CP)} on some $[0,T)$ with these data satisfies
$T\le T_{\max}$ and coincides with $(\cE,\cH)$ on $[0,T)$; and
$\nabla\cdot\cD(t)=\nabla\cdot\cH(t)=0$ for all $t\in[0,T_{\max})$;
\item \textup{(}continuous dependence\textup{)} for every $T'\in(0,T_{\max}(U_0))$ there are $r>0$ and
$C\ge1$ such that every $V_0\in X^s$ with $\|V_0-U_0\|_s\le r$ satisfies $T_{\max}(V_0)>T'$, and the
solutions $V,\tilde V$ with data $V_0,\tilde V_0$ in this ball satisfy
$\max_{[0,T']}\|V(t)-\tilde V(t)\|_s\le C\|V_0-\tilde V_0\|_s$. In particular,
$T_{\max}:X^s\to(0,\infty]$ is lower semicontinuous, and for data as in \textup{(c)} the solution of
\textup{(CP)} depends Lipschitz continuously on $(\cE_0,\cH_0)\in(H^s)^2$, in $C([0,T'];(H^s)^2)$ for
every $T'<T_{\max}$.
\end{enumerate}
Uniqueness among all classical solutions of \textup{(CP)} is proved in Corollary~\ref{B:cor-uniq}.
\end{theorem}

\begin{proof}
By Lemma~\ref{B:lem-duhamel}, a function $U\in C([0,T];X^s)$ is a solution in the stated class if and
only if it is a \emph{mild solution}, i.e.
\begin{equation}\label{B:eq-mild}
U(t)=G(t)U_0+\int_0^tG(t-\tau)\mathcal N(U)(\tau)\,d\tau,\qquad t\in[0,T]:
\end{equation}
for ``if'', we apply the lemma with $Q:=\mathcal N(U)\in C([0,T];X^s)$, and for ``only if'', we apply
its uniqueness part with the same $Q$. As $\mathcal N$ has memory, the semilinear theory of
\cite[Ch.~6]{Pazy1983} does not apply verbatim. We therefore carry out the contraction argument
directly, by using the causality of $\mathcal N$.

\emph{Step 1: local solutions with given history.} Let $0\le t_0<\Theta$ and $\rho>0$. Let
$W\in C([0,t_0];X^s)$ satisfy \eqref{B:eq-mild} on $[0,t_0]$ and $\max_{[0,t_0]}\|W\|_s\le\rho$. For
$t_0=0$, $W$ is $U_0$ with $\|U_0\|_s\le\rho$. Set $L:=C_*(K(\Theta)+4\kappa\gamma\rho^2)$ and
$\delta:=\min\{\Theta-t_0,1/(2L)\}$. We consider the complete metric space
$\mathcal X:=\{V\in C([0,t_0+\delta];X^s):\ V=W\text{ on }[0,t_0],\ \max\|V\|_s\le2\rho\}$, which is
nonempty, as it contains the extension of $W$ by the constant $W(t_0)$. On this space, we define
$\Gamma(V):=W$ on $[0,t_0]$ and
$\Gamma(V)(t):=G(t-t_0)W(t_0)+\int_{t_0}^tG(t-\tau)\mathcal N(V)(\tau)\,d\tau$ for
$t\in[t_0,t_0+\delta]$. By \eqref{B:eq-NLip} with $\rho'=2\rho$, applied to the pair $V$ and $0$, we
have $\|\mathcal N(V)(\tau)\|_s\le2\rho L$, and hence
$\|\Gamma(V)(t)\|_s\le\rho+\delta\cdot2\rho L\le2\rho$. As $V-\tilde V=0$ on $[0,t_0]$, we also have
$\|\Gamma(V)(t)-\Gamma(\tilde V)(t)\|_s\le\delta L\max\|V-\tilde V\|_s\le\frac12\max\|V-\tilde V\|_s$.
The fixed point $U$ satisfies \eqref{B:eq-mild} on $[0,t_0+\delta]$. To see this, we apply
$G(t-t_0)$ to \eqref{B:eq-mild} at $t_0$. By the group law and the fact that bounded operators
commute with Bochner integrals, we obtain
$G(t-t_0)W(t_0)=G(t)U_0+\int_0^{t_0}G(t-\tau)\mathcal N(W)(\tau)\,d\tau$. In addition, we have
$\mathcal N(U)=\mathcal N(W)$ on $[0,t_0]$ by causality. Note that $L$ depends only on
$(\rho,\Theta)$, and that $\delta\ge\min\{1,1/(2L)\}$ whenever $\Theta-t_0\ge1$.

\emph{Step 2: stability and uniqueness.} Let $U,V\in C([0,T];X^s)$ satisfy \eqref{B:eq-mild} on
$[0,T]$ with $U_0$ replaced by $U(0)$ and $V(0)$, respectively. Let $\rho'$ be a bound for both norms
on $[0,T]$, and set $L_T:=C_*(K(T)+\kappa\gamma\rho'^2)$. By \eqref{B:eq-NLip} and the isometry
property, the function $\phi(t):=\max_{[0,t]}\|U-V\|_s$ satisfies
$\phi(t)\le\|U(0)-V(0)\|_s+L_T\int_0^t\phi$. Here we use that the right-hand side of the bound for
$\|U(t')-V(t')\|_s$ with $t'\le t$ is nondecreasing in $t'$. As $\phi$ is continuous, Gronwall's
lemma gives
\begin{equation}\label{B:eq-stab}
\max_{[0,t]}\|U-V\|_s\le\mathrm{e}^{L_Tt}\,\|U(0)-V(0)\|_s,\qquad 0\le t\le T .
\end{equation}
In particular, $U=V$ on $[0,T]$ if $U(0)=V(0)$.

\emph{Step 3: maximal solution.} Let $T_{\max}$ be the supremum of all $T>0$ for which a mild solution
exists on $[0,T]$. By Step~1 with $t_0=0$, this supremum is positive. By Step~2, the solutions patch
together to a unique $U\in C([0,T_{\max});X^s)$, and (a) follows from Step~2 and the equivalence noted
at the beginning of the proof.

\emph{Step 4: norm blowup.} Suppose that $T_{\max}<\infty$ and
$\rho:=\sup_{[0,T_{\max})}\|U\|_s<\infty$. We take $\Theta:=T_{\max}+1$,
$L:=C_*(K(\Theta)+4\kappa\gamma\rho^2)$ as in Step~1, $\delta:=\min\{1,1/(2L)\}$ and
$t_0:=\max\{0,T_{\max}-\delta/2\}$. If $t_0>0$, let $W:=U|_{[0,t_0]}$, and if $t_0=0$, let $W:=U_0$.
In both cases, we have $\max_{[0,t_0]}\|W\|_s\le\rho$ and $\Theta-t_0\ge1$. Hence the step length of
Step~1 is at least $\delta$, and Step~1 yields a mild solution on $[0,t_0+\delta]$. If $t_0>0$, then
$t_0+\delta=T_{\max}+\delta/2$. If $t_0=0$, then $T_{\max}\le\delta/2$, and hence
$t_0+\delta=\delta\ge2T_{\max}$. In both cases, this contradicts the definition of $T_{\max}$. Hence
$\sup_{[0,T_{\max})}\|U\|_s=\infty$.

\emph{Step 5: the $L^\infty$ criterion.} Suppose that $T_{\max}<\infty$ and
$A_0:=\sup_{[0,T_{\max})}\|\cE(t)\|_{L^\infty}<\infty$. The third component of \eqref{B:eq-mild} is
$y(t)=y_0+\int_0^t\gamma(\cE-y)$, since $G$ acts as the identity on this component. Hence
$y\in C^1([0,T_{\max});H^s)$ and $y'=\gamma(\cE-y)$. By uniqueness for this linear equation (as in
Step~3 of the proof of Theorem~\ref{B:thm-equiv}), we obtain
$y(t)=\mathrm{e}^{-\gamma t}y_0+\gamma\int_0^t\mathrm{e}^{-\gamma(t-\tau)}\cE(\tau)\,d\tau$.
Evaluating at $x$, we get
\[
|y(x,t)|\le\|y_0\|_\infty+\gamma\int_0^t\mathrm{e}^{-\gamma(t-\tau)}|\cE(x,\tau)|\,d\tau
\le\|y_0\|_\infty+(1-\mathrm{e}^{-\gamma t})A_0 .
\]
Hence $\|\cE(t)\|_\infty+\|y(t)\|_\infty\le A_1:=2A_0+\|y_0\|_\infty$. By \eqref{B:eq-mild}, the
isometry property, the tame bound stated after \eqref{B:eq-NLip} and Lemma~\ref{B:lem-leibniz}, we
obtain
\begin{multline*}
\|U(t)\|_s\le\|U_0\|_s+C_*\int_0^t\Big[\big(|\chi_1(0)|+\gamma+\kappa\gamma A_1^2\big)\|U(\tau)\|_s\\
+\|\chi_1'\|_{L^1(0,T_{\max})}\max_{[0,\tau]}\|U\|_s\Big]d\tau .
\end{multline*}
The function $\phi(t):=\max_{[0,t]}\|U\|_s$ is continuous and nondecreasing, and this estimate gives
$\phi(t)\le\|U_0\|_s+C_*(K(T_{\max})+\kappa\gamma A_1^2)\int_0^t\phi$. Gronwall's lemma then yields
$\phi(t)\le\|U_0\|_s\exp\big(C_*(K(T_{\max})+\kappa\gamma A_1^2)T_{\max}\big)$ for all $t<T_{\max}$,
which contradicts Step~4. Therefore, $\sup_{[0,T_{\max})}\|\cE(t)\|_\infty=\infty$. As
$\cE\in C([0,T'];H^s)$ is bounded in $L^\infty$ on each $[0,T']$ with $T'<T_{\max}$, this proves (b).

\emph{Proof of (c).} This follows from Theorem~\ref{B:thm-equiv}(b). For uniqueness, we note that, by
Theorem~\ref{B:thm-equiv}(a), a solution of \textup{(CP)} on $[0,T)$ yields a solution of
\eqref{B:eq-A} in our class with data $(\cE_0,\cH_0,0)$, and (a) applies to this solution.

\emph{Step 6: proof of (d).} Let $\rho_U:=\max_{[0,T']}\|U\|_s$, $\rho':=\rho_U+1$,
$L':=C_*(K(T')+\kappa\gamma\rho'^2)$, $C:=\mathrm{e}^{L'T'}$ and $r:=1/(2C)$. Let
$\|V_0-U_0\|_s\le r$, and let $V$ be the maximal solution with data $V_0$. Set
$\tau_V:=\min\{T',T_{\max}(V_0)\}$, and let $J$ be the set of $t\in[0,\tau_V)$ with
$\max_{[0,t]}\|V\|_s\le\rho'$. Then $0\in J$, as $\|V_0\|_s\le\rho_U+r<\rho'$. For $t\in J$,
\eqref{B:eq-stab} on $[0,t]$ (where $L_t\le L'$) gives $\|V-U\|_s\le Cr=\frac12$ on $[0,t]$, and hence
$\|V\|_s\le\rho_U+\frac12<\rho'$ on $[0,t]$. By continuity of $t\mapsto\|V(t)\|_s$, the set $J$ is
open and closed in $[0,\tau_V)$. Hence $J=[0,\tau_V)$ and $\|V\|_s\le\rho_U+\frac12$ on
$[0,\tau_V)$. If $T_{\max}(V_0)\le T'$, this contradicts Step~4. Hence $T_{\max}(V_0)>T'$ and, by
continuity, $\|V\|_s\le\rho_U+\frac12$ on $[0,T']$. For two such data $V_0,\tilde V_0$,
\eqref{B:eq-stab} on $[0,T']$ (both norms $\le\rho'$) gives
$\max_{[0,T']}\|V-\tilde V\|_s\le C\|V_0-\tilde V_0\|_s$. As $T'<T_{\max}(U_0)$ was arbitrary, we have
$\liminf_{V_0\to U_0}T_{\max}(V_0)\ge T_{\max}(U_0)$, i.e.\ $T_{\max}$ is lower semicontinuous. For
data as in (c), the first two components of $U$ form the solution of \textup{(CP)}, and
$\|(\cE_0,\cH_0,0)-(\tilde\cE_0,\tilde\cH_0,0)\|_s$ is equivalent to the $(H^s)^2$-distance of the
data. This proves the last assertion.
\end{proof}

\begin{remark}[Independence of $s$]\label{B:rem-s}
If $U_0\in X^{s'}$ with $s'>s\ge3$, then the $X^{s'}$-solution is the $X^s$-solution, and the two
maximal times coincide. By uniqueness, we have $T_{\max}^{(s')}\le T_{\max}^{(s)}$. If the inequality
were strict, then by (b) for $s'$ the norm $\|\cE\|_\infty$ would be unbounded near
$T_{\max}^{(s')}<T_{\max}^{(s)}$, which is impossible.
\end{remark}

\subsection{Finite speed of propagation and uniqueness}\label{subsec:cauchy-fsp}
For localization, we need finite speed of propagation for classical solutions, for which no
integrability in $x$ is assumed.

\begin{definition}[Classical solutions of \eqref{B:eq-A}]\label{B:def-classA}
A function $U=(\cE,\cH,y)\in C^1(\R^3\times[0,T);\R^9)$ is a \emph{classical solution of
\eqref{B:eq-A}} if the three equations hold at every $(x,t)\in\R^3\times[0,T)$, with
$(\chi_1'\star\cE)(x,t)=\int_0^t\chi_1'(t-\tau)\cE(x,\tau)\,d\tau$. No integrability in $x$ is required. By
the proof of Theorem~\ref{B:thm-equiv}, the $H^s$-solutions of Theorem~\ref{B:thm-lwp} are classical
solutions.
\end{definition}

\begin{theorem}[Finite speed of propagation]\label{B:thm-fsp}
Assume \textup{(K1)} and \textup{(K3)}. Let $U^j=(\cE^j,\cH^j,y^j)$, $j=1,2$, be classical solutions
of \eqref{B:eq-A} on $\R^3\times[0,T)$ with $y^j(\cdot,0)=0$. Let $x_0\in\R^3$, $R>0$, and suppose
that $\cE^1(\cdot,0)=\cE^2(\cdot,0)$ and $\cH^1(\cdot,0)=\cH^2(\cdot,0)$ on $B(x_0,R)$. Then $U^1=U^2$
on $\{(x,t):\ 0\le t<T,\ |x-x_0|<R-c_0t\}$.
\end{theorem}

\begin{proof}
Fix $t_1<\min\{T,R/c_0\}$, and let $Z:=\{(x,t):0\le t\le t_1,\ |x-x_0|\le R-c_0t\}$. As this set is
compact, we have $m:=\max_Z\max_j(|\cE^j|+|y^j|)<\infty$. On $\{|\cE|,|y|\le m\}$, the cubic
polynomial \eqref{B:eq-F} is Lipschitz with constant $L_m:=15\kappa\gamma m^2$. To see this, we use
$|\mathsf B(a,b,c)|\le|a||b||c|$, the telescoping identity
$\mathsf B(a,b,c)-\mathsf B(\tilde a,\tilde b,\tilde c)=\mathsf B(a-\tilde a,b,c)+\mathsf B(\tilde a,b-\tilde b,c)
+\mathsf B(\tilde a,\tilde b,c-\tilde c)$ and $|\cE-y|\le2m$. It follows that each of
$\mathsf B(y,y,\cE-y)$ and $\mathsf B(y,\cE-y,y)$ changes by at most
$5m^2|y-\tilde y|+m^2|\cE-\tilde\cE|$.

Let $(e,h,w):=U^1-U^2$ and $\eta:=\frac12\big(\varepsilon_0|e|^2+\mu_0|h|^2+\varepsilon_0|w|^2\big)\in C^1$.
From \eqref{B:eq-A} and $\nabla\cdot(e\times h)=h\cdot(\nabla\times e)-e\cdot(\nabla\times h)$, we
obtain
\begin{multline*}
\partial_t\eta+\nabla\cdot(e\times h)=\varepsilon_0\Big[-\chi_1(0)|e|^2-e\cdot(\chi_1'\star e)\\
+e\cdot\big(F(\cE^1,y^1)-F(\cE^2,y^2)\big)+\gamma w\cdot(e-w)\Big].
\end{multline*}
On $Z$, by using $L_m|e|(|e|+|w|)\le\frac32L_m|e|^2+\frac12L_m|w|^2$ and
$\gamma|w||e|\le\frac\gamma2(|e|^2+|w|^2)$, we bound the right-hand side by
$\varepsilon_0|e|\,|\chi_1'\star e|+2A\eta$ with $A:=|\chi_1(0)|+2L_m+\gamma$. Let
$B(t):=B(x_0,R-c_0t)$ and $\mathcal Q(t):=\int_{B(t)}\eta(x,t)\,dx$ for $t\in[0,t_1]$. In polar
coordinates, we have $\mathcal Q(t)=\int_0^{R-c_0t}q(r,t)\,dr$ with
$q(r,t)=r^2\int_{S^2}\eta(x_0+r\theta,t)\,d\theta$, and $q,\partial_tq$ are continuous. Hence
$\mathcal Q\in C^1$, and
$\mathcal Q'(t)=\int_{B(t)}\partial_t\eta\,dx-c_0\int_{\partial B(t)}\eta\,dS$. By the divergence
theorem, with $n$ the outer unit normal, we get
\[
\mathcal Q'(t)=-\int_{\partial B(t)}\big[(e\times h)\cdot n+c_0\eta\big]\,dS
+\int_{B(t)}\big(\partial_t\eta+\nabla\cdot(e\times h)\big)\,dx .
\]
The boundary integrand is nonnegative, as
$|(e\times h)\cdot n|\le|e||h|\le\frac{c_0}{2}(\varepsilon_0|e|^2+\mu_0|h|^2)\le c_0\eta$. Here we use
$\varepsilon_0|e|^2+\mu_0|h|^2\ge2(\varepsilon_0\mu_0)^{1/2}|e||h|=2c_0^{-1}|e||h|$. For the memory
term, we use Tonelli's theorem, the Cauchy--Schwarz inequality and $B(t)\subset B(\tau)$ for
$\tau\le t$:
\begin{align*}
&\int_{B(t)}|e(x,t)|\int_0^t|\chi_1'(t-\tau)||e(x,\tau)|\,d\tau\,dx\\
&\qquad\le\int_0^t|\chi_1'(t-\tau)|\,\|e(t)\|_{L^2(B(t))}\|e(\tau)\|_{L^2(B(\tau))}\,d\tau
\le\frac{2}{\varepsilon_0}\|\chi_1'\|_{L^1(0,t_1)}\overline{\mathcal Q}(t),
\end{align*}
where $\overline{\mathcal Q}(t):=\max_{[0,t]}\mathcal Q$. Hence
$\mathcal Q'(t)\le\big(2A+2\|\chi_1'\|_{L^1(0,t_1)}\big)\overline{\mathcal Q}(t)=:b\,\overline{\mathcal Q}(t)$.
Note that $\mathcal Q(0)=0$, as the data agree on $B(x_0,R)$ and $w(0)=0$. Hence
$\mathcal Q(t)\le b\int_0^t\overline{\mathcal Q}$, and therefore
$\overline{\mathcal Q}(t)\le b\int_0^t\overline{\mathcal Q}$. Gronwall's lemma then implies
$\overline{\mathcal Q}\equiv0$ on $[0,t_1]$. As $\eta\ge0$ is continuous, we have $e=h=w=0$ on
$\{|x-x_0|<R-c_0t,\ t\le t_1\}$. Since $t_1$ was arbitrary, the claim follows.
\end{proof}

\begin{corollary}[Compact support]\label{B:cor-supp}
If $U$ is a classical solution of \eqref{B:eq-A} on $[0,T)$ with $y(\cdot,0)=0$ and
$\cE(\cdot,0)=\cH(\cdot,0)=0$ on $\{|x|>R_0\}$, then $U(x,t)=0$ whenever $|x|>R_0+c_0t$.
\end{corollary}

\begin{proof}
Given $(x,t)$ with $|x|>R_0+c_0t$, let $r:=|x|-R_0>c_0t$. Then $B(x,r)\subset\{|z|>R_0\}$, so the data
of $U$ and of the zero solution agree on $B(x,r)$. Theorem~\ref{B:thm-fsp} gives $U=0$ on
$\{(z,t'):|z-x|<r-c_0t'\}$, which contains $(x,t)$.
\end{proof}

\begin{corollary}[Uniqueness among classical solutions]\label{B:cor-uniq}
Assume \textup{(K1)}, \textup{(K3)} and $s\ge3$, let $\cE_0,\cH_0\in H^s$ be divergence free, and let
$(\cE,\cH)$ be the maximal solution of \textup{(CP)} on $[0,T_{\max})$
(Theorem~\ref{B:thm-lwp}(c)). Let $(\tilde\cE,\tilde\cH)$ be any classical solution of \textup{(CP)} on
$\R^3\times[0,T)$ with the same data (Definition~\ref{B:def-CP}; no integrability in $x$ is assumed).
Then $(\tilde\cE,\tilde\cH)=(\cE,\cH)$ on $\R^3\times[0,\min\{T,T_{\max}\})$. If, in addition, $\cE_0$
and $\cH_0$ have compact support, then $T\le T_{\max}$.
\end{corollary}

\begin{proof}
Let $\tilde y(x,t):=\int_0^tk_\gamma(t-\tau)\tilde\cE(x,\tau)\,d\tau$. We first show that
$\tilde U:=(\tilde\cE,\tilde\cH,\tilde y)$ is a classical solution of \eqref{B:eq-A} on
$\R^3\times[0,T)$ with $\tilde y(\cdot,0)=0$. Fix $x$ and apply Lemma~\ref{B:lem-leibniz} with
$\mathcal B=\R^3$ to $f:=\tilde\cE(x,\cdot)$ on each $[0,T'']$, $T''<T$. As in Step~1 of the proof of
Theorem~\ref{B:thm-equiv}, the functions $\chi_1\star f$ and $\tilde y(x,\cdot)=k_\gamma\star f$ are
$C^1$, with $(\chi_1\star f)'=\chi_1(0)f+\chi_1'\star f$ and
$\partial_t\tilde y=\gamma(\tilde\cE-\tilde y)$. In addition, we have
$\tilde\cD(x,t)=\varepsilon_0[f+\chi_1\star f-\kappa|\tilde y|^2\tilde y](t)$ by
Lemma~\ref{B:lem-factor} (second case). Differentiating in $t$ and using
$\partial_t\tilde\cD=\nabla\times\tilde\cH$ for $t>0$, we obtain the first equation of \eqref{B:eq-A}
for $t>0$, and at $t=0$ by continuity. The second equation holds for $t>0$, and hence at $t=0$, and
the third equation holds by construction. It remains to show that
$\tilde y\in C^1(\R^3\times[0,T))$. The integrand $\partial_j\tilde\cE$ is continuous, and hence
locally bounded. Differentiating under the integral sign, we obtain the continuous derivatives
$\partial_j\tilde y=k_\gamma\star\partial_j\tilde\cE$, and
$\partial_t\tilde y=\gamma(\tilde\cE-\tilde y)$ is continuous.

The $H^s$-solution $U=(\cE,\cH,y)$ is a classical solution of \eqref{B:eq-A} with $y(\cdot,0)=0$
(see Definition~\ref{B:def-classA}). Given $(x_0,t)$ with $t<\min\{T,T_{\max}\}$, choose $R>c_0t$. As
the data of $U$ and $\tilde U$ agree on $B(x_0,R)$, Theorem~\ref{B:thm-fsp} gives
$U(x_0,t)=\tilde U(x_0,t)$.

Now let $\cE_0=\cH_0=0$ outside $B(0,R_0)$, and suppose that $T>T_{\max}$. Then $T_{\max}<\infty$,
and $\cE(x,t)=0$ for $|x|>R_0+c_0t$ by Corollary~\ref{B:cor-supp}. Set
$K_0:=\overline{B(0,R_0+c_0T_{\max})}$. For $t<T_{\max}$, we have
\[
\|\cE(t)\|_{L^\infty}=\max_{x\in K_0}|\tilde\cE(x,t)|\le\max_{K_0\times[0,T_{\max}]}|\tilde\cE|<\infty,
\]
as $\tilde\cE$ is continuous on the compact set $K_0\times[0,T_{\max}]\subset\R^3\times[0,T)$. This
contradicts Theorem~\ref{B:thm-lwp}(b). Hence $T\le T_{\max}$.
\end{proof}
\section{Finite-energy blowup}\label{sec:blowup}

Throughout this section, we assume \textup{(K1)} and \textup{(K3)}. All linear kernels of
Lemma~\ref{B:lem-examples}, including the Drude kernel, are admitted. We first reduce spatially
homogeneous solutions to a scalar Volterra system (Proposition~\ref{B:prop-red}) and show that the
solutions of this system blow up for large data (Theorems~\ref{B:thm-homblow}
and~\ref{B:thm-sharp}). By using finite speed of propagation, we then place these solutions in a
backward light cone of a localized solution (Theorem~\ref{B:thm-main}).

\subsection{Spatially homogeneous solutions}\label{subsec:blowup-hom}

\begin{proposition}[Reduction to a Volterra system]\label{B:prop-red}
Let $|a|=1$, $e_0\in\R$, $T\in(0,\infty]$ and $e,y\in C^1([0,T))$. Then $U:=(e(t)a,0,y(t)a)$ is a
classical solution of \eqref{B:eq-A} on $\R^3\times[0,T)$ with $U(\cdot,0)=(e_0a,0,0)$ if and only if
\begin{equation}\label{B:eq-V}
e+\chi_1\star e-\kappa y^3=e_0\ \textup{ and }\ y'=\gamma(e-y)\ \textup{ on }[0,T),\qquad y(0)=0.
\tag{HV}
\end{equation}
In that case $\cE:=e(t)a$, $\cH:=0$ is a classical solution of \textup{(CP)} on $\R^3\times[0,T)$
with data $(e_0a,0)$ (Definition~\ref{B:def-CP}), and $\cD(t)=\varepsilon_0e_0a$ for $t\in[0,T)$. It is
spatially homogeneous and, unless $e\equiv0$, has infinite energy, so that it is not an $H^s$-solution.
\end{proposition}

\begin{proof}
We have $\nabla\times(e(t)a)=0$, and $y=y(t)a$ gives
$|y|^2\partial_ty+2(y\cdot\partial_ty)y=3y^2y'a=(y^3)'a$. Hence the first equation of \eqref{B:eq-A}
reads $e'+\chi_1(0)e+\chi_1'\star e-\kappa(y^3)'=0$. By \eqref{B:eq-leibniz}, this equation is
$\frac{d}{dt}\big[e+\chi_1\star e-\kappa y^3\big]=0$. As $(\chi_1\star e)(0)=0$, $e(0)=e_0$ and
$y(0)=0$, it is equivalent to the first relation of \eqref{B:eq-V}. The second equation of
\eqref{B:eq-A} is trivial, and the third is $y'=\gamma(e-y)$. This proves the equivalence. Note that
$y$ and $k_\gamma\star e$ both solve $z'=\gamma(e-z)$, $z(0)=0$. Hence $y=k_\gamma\star e$ is the
filtered field, and by Step~0 of the proof of Theorem~\ref{B:thm-equiv}, we obtain
$\cD=\varepsilon_0(e+\chi_1\star e-\kappa y^3)a=\varepsilon_0e_0a$. Therefore,
$\partial_t\cD=0=\nabla\times\cH$, $\mu_0\partial_t\cH=0=-\nabla\times\cE$, and both divergences
vanish.
\end{proof}

\begin{proposition}[Well-posedness of \eqref{B:eq-V}]\label{B:prop-Vwp}
For every $e_0\in\R$ there are $T_{\rm hom}\in(0,\infty]$ and a unique maximal solution
$(e,y)\in C([0,T_{\rm hom}))\times C^1([0,T_{\rm hom}))$ of \eqref{B:eq-V}. Every solution on some
$[0,T)$ is a restriction of it, and $e\in C^1$ automatically. If $T_{\rm hom}<\infty$, then
$\limsup_{t\uparrow T_{\rm hom}}|y(t)|=\infty$ and $\limsup_{t\uparrow T_{\rm hom}}|e(t)|=\infty$.
\end{proposition}

\begin{proof}
For continuous $(e,y)$, we first show that \eqref{B:eq-V} is equivalent to
\begin{equation}\label{B:eq-Vint}
\begin{aligned}
e(t)&=e_0+\int_0^t\big[-\chi_1(0)e-\chi_1'\star e+3\kappa\gamma y^2(e-y)\big](r)\,dr,\\
y(t)&=\gamma\int_0^t(e-y)(r)\,dr .
\end{aligned}
\end{equation}
If \eqref{B:eq-V} holds, then $e=e_0-\chi_1\star e+\kappa y^3\in C^1$ by
Lemma~\ref{B:lem-leibniz}, and by differentiating and using $y'=\gamma(e-y)$, we obtain
\eqref{B:eq-Vint}. Conversely, \eqref{B:eq-Vint} gives $e\in C^1$ and
$\frac{d}{dt}\big[e+\chi_1\star e-\kappa y^3\big]=3\kappa\gamma y^2(e-y)-3\kappa y^2\gamma(e-y)=0$.
Note that \eqref{B:eq-Vint} is the mild formulation of Theorem~\ref{B:thm-lwp} with $X^s$ replaced by
$\R^2$, $G\equiv I$, and the causal nonlinearity
$(e,y)\mapsto\big(-\chi_1(0)e-\chi_1'\star e+3\kappa\gamma y^2(e-y),\,\gamma(e-y)\big)$. This
nonlinearity satisfies \eqref{B:eq-NLip} with $\kappa\gamma\rho'^2$ replaced by
$C\kappa\gamma\rho'^2$. Hence Steps~1--4 of the proof of Theorem~\ref{B:thm-lwp} apply verbatim and
give the maximal solution, with $\sup_{[0,T_{\rm hom})}(|e|+|y|)=\infty$ if $T_{\rm hom}<\infty$.
Assume that $T_{\rm hom}<\infty$ and $|y|\le k$ on $[0,T_{\rm hom})$. By \eqref{B:eq-V}, we then have
$|e(t)|\le|e_0|+\kappa k^3+\|\chi_1\|_{L^\infty(0,T_{\rm hom})}\int_0^t|e|$, so that $e$ is bounded by
Gronwall's lemma, which is a contradiction. Hence $\limsup|y|=\infty$. As
$|y(t)|=\big|\gamma\int_0^t\mathrm{e}^{-\gamma(t-r)}e(r)\,dr\big|\le\max_{[0,t]}|e|$, we also have
$\limsup|e|=\infty$.
\end{proof}

\subsection{Blowup of the homogeneous system}\label{subsec:blowup-thr}
The following lemma bounds the linear memory by the filtered field alone.

\begin{lemma}[Key estimate]\label{B:lem-key}
Let $(e,y)$ solve \eqref{B:eq-V} on $[0,T)$. Then for $0\le t<T$
\[
|(\chi_1\star e)(t)|\le\Lambda(t)\max_{[0,t]}|y| .
\]
\end{lemma}

\begin{proof}
From $y'=\gamma(e-y)$, we get $e=y+y'/\gamma$. The function $s\mapsto\chi_1(t-s)$ is absolutely
continuous on $[0,t]$ with derivative $-\chi_1'(t-s)$, and $y\in C^1$. By integrating by parts and
using $y(0)=0$, we obtain
$\int_0^t\chi_1(t-s)y'(s)\,ds=\chi_1(0)y(t)+(\chi_1'\star y)(t)$. Hence
\[
(\chi_1\star e)(t)=(\chi_1\star y)(t)+\gamma^{-1}\chi_1(0)y(t)+\gamma^{-1}(\chi_1'\star y)(t),
\]
and the three terms are bounded by $\|\chi_1\|_{L^1(0,t)}$, $\gamma^{-1}|\chi_1(0)|$ and
$\gamma^{-1}\|\chi_1'\|_{L^1(0,t)}$ times $\max_{[0,t]}|y|$, respectively.
\end{proof}

For $\Lambda\ge0$, we set
\[
e_{\rm crit}(\Lambda):=\tfrac23(1+\Lambda)^{3/2}(3\kappa)^{-1/2}=\max_{v\ge0}\big((1+\Lambda)v-\kappa v^3\big).
\]

\begin{theorem}[Blowup of homogeneous solutions]\label{B:thm-homblow}
Fix $T_0>0$ and $e_0\in\R$, let $\Lambda_0:=\Lambda(T_0)$, $L_0:=1+\Lambda_0$ and
$f_0(v):=\kappa v^3-L_0v+e_0$, and for $e_0>e_{\rm crit}(\Lambda_0)$ put
\[
T_1:=\gamma^{-1}\int_0^\infty\frac{dv}{f_0(v)} .
\]
Let $(e,y)$ be the maximal solution of \eqref{B:eq-V}.
\begin{enumerate}[label=\textup{(\alph*)},leftmargin=*]
\item If $e_0>e_{\rm crit}(\Lambda_0)$, then $y'(t)\ge\gamma(e_0-e_{\rm crit}(\Lambda_0))>0$ on
$[0,\tau)$, where $\tau:=\min\{T_0,T_{\rm hom}\}$, and $\tau\le T_1<\infty$.
\item If in addition $T_1<T_0$, then $T_{\rm hom}\le T_1$, $y(t)\uparrow\infty$ and
$e(t)\ge y(t)+e_0-e_{\rm crit}(\Lambda_0)\to\infty$ as $t\uparrow T_{\rm hom}$. Moreover,
$y(t)\sim(2\gamma\kappa(T_{\rm hom}-t))^{-1/2}$ and
$e(t)\sim\kappa^{-1/2}(2\gamma(T_{\rm hom}-t))^{-3/2}$ as $t\uparrow T_{\rm hom}$.
\item If $e_0\ge2\sqrt2\,e_{\rm crit}(\Lambda_0)$, then
$T_1\le\frac{4\pi}{3\sqrt3}\,\gamma^{-1}\kappa^{-1/3}e_0^{-2/3}$.
\end{enumerate}
In particular, if
\begin{equation}\label{B:eq-e0cond}
e_0\ge2\sqrt2\,e_{\rm crit}(\Lambda(T_0))\qquad\text{and}\qquad
e_0>\Big(\frac{4\pi}{3\sqrt3\,\gamma T_0}\Big)^{3/2}\kappa^{-1/2},
\end{equation}
then $T_1<T_0$, and the homogeneous solution blows up at $T_{\rm hom}\le T_1<T_0$.
\end{theorem}

\begin{proof}
\emph{Minimum of $f_0$.} On $[0,\infty)$, the derivative $f_0'(v)=3\kappa v^2-L_0$ vanishes only at
$v_*=(L_0/(3\kappa))^{1/2}$, and
$f_0(v_*)=v_*(\kappa v_*^2-L_0)+e_0=e_0-\frac23L_0v_*=e_0-e_{\rm crit}(\Lambda_0)$.
Hence $f_0\ge f_*:=e_0-e_{\rm crit}(\Lambda_0)>0$ on $[0,\infty)$. As we also have
$f_0(v)\ge\kappa v^3/2$ for large $v$, we get $T_1<\infty$.

\emph{Proof of (a).} Let $t<\tau$, so that $t\le T_0$ and $\Lambda(t)\le\Lambda_0$. By \eqref{B:eq-V}
and Lemma~\ref{B:lem-key}, we have
\begin{equation}\label{B:eq-ineq}
y'=\gamma\big(e_0+\kappa y^3-y-\chi_1\star e\big)\ge\gamma\Big(e_0+\kappa y^3-y-\Lambda_0\max_{[0,t]}|y|\Big).
\end{equation}
Let $S:=\{t\in[0,\tau):\ y'>0\text{ on }[0,t]\}$. Then $0\in S$, as
$y'(0)=\gamma(e(0)-y(0))=\gamma e_0>0$. Let $t^*:=\sup S$. For $t<t^*$, the function $y$ is
nondecreasing on $[0,t]$ with $y(0)=0$, so that $\max_{[0,t]}|y|=y(t)$, and \eqref{B:eq-ineq} gives
$y'(t)\ge\gamma f_0(y(t))\ge\gamma f_*$. If $t^*<\tau$, then the continuity of $y'$ gives
$y'(t^*)\ge\gamma f_*>0$. Hence $y'>0$ on $[t^*,t^*+\eta]$ for some $\eta>0$, which contradicts the
definition of $t^*$. Therefore, $t^*=\tau$, and $y'\ge\gamma f_0(y)\ge\gamma f_*$ on $[0,\tau)$. For
the comparison, we set $\mathcal G(v):=\int_0^vdw/f_0(w)$. Then
$(\mathcal G\circ y)'=y'/f_0(y)\ge\gamma$ and $\mathcal G(y(0))=0$, so that
$\gamma t\le\mathcal G(y(t))<\mathcal G(\infty)=\gamma T_1$ for $t<\tau$. Hence $\tau\le T_1$.

\emph{Proof of (b).} As $\min\{T_0,T_{\rm hom}\}\le T_1<T_0$, we have $T_{\rm hom}\le T_1<T_0$.
Hence (a) holds on all of $[0,T_{\rm hom})$, and $y$ is increasing there.
Proposition~\ref{B:prop-Vwp} gives $\limsup y=\infty$, so that $y\uparrow\infty$. In addition, we
have $e=y+y'/\gamma\ge y+f_*$. We next prove the rate. As $|\chi_1\star e|\le\Lambda_0y$, we obtain
from \eqref{B:eq-V} that $\big|y'/(\gamma\kappa y^3)-1\big|\le(|e_0|+L_0y)/(\kappa y^3)\to0$. Hence
$(y^{-2})'=-2y'/y^3=-2\gamma\kappa(1+o(1))$. Integrating over $[t,T_{\rm hom})$, where
$y^{-2}\to0$, we get $y(t)^{-2}=2\gamma\kappa(T_{\rm hom}-t)(1+o(1))$. Finally, we have
$e=e_0+\kappa y^3-\chi_1\star e=\kappa y^3(1+o(1))$, and hence
$e\sim\kappa\big(2\gamma\kappa(T_{\rm hom}-t)\big)^{-3/2}=\kappa^{-1/2}(2\gamma(T_{\rm hom}-t))^{-3/2}$.

\emph{Proof of (c).} Let $q(v):=\frac12(\kappa v^3+e_0)-L_0v$. Its minimum over $v\ge0$ is attained at
$v_\sharp=(2L_0/(3\kappa))^{1/2}$, where
$q(v_\sharp)=\frac{e_0}2-\frac23L_0v_\sharp=\frac{e_0}2-\frac{2\sqrt2}{3}L_0^{3/2}(3\kappa)^{-1/2}$.
Hence $q\ge0$ on $[0,\infty)$ if and only if
$e_0\ge\frac{4\sqrt2}{3}L_0^{3/2}(3\kappa)^{-1/2}=2\sqrt2\,e_{\rm crit}(\Lambda_0)$, and in this case
$f_0(v)\ge\frac12(\kappa v^3+e_0)$. With $v=(e_0/\kappa)^{1/3}w$, we obtain
\[
T_1\le\frac2\gamma\int_0^\infty\frac{dv}{\kappa v^3+e_0}
=\frac2\gamma\,\kappa^{-1/3}e_0^{-2/3}\int_0^\infty\frac{dw}{1+w^3}
=\frac2\gamma\,\kappa^{-1/3}e_0^{-2/3}\cdot\frac{2\pi}{3\sqrt3},
\]
where $\int_0^\infty\frac{dw}{1+w^3}=\frac{\pi/3}{\sin(\pi/3)}$ by the substitution $t=w^3$ and Euler's
reflection formula. The final claim follows from (c) and (b), as the second condition in
\eqref{B:eq-e0cond} is equivalent to $\frac{4\pi}{3\sqrt3}\gamma^{-1}\kappa^{-1/3}e_0^{-2/3}<T_0$.
\end{proof}

\begin{remark}[Choice of the horizon]\label{B:rem-circ}
Note that $\Lambda_0=\Lambda(T_0)$ depends on the horizon. Hence we first fix $T_0$ and then take
$e_0$ large as in \eqref{B:eq-e0cond}. For the Drude kernel of Lemma~\ref{B:lem-examples}(a) with
$\gamma_D>0$, the value $\Lambda(T_0)$ is explicit. We have $\chi_1(0)=0$,
$\|\chi_1\|_{L^1(0,T_0)}=\frac{\omega_p^2}{\gamma_D}\big(T_0-\frac{1-\mathrm{e}^{-\gamma_DT_0}}{\gamma_D}\big)$
and $\|\chi_1'\|_{L^1(0,T_0)}=\frac{\omega_p^2}{\gamma_D}(1-\mathrm{e}^{-\gamma_DT_0})$.
\end{remark}

Without linear dispersion, the threshold is sharp. Recall the polynomial
$g_{e_0}(v)=\kappa v^3-v+e_0$ of Proposition~\ref{B:prop-family}.

\begin{theorem}[Sharp threshold for $\chi_1\equiv0$]\label{B:thm-sharp}
Let $\chi_1\equiv0$ and $e_0>0$. The solution of \eqref{B:eq-V} blows up in finite time if and only if
$e_0>e_{\rm crit}(0)=\frac23(3\kappa)^{-1/2}$, and then
$T_{\rm hom}=\gamma^{-1}\int_0^\infty dv/(\kappa v^3-v+e_0)$. If $0<e_0\le e_{\rm crit}(0)$, the solution
is global, $0\le y(t)<v_1$, $y(t)\uparrow v_1$ and $e(t)\to v_1$ as $t\to\infty$, where
$v_1\in(0,(3\kappa)^{-1/2}]$ is the smallest positive zero of $g_{e_0}$. By the symmetry
$(e,y)\mapsto(-e,-y)$, for $e_0\ne0$ blowup occurs if and only if $|e_0|>e_{\rm crit}(0)$; $e_0=0$ gives
$e=y\equiv0$.
\end{theorem}

\begin{proof}
With $\chi_1\equiv0$, \eqref{B:eq-V} reads $e=e_0+\kappa y^3$ and $y'=\gamma g_{e_0}(y)$, $y(0)=0$. This
is an autonomous ordinary differential equation with smooth right-hand side, and hence the
Picard--Lindel\"of theorem gives uniqueness. If $e_0>e_{\rm crit}(0)$, then
$\min_{v\ge0}g_{e_0}=e_0-e_{\rm crit}(0)>0$ (see the proof of Theorem~\ref{B:thm-homblow} with
$\Lambda_0=0$). Hence $y$ is increasing and $\mathcal G(y(t))=\gamma t$ with
$\mathcal G(v):=\int_0^vdw/g_{e_0}(w)$. It follows that $\gamma t<\mathcal G(\infty)<\infty$ on
$[0,T_{\rm hom})$. Therefore, $T_{\rm hom}<\infty$ and $y\uparrow\infty$ (see
Proposition~\ref{B:prop-Vwp}), and letting $t\uparrow T_{\rm hom}$ gives
$\gamma T_{\rm hom}=\mathcal G(\infty)$. If $0<e_0\le e_{\rm crit}(0)$, then $g_{e_0}(0)=e_0>0$ and
$g_{e_0}((3\kappa)^{-1/2})=e_0-e_{\rm crit}(0)\le0$, so that $v_1$ exists and $g_{e_0}>0$ on
$[0,v_1)$. As the constant $v_1$ is a solution, uniqueness gives $y(t)<v_1$ for all $t$. Thus $y$ is
increasing and bounded, and $T_{\rm hom}=\infty$ by Proposition~\ref{B:prop-Vwp}. The limit
$\ell\le v_1$ satisfies $g_{e_0}(\ell)=0$, since otherwise $y'\ge\gamma\min_{[0,\ell]}g_{e_0}>0$
would imply $y\to\infty$. Hence $\ell=v_1$, and $e=e_0+\kappa y^3\to e_0+\kappa v_1^3=v_1$.
\end{proof}

\begin{figure}[tbp]
\centering
\includegraphics{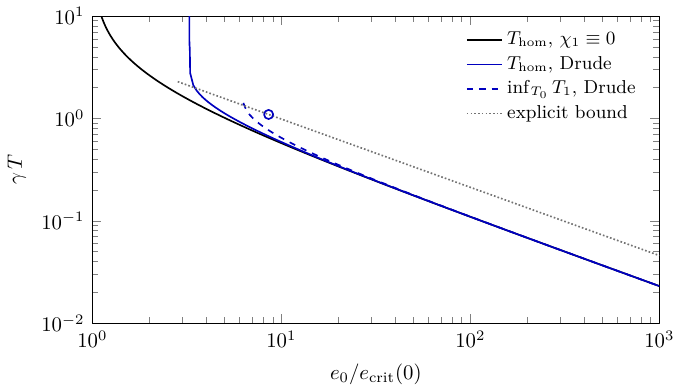}
\caption{Blowup times of the solutions of \eqref{B:eq-V} for $\kappa=\gamma=1$ against
$e_0/e_{\mathrm{crit}}(0)$, where $e_{\mathrm{crit}}(0)=\frac23(3\kappa)^{-1/2}$.
Black: $T_{\mathrm{hom}}$ for $\chi_1\equiv0$ (Theorem~\ref{B:thm-sharp}). This curve is universal.
Blue, solid: $T_{\mathrm{hom}}$ for the Drude kernel with $\omega_p=\gamma_D=1$. It is finite for
$e_0>3.259\,e_{\mathrm{crit}}(0)$. Near this threshold, the solution blows up alternately to
$+\infty$ and to $-\infty$, so that the curve has jumps (see Appendix~\ref{app:numerics}).
Blue, dashed: the bound $T_1$ of Theorem~\ref{B:thm-homblow}(b) for the same kernel, minimized over the
admissible horizons $T_0$. The infimum is the smallest $T_0$ with $T_1=T_0$, and admissible horizons
exist for $e_0\ge6.27\,e_{\mathrm{crit}}(0)$.
Dotted: the explicit bound of Theorem~\ref{B:thm-homblow}(c). It is valid for
$e_0\ge2\sqrt2\,e_{\mathrm{crit}}(0)$ if $\chi_1\equiv0$. For the Drude kernel, it is valid when
\eqref{B:eq-e0cond} holds for some $T_0$, i.e.\ for $e_0\ge8.56\,e_{\mathrm{crit}}(0)$ (circle).}
\label{fig:blowup-times}
\end{figure}

Figure~\ref{fig:blowup-times} compares the blowup time $T_{\rm hom}$ with the bounds of
Theorem~\ref{B:thm-homblow}, without linear dispersion and for a Drude kernel.

\begin{remark}[Interpretation of the threshold]\label{B:rem-interp}
For $\chi_1\equiv0$, Proposition~\ref{B:prop-red} gives $\cD\equiv\varepsilon_0e_0a$, and
$e_{\rm crit}(0)=\max_{v\ge0}(v-\kappa v^3)$ is the maximum of the static constitutive curve
$\cD/\varepsilon_0=v-\kappa v^3$ (see Remark~\ref{B:rem-B1}(ii)). The spatially homogeneous static
states with $\cH\equiv0$ and displacement $\varepsilon_0e_0a$ are the fields $\cE\equiv va$ with
$g_{e_0}(v)=0$. If $0<e_0\le e_{\rm crit}(0)$, then the field relaxes to the static state $v_1a$ on
the increasing branch $0\le v\le(3\kappa)^{-1/2}$ by Theorem~\ref{B:thm-sharp}. If
$e_0>e_{\rm crit}(0)$, then there is no static state on the increasing branch, and the only static
state is $v_-a$, where $v_-<-(3\kappa)^{-1/2}$ is the unique real zero of $g_{e_0}$. This state lies
on the decreasing branch and is antiparallel to $\cD$. As $y$ increases from $y(0)=0$, this state is
not reached from zero history. The field tends to infinity in finite time. Note that, with
$v_c:=(3\kappa)^{-1/2}$, the polynomial $g_{e_0}$ increases on $(-\infty,-v_c]$ and on
$[v_c,\infty)$, decreases on $[-v_c,v_c]$, and satisfies $g_{e_0}(\pm v_c)=e_0\mp e_{\rm crit}(0)>0$.
Hence its only real zero lies in $(-\infty,-v_c)$.

Formally, as $\gamma\to\infty$, the kernel \eqref{B:eq-K3} tends to the instantaneous defocusing law
$\cD=\varepsilon_0(1-\kappa|\cE|^2)\cE$. The Jacobian of this law has the eigenvalues
$\varepsilon_0(1-\kappa|\cE|^2)$ (twice) and $\varepsilon_0(1-3\kappa|\cE|^2)$. The corresponding
quasilinear system loses hyperbolicity when $|\cE|^2$ reaches $1/(3\kappa)$, and plane waves of smaller
amplitude form shocks (see Theorem~\ref{A:thmA}(b),(c)). For finite $\gamma$, the system
\eqref{B:eq-A} is semilinear, hyperbolicity cannot be lost, and the corresponding phenomenon is the
amplitude blowup above.
\end{remark}

\subsection{Localization: finite-energy singular solutions}\label{subsec:blowup-loc}

\begin{theorem}[Finite-energy singular solutions]\label{B:thm-main}
Assume \textup{(K1)}, \textup{(K3)} and $s\ge3$. Fix $T_0>0$, let $e_0$ satisfy \eqref{B:eq-e0cond},
and let $T_1<T_0$ be as in Theorem~\ref{B:thm-homblow}. Let $R>c_0T_1$, let $\varphi\in C_c^\infty(\R^3)$
with $\varphi=1$ on $B(0,R)$ and $\supp\varphi\subset\overline{B(0,R_\varphi)}$, let
$\mathcal A(x):=(0,0,-e_0x_1)$, and
\begin{equation}\label{B:eq-data}
\cE_0:=\nabla\times(\varphi\mathcal A)=e_0\big(-x_1\partial_2\varphi,\ \varphi+x_1\partial_1\varphi,\ 0\big),
\qquad \cH_0:=0 .
\end{equation}
Then $\cE_0\in C_c^\infty$, $\nabla\cdot\cE_0=0$ and $\cE_0=e_0e_2$ on $B(0,R)$. The maximal solution
$(\cE,\cH)$ of \textup{(CP)} given by Theorem~\ref{B:thm-lwp}(c) is the unique classical solution of
\textup{(CP)} on $\R^3\times[0,T)$ for every $T\le T_{\max}$, and no classical solution with these
data exists on $\R^3\times[0,T)$ for $T>T_{\max}$ (Corollary~\ref{B:cor-uniq}). Moreover:
\begin{enumerate}[label=\textup{(\alph*)},leftmargin=*]
\item $T_{\max}\le T_{\rm hom}\le T_1<T_0$ and $\limsup_{t\uparrow T_{\max}}\|\cE(t)\|_{L^\infty}=\infty$;
\item for $0\le t<T_{\max}$ and $|x|<R-c_0t$: $\cE(x,t)=e(t)e_2$, $\cH(x,t)=0$, $y(x,t)=y(t)e_2$ and
$\cD(x,t)=\varepsilon_0e_0e_2$, where $(e,y)$ solves \eqref{B:eq-V}. Thus $\cD$ and $\cH$ are constant
in this cone; only $\cE$, $y$ and the polarization $\cD-\varepsilon_0\cE=\varepsilon_0(e_0-e(t))e_2$
change;
\item for every $t<T_{\max}$: $(\cE,\cH,y)(t)\in H^m$ for all $m$,
$\supp(\cE,\cH,y)(t)\subset\overline{B(0,R_\varphi+c_0t)}$, the electromagnetic energy
$\frac12\int(\varepsilon_0|\cE|^2+\mu_0|\cH|^2)\,dx$ and $\|\cD(t)\|_{L^2}$ are finite, and
$\nabla\cdot\cD(t)=\nabla\cdot\cH(t)=0$;
\item \textup{(}active medium\textup{)} for every $x\in\R^3$ and $0\le t<T_{\max}$, the work
$W(x,t):=\int_0^t\cE(x,r)\cdot\partial_r\cP_{\rm NL}(x,r)\,dr$ done by the field on the cubic
polarization $\cP_{\rm NL}:=-\varepsilon_0\kappa|y|^2y$ is given by \eqref{B:eq-work} with
$y=y(x,\cdot)$; hence $W(x,t)\le0$, and, for $0<t<T_{\max}$, $W(x,t)<0$ unless $\cE(x,\cdot)\equiv0$
on $[0,t]$. If $T_{\max}=T_{\rm hom}$, then $W(0,t)\to-\infty$ as $t\uparrow T_{\max}$.
\end{enumerate}
\end{theorem}

\begin{proof}
\emph{Data.} We have $\varphi\mathcal A=(0,0,-e_0x_1\varphi)$, and hence
$\nabla\times(\varphi\mathcal A)=\big(-e_0x_1\partial_2\varphi,\ \partial_1(e_0x_1\varphi),\ 0\big)$,
which is \eqref{B:eq-data}. On the open ball $B(0,R)$, we have $\varphi=1$ and $\nabla\varphi=0$, so
that $\cE_0=e_0e_2$ there. In addition,
$\nabla\cdot\cE_0=\nabla\cdot\nabla\times(\varphi\mathcal A)=0$ and
$\cE_0\in C_c^\infty\subset H^m$ for all $m$.

\emph{Proof of (a) and (b).} Let $U$ be the $H^s$-solution with data $(\cE_0,0,0)$ on
$[0,T_{\max})$, and let $V:=(e(t)e_2,0,y(t)e_2)$, where $(e,y)$ is the maximal solution of
\eqref{B:eq-V} on $[0,T_{\rm hom})$. By Theorem~\ref{B:thm-homblow}, we have
$T_{\rm hom}\le T_1<T_0$ and $e(t)\to\infty$ as $t\uparrow T_{\rm hom}$. By
Definition~\ref{B:def-classA} and Proposition~\ref{B:prop-red}, both $U$ and $V$ are classical
solutions of \eqref{B:eq-A} on $[0,\tau)$, $\tau:=\min\{T_{\max},T_{\rm hom}\}$, with vanishing
$y$-data and with data that agree on $B(0,R)$. Hence Theorem~\ref{B:thm-fsp} gives $U=V$ on
$\{|x|<R-c_0t,\ t<\tau\}$. Suppose that $T_{\max}>T_{\rm hom}$. Then
$\tau=T_{\rm hom}\le T_1<R/c_0$, so that $(0,t)$ lies in the cone for all $t<T_{\rm hom}$, and
$|\cE(0,t)|=e(t)\to\infty$ as $t\uparrow T_{\rm hom}$. However, $[0,T_{\rm hom}]$ is a compact subset
of $[0,T_{\max})$, and hence
$\sup_{t\le T_{\rm hom}}\|\cE(t)\|_\infty\le C\sup_{t\le T_{\rm hom}}\|\cE(t)\|_{H^s}<\infty$, which
is a contradiction. Therefore, $T_{\max}\le T_{\rm hom}\le T_1<\infty$. It follows that
$\tau=T_{\max}$, and the identities for $\cE$, $\cH$ and $y$ in (b) hold.
Theorem~\ref{B:thm-lwp}(b) gives $\limsup\|\cE(t)\|_\infty=\infty$. It remains to prove the identity
for $\cD$. If $|x|<R-c_0t$, then $|x|<R-c_0r$ for every $r\in[0,t]$, and hence
$\cE(x,r)=e(r)e_2$ for $r\in[0,t]$. By evaluating \eqref{B:eq-Dformula} at $x$ (see Step~0 of the
proof of Theorem~\ref{B:thm-equiv}) and using \eqref{B:eq-V}, we obtain
$\cD(x,t)=\varepsilon_0\big[e(t)+(\chi_1\star e)(t)-\kappa y(t)^3\big]e_2=\varepsilon_0e_0e_2$.

\emph{Proof of (c).} The regularity follows from Remark~\ref{B:rem-s}, and the support property
follows from Corollary~\ref{B:cor-supp}. The $L^2$-norms are finite by $H^s\subset L^2$ and
\eqref{B:eq-Dformula}, and the divergence constraints follow from Theorem~\ref{B:thm-lwp}(c).

\emph{Proof of (d).} For each $x$, the function $\cE(x,\cdot)$ is continuous on $[0,T_{\max})$ with
zero history, and $y(x,\cdot)$ is its filtered field by Theorem~\ref{B:thm-equiv}(a). Hence
Lemma~\ref{B:lem-work} applies. If $T_{\max}=T_{\rm hom}$, then $(0,t)$ lies in the cone of (b) for
all $t<T_{\max}$, as $T_{\max}\le T_1<R/c_0$. Hence $y(0,t)=y(t)e_2$, where $y(t)\to\infty$ by
Theorem~\ref{B:thm-homblow}(b), and we obtain
$W(0,t)\le-\frac34\varepsilon_0\kappa\,y(t)^4\to-\infty$.
\end{proof}

\begin{remark}[Scope of Theorem~\ref{B:thm-main}]\label{B:rem-main}
\emph{Blowup time and location.} Theorem~\ref{B:thm-main} gives $T_{\max}\le T_{\rm hom}$ and does
not give equality. A priori, the solution could blow up earlier in the transition region
$R-c_0t\le|x|\le R_\varphi+c_0t$. If $T_{\max}=T_{\rm hom}$, then (b) gives $|\cE|=e(t)\to\infty$
uniformly on the ball $B(0,R-c_0T_1)$, at the rate $\kappa^{-1/2}(2\gamma(T_{\max}-t))^{-3/2}$ of
Theorem~\ref{B:thm-homblow}(b). In this case, we also have $\|\cE(t)\|_{L^2}\to\infty$. In general,
the theorem gives blowup in $L^\infty$.

\emph{Nature of the singularity.} By (b), $(\cD,\cH)$ is constant in the backward cone, while $\cE$ and
the polarization $\varepsilon_0(e_0-e(t))e_2$ diverge if $T_{\max}=T_{\rm hom}$. In this case, the
singularity is a runaway of the constitutive inversion $\cD\mapsto\cE$, which is governed by
\eqref{B:eq-V}, and it is not a focusing or propagation singularity. Whether $\cD$ or $\cH$ becomes
unbounded anywhere, for instance in the transition region if $T_{\max}<T_{\rm hom}$, is open.

\emph{Amplitude regime.} As $\kappa\,e_{\rm crit}(\Lambda_0)^2=\frac4{27}L_0^3$, the condition
\eqref{B:eq-e0cond} implies $\kappa e_0^2\ge\frac{32}{27}L_0^3\ge\frac{32}{27}$. For $\chi_1\equiv0$,
the sharp homogeneous threshold of Theorem~\ref{B:thm-sharp} is $\kappa e_0^2>\frac4{27}$, and along
every homogeneous blowup, $y$ crosses the turning point $(3\kappa)^{-1/2}$ of the static constitutive
curve. These amplitudes lie beyond the validity of a cubic truncation of the material response (see
\cite{JolyMetivierRauch1996}, \cite[\S1.4.3]{Boyd2008} and Section~\ref{subsec:intro-scope}). We do
not address global existence for small data here, except for the spatially homogeneous problem with
$\chi_1\equiv0$ (Theorem~\ref{B:thm-sharp}).
\end{remark}

\begin{remark}[Activity and a non-coercive energy]\label{B:rem-active}
The blowup in Theorems~\ref{B:thm-eternal} and~\ref{B:thm-main} is due to the activity of
\eqref{B:eq-K3}. Every field with zero history does nonpositive work on the cubic polarization
(Lemma~\ref{B:lem-work}), and the explicit solutions do negative work on every time interval
(Theorem~\ref{B:thm-eternal}(d)). In the time-harmonic approximation, the medium has nonlinear gain
although it is Kerr-defocusing (Proposition~\ref{B:prop-chi3hat}). By integrating the work identity
in space, we obtain the energy identity \eqref{C:eq:globalenergy} with $\sigma=-1$ (see
Proposition~\ref{C:prop:energy}). More precisely, for $\chi_1\equiv0$, $s\ge3$ and every solution
$U\in C([0,T);X^s)\cap C^1([0,T);X^{s-1})$ of \eqref{B:eq-A}, the energy
$\int\big[\frac{\varepsilon_0}{2}|\cE|^2+\frac{\mu_0}{2}|\cH|^2-\frac34\varepsilon_0\kappa|y|^4\big]dx$
is nondecreasing and not coercive, which is consistent with blowup. For passive linear and cubic
responses, this mechanism is excluded (see Section~\ref{sec:sign} and
Remark~\ref{rem:general-passivity}).
\end{remark}
\section{Passive and active Debye kernels}\label{sec:sign}\label{C:sec:C1}

The kernel \eqref{B:eq-K3} is the member $\sigma=-1$ of the family of factorized Debye kernels
$\chi^{(3)}_\sigma=\sigma\kappa\,k_\gamma\otimes k_\gamma\otimes k_\gamma$, $\sigma\in\{+1,-1\}$, which
differ only in the sign of the cubic response. In this section, we show that this sign determines
passivity and the energy balance. For $\sigma=+1$, the energy identity excludes the blowup mechanism
of Sections~\ref{sec:explicit} and~\ref{sec:blowup}, and we prove that planar initial--history
problems are globally well-posed (Theorem~\ref{C:thm:1D}).

\subsection{Standing assumptions and solutions with prescribed history}\label{subsec:sign-conv}\label{C:sec:conv}

Throughout this section and Section~\ref{sec:lorentz}, we assume that $\chi^{(1)}\equiv0$ and that the
cubic kernel $\chi^{(3)}$ does not depend on $x$. For a causal kernel $h\in L^1(\R)$ and a measurable
function $f:(-\infty,T)\to\R^m$ that is bounded on $(-\infty,t]$ for every $t<T$, we write
$(h*f)(t):=\int_{-\infty}^th(t-s)f(s)\,ds$, $t<T$. If $f=0$ on $(-\infty,t_0)$, the integral is taken
over $[t_0,t]$. For $y,\xi\in\R^m$, $m\in\{2,3\}$, the Jacobian $M(y)=|y|^2I+2\,y\otimes y$ of
$y\mapsto|y|^2y$ satisfies
\begin{equation}\label{C:eq:M}
\xi\cdot M(y)\xi=|y|^2|\xi|^2+2(y\cdot\xi)^2\ge|y|^2|\xi|^2,\qquad |M(y)\xi|\le3|y|^2|\xi| .
\end{equation}
If $t\mapsto y(t)$ is $C^1$, then $M_t:=\frac{d}{dt}M(y(t))=2(y\cdot y_t)I+2(y_t\otimes y+y\otimes y_t)$,
and for $\xi,\zeta\in\R^m$ we have
\begin{equation}\label{C:eq:Mt}
\xi\cdot M_t\zeta=2(y\cdot y_t)(\xi\cdot\zeta)+2(\xi\cdot y_t)(y\cdot\zeta)+2(\xi\cdot y)(y_t\cdot\zeta).
\end{equation}

We also use solutions with an arbitrary prescribed history.

\begin{definition}[Solutions with prescribed history; blowup]\label{C:def:sol}
Let $\chi^{(1)}\equiv0$, let $\chi^{(3)}\in L^1(\R^3)$ be real, causal and independent of $x$, and
let $-\infty\le t_0<T\le\infty$; for $t_0=-\infty$ the interval $[t_0,T)$ means $(-\infty,T)$.
A \emph{classical solution of \eqref{eq:max}--\eqref{eq:const} on $(t_0,T)$} is a pair $(\cE,\cH)$
of a Borel measurable field $\cE:\R^3\times(-\infty,T)\to\R^3$ and a field
$\cH:\R^3\times[t_0,T)\to\R^3$ such that
\begin{enumerate}[label=\textup{(\roman*)}]
\item $\sup_{s\le t}|\cE(x,s)|<\infty$ for every $(x,t)\in\R^3\times(-\infty,T)$;
\item $\cH$ and the restrictions to $\R^3\times[t_0,T)$ of $\cE$ and of the field $\cD$ defined by
\eqref{eq:const} belong to $C^1(\R^3\times[t_0,T))$, with one-sided time derivatives at $t=t_0$ if
$t_0>-\infty$;
\item \eqref{eq:max} holds pointwise on $\R^3\times(t_0,T)$.
\end{enumerate}
If $t_0=-\infty$, we speak of an \emph{eternal solution with bounded past}; these are the eternal
solutions of Definition~\ref{thm:prelim-eternal} that satisfy \textup{(i)}. If $t_0>-\infty$, the
restriction $\cE_h:=\cE|_{\R^3\times(-\infty,t_0)}$ is the \emph{history} and $(\cE,\cH)(\cdot,t_0)$
are the \emph{initial values} of the \emph{initial--history problem}; for $t_0=0$ and $\cE_h=0$ the
definition is that of the classical solutions of \textup{(CP)} in Definition~\ref{B:def-CP} (with
$\chi_1\equiv0$). A solution \emph{blows up} at $T<\infty$ if
$\limsup_{t\uparrow T}\sup_{x}|\cE(x,t)|=\infty$.
\end{definition}

By (i), the cubic integral in \eqref{eq:const} converges absolutely, and its modulus is at most
$\|\chi^{(3)}\|_{L^1}\sup_{s\le t}|\cE(x,s)|^3$. For $t_0>-\infty$, the fields $\cE$ and $\cD$ may jump
at $t_0$ (compare Proposition~\ref{B:prop-impulse}). In this case, (ii) and (iii) imply
$\nabla\cdot\cD(\cdot,t_0)=0=\nabla\cdot\cH(\cdot,t_0)$, where $\cD(\cdot,t_0)$ is computed by
\eqref{eq:const} from $\cE(\cdot,t_0)$ and the history.

\subsection{The family \texorpdfstring{$\chi^{(3)}_\sigma$}{chi(3)sigma} and the energy identity}\label{subsec:sign-energy}

Fix $\kappa,\gamma>0$ and $\sigma\in\{+1,-1\}$. With the Debye filter $k_\gamma$ of
Section~\ref{sec:prelim}, we set
\begin{equation}\label{C:eq:debyekernel}
\chi^{(3)}_\sigma(\tau_1,\tau_2,\tau_3):=\sigma\kappa\gamma^3\mathrm e^{-\gamma(\tau_1+\tau_2+\tau_3)}\mathbf 1_{[0,\infty)^3}(\tau)
=\sigma\kappa\,k_\gamma(\tau_1)k_\gamma(\tau_2)k_\gamma(\tau_3).
\end{equation}
Thus $\chi^{(3)}_{-1}$ is the kernel \eqref{B:eq-K3}, and the filtered field is $y=k_\gamma*\cE$. By
Proposition~\ref{B:prop-chi3hat} and linearity, the three coefficients of (3b) in \cite{DH24} coincide
for $\chi^{(3)}_\sigma$, and their common value is
$\hat\chi^{(3)}_\sigma(\omega)=\sigma\kappa\gamma^3(\gamma+\mathrm i\omega)/(\gamma^2+\omega^2)^2$.
Hence, in the sense of Definition~\ref{thm:lorentz-focusing}, the passive kernel $\chi^{(3)}_{+1}$
(see Corollary~\ref{C:cor:passive}) is Kerr-focusing at every frequency, with nonlinear absorption,
while the active kernel $\chi^{(3)}_{-1}$ is Kerr-defocusing at every frequency, with nonlinear gain.

\begin{lemma}[Reduction to the filtered field]\label{C:lem:reduction}
Let $-\infty\le t_0<T\le\infty$, with the convention of Definition~\ref{C:def:sol} for $[t_0,T)$. Let
$\cE:\R^3\times(-\infty,T)\to\R^3$ be Borel measurable and satisfy \textup{(i)} of
Definition~\ref{C:def:sol}, with $\cE(x,\cdot)$ continuous on $[t_0,T)$ for each $x$, and let
\[
y(x,t):=(k_\gamma*\cE(x,\cdot))(t)=\gamma\int_{-\infty}^t\mathrm e^{-\gamma(t-s)}\cE(x,s)\,ds .
\]
\begin{enumerate}[label=\textup{(\alph*)}]
\item For $\chi^{(3)}=\chi^{(3)}_\sigma$ the cubic term of \eqref{eq:const} equals
$\varepsilon_0\sigma\kappa|y|^2y$; thus $\cD=\varepsilon_0(\cE+\sigma\kappa|y|^2y)$.
\item $y(x,\cdot)$ is continuous on $(-\infty,T)$ and $C^1$ on $[t_0,T)$ \textup{(}one-sided at
$t_0$ if $t_0>-\infty$\textup{)}, and $y_t=\gamma(\cE-y)$ on $[t_0,T)$.
\item Let $\cH:\R^3\times[t_0,T)\to\R^3$. Then $(\cE,\cH)$ is a classical solution of
\eqref{eq:max}--\eqref{eq:const} on $(t_0,T)$ with $\chi^{(3)}=\chi^{(3)}_\sigma$ if and only if
$\cE|_{\R^3\times[t_0,T)}$, $\cH$ and $|y|^2y$ belong to $C^1(\R^3\times[t_0,T))$ \textup{(}by
\textup{(a)}, the last condition is equivalent to $\cD\in C^1(\R^3\times[t_0,T))$\textup{)} and,
pointwise on $\R^3\times(t_0,T)$,
\begin{equation}\label{C:eq:Ssigma}\tag{$S_\sigma$}
\begin{cases}
\varepsilon_0\partial_t\cE=\nabla\times\cH-\sigma\varepsilon_0\kappa\gamma\,M(y)(\cE-y),\\
\mu_0\partial_t\cH=-\nabla\times\cE,\\
\partial_ty=\gamma(\cE-y),\\
\nabla\cdot\big(\cE+\sigma\kappa|y|^2y\big)=0=\nabla\cdot\cH .
\end{cases}
\end{equation}
\item Let $z:\R^3\times(t_0,T)\to\R^3$ be $C^1$ in $t$ with $z_t=\gamma(\cE-z)$ on $(t_0,T)$, and
suppose that either $t_0>-\infty$ and $z(x,t)\to y(x,t_0)$ as $t\downarrow t_0$, or $t_0=-\infty$
and $z(x,\cdot)$ is bounded on $(-\infty,t_1]$ for every $t_1<T$. Then $z=y$ on
$\R^3\times(t_0,T)$. Here $y(x,t_0)=\gamma\int_{-\infty}^{t_0}\mathrm e^{-\gamma(t_0-s)}\cE(x,s)\,ds$
depends only on the history, and every $y_0\in\R^3$ is attained by a bounded history, for instance
by $\cE\equiv y_0$ on $(-\infty,t_0)$.
\end{enumerate}
\end{lemma}

\begin{proof}
(a) In the proof of Lemma~\ref{B:lem-factor}, we use the product structure of the kernel but not the
sign of its prefactor. Hence this proof applies with $-\kappa$ replaced by $\sigma\kappa$. Its
integrability hypothesis holds, as $\cE(x,\cdot)$ is bounded on $(-\infty,t]$.

(b) We have $\mathrm e^{\gamma t}y(x,t)=\gamma\int_{-\infty}^t\mathrm e^{\gamma s}\cE(x,s)\,ds$, and the
integrand is bounded, hence integrable, on each $(-\infty,t]$. Therefore, $y(x,\cdot)$ is continuous
on $(-\infty,T)$. On $[t_0,T)$ the integrand is continuous, and by the fundamental theorem of calculus
$\mathrm e^{\gamma t}y$ is $C^1$ there with derivative $\gamma\mathrm e^{\gamma t}\cE$. Hence
$y_t=\gamma(\cE-y)$ on $[t_0,T)$.

(c) If $(\cE,\cH)$ is a classical solution, then
$\cE|_{\R^3\times[t_0,T)},\cH,\cD\in C^1(\R^3\times[t_0,T))$ by Definition~\ref{C:def:sol}(ii), and
$|y|^2y=(\cD/\varepsilon_0-\cE)/(\sigma\kappa)$ is $C^1$ by (a).
In both directions, $y(x,\cdot)$ is $C^1$ on $[t_0,T)$ by (b), and by the chain rule we have, on
$\R^3\times[t_0,T)$,
\begin{equation}\label{C:eq:dtD}
\partial_t\cD=\varepsilon_0\partial_t\cE+\sigma\varepsilon_0\kappa M(y)y_t
=\varepsilon_0\partial_t\cE+\sigma\varepsilon_0\kappa\gamma M(y)(\cE-y).
\end{equation}
Hence the equation $\partial_t\cD=\nabla\times\cH$ on $(t_0,T)$ is the first line of
\eqref{C:eq:Ssigma}, and $\nabla\cdot\cD=0$ is the last line. The second line is common to both
systems, and the third line holds by (b). Conversely, under the stated regularity,
$\cD=\varepsilon_0(\cE+\sigma\kappa|y|^2y)\in
C^1(\R^3\times[t_0,T))$ is the field of \eqref{eq:const} by (a), and \eqref{C:eq:dtD} holds. Then
\eqref{C:eq:Ssigma} gives \eqref{eq:max} on $(t_0,T)$. Together with (i), these are the conditions
of Definition~\ref{C:def:sol}.

(d) By (b), the function $w:=z-y$ is $C^1$ in $t$ on $(t_0,T)$ with $w_t=-\gamma w$, so that
$w(t)=\mathrm e^{-\gamma(t-t')}w(t')$ for $t_0<t'\le t<T$. If $t_0>-\infty$, we let
$t'\downarrow t_0$. Then $w(t')\to0$ by the hypothesis on $z$ and the continuity of $y$ at $t_0$. If
$t_0=-\infty$, then $w$ is bounded on $(-\infty,t]$, as $|y(t')|\le\sup_{s\le t}|\cE(s)|$ for
$t'\le t$, and $\mathrm e^{-\gamma(t-t')}\to0$ as $t'\to-\infty$. In both cases, we obtain $w(t)=0$.
For the last assertion, note that $\gamma\int_{-\infty}^{t_0}\mathrm e^{-\gamma(t_0-s)}y_0\,ds=y_0$.
\end{proof}

We write $(S_+)$ and $(S_-)$ for \eqref{C:eq:Ssigma} with $\sigma=\pm1$. The first three lines of
$(S_-)$ are the augmented system of Theorem~\ref{B:thm-equiv} with $\chi_1\equiv0$.

\begin{proposition}[Energy identities]\label{C:prop:energy}
Let $\cE,\cH,y$ be $C^1$ on $\R^3\times(t_0,T)$ and satisfy the first three lines of
\eqref{C:eq:Ssigma}. Then, pointwise,
\begin{equation}\label{C:eq:localenergy}
\partial_te_\sigma+\nabla\cdot(\cE\times\cH)=-\sigma q,\qquad
e_\sigma:=\frac{\varepsilon_0}{2}|\cE|^2+\frac{\mu_0}{2}|\cH|^2+\frac34\sigma\varepsilon_0\kappa|y|^4,
\end{equation}
where
\begin{align*}
q&:=\frac{\varepsilon_0\kappa}{\gamma}\big(|y|^2|y_t|^2+2(y\cdot y_t)^2\big)
=\frac{\varepsilon_0\kappa}{\gamma}\,y_t\cdot M(y)y_t\\
&\phantom{:}=\varepsilon_0\kappa\gamma\,(\cE-y)\cdot M(y)(\cE-y)\ \ge0 .
\end{align*}
If moreover $(\cE,\cH,y)\in C([t_0,T);H^s(\R^3))\cap C^1([t_0,T);H^{s-1}(\R^3))$ for some
$s>3/2$, then $W_\sigma(t):=\int_{\R^3}e_\sigma(x,t)\,dx$ is $C^1$ on $[t_0,T)$ and
\begin{equation}\label{C:eq:globalenergy}
W_\sigma'(t)=-\sigma\int_{\R^3}q(x,t)\,dx .
\end{equation}
\end{proposition}

\begin{proof}
By the first three lines of \eqref{C:eq:Ssigma}, the fields $\cD:=\varepsilon_0\cE+\cP$, with
$\cP:=\sigma\varepsilon_0\kappa|y|^2y\in C^1$, and $\cH$ satisfy the two evolution equations in
\eqref{eq:max}, and we have $\partial_t\cP=\sigma\varepsilon_0\kappa M(y)y_t$. Hence Poynting's
identity \eqref{eq:prelim-poynting} holds with the right-hand side
$-\sigma\varepsilon_0\kappa\,\cE\cdot M(y)y_t$. By the third line, we have $\cE=y+\gamma^{-1}y_t$.
Hence \eqref{eq:prelim-alg} gives
$\cE\cdot M(y)y_t=\partial_t(\frac34|y|^4)+\gamma^{-1}y_t\cdot M(y)y_t$. As
$y_t\cdot M(y)y_t=|y|^2|y_t|^2+2(y\cdot y_t)^2$, we obtain \eqref{C:eq:localenergy}. The last
expression for $q$ follows from $y_t=\gamma(\cE-y)$.

We now prove \eqref{C:eq:globalenergy}. Note that $H^s(\R^3)\hookrightarrow L^2\cap L^\infty$ and
$y_t=\gamma(\cE-y)\in C([t_0,T);H^s)$. Hence $y\in C^1([t_0,T);L^2\cap L^\infty)$ and
$\cE,\cH\in C^1([t_0,T);L^2)$. It follows that $W_\sigma$ is $C^1$, and that its derivative is the
integral of the pointwise derivative. The integral of the flux term vanishes, as
$\cE\times\cH\in W^{1,1}(\R^3)$ for $\cE,\cH\in H^1$.
\end{proof}

The following corollary shows that $\sigma$ determines passivity at a single point of space.

\begin{corollary}[$\sigma=+1$ is passive, $\sigma=-1$ is strictly active]\label{C:cor:passive}
Let $\cE\in C^1_c(\R;\R^3)$ be a field at a fixed point of space, $y:=k_\gamma*\cE$ and
$\cD:=\varepsilon_0(\cE+\sigma\kappa|y|^2y)$, i.e.\ $\cD$ is given by \eqref{eq:const} with
$\chi^{(3)}=\chi^{(3)}_\sigma$. Then for every $t\in\R$
\begin{gather*}
\int_{-\infty}^t\cE\cdot\cD'\,ds=\frac{\varepsilon_0}{2}|\cE(t)|^2+\frac34\sigma\varepsilon_0\kappa|y(t)|^4
+\frac{\sigma\varepsilon_0\kappa}{\gamma}\int_{-\infty}^ty'\cdot M(y)y'\,ds,\\
\int_{\R}\cE\cdot\cD'\,ds=\frac{\sigma\varepsilon_0\kappa}{\gamma}\int_{\R}y'\cdot M(y)y'\,ds ,
\end{gather*}
and $\int_{\R}y'\cdot M(y)y'\,ds>0$ unless $\cE\equiv0$. Consequently, for $\sigma=+1$ the work
$\int_{-\infty}^t\cE\cdot\cD'\,ds$ done by the field is nonnegative for every $t$ \textup{(}passivity\textup{)},
while for $\sigma=-1$ the net work $\int_\R\cE\cdot\cD'\,ds$ of every nonzero input is negative: the
medium returns more energy than it receives.
\end{corollary}

\begin{proof}
We write $\cD=\varepsilon_0\cE+\cP$ with $\cP:=\sigma\varepsilon_0\kappa|y|^2y$. Note that $\cE$ and
$y$ vanish before $t_a:=\inf\supp\cE$. Hence the first identity follows from
$\int_{-\infty}^t\varepsilon_0\cE\cdot\cE'\,ds=\frac{\varepsilon_0}2|\cE(t)|^2$ and the work identity
\eqref{B:eq-work}, which we apply with $-\sigma\kappa$ in place of $\kappa$ to the field
$s\mapsto\cE(t_a+s)$ with zero history. The corresponding filtered field is $y(t_a+\cdot)$. After
$t_1:=\sup\supp\cE$, we have $\cE=0$ and
$y(t)=\mathrm e^{-\gamma(t-t_1)}y(t_1)\to0$. Hence the boundary terms vanish as $t\to\infty$, and we
obtain the second identity. By \eqref{C:eq:M}, we have
$y'\cdot M(y)y'\ge|y|^2|y'|^2\ge(y\cdot y')^2=\frac14\big((|y|^2)'\big)^2$. If the integral
vanishes, then $|y|^2$ is constant and hence equal to $0$. Therefore, $y\equiv0$ and
$\cE=y+y'/\gamma\equiv0$.
\end{proof}

\begin{remark}[Passive responses exclude homogeneous blowup with zero history]\label{rem:general-passivity}
In this remark, we do not use the standing assumption $\chi^{(1)}\equiv0$. Let $\chi^{(1)}$ and
$\chi^{(3)}$ be real, causal and independent of $x$, and let $(\cE,\cH)$ be a spatially homogeneous
classical solution of \textup{(CP)} on $\R^3\times[0,T)$ in the sense of Definition~\ref{B:def-CP},
i.e.\ $\cE,\cH\in C^1([0,T);\R^3)$ depend only on $t$, $\cE:=0$ for $t<0$, all integrals in
\eqref{eq:const} converge absolutely, the field $\cD$ defined by these integrals is $C^1$ on $[0,T)$,
and \eqref{eq:max} holds on $(0,T)$. We write $\cD=\varepsilon_0\cE+\cP_{\rm lin}+\cP_{\rm NL}$, where
$\cP_{\rm lin}$ and $\cP_{\rm NL}$ are $\varepsilon_0$ times the linear and the cubic integral in
\eqref{eq:const}, respectively, and we assume that $\cP_{\rm lin},\cP_{\rm NL}\in C^1([0,T))$. Under
\textup{(K1)}, this assumption holds for $\cP_{\rm lin}=\varepsilon_0\chi_1\star\cE$ by
Lemma~\ref{B:lem-leibniz}, and for $\chi^{(3)}=\chi^{(3)}_\sigma$ it holds for
$\cP_{\rm NL}=\sigma\varepsilon_0\kappa|y|^2y$ by Lemma~\ref{B:lem-work}. Then the works
$W_{\rm lin}(t):=\int_0^t\cE\cdot\cP_{\rm lin}'\,ds$ and
$W_{\rm NL}(t):=\int_0^t\cE\cdot\cP_{\rm NL}'\,ds$ done by the field satisfy
\begin{equation}\label{eq:sign-genpass}
\frac{\varepsilon_0}{2}|\cE(t)|^2+W_{\rm lin}(t)+W_{\rm NL}(t)=\frac{\varepsilon_0}{2}|\cE(0)|^2,
\qquad 0\le t<T .
\end{equation}
To show this, note that $\nabla\times\cE=\nabla\times\cH=0$, so that \eqref{eq:max} gives $\cD'=0$
and $\cH'=0$ on $(0,T)$. We also have $\cD(0)=\varepsilon_0\cE(0)$, as at $t=0$ the integrands in
\eqref{eq:const} vanish outside a null set. Hence
$\varepsilon_0\cE'+\cP_{\rm lin}'+\cP_{\rm NL}'=\cD'=0$ on $[0,T)$. Taking the scalar product with
$\cE$ and integrating over $[0,t]$, we obtain \eqref{eq:sign-genpass}.

We call a response passive if the work done on it is nonnegative at all times for every input that
vanishes for $s<0$ and is continuous for $s\ge0$ \textup{(}a jump at $s=0$ is allowed\textup{)} and
for which its polarization is $C^1$, as in Section~\ref{subsec:prelim-work}. If both
responses are passive, then \eqref{eq:sign-genpass} gives $|\cE(t)|\le|\cE(0)|$ on $[0,T)$, while
$\cH\equiv\cH(0)$ and $\cD\equiv\varepsilon_0\cE(0)$. Hence no spatially homogeneous solution of
\textup{(CP)} blows up. The cubic kernel $\chi^{(3)}_{+1}$ is passive by Lemma~\ref{B:lem-work},
applied with $-\kappa$ in place of $\kappa$ (see Corollary~\ref{C:cor:passive}). The Drude kernel of
Lemma~\ref{B:lem-examples}(a) with $\gamma_D\ge0$ is also passive. By Remark~\ref{B:rem-K1}(iii),
$\cP_{\rm lin}$ is $C^2$ with $\cP_{\rm lin}''+\gamma_D\cP_{\rm lin}'=\varepsilon_0\omega_p^2\cE$ and
$\cP_{\rm lin}'(0)=0$. Inserting
$\cE=(\cP_{\rm lin}''+\gamma_D\cP_{\rm lin}')/(\varepsilon_0\omega_p^2)$ into the definition of
$W_{\rm lin}$, we obtain
\[
W_{\rm lin}(t)=\frac{|\cP_{\rm lin}'(t)|^2}{2\varepsilon_0\omega_p^2}
+\frac{\gamma_D}{\varepsilon_0\omega_p^2}\int_0^t|\cP_{\rm lin}'|^2\,ds\ \ge0 .
\]
Thus, for a Drude kernel with $\gamma_D\ge0$ together with $\chi^{(3)}_{+1}$, no spatially homogeneous
solution with zero history blows up. For $\chi^{(1)}\equiv0$, Proposition~\ref{C:prop:homplus} gives
more information. Theorem~\ref{B:thm-main} and Proposition~\ref{C:rem:local}(b) localize a
homogeneous blowup solution with zero history, and in both results the cubic response is active
(see Lemma~\ref{B:lem-work} and Remark~\ref{C:rem:interp}(ii)). By \eqref{eq:sign-genpass}, this
mechanism is not available for passive responses. This identity gives no information on solutions
that are not spatially homogeneous or have a nonzero history, and it does not exclude other blowup
(compare Remark~\ref{C:rem:open}).
\end{remark}

\subsection{The passive sign: homogeneous solutions and local energy}\label{subsec:sign-passive}

\begin{proposition}[$\sigma=+1$: homogeneous solutions are global, bounded and convergent]\label{C:prop:homplus}
Let $\sigma=+1$ and let $(\cE,\cH)$ be a spatially homogeneous classical solution of
\eqref{eq:max}--\eqref{eq:const} on $(t_0,T)$ with $\chi^{(3)}=\chi^{(3)}_{+1}$, i.e.\ $\cE$ and $\cH$
depend on $t$ only.
\begin{enumerate}[label=\textup{(\alph*)}]
\item $\cD\equiv\cD^*$ and $\cH\equiv\cH^*$ are constant on $[t_0,T)$. With $d:=\cD^*/\varepsilon_0$,
the filtered field solves the gradient flow
\[
y'=-\gamma\nabla\Psi_d(y),\qquad \Psi_d(y):=\tfrac12|y|^2+\tfrac{\kappa}{4}|y|^4-d\cdot y,
\]
and $\cE=d-\kappa|y|^2y$.
\item $\Psi_d$ has a unique critical point $y_{\rm eq}=s\,d/|d|$, where $s\ge0$ solves
$s+\kappa s^3=|d|$ \textup{(}$y_{\rm eq}=0$ if $d=0$\textup{)}, and
$|y(t)-y_{\rm eq}|\le\mathrm e^{-\gamma(t-t_1)}|y(t_1)-y_{\rm eq}|$ for $t_0<t_1\le t<T$.
Consequently the solution extends to a global one on $(t_0,\infty)$, $\cE$ is bounded, and
$\cE(t)\to y_{\rm eq}$ as $t\to\infty$; in particular no spatially homogeneous solution blows up.
\item Every spatially homogeneous eternal solution with bounded past is constant: $\cE\equiv y_{\rm eq}$.
\end{enumerate}
\end{proposition}

\begin{proof}
(a) For $x$-independent fields, we have $\nabla\times\cH=\nabla\times\cE=0$. Hence
$\partial_t\cD=0=\partial_t\cH$ on $(t_0,T)$, and $\cD,\cH$ are constant on $[t_0,T)$ by continuity. By
Lemma~\ref{C:lem:reduction}(a),(b), we obtain $\cE=d-\kappa|y|^2y$ and
$y'=\gamma(\cE-y)=\gamma(d-y-\kappa|y|^2y)=-\gamma\nabla\Psi_d(y)$ on $[t_0,T)$.

(b) As $\nabla^2\Psi_d(y)=I+\kappa M(y)\ge I$, the function $\Psi_d$ is $1$-strongly convex and
coercive. Its unique critical point solves $y+\kappa|y|^2y=d$. Hence $y$ is a nonnegative multiple of
$d$ with $s+\kappa s^3=|d|$, and this equation has a unique root $s\ge0$. By strong convexity, we have
$(\nabla\Psi_d(a)-\nabla\Psi_d(b))\cdot(a-b)\ge|a-b|^2$, and hence
\[
\tfrac{d}{dt}|y-y_{\rm eq}|^2=-2\gamma\big(\nabla\Psi_d(y)-\nabla\Psi_d(y_{\rm eq})\big)\cdot(y-y_{\rm eq})
\le-2\gamma|y-y_{\rm eq}|^2 ,
\]
which gives the contraction estimate. Therefore, $y$ stays bounded, and for any $t_1\in[t_0,T)$ the
solution $\tilde y$ of the polynomial equation $\tilde y'=-\gamma\nabla\Psi_d(\tilde y)$ with
$\tilde y(t_1)=y(t_1)$ exists on $[t_1,\infty)$ and equals $y$ on $[t_1,T)$. We extend $\cE$ to
$[T,\infty)$ by $\cE:=d-\kappa|\tilde y|^2\tilde y$ and keep $\cH\equiv\cH^*$. Then
$\tilde y_t=\gamma(\cE-\tilde y)$ on $(t_1,\infty)$, so that $\tilde y=k_\gamma*\cE$ there by
Lemma~\ref{C:lem:reduction}(d) with $t_1$ in place of $t_0$. Hence $\cD=\varepsilon_0d$ stays
constant, and by Lemma~\ref{C:lem:reduction}(c) the extended pair is a classical solution on
$(t_0,\infty)$. Finally, we obtain $\cE\to d-\kappa|y_{\rm eq}|^2y_{\rm eq}=y_{\rm eq}$.

(c) If $t_0=-\infty$, then Definition~\ref{C:def:sol}(i) gives
$|y(t)|\le\sup_{s\le t_1}|\cE(s)|<\infty$ for all $t\le t_1$. Letting $t\to-\infty$ in
$|y(t_1)-y_{\rm eq}|\le\mathrm e^{-\gamma(t_1-t)}|y(t)-y_{\rm eq}|$, we obtain $y(t_1)=y_{\rm eq}$
for every $t_1$.
\end{proof}

\begin{proposition}[$\sigma=+1$: local energy inequality]\label{C:prop:cone}
Let $\sigma=+1$ and let $\cE,\cH,y\in C^1(\R^3\times[0,T))$ satisfy the first three lines of $(S_+)$.
Then for $x_0\in\R^3$, $R>0$ and $0\le t<\min\{T,R/c_0\}$,
\[
\int_{|x-x_0|<R-c_0t}e_{+}(x,t)\,dx+\int_0^t\!\!\int_{|x-x_0|<R-c_0s}q\,dx\,ds
\le\int_{|x-x_0|<R}e_{+}(x,0)\,dx .
\]
\end{proposition}

\begin{proof}
Integrate \eqref{C:eq:localenergy} over the truncated cone
$\{(x,s):0<s<t,\ |x-x_0|<R-c_0s\}$ and apply the divergence theorem in $\R^4$ to the field
$(\cE\times\cH,e_+)$. The top of the cone contributes $\int e_+(\cdot,t)$, and the bottom contributes
$-\int e_+(\cdot,0)$. On the lateral boundary, the outward unit normal is
$(\hat x,c_0)/\sqrt{1+c_0^2}$ with $\hat x=(x-x_0)/|x-x_0|$, and the contribution is
$\int[(\cE\times\cH)\cdot\hat x+c_0e_+]\,dS/\sqrt{1+c_0^2}\ge0$, as the
arithmetic--geometric mean inequality and $c_0\sqrt{\varepsilon_0\mu_0}=1$ give
\[
|\cE\times\cH|\le|\cE||\cH|\le c_0\Big(\frac{\varepsilon_0}{2}|\cE|^2+\frac{\mu_0}{2}|\cH|^2\Big)\le c_0e_+ .
\qedhere
\]
\end{proof}

\begin{corollary}[$\sigma=+1$: no blowup uniformly on a ball]\label{C:cor:noball}
Let $\sigma=+1$, $T<\infty$, and let $\cE,\cH,y\in C^1(\R^3\times[0,T))$ solve $(S_+)$. Then for
every ball $B=B(x_0,r)$
\[
\sup_{t<T}\int_B\big(|\cE|^2+|\cH|^2+|y|^4\big)(x,t)\,dx<\infty .
\]
In particular there is no ball $B$ on which $\inf_{x\in B}|\cE(x,t)|\to\infty$ or
$\inf_{x\in B}|y(x,t)|\to\infty$ as $t\uparrow T$.
\end{corollary}

\begin{proof}
Apply Proposition~\ref{C:prop:cone} with $R=r+c_0T$. Then $B\subset B(x_0,R-c_0t)$ for all $t<T$,
and $e_+\ge\frac{\varepsilon_0}2|\cE|^2+\frac{\mu_0}2|\cH|^2+\frac34\varepsilon_0\kappa|y|^4$. The
right-hand side $\int_{B(x_0,R)}e_+(x,0)\,dx$ is finite, as the fields are continuous at $t=0$.
\end{proof}

In Section~\ref{sec:blowup}, we localize a spatially homogeneous blowup in a light cone. This
mechanism produces blowup of the above uniform type whenever the localized solution exists up to the
homogeneous blowup time. For $\sigma=+1$, the mechanism is excluded by Corollary~\ref{C:cor:noball}
and, more directly, by Proposition~\ref{C:prop:homplus}. Concentrated blowup in two or three
dimensions is not excluded (see Remark~\ref{C:rem:open}).

\subsection{Global well-posedness in planar geometry}\label{subsec:sign-planar}

We consider fields that depend only on $t$ and on $x_1$, which we write as $x\in\R$, and that are
transversely polarized: $\cE=(0,\cE_2,\cE_3)$, $\cH=(0,\cH_2,\cH_3)$, $y=(0,y_2,y_3)$. For such
fields, we have $\nabla\times F=(0,-\partial_xF_3,\partial_xF_2)$,
i.e.\ $(\nabla\times F)_\perp=J\partial_xF_\perp$ with $J=\begin{pmatrix}0&-1\\1&0\end{pmatrix}$,
$J^\top=-J$. As $\cD_1=\varepsilon_0(\cE_1+\kappa|y|^2y_1)=0$ and $\cH_1=0$, the first components of
$(S_+)$ and both divergence conditions hold trivially. Writing $\cE,\cH,y$ for the $\R^2$-valued
transverse parts, we see that $(S_+)$ becomes
\begin{equation}\label{C:eq:S1D}
\varepsilon_0\cE_t=J\partial_x\cH-\varepsilon_0\kappa\gamma M(y)(\cE-y),\qquad
\mu_0\cH_t=-J\partial_x\cE,\qquad y_t=\gamma(\cE-y),
\end{equation}
with $M(y)=|y|^2I_2+2\,y\otimes y$. To prove global existence, we need a second energy identity,
which is the first-order analogue of \eqref{C:eq:localenergy}.

\begin{lemma}[Second-order energy identity]\label{C:lem:secondenergy}
Let $y\in C^3(I;\R^m)$ on an interval $I$, and put $z:=y'$, $V:=z+\gamma^{-1}z'$ and
$\Pi:=\varepsilon_0V+\sigma\varepsilon_0\kappa M(y)z$. Then on $I$
\begin{equation}\label{C:eq:second}
\begin{split}
V\cdot\Pi'={}&\frac{d}{dt}\Big[\frac{\varepsilon_0}{2}|V|^2+\frac{\sigma\varepsilon_0\kappa}{2}z\cdot M(y)z\Big]
+3\sigma\varepsilon_0\kappa(y\cdot z)|z|^2\\
&+\frac{\sigma\varepsilon_0\kappa}\gamma\Big(z'\cdot M(y)z'+4(y\cdot z)(z\cdot z')+2|z|^2(y\cdot z')\Big).
\end{split}
\end{equation}
\end{lemma}

\begin{proof}
We have $\Pi'=\varepsilon_0V'+\sigma\varepsilon_0\kappa(M(y)z'+M_tz)$ and $V\cdot V'=\frac12(|V|^2)'$.
As $M$ is symmetric, we have $\frac{d}{dt}(z\cdot Mz)=2z\cdot Mz'+z\cdot M_tz$, so that
$z\cdot(Mz)'=\frac12\frac{d}{dt}(z\cdot Mz)+\frac12z\cdot M_tz$. By \eqref{C:eq:Mt} with $y_t=z$,
we obtain
\begin{equation}\label{eq:sign-Mtz}
\begin{gathered}
z\cdot M_tz=6(y\cdot z)|z|^2,\qquad M_tz=4(y\cdot z)z+2|z|^2y,\\
z'\cdot M_tz=4(y\cdot z)(z\cdot z')+2|z|^2(y\cdot z').
\end{gathered}
\end{equation}
Hence
$V\cdot(Mz)'=z\cdot(Mz)'+\gamma^{-1}z'\cdot(Mz)'
=\frac12\frac{d}{dt}(z\cdot Mz)+3(y\cdot z)|z|^2+\gamma^{-1}\big(z'\cdot Mz'+z'\cdot M_tz\big)$,
which gives \eqref{C:eq:second}.
\end{proof}

If $y$ is the filtered field, then $\cE=y+\gamma^{-1}y_t$, so that $V=\cE_t$ and $\Pi=\cD_t$. In the
proof of Theorem~\ref{C:thm:1D}, these time derivatives exist only as $L^2$-valued derivatives, and
we use the identity in integrated form.

\begin{definition}[Planar strong solutions]\label{thm:sign-strong}
Let $\cE_h\in C_b((-\infty,0];H^1(\R;\R^2))$ and $\cE_0,\cH_0\in H^1(\R;\R^2)$. A \emph{strong
solution on $[0,T)$} of the planar initial--history problem for \eqref{eq:max}--\eqref{eq:const} with
$\chi^{(3)}=\chi^{(3)}_{+1}$, history $\cE_h$ and initial values $(\cE_0,\cH_0)$ is a pair
$(\cE,\cH)\in C([0,T);H^1)\cap C^1([0,T);L^2)$ of transverse fields with
$(\cE,\cH)(0)=(\cE_0,\cH_0)$ such that, with $\cE:=\cE_h$ on $(-\infty,0)$, the field $\cD$ defined by
\eqref{eq:const} belongs to $C^1([0,T);L^2)$ and \eqref{eq:max} holds in $L^2$ for $t\in(0,T)$.
\end{definition}

\begin{theorem}[Global well-posedness for $\sigma=+1$ in planar geometry]\label{C:thm:1D}
Let $\sigma=+1$.
\begin{enumerate}[label=\textup{(\alph*)}]
\item For every $U_0=(\cE_0,\cH_0,y_0)\in H^1(\R;\R^2)^3$ the system \eqref{C:eq:S1D} has a unique
solution $U=(\cE,\cH,y)\in C([0,\infty);H^1)\cap C^1([0,\infty);L^2)$ with $U(0)=U_0$, the equations
holding in $L^2$ for every $t\ge0$. There is a constant $C$, depending only on
$\varepsilon_0,\mu_0,\kappa,\gamma$ and $\|U_0\|_{H^1}$, such that for all $t\ge0$
\[
\|U(t)\|_{H^1}\le C(1+t)^3,\qquad \|\cE(t)\|_{L^\infty}+\|y(t)\|_{L^\infty}\le C(1+t).
\]
\item Let $\cE_h\in C_b((-\infty,0];H^1(\R;\R^2))$ and $\cE_0,\cH_0\in H^1(\R;\R^2)$. Then the
planar initial--history problem for \eqref{eq:max}--\eqref{eq:const} with
$\chi^{(3)}=\chi^{(3)}_{+1}$, history $\cE_h$ and initial values $(\cE_0,\cH_0)$ has a unique global
strong solution. It consists of the first two components of the solution of \textup{(a)} with
$y_0:=\gamma\int_{-\infty}^0\mathrm e^{\gamma s}\cE_h(s)\,ds$, and uniqueness holds among strong
solutions on every interval $[0,T)$.
\end{enumerate}
\end{theorem}

\begin{proof}
We use the spaces $X:=L^2(\R;\R^2)^3$ and $Y_1:=H^1(\R;\R^2)^3$ and the local theory of
Lemma~\ref{thm:app-lorentz-planar}. This lemma provides a unique maximal solution
$U\in C([0,T_{\max});Y_1)\cap C^1([0,T_{\max});X)$, with $\|U(t)\|_{Y_1}\to\infty$ as
$t\uparrow T_{\max}$ if $T_{\max}<\infty$, continuous dependence on the data, and additional
regularity for $H^2$ data. We first prove $T_{\max}=\infty$ and the bounds for
$U_0\in H^2(\R;\R^2)^3$ (Steps~1--3) and then for $U_0\in Y_1$ (Step~4). In Step~5, we prove (b). The
norms $\|\cdot\|_2$ and $\|\cdot\|_\infty$ refer to $L^2(\R)$ and $L^\infty(\R)$, respectively, and
we set $z:=y_t$.

\emph{Step 1: zeroth-order bounds.} Let $U_0\in H^2$ and $T<T_{\max}$. By
Lemma~\ref{thm:app-lorentz-planar}(c), we have $U\in C^1([0,T];Y_1)$, so that
$W_+(t):=\int_\R e_+(x,t)\,dx$, with $e_+$ as in \eqref{C:eq:localenergy}, is $C^1$. We repeat the
computation in the proof of Proposition~\ref{C:prop:energy}, with the identity
$\langle\cE,J\partial_x\cH\rangle=\langle\cH,J\partial_x\cE\rangle$
for $\cE,\cH\in H^1$ in place of the flux term, and obtain
$W_+'=-\frac{\varepsilon_0\kappa}{\gamma}\int z\cdot M(y)z\,dx\le0$. All terms of $W_+$ are
nonnegative. Hence, with $w_0:=W_+(0)$, $Y_2:=\max\{\|y_0\|_2,(2w_0/\varepsilon_0)^{1/2}\}$ and
$Z_2:=\gamma\big((2w_0/\varepsilon_0)^{1/2}+Y_2\big)$, we have
\begin{align}
\|\cE(t)\|_2&\le(2w_0/\varepsilon_0)^{1/2},&\|\cH(t)\|_2&\le(2w_0/\mu_0)^{1/2},\label{eq:sign-W1}\\
\|y(t)\|_2&\le Y_2,&\|z(t)\|_2&\le Z_2.\label{eq:sign-W2}
\end{align}
Here \eqref{eq:sign-W2} follows from Minkowski's inequality and the representation
$y(t)=\mathrm e^{-\gamma t}y_0+\gamma\int_0^t\mathrm e^{-\gamma(t-s)}\cE(s)\,ds$. The same
representation gives
\begin{equation}\label{C:eq:yinfty}
\begin{gathered}
|y(x,t)|\le\max\Big\{|y_0(x)|,\sup_{0\le s\le t}\|\cE(s)\|_\infty\Big\},\\
\|\partial_xy(t)\|_2\le\max\Big\{\|\partial_xy_0\|_2,\sup_{0\le s\le t}\|\partial_x\cE(s)\|_2\Big\}.
\end{gathered}
\end{equation}

\emph{Step 2: first-order energy.} Let
$W_1(t):=\frac{\varepsilon_0}{2}\|\cE_t\|_2^2+\frac{\mu_0}{2}\|\cH_t\|_2^2+\frac{\varepsilon_0\kappa}{2}\int z\cdot M(y)z\,dx$.
By Lemma~\ref{thm:app-lorentz-planar}(c), we have $\cE_t,\cH_t\in C([0,T];H^1)\cap C^1([0,T];L^2)$,
$z\in C^1([0,T];H^1)$ and $z_t\in C([0,T];H^1)$. We also have $M(y)\in C^1([0,T];L^\infty)$, with
$M_t$ given by \eqref{C:eq:Mt}, as $y\in C^1([0,T];H^1)$ and $H^1(\R)\hookrightarrow L^\infty$. As
$(f,g)\mapsto\langle f,g\rangle$ is continuous on $L^2\times L^2$ and
$(f,N,g)\mapsto\int f\cdot Ng\,dx$ on $L^2\times L^\infty\times L^2$, the product rule gives
$W_1\in C^1([0,T])$ and
\[
W_1'=\langle\cE_t,\varepsilon_0\cE_{tt}\rangle+\langle\cH_t,\mu_0\cH_{tt}\rangle
+\varepsilon_0\kappa\int z_t\cdot M(y)z\,dx+\frac{\varepsilon_0\kappa}{2}\int z\cdot M_tz\,dx .
\]
By Lemma~\ref{thm:app-lorentz-planar}(c), we have
$\varepsilon_0\cE_{tt}=J\partial_x\cH_t-\varepsilon_0\kappa(M(y)z_t+M_tz)$ and
$\mu_0\cH_{tt}=-J\partial_x\cE_t$ in $C([0,T];L^2)$. The curl terms cancel, as
$\langle\cE_t,J\partial_x\cH_t\rangle=\langle\cH_t,J\partial_x\cE_t\rangle$ for $\cE_t,\cH_t\in H^1$.
We now repeat the computation of Lemma~\ref{C:lem:secondenergy} under the integral, i.e.\ we insert
$\cE_t=z+\gamma^{-1}z_t$ and use the symmetry of $M(y)$ and \eqref{eq:sign-Mtz} with $z_t$ in place
of $z'$. All integrands belong to $L^1(\R)$, as $z,z_t\in L^2\cap L^\infty$ and $y\in L^\infty$. We
obtain
\[
W_1'=-\varepsilon_0\kappa\int\Big[3(y\cdot z)|z|^2+\frac1\gamma\Big(z_t\cdot M(y)z_t+4(y\cdot z)(z\cdot z_t)+2|z|^2(y\cdot z_t)\Big)\Big]dx .
\]
Note that $|4(y\cdot z)(z\cdot z_t)+2|z|^2(y\cdot z_t)|\le6|y||z|^2|z_t|\le\frac12|y|^2|z_t|^2+18|z|^4$,
and that $z_t\cdot M(y)z_t\ge|y|^2|z_t|^2$ by \eqref{C:eq:M}. Therefore,
\begin{equation}\label{C:eq:E1ineq}
W_1'+\frac{\varepsilon_0\kappa}{2\gamma}\int|y|^2|z_t|^2\,dx\le\varepsilon_0\kappa\int\Big(3|y||z|^3+\frac{18}{\gamma}|z|^4\Big)dx .
\end{equation}
Let $\overline W_1(t):=\max_{[0,t]}W_1$. From $\mu_0\cH_t=-J\partial_x\cE$, we get
$\|\partial_x\cE\|_2=\mu_0\|\cH_t\|_2\le(2\mu_0W_1)^{1/2}$. The inequality
$\|f\|_\infty^2\le\|f\|_2\|f'\|_2$ for $f\in H^1(\R;\R^2)$ follows from
$|f(x)|^2=2\int_{-\infty}^xf\cdot f'=-2\int_x^\infty f\cdot f'$. Combined with \eqref{eq:sign-W1},
this inequality gives $\|\cE(t)\|_\infty\le K_1W_1(t)^{1/4}$ with
$K_1:=(2w_0/\varepsilon_0)^{1/4}(2\mu_0)^{1/4}$. By \eqref{C:eq:yinfty}, we have
$\|y(t)\|_\infty\le Y_\infty+K_1\overline W_1(t)^{1/4}$ with $Y_\infty:=\|y_0\|_\infty$, and hence
$\|z(t)\|_\infty\le\gamma(\|\cE\|_\infty+\|y\|_\infty)\le2\gamma(Y_\infty+K_1\overline W_1^{1/4})$.
In addition, $\||y||z|\|_2\le(2W_1/(\varepsilon_0\kappa))^{1/2}$ by \eqref{C:eq:M}. By using
$\int|y||z|^3\le\|z\|_\infty\||y||z|\|_2\|z\|_2$ and $\int|z|^4\le\|z\|_\infty^2\|z\|_2^2$, we obtain
from \eqref{C:eq:E1ineq}, for a constant $C_*$ depending only on
$\varepsilon_0,\mu_0,\kappa,\gamma,w_0,Y_2,Y_\infty$,
\[
W_1'\le C_*\big(1+\overline W_1^{1/4}\big)\overline W_1^{1/2}+C_*\big(1+\overline W_1^{1/4}\big)^2
\le C_*'\big(1+\overline W_1^{3/4}\big).
\]
As $\overline W_1$ is nondecreasing, we have
$\overline W_1(t)\le W_1(0)+C_*'t+C_*'t\,\overline W_1(t)^{3/4}$.
Young's inequality $C_*'t\,\overline W_1^{3/4}\le\frac34\overline W_1+\frac14(C_*'t)^4$ then gives
$\overline W_1(t)\le4W_1(0)+4C_*'t+(C_*'t)^4$.

\emph{Step 3: $H^1$ bound and globality for $H^2$ data.} We have
$\|\partial_x\cE\|_2\le(2\mu_0\overline W_1)^{1/2}$. The first equation of \eqref{C:eq:S1D} gives
$J\partial_x\cH=\varepsilon_0\cE_t+\varepsilon_0\kappa M(y)z$, so that
$\|\partial_x\cH\|_2\le\varepsilon_0\|\cE_t\|_2+3\varepsilon_0\kappa\|y\|_\infty\,\||y||z|\|_2$ by
\eqref{C:eq:M}. We bound $\|\partial_xy\|_2$ by \eqref{C:eq:yinfty} and the $L^2$ norms by
\eqref{eq:sign-W1}--\eqref{eq:sign-W2}. Combining these bounds with Step~2, we obtain
$\|U(t)\|_{Y_1}\le C(1+t)^3$ and $\|\cE(t)\|_\infty+\|y(t)\|_\infty\le C(1+t)$ on $[0,T_{\max})$,
where $C$ depends on $w_0$, $W_1(0)$, $\|U_0\|_{Y_1}$ and $\|y_0\|_\infty$. These quantities are
bounded by a continuous function of $\|U_0\|_{Y_1}$. To see this, note that $W_1(0)$ is computed from
$\cE_t(0)=\varepsilon_0^{-1}J\partial_x\cH_0-\kappa\gamma M(y_0)(\cE_0-y_0)$,
$\cH_t(0)=-\mu_0^{-1}J\partial_x\cE_0$ and $z(0)=\gamma(\cE_0-y_0)$, and that $H^1(\R)$ is an algebra
embedded in $L^\infty$. By the blowup alternative, we conclude that $T_{\max}=\infty$.

\emph{Step 4: $H^1$ data.} Let $U_0\in Y_1$ and $U_0^n\in H^2$ with $U_0^n\to U_0$ in $Y_1$. The
bounds of Step~3 hold for the solutions $U^n$ uniformly in $n$, as $w_0$ and $W_1(0)$ depend
continuously on the data in $Y_1$. For $T<T_{\max}(U_0)$, we have $U^n\to U$ in $C([0,T];Y_1)$ by
Lemma~\ref{thm:app-lorentz-planar}(b). Hence $\|U(t)\|_{Y_1}\le C(1+t)^3$ and
$\|\cE(t)\|_\infty+\|y(t)\|_\infty\le C(1+t)$ on $[0,T_{\max}(U_0))$, and therefore
$T_{\max}(U_0)=\infty$. This proves (a), as the uniqueness is part of
Lemma~\ref{thm:app-lorentz-planar}(a).

\emph{Step 5: proof of \textup{(b)}.} Let $\cE_h\in C_b((-\infty,0];H^1)$, $\cE_0,\cH_0\in H^1$ and
$y_0:=\gamma\int_{-\infty}^0\mathrm e^{\gamma s}\cE_h(s)\,ds\in H^1$ (a Bochner integral), and let
$U=(\cE,\cH,y)$ be the global solution of (a) with $U(0)=(\cE_0,\cH_0,y_0)$. We extend $\cE$ by
$\cE_h$ to $t<0$. Recall that point evaluation is continuous on $H^1(\R)$. Hence, for each $x$, the
function $\cE(x,\cdot)$ is bounded on $(-\infty,t]$ for every $t$ and continuous on $[0,\infty)$, and
$y(x,\cdot)$ is $C^1$ on $[0,\infty)$, as $y_t=\gamma(\cE-y)\in C([0,\infty);H^1)$. We also have
$y_t=\gamma(\cE-y)$ and $y(x,0)=(k_\gamma*\cE(x,\cdot))(0)$. By Lemma~\ref{C:lem:reduction}(d),(a),
applied for fixed $x$ with $t_0=0$, we obtain $y=k_\gamma*\cE$, and the field $\cD$ of
\eqref{eq:const} equals $\varepsilon_0(\cE+\kappa|y|^2y)$. As $H^1(\R)$ is an algebra, we have
$|y|^2y\in C^1([0,\infty);H^1)$ with derivative $M(y)y_t$. Hence $\cD\in C^1([0,\infty);L^2)$ and
$\partial_t\cD=\varepsilon_0\cE_t+\varepsilon_0\kappa\gamma M(y)(\cE-y)=J\partial_x\cH$ by
\eqref{C:eq:S1D}. Together with the second equation of \eqref{C:eq:S1D}, this shows that
\eqref{eq:max} holds in $L^2$ for $t>0$. The first components and the divergence conditions hold
trivially. Conversely, let $(\cE,\cH)$ be a strong solution on some $[0,T)$ and set
$y:=k_\gamma*\cE$, i.e.\
$y(t)=\mathrm e^{-\gamma t}y_0+\gamma\int_0^t\mathrm e^{-\gamma(t-s)}\cE(s)\,ds$. Then
$y\in C^1([0,T);H^1)$ with $y_t=\gamma(\cE-y)$, and $\cD=\varepsilon_0(\cE+\kappa|y|^2y)$ by
Lemma~\ref{C:lem:reduction}(a). Hence $\partial_t\cD=\varepsilon_0\cE_t+\varepsilon_0\kappa M(y)y_t$, and
\eqref{eq:max} yields \eqref{C:eq:S1D} in $L^2$. Thus $(\cE,\cH,y)$ belongs, on every compact
subinterval of $[0,T)$, to the uniqueness class of Lemma~\ref{thm:app-lorentz-planar}(a) with data
$(\cE_0,\cH_0,y_0)$, and hence it coincides with $U$ on $[0,T)$.
\end{proof}

\begin{remark}[The passive sign in two and three dimensions]\label{C:rem:open}
In the proof of Theorem~\ref{C:thm:1D}, we use the embedding $H^1(\R)\hookrightarrow L^\infty$ in the
sharp form $\|f\|_\infty^2\le\|f\|_2\|f'\|_2$. With this inequality, the right-hand side of
\eqref{C:eq:E1ineq} is sublinear in $W_1$. In $\R^2$ or $\R^3$, the first-order energy controls
$\nabla\times\cE$ and $\nabla\times\cH$, while it does not control
$\nabla\cdot\cE=-\kappa\nabla\cdot(|y|^2y)$. In addition, $H^1\not\hookrightarrow L^\infty$, and the
natural energy estimate for second time derivatives can be closed only with a superlinear right-hand
side. Global existence for $\sigma=+1$ and large data in two or three space dimensions, in particular
in the TM geometry (5) of \cite{DH24} with $k\neq0$, remains open. By Corollary~\ref{C:cor:noball},
any blowup would have to concentrate.
\end{remark}
\section{A Lorentz-type kernel: blowup governed by the static response}\label{sec:lorentz}\label{C:sec:C2}

The kernel \eqref{B:eq-K3} is Kerr-defocusing at every frequency (Proposition~\ref{B:prop-chi3hat}).
The same holds, for every polarization, for every product of completely monotone (Debye-type) factors
with an overall minus sign (Proposition~\ref{C:prop:debye} and Corollary~\ref{C:cor:polar}). In this
section, we study the Lorentz-type kernel $\chi^{(3)}_L=-\kappa\,g\otimes g\otimes g$ with
$g(\tau)=\sin(\Omega\tau)\mathrm e^{-\beta\tau}\mathbf 1_{\tau\ge0}$. This kernel is Kerr-focusing
exactly for $|\omega|>\nu:=(\Omega^2+\beta^2)^{1/2}$ (Lemma~\ref{C:lem:lorentz}), and it has
spatially homogeneous and finite-energy solutions that blow up in finite time
(Theorems~\ref{C:thm:eternal} and~\ref{C:thm:switch}, Proposition~\ref{C:rem:local}). As for
\eqref{B:eq-K3}, this blowup is governed by activity and the static response
(Remark~\ref{C:rem:interp}). The standing assumptions of Section~\ref{subsec:sign-conv} remain in
force, and solutions are understood in the sense of Definition~\ref{C:def:sol}.

\subsection{The effective Kerr coefficient}\label{subsec:lorentz-spm}

For $\chi\in L^1(\R^3)$, we use the three-variable Fourier transform
$\hat\chi(\omega_1,\omega_2,\omega_3)$ of Section~\ref{subsec:intro-model}. Note that, if $\chi$ is
real, then $\hat\chi(-\omega_1,-\omega_2,-\omega_3)=\overline{\hat\chi(\omega_1,\omega_2,\omega_3)}$.

\begin{lemma}[Harmonic content of the cubic term]\label{C:lem:harmonics}
Let $\chi^{(3)}\in L^1(\R^3)$ be real and causal, $\omega\in\R$, $E\in\C^3$, and
$\cE(t)=E\mathrm e^{-\mathrm i\omega t}+\overline E\mathrm e^{\mathrm i\omega t}$. Then
\begin{multline*}
\int_{\R^3}\chi^{(3)}(t-s_1,t-s_2,t-s_3)\big(\cE(s_2)\cdot\cE(s_3)\big)\cE(s_1)\,ds\\
=N_\omega(E)\,\mathrm e^{-\mathrm i\omega t}+\hat\chi^{(3)}(\omega,\omega,\omega)(E\cdot E)E\,\mathrm e^{-3\mathrm i\omega t}+\text{c.c.},
\end{multline*}
where
\[
N_\omega(E):=\big(\hat\chi^{(3)}(\omega,-\omega,\omega)+\hat\chi^{(3)}(\omega,\omega,-\omega)\big)|E|^2E
+\hat\chi^{(3)}(-\omega,\omega,\omega)(E\cdot E)\overline E .
\]
In particular:
\begin{enumerate}[label=\textup{(\alph*)}]
\item if $E=a\,n$ with $a\in\C$ and $n\in S^2$ \textup{(}linear polarization\textup{)},
then $N_\omega(E)=\hat\chi_{\rm SPM}(\omega)|a|^2a\,n$, where
\[
\hat\chi_{\rm SPM}(\omega):=\hat\chi^{(3)}(-\omega,\omega,\omega)+\hat\chi^{(3)}(\omega,-\omega,\omega)+\hat\chi^{(3)}(\omega,\omega,-\omega);
\]
\item if $E\cdot E=0$ \textup{(}circular polarization\textup{)}, then only the first term of
$N_\omega(E)$ remains;
\item if \eqref{eq:const} used the ordering $(\cE(s_1)\cdot\cE(s_2))\cE(s_3)$, with the free vector
in the third slot, the coefficient of $\mathrm e^{-\mathrm i\omega t}$ would be
\begin{multline*}
N^{(3)}_\omega(E):=\big(\hat\chi^{(3)}(-\omega,\omega,\omega)+\hat\chi^{(3)}(\omega,-\omega,\omega)\big)|E|^2E\\
+\hat\chi^{(3)}(\omega,\omega,-\omega)(E\cdot E)\overline E
\end{multline*}
\textup{(}see Remark~\ref{B:rem-3b}\textup{)}; for $E=a\,n$ as in \textup{(a)} it also equals
$\hat\chi_{\rm SPM}(\omega)|a|^2a\,n$.
\end{enumerate}
\end{lemma}

\begin{proof}
We write $\cE(s)=\sum_{a=\pm1}E_a\mathrm e^{-\mathrm ia\omega s}$ with $E_{+1}=E$ and
$E_{-1}=\overline E$. Substituting $s_j=t-\tau_j$, we find that the term with signs $(a_1,a_2,a_3)$ is
$(E_{a_2}\cdot E_{a_3})E_{a_1}\,\hat\chi^{(3)}(a_1\omega,a_2\omega,a_3\omega)\,\mathrm e^{-\mathrm i(a_1+a_2+a_3)\omega t}$.
We first consider the terms with $\sum a_j=1$. The signs $(-1,1,1)$ give
$(E\cdot E)\overline E\,\hat\chi^{(3)}(-\omega,\omega,\omega)$, the signs
$(1,-1,1)$ give $(\overline E\cdot E)E=|E|^2E$ with $\hat\chi^{(3)}(\omega,-\omega,\omega)$, and the
signs $(1,1,-1)$ give $|E|^2E$ with $\hat\chi^{(3)}(\omega,\omega,-\omega)$. The signs $(1,1,1)$ give
the third harmonic, and the terms with $-\sum a_j$ are the complex conjugates, as $\chi^{(3)}$ is
real. The assertions (a) and (b) follow from $(E\cdot E)\overline E=|a|^2a\,n=|E|^2E$ for $E=an$ and
from $E\cdot E=0$, respectively. The assertion (c) follows in the same way, with the free vector in
the third slot.
\end{proof}

\begin{remark}[Polarization of the time-harmonic fields]\label{thm:lorentz-polar}
By (a), for linearly polarized fields, the equation (3b) in \cite{DH24} reads
$D=\varepsilon_0\big(1+\hat\chi^{(1)}(\omega)+\hat\chi_{\rm SPM}(\omega)|a|^2\big)E$. The TM fields
$E=\mu_0(u_1,u_2,0)^\top\mathrm e^{\mathrm ikx_2}$ of (5) in \cite{DH24} are in general elliptically
polarized. For the linear problem, (6)--(7) there give $u_1=ku_3/V$ and
$u_2=\mathrm i\partial_{x_1}u_3/V$ with $V=-\omega\varepsilon_0\mu_0(1+\hat\chi^{(1)}(\omega))$. Hence
$|E\cdot E|<|E|^2$ wherever $ku_3\partial_{x_1}u_3\neq0$ (for real $V$, $u_3$), and both coefficients
in $N_\omega$ are relevant (Corollary~\ref{C:cor:polar}).
\end{remark}

\begin{definition}[Kerr-focusing and Kerr-defocusing kernels]\label{thm:lorentz-focusing}
Let $\chi^{(3)}\in L^1(\R^3)$ be real and causal, and let $\omega\in\R$. The kernel $\chi^{(3)}$ is
\emph{(Kerr-)focusing at $\omega$} if $\operatorname{Re}\hat\chi_{\rm SPM}(\omega)>0$, and
\emph{(Kerr-)defocusing at $\omega$} if $\operatorname{Re}\hat\chi_{\rm SPM}(\omega)<0$.
\end{definition}

If $\operatorname{Re}(1+\hat\chi^{(1)}(\omega))>0$, focusing is the usual condition $n_2>0$ on the
nonlinear refractive index. Note that the definition refers to linear polarization. In general, we
write $N_\omega(E)=\alpha|E|^2E+b(E\cdot E)\overline E$ as in Lemma~\ref{C:lem:harmonics}, so that
$\alpha+b=\hat\chi_{\rm SPM}(\omega)$. As $\overline E\cdot E=|E|^2$ and $|E\cdot E|\le|E|^2$, we have
for $E\neq0$
\begin{equation}\label{eq:lorentz-convex}
\overline E\cdot N_\omega(E)=\alpha|E|^4+b|E\cdot E|^2=|E|^4\big[(1-\lambda)\alpha+\lambda\,\hat\chi_{\rm SPM}(\omega)\big],
\end{equation}
where $\lambda:=|E\cdot E|^2/|E|^4\in[0,1]$, with $\lambda=1$ for linear and $\lambda=0$ for circular
polarization. For kernels symmetric under all
permutations of $(\tau_1,\tau_2,\tau_3)$, such as $\chi^{(3)}_\sigma$ and $\chi^{(3)}_L$ below, the
three numbers in $\hat\chi_{\rm SPM}$ coincide with the common value $\hat\chi^{(3)}(\omega)$ of
\cite[p.~2]{DH24}. In this case, we have $\alpha=2\hat\chi^{(3)}(\omega)$ and
$\operatorname{Re}(\overline E\cdot N_\omega(E))=(2+\lambda)|E|^4\operatorname{Re}\hat\chi^{(3)}(\omega)$,
and focusing means $\operatorname{Re}\hat\chi^{(3)}(\omega)>0$ for every polarization.

\begin{proposition}[Debye-type factors with an overall minus sign never focus]\label{C:prop:debye}
Let $g_j(\tau)=\mathbf 1_{\tau\ge0}\int_{(0,\infty)}\mathrm e^{-s\tau}\,d\rho_j(s)$, $j=1,2,3$, with
positive Borel measures $\rho_j\neq0$ such that $\int s^{-1}d\rho_j(s)<\infty$ \textup{(}so
$g_j\in L^1(\R)$; this includes Debye factors and positive sums of exponentials\textup{)}, and let
$\chi^{(3)}=-\kappa\,g_1\otimes g_2\otimes g_3$ with $\kappa>0$. Then for every $\omega\in\R$ the sum
of any two of $\hat\chi^{(3)}(\omega,\omega,-\omega)$, $\hat\chi^{(3)}(\omega,-\omega,\omega)$ and
$\hat\chi^{(3)}(-\omega,\omega,\omega)$, and hence $\hat\chi_{\rm SPM}(\omega)$, has negative real
part, and so has each of them if $g_1=g_2=g_3$. The same holds for positive mixtures
$\chi^{(3)}=-\kappa\int_\Theta g^\vartheta_1\otimes g^\vartheta_2\otimes g^\vartheta_3\,dm(\vartheta)$
with a positive measure $m\neq0$ on a measurable space $\Theta$, triples
$(g^\vartheta_1,g^\vartheta_2,g^\vartheta_3)$ as above \textup{(}equal for the last assertion\textup{)},
$(\vartheta,\tau)\mapsto g^\vartheta_j(\tau)$ measurable, and
$\int_\Theta\prod_j\|g^\vartheta_j\|_{L^1}\,dm(\vartheta)<\infty$.
\end{proposition}

\begin{proof}
By Fubini's theorem, we have $\hat g_j(\omega)=\int(s-\mathrm i\omega)^{-1}d\rho_j(s)
=\int(s+\mathrm i\omega)(s^2+\omega^2)^{-1}d\rho_j(s)$. It follows that
$\operatorname{Re}\hat g_j>0$ and
$\sgn\operatorname{Im}\hat g_j(\omega)=\sgn\omega$. Note that the real parts in
question are even in $\omega$. We thus let $\omega\ge0$ and write
$\hat g_j(\pm\omega)=r_j\mathrm e^{\pm\mathrm i\theta_j}$ with $r_j>0$ and $\theta_j\in[0,\pi/2)$. Set
$r:=r_1r_2r_3$. Then the coefficients at $(\omega,\omega,-\omega)$,
$(\omega,-\omega,\omega)$ and $(-\omega,\omega,\omega)$ are $-\kappa r\mathrm e^{\mathrm iA}$,
$-\kappa r\mathrm e^{\mathrm iB}$ and $-\kappa r\mathrm e^{\mathrm iC}$, where $A=\theta_1+\theta_2-\theta_3$,
$B=\theta_1-\theta_2+\theta_3$ and $C=-\theta_1+\theta_2+\theta_3$. As all $\theta_j$ and
$|\theta_i-\theta_k|$ lie in $[0,\pi/2)$, we have $\cos A+\cos B=2\cos\theta_1\cos(\theta_2-\theta_3)>0$,
$\cos B+\cos C=2\cos\theta_3\cos(\theta_1-\theta_2)>0$ and $\cos A+\cos C=2\cos\theta_2\cos(\theta_1-\theta_3)>0$.
This proves the assertion on the pair sums. In addition, $\operatorname{Re}\hat\chi_{\rm SPM}(\omega)$
is half their sum, and $A=B=C=\theta_1$ if $g_1=g_2=g_3$. For mixtures, Fubini's theorem gives
$\hat\chi^{(3)}(\omega_1,\omega_2,\omega_3)=-\kappa\int_\Theta\prod_j\hat g^\vartheta_j(\omega_j)\,dm(\vartheta)$,
and each real part in question is the integral of a negative function over $m\neq0$.
\end{proof}

\begin{example}[A single coefficient can be positive]\label{thm:lorentz-example}
Let $g_j=k_{\gamma_j}$ with $(\gamma_1,\gamma_2,\gamma_3)=(0.1,0.1,100)$ and $\kappa=\omega=1$. In the
proof above, we then have $\theta_j=\arctan(\omega/\gamma_j)$ and
$A=2\arctan10-\arctan0.01\approx2.93\in(\pi/2,\pi)$. Consequently,
$\operatorname{Re}\hat\chi^{(3)}(\omega,\omega,-\omega)=-r\cos A\approx9.68\cdot10^{-3}>0$, while
$\operatorname{Re}\hat\chi_{\rm SPM}(\omega)\approx-1.01\cdot10^{-2}$.
\end{example}

\begin{corollary}[Defocusing for every polarization]\label{C:cor:polar}
Under the hypotheses of Proposition~\ref{C:prop:debye}, including mixtures,
$\operatorname{Re}(\overline E\cdot N_\omega(E))<0$ and $\operatorname{Re}(\overline E\cdot N^{(3)}_\omega(E))<0$
for all $\omega\in\R$ and $E\in\C^3\setminus\{0\}$ \textup{(}Lemma~\ref{C:lem:harmonics}\textup{)}: these
kernels are defocusing at every frequency and for every polarization, although a single coefficient can
have positive real part \textup{(}Example~\ref{thm:lorentz-example}\textup{)}.
\end{corollary}

\begin{proof}
By \eqref{eq:lorentz-convex}, $\operatorname{Re}(\overline E\cdot N_\omega(E))$ is $|E|^4$ times a
convex combination of $\operatorname{Re}\alpha$, where
$\alpha=\hat\chi^{(3)}(\omega,-\omega,\omega)+\hat\chi^{(3)}(\omega,\omega,-\omega)$, and of
$\operatorname{Re}\hat\chi_{\rm SPM}(\omega)$. Both numbers are negative by
Proposition~\ref{C:prop:debye}. For $N^{(3)}_\omega$, we replace $\alpha$ by
$\hat\chi^{(3)}(-\omega,\omega,\omega)+\hat\chi^{(3)}(\omega,-\omega,\omega)$
and $b$ by $\hat\chi^{(3)}(\omega,\omega,-\omega)$, and we again have
$\alpha+b=\hat\chi_{\rm SPM}(\omega)$.
\end{proof}

\subsection{The Lorentz-type kernel}\label{subsec:lorentz-kernel}

Fix $\Omega,\beta,\kappa>0$, set $\nu:=(\Omega^2+\beta^2)^{1/2}$, and let
\begin{equation}\label{C:eq:lorentzkernel}
g(\tau):=\sin(\Omega\tau)\mathrm e^{-\beta\tau}\mathbf 1_{\tau\ge0},\qquad
\chi^{(3)}_L(\tau_1,\tau_2,\tau_3):=-\kappa\,g(\tau_1)g(\tau_2)g(\tau_3).
\end{equation}
The kernel $\chi^{(3)}_L$ is real and causal. It is continuous on $\R^3$ (as $g(0)=0$), Lipschitz,
and symmetric under permutations of $(\tau_1,\tau_2,\tau_3)$. We also have
$|\chi^{(3)}_L(\tau)|\le\kappa\mathrm e^{-\beta(\tau_1+\tau_2+\tau_3)}$ on $[0,\infty)^3$, so that
$\|\chi^{(3)}_L\|_{L^1}\le\kappa\beta^{-3}$. In particular, this kernel satisfies the hypotheses of
\cite{DH24} on the cubic kernel. In this section, the filtered field is $y=g*\cE$, and for a
homogeneous field $\cE=e(t)n$ it is $y=(g*e)n$.

\begin{lemma}[Frequency-domain sign]\label{C:lem:lorentz}
For $\omega\in\R$, $\hat g(\omega)=\Omega/(\nu^2-\omega^2-2\mathrm i\beta\omega)$, and the three numbers
in $\hat\chi_{\rm SPM}(\omega)$ coincide with $\hat\chi^{(3)}_L(\omega):=-\kappa|\hat g(\omega)|^2\hat g(\omega)$,
where
\[
\operatorname{Re}\hat\chi^{(3)}_L(\omega)=\frac{\kappa\Omega^3(\omega^2-\nu^2)}{|\nu^2-\omega^2-2\mathrm i\beta\omega|^4},\qquad
\operatorname{Im}\hat\chi^{(3)}_L(\omega)=-\frac{2\kappa\beta\omega\Omega^3}{|\nu^2-\omega^2-2\mathrm i\beta\omega|^4}.
\]
Hence $\chi^{(3)}_L$ is Kerr-focusing at $\omega$ if and only if $|\omega|>\nu$, and Kerr-defocusing
for $|\omega|<\nu$; its static coefficient is $\hat\chi^{(3)}_L(0,0,0)=-\kappa\Omega^3/\nu^6<0$; and
$\operatorname{Im}\hat\chi^{(3)}_L(\omega)<0$ for $\omega>0$.
\end{lemma}

\begin{proof}
By using
$\sin(\Omega\tau)=(\mathrm e^{\mathrm i\Omega\tau}-\mathrm e^{-\mathrm i\Omega\tau})/(2\mathrm i)$ and
$\int_0^\infty\mathrm e^{(-\beta+\mathrm i\omega\pm\mathrm i\Omega)\tau}d\tau=1/(\beta-\mathrm i\omega\mp\mathrm i\Omega)$,
we obtain
\begin{multline*}
\hat g(\omega)=\frac1{2\mathrm i}\Big[\frac1{\beta-\mathrm i(\omega+\Omega)}-\frac1{\beta-\mathrm i(\omega-\Omega)}\Big]\\
=\frac{\Omega}{(\beta-\mathrm i\omega)^2+\Omega^2}=\frac{\Omega}{\nu^2-\omega^2-2\mathrm i\beta\omega}.
\end{multline*}
Furthermore, we have
$\hat\chi^{(3)}_L(\omega_1,\omega_2,\omega_3)=-\kappa\hat g(\omega_1)\hat g(\omega_2)\hat g(\omega_3)$.
As $\hat g(-\omega)=\overline{\hat g(\omega)}$, each permutation of $(\omega,\omega,-\omega)$
gives $-\kappa|\hat g|^2\hat g$. With $\Delta:=\nu^2-\omega^2-2\mathrm i\beta\omega$, we have
$|\hat g|^2=\Omega^2/|\Delta|^2$, $\operatorname{Re}\hat g=\Omega(\nu^2-\omega^2)/|\Delta|^2$ and
$\operatorname{Im}\hat g=2\beta\omega\Omega/|\Delta|^2$, and the stated formulas follow.
\end{proof}

In the $\mathrm e^{-\mathrm i\omega t}$ convention of \cite{DH24}, the inequality
$\operatorname{Im}\hat\chi^{(3)}_L(\omega)<0$ for $\omega>0$ means nonlinear gain. For $|\omega|>\nu$,
the ratio
$|\operatorname{Im}\hat\chi^{(3)}_L/\operatorname{Re}\hat\chi^{(3)}_L|=2\beta|\omega|/(\omega^2-\nu^2)$
tends to $\infty$ as $|\omega|\downarrow\nu$. Therefore, just above $\nu$, the nonlinear response is
dominated by gain, while it is Kerr-dominated for $\omega^2-\nu^2\gg2\beta|\omega|$
(Figure~\ref{fig:lorentz}(a)).

\subsection{Spatially homogeneous solutions: a softening Duffing oscillator}\label{subsec:lorentz-duffing}

For $d\in\R$, we consider the damped Duffing equation
\begin{equation}\label{C:eq:duffing}
y''+2\beta y'+\nu^2y=\Omega\big(d+\kappa y^3\big)\quad\Longleftrightarrow\quad y''+2\beta y'=p(y),
\end{equation}
where $p(\eta):=\Omega\kappa\eta^3-\nu^2\eta+\Omega d$. We also set $y_m:=\nu/\sqrt{3\Omega\kappa}$ and
$d_c:=2\nu^3/(3\Omega\sqrt{3\Omega\kappa})$.

\begin{lemma}[Convolution with $g$]\label{C:lem:conv}
Let $-\infty\le t_0<T\le\infty$, and let $e:(-\infty,T)\to\R$ be measurable, bounded on
$(-\infty,t]$ for each $t<T$, and continuous on $(t_0,T)$. Then $y:=g*e$, i.e.\
$y(t)=\int_{-\infty}^t\sin(\Omega(t-s))\mathrm e^{-\beta(t-s)}e(s)\,ds$, belongs to
$C^1((-\infty,T))\cap C^2((t_0,T))$ and satisfies $y'=g'*e$ on $(-\infty,T)$, where
$g'(\tau):=(\Omega\cos\Omega\tau-\beta\sin\Omega\tau)\mathrm e^{-\beta\tau}\mathbf 1_{\tau>0}$, and
$y''+2\beta y'+\nu^2y=\Omega e$ on $(t_0,T)$. If $t_0>-\infty$ and $e$ is continuous on $[t_0,T)$, then $y\in C^2([t_0,T))$ \textup{(}one-sided
derivatives at $t_0$\textup{)} and the equation holds on $[t_0,T)$; if moreover $e=0$ on
$(-\infty,t_0)$, then $y(t_0)=y'(t_0)=0$. The same holds componentwise for $\R^3$-valued $e$.
\end{lemma}

\begin{proof}
Let $Y(t):=\int_{-\infty}^t\mathrm e^{(-\beta+\mathrm i\Omega)(t-s)}e(s)\,ds=\mathrm e^{(-\beta+\mathrm i\Omega)t}\mathcal I(t)$
with $\mathcal I(t):=\int_{-\infty}^t\mathrm e^{(\beta-\mathrm i\Omega)s}e(s)\,ds$. Note that the
integrands are bounded by $\mathrm e^{\beta s}\sup_{(-\infty,t]}|e|$. The function $\mathcal I$ is
locally absolutely continuous on $(-\infty,T)$, with
$\mathcal I'(t)=\mathrm e^{(\beta-\mathrm i\Omega)t}e(t)$ almost everywhere and at
every continuity point of $e$, in particular on $(t_0,T)$. Hence $Y'=(-\beta+\mathrm i\Omega)Y+e$ in the
same sense. As $g(\tau)=\operatorname{Im}\mathrm e^{(-\beta+\mathrm i\Omega)\tau}$ for $\tau\ge0$ and
$e$ is real, we have $y=\operatorname{Im}Y$, and
$y'=\Omega\operatorname{Re}Y-\beta\operatorname{Im}Y$ almost
everywhere. The right-hand side is continuous and equals $g'*e$, as
$g'(\tau)=\Omega\operatorname{Re}\mathrm e^{(-\beta+\mathrm i\Omega)\tau}-\beta\operatorname{Im}\mathrm e^{(-\beta+\mathrm i\Omega)\tau}$
for $\tau>0$. Therefore, $y\in C^1((-\infty,T))$ and $y'=g'*e$. At every continuity point of $e$, by
using $\Omega\operatorname{Re}Y=y'+\beta y$, we obtain
\[
y''=-\beta y'+\Omega\operatorname{Re}Y'=-\beta y'+\Omega\big(-\beta\operatorname{Re}Y-\Omega\operatorname{Im}Y+e\big)
=-2\beta y'-\nu^2y+\Omega e ,
\]
and hence $y\in C^2((t_0,T))$. If $e$ is continuous on $[t_0,T)$, the same computation holds at $t_0$
with one-sided derivatives. With zero history, we also have $Y(t_0)=0$, so that $y(t_0)=0$ and
$y'(t_0)=\Omega\operatorname{Re}Y(t_0)-\beta\operatorname{Im}Y(t_0)=0$.
\end{proof}

\begin{lemma}[Homogeneous solutions and the Duffing equation]\label{C:lem:homL}
Let $\chi^{(3)}=\chi^{(3)}_L$, $n\in S^2$ and $d\in\R$.
\begin{enumerate}[label=\textup{(\alph*)}]
\item \textup{(}Eternal solutions.\textup{)} Let $y\in C^2((-\infty,T))$ solve \eqref{C:eq:duffing}
and be bounded on $(-\infty,0]$. Then $\cE(x,t):=(d+\kappa y(t)^3)n$, $\cH\equiv0$, is an eternal
classical solution of \eqref{eq:max}--\eqref{eq:const} on $\R^3\times(-\infty,T)$ with
$\cD\equiv\varepsilon_0dn$, and $g*(d+\kappa y^3)=y$.
\item \textup{(}Zero history, switched on at $t=0$.\textup{)} Let $y\in C^2([0,T))$ solve
\eqref{C:eq:duffing} with $y(0)=y'(0)=0$. Put $\cE(x,t):=0$ for $t<0$,
$\cE(x,t):=(d+\kappa y(t)^3)n$ for $0\le t<T$, and $\cH\equiv0$. Then \eqref{eq:const} gives $\cD=0$
for $t<0$ and $\cD=\varepsilon_0dn$ for $t\in[0,T)$, and $(\cE,\cH)$ is a classical solution of
\eqref{eq:max}--\eqref{eq:const} on $(0,T)$ with zero history and initial values
$(\cE,\cH)(0)=(dn,0)$. For $d\neq0$, $\cD$ jumps at $t=0$, so \eqref{eq:max} holds on $(0,T)$ only.
\item Conversely, let $(\cE,\cH)$ be a spatially homogeneous classical solution on $(t_0,T)$ with
$\cE=e(t)n$ for all $t<T$ and $\cH$ constant. Then $\cD\equiv\varepsilon_0dn$ on $[t_0,T)$ for some
$d\in\R$, $e=d+\kappa y^3$ on $[t_0,T)$ with $y:=g*e$, and $y$ solves \eqref{C:eq:duffing} on
$[t_0,T)$. If $t_0=-\infty$ and $e=0$ on $(-\infty,0)$, then $\cE\equiv0$.
\end{enumerate}
\end{lemma}

\begin{proof}
(a) The function $e:=d+\kappa y^3$ is continuous and bounded on $(-\infty,0]$. By
Lemma~\ref{C:lem:conv}, the function $\tilde y:=g*e$ is $C^2$, bounded on $(-\infty,0]$ by
$\|g\|_{L^1}\sup_{(-\infty,0]}|e|$, and solves the same linear equation as $y$. Thus $w:=y-\tilde y$
solves $w''+2\beta w'+\nu^2w=0$, i.e.\ $w=\mathrm e^{-\beta t}(a\cos\Omega t+b\sin\Omega t)$. The
boundedness of this function on $(-\infty,0]$ implies $a=b=0$, as
$|a\cos\Omega t_k+b\sin\Omega t_k|=\sqrt{a^2+b^2}$ along a sequence $t_k\to-\infty$, while
$\mathrm e^{-\beta t_k}\to\infty$. We apply Fubini's theorem as in
Lemma~\ref{C:lem:reduction}(a), where the absolute convergence follows from
$\kappa\big(\int|g(t-s)||e(s)|\,ds\big)^3<\infty$, and find that the cubic term of \eqref{eq:const}
equals $-\varepsilon_0\kappa\,y(t)^3(n\cdot n)n=-\varepsilon_0\kappa y^3n$. Hence
$\cD=\varepsilon_0(e-\kappa y^3)n=\varepsilon_0dn$. It follows that $\partial_t\cD=0=\nabla\times\cH$,
$\mu_0\partial_t\cH=0=-\nabla\times\cE$ (as $\cE$ is independent of $x$), and
$\nabla\cdot\cD=\nabla\cdot\cH=0$. In addition, $\cE$ is $C^2$ in $t$.

(b) By Lemma~\ref{C:lem:conv} with $t_0=0$ and zero history, the function $\tilde y:=g*e$ solves the
same linear initial value problem as $y$, with a forcing which is continuous on $[0,T)$. Therefore,
$\tilde y=y$. The rest of the proof is as in (a), and the initial values are
$\cE(0)=(d+\kappa y(0)^3)n=dn$ and $\cH(0)=0$.

(c) If $\cE=e(t)n$ and $\cH$ is constant, then \eqref{eq:max} gives $\partial_t\cD=0$ on $(t_0,T)$.
Consequently, $\cD$ is constant on $[t_0,T)$, as $\cD\in C^1(\R^3\times[t_0,T))$. The function $e$ is
bounded on $(-\infty,t]$ for $t<T$ by Definition~\ref{C:def:sol}(i), and it is continuous on
$[t_0,T)$. We can thus apply
Lemma~\ref{C:lem:conv} to $y:=g*e$, and as in (a) the cubic term of \eqref{eq:const}
equals $-\varepsilon_0\kappa y^3n$. Hence $\cD=\varepsilon_0(e-\kappa y^3)n=\varepsilon_0dn$ for
a constant $d$, i.e.\ $e=d+\kappa y^3$ on $[t_0,T)$, and \eqref{C:eq:duffing} holds on $[t_0,T)$ by
Lemma~\ref{C:lem:conv}. If $t_0=-\infty$ and $e=0$ on $(-\infty,0)$, then $\cD$ is constant on
$(-\infty,T)$ and vanishes for $t<0$, so $d=0$. Then $y$ solves \eqref{C:eq:duffing} with $d=0$
and $y(0)=y'(0)=0$ (Lemma~\ref{C:lem:conv} with $t_0=0$), and hence $y\equiv0$ and $e\equiv0$.
\end{proof}

\begin{lemma}[The cubic $p$]\label{C:lem:p}\leavevmode
\begin{enumerate}[label=\textup{(\alph*)}]
\item $\min_{[0,\infty)}p=p(y_m)=\Omega(d-d_c)$; hence $p>0$ on $[0,\infty)$ if $d>d_c$.
\item If $d\neq d_c$, the largest real root $y_+$ of $p$ is simple, $p'(y_+)>0$, and $p>0$ on
$(y_+,\infty)$.
\end{enumerate}
\end{lemma}

\begin{proof}
The derivative $p'(\eta)=3\Omega\kappa\eta^2-\nu^2$ vanishes at $\pm y_m$, and we have
$p(y_m)=y_m(\Omega\kappa y_m^2-\nu^2)+\Omega d=-\frac23\nu^2y_m+\Omega d=\Omega(d-d_c)$, as
$\Omega d_c=\frac23\nu^2y_m$. On $[0,\infty)$, the function $p$ decreases on $[0,y_m]$ and increases
afterwards. This proves (a). To prove (b), note that $p>0$ beyond its largest root, as
$p(\eta)\to\infty$. Hence $p'(y_+)\ge0$. If $p'(y_+)=0$, then $y_+$ is a double root, and hence
$y_+=\pm y_m$ and $d=\pm d_c$. As
$\Omega\kappa(\eta\mp y_m)^2(\eta\pm2y_m)=\Omega\kappa\eta^3-\nu^2\eta\pm2\Omega\kappa y_m^3$ and
$2\Omega\kappa y_m^3=\Omega d_c$, we have $p=\Omega\kappa(\eta-y_m)^2(\eta+2y_m)$ for $d=d_c$, which
is excluded, and $p=\Omega\kappa(\eta+y_m)^2(\eta-2y_m)$ for $d=-d_c$. In the latter case, the largest
root $2y_m$ is simple, which is a contradiction.
\end{proof}

\begin{lemma}[Escape]\label{C:lem:escape}
Let $y$ be the maximal solution of $y''+2\beta y'=p(y)$ on $[t_1,T^*)$ with $y(t_1)=a$ and
$y'(t_1)=b\ge0$, and assume that $p(\eta)>0$ for all $\eta\ge a$. Then $y'>0$ on $(t_1,T^*)$ and
$y(t)\to+\infty$ as $t\uparrow T^*$.
\end{lemma}

\begin{proof}
If $b>0$, or if $b=0$ (in which case $y''(t_1)=p(a)>0$), there is $\delta>0$ with $y'>0$ on
$(t_1,t_1+\delta]$. Let $t_2:=\sup\{t\in(t_1,T^*):y'>0\text{ on }(t_1,t)\}$. If $t_2<T^*$, then
$y'(t_2)=0$ and $y(t_2)>a$, so $y''(t_2)=p(y(t_2))>0$. Hence $y'<0$ just before $t_2$, which is a
contradiction. Thus $y'>0$ on $(t_1,T^*)$, and $L:=\lim y(t)\in(a,\infty]$ exists. Suppose that
$L<\infty$. With $P:=\max_{[a,L]}p$, the identity $(\mathrm e^{2\beta t}y')'=\mathrm e^{2\beta t}p(y)$
gives $0<y'\le\max\{b,P/(2\beta)\}$. Consequently, $(y,y')$ is bounded, and $T^*=\infty$. With
$m:=\min_{[a,L]}p>0$, the same identity gives
$y'(t)\ge\frac{m}{2\beta}\big(1-\mathrm e^{-2\beta(t-t_1)}\big)\ge\frac m{4\beta}$ for
$t\ge t_1+\frac{\ln2}{2\beta}$. Therefore, $y\to\infty$, which is a contradiction.
\end{proof}

\begin{lemma}[Finite-time blowup with rate]\label{C:lem:blowup}
Let $y$ be a maximal solution of $y''+2\beta y'=p(y)$ on $[t_1,T^*)$ with $y'>0$ on $(t_1,T^*)$ and
$y(t)\to\infty$ as $t\uparrow T^*$. Then $T^*<\infty$ and
\[
\lim_{t\uparrow T^*}(T^*-t)\,y(t)=\sqrt{\frac{2}{\Omega\kappa}} .
\]
More precisely, there are constants $0<c\le C'$ with $\frac{1}{C'(T^*-t)}\le y(t)\le\frac1{c(T^*-t)}$
near $T^*$.
\end{lemma}

\begin{proof}
Fix $\eta_1>\max\{y(t_1),1\}$ with
$\eta_1\ge\max\{2\sqrt2\,\nu/\sqrt{\Omega\kappa},(8|d|/\kappa)^{1/3}\}$. Then
$\frac18\Omega\kappa\eta^3\ge\nu^2\eta$ and $\frac18\Omega\kappa\eta^3\ge\Omega|d|$ for
$\eta\ge\eta_1$, and hence $p(\eta)\ge\frac34\Omega\kappa\eta^3$ there. As $y$ is a strictly increasing
$C^2$ bijection from $[t(\eta_1),T^*)$ onto $[\eta_1,\infty)$, it has a $C^2$ inverse $t(\eta)$ with
$t'(\eta)=1/y'(t(\eta))$. Set $w(\eta):=y'(t(\eta))>0$ and $\mathcal A(\eta):=\frac12w(\eta)^2$. Then
$\mathcal A'(\eta)=y''(t(\eta))=p(\eta)-2\beta w(\eta)$.

\emph{Lower bound.} By the arithmetic--geometric mean inequality, we have
\[
2\beta w\le\frac{\Omega\kappa}4\eta^3+\frac{4\beta^2}{\Omega\kappa\eta^3}w^2=\frac{\Omega\kappa}4\eta^3+\alpha(\eta)\mathcal A,\qquad
\alpha(\eta):=\frac{8\beta^2}{\Omega\kappa\eta^3}.
\]
Hence $\mathcal A'\ge\frac{\Omega\kappa}{2}\eta^3-\alpha\mathcal A$ on $[\eta_1,\infty)$. With
$\ell(\eta):=\int_{\eta_1}^\eta\alpha=\frac{4\beta^2}{\Omega\kappa}(\eta_1^{-2}-\eta^{-2})\le\ell_\infty:=\frac{4\beta^2}{\Omega\kappa\eta_1^2}$,
we get $(\mathrm e^{\ell}\mathcal A)'\ge\frac{\Omega\kappa}2\eta^3$ and hence
$\mathcal A(\eta)\ge\mathrm e^{-\ell_\infty}\frac{\Omega\kappa}{8}(\eta^4-\eta_1^4)$. Therefore, for
$\eta\ge\eta_2:=2^{1/4}\eta_1$, we obtain $w(\eta)\ge c\,\eta^2$ with
$c:=\mathrm e^{-\ell_\infty/2}(\Omega\kappa/8)^{1/2}$. Since $t(\eta)\to T^*$ as $\eta\to\infty$, for
$t\ge t(\eta_2)$ we have $T^*-t=\int_{y(t)}^\infty d\eta/w(\eta)\le1/(c\,y(t))<\infty$.

\emph{Upper bound.} We have $\mathcal A'\le p(\eta)\le\Omega\kappa\eta^3+\Omega|d|$ for $\eta\ge0$, and
hence $\mathcal A(\eta)\le\mathcal A(\eta_1)+\frac{\Omega\kappa}4\eta^4+\Omega|d|\eta$. This gives
$w\le C'\eta^2$ on $[\eta_1,\infty)$ with $C'^2:=2\mathcal A(\eta_1)+\Omega\kappa/2+2\Omega|d|$, and then
$T^*-t\ge1/(C'y(t))$.

\emph{Limit.} On $[\eta_1,\infty)$, we have
$|\mathcal A'-\Omega\kappa\eta^3|\le\nu^2\eta+\Omega|d|+2\beta C'\eta^2\le K\eta^2$ for a constant $K$.
Hence $|\mathcal A-\frac{\Omega\kappa}{4}\eta^4|\le K'\eta^3$. This gives
$w=\sqrt{\Omega\kappa/2}\,\eta^2(1+O(\eta^{-1}))$ and
$\int_\eta^\infty d\xi/w(\xi)=\sqrt{2/(\Omega\kappa)}\,\eta^{-1}(1+O(\eta^{-1}))$. Evaluating at
$\eta=y(t)$, we obtain the limit.
\end{proof}

\subsection{Explicit blowup solutions}\label{subsec:lorentz-explicit}

\begin{theorem}[Eternal blowup solutions leaving an unstable equilibrium]\label{C:thm:eternal}
Let $\chi^{(1)}\equiv0$, $\chi^{(3)}=\chi^{(3)}_L$ as in \eqref{C:eq:lorentzkernel}, $n\in S^2$ and
$d\in\R\setminus\{d_c\}$, and let $y_+$ be the largest real root of $p$.
\begin{enumerate}[label=\textup{(\alph*)}]
\item The constant field $\cE_+:=(d+\kappa y_+^3)n=\Omega^{-1}\nu^2y_+n$, $\cH\equiv0$, is a
spatially homogeneous equilibrium of \eqref{eq:max}--\eqref{eq:const}, with $\cD\equiv\varepsilon_0dn$.
\item There are $T^*<\infty$ and an eternal, spatially homogeneous classical solution
$\cE(x,t)=(d+\kappa y(t)^3)n$, $\cH\equiv0$, $\cD\equiv\varepsilon_0dn$ of
\eqref{eq:max}--\eqref{eq:const} on $\R^3\times(-\infty,T^*)$, where $y$ solves
\eqref{C:eq:duffing}, such that $\cE(t)\to\cE_+$, $y(t)\to y_+$ and $y'(t)\to0$ as $t\to-\infty$;
$y'>0$ on $(-\infty,T^*)$, so that $t\mapsto d+\kappa y(t)^3$ is increasing; and
$(T^*-t)y(t)\to\sqrt{2/(\Omega\kappa)}$, so that, uniformly in $x$,
\[
|\cE(x,t)|=|d+\kappa y(t)^3|\sim\kappa\Big(\frac{2}{\Omega\kappa}\Big)^{3/2}(T^*-t)^{-3}\qquad(t\uparrow T^*).
\]
\end{enumerate}
For $d=0$ one has $\cD\equiv0$ and $y_+=\nu/\sqrt{\Omega\kappa}$: the solution is a self-sustained
homogeneous field leaving the unstable equilibrium $\cE_+=\nu^3(\Omega\sqrt{\Omega\kappa})^{-1}n$.
Time translates give a one-parameter family of such solutions.
\end{theorem}

\begin{proof}
We write \eqref{C:eq:duffing} as $Y'=f(Y)$, $Y=(y,v)$, with $f(y,v)=(v,-2\beta v+p(y))$. The
equilibrium $(y_+,0)$ has the eigenvalues $\lambda_\pm=-\beta\pm\sqrt{\beta^2+p'(y_+)}$, and
$\lambda_-<0<\lambda_+$, as $p'(y_+)>0$ (Lemma~\ref{C:lem:p}(b)). Therefore, this equilibrium is a
hyperbolic saddle. By the stable manifold theorem (see, e.g., \cite[Sect.~2.7]{Perko2001}), its local
unstable manifold $W^u$ is a $C^1$ curve through $(y_+,0)$, tangent to $(1,\lambda_+)$ and invariant
under the backward flow, and backward orbits on $W^u$ converge to $(y_+,0)$. As the tangent is not
vertical, $W^u$ is locally a graph $v=h(y)$ with $h\in C^1$, $h(y_+)=0$ and
$h'(y_+)=\lambda_+>0$. Hence $h>0$ on
$(y_+,y_++\delta]$ for some $\delta>0$. Let $a\in(y_+,y_++\delta]$, $b:=h(a)>0$, and let $y$ be the
solution with $(y(0),y'(0))=(a,b)$. Then $y$ exists on $(-\infty,0]$, $y(t)\to y_+$ and $y'(t)\to0$ as
$t\to-\infty$, and $y$ solves $y'=h(y)$ for $t\le0$. As $y_+$ is an equilibrium of this equation
and $h>0$ on $(y_+,a]$, the solution $y$ stays in $(y_+,a]$, and $y'=h(y)>0$ on $(-\infty,0]$. Since
$p>0$ on $[a,\infty)$ (Lemma~\ref{C:lem:p}(b)), Lemma~\ref{C:lem:escape} gives $y'>0$ on $(0,T^*)$ and
$y\to\infty$, and Lemma~\ref{C:lem:blowup} gives $T^*<\infty$ and the rate. By
Lemma~\ref{C:lem:homL}(a), the function $y$ gives the stated eternal solution. Statement (a) follows
from Lemma~\ref{C:lem:homL}(a) applied to $y\equiv y_+$, as
$p(y_+)=0\Leftrightarrow\Omega(d+\kappa y_+^3)=\nu^2y_+$. For $d=0$, we have
$p(\eta)=\eta(\Omega\kappa\eta^2-\nu^2)$, and hence $y_+=\nu/\sqrt{\Omega\kappa}$.
\end{proof}

\begin{theorem}[Zero history, field switched on at $t=0$]\label{C:thm:switch}
Let $\chi^{(1)}\equiv0$, $\chi^{(3)}=\chi^{(3)}_L$, $n\in S^2$ and
$d>d_c=2\nu^3/(3\Omega\sqrt{3\Omega\kappa})$. Let $y$ be the maximal solution of \eqref{C:eq:duffing}
with $y(0)=y'(0)=0$. Then $y'>0$ on $(0,T^*)$, $T^*<\infty$, and $(T^*-t)y(t)\to\sqrt{2/(\Omega\kappa)}$.
The fields $\cE=0$ for $t<0$, $\cE=(d+\kappa y^3)n$ for $t\in[0,T^*)$, and $\cH\equiv0$ form a classical
solution of \eqref{eq:max}--\eqref{eq:const} on $(0,T^*)$ with zero history and
$\cD(t)=\varepsilon_0dn$ for $0\le t<T^*$. It blows up at $T^*$, with
$|\cE(x,t)|\sim\kappa(2/(\Omega\kappa))^{3/2}(T^*-t)^{-3}$ uniformly in $x$.
\end{theorem}

\begin{proof}
By Lemma~\ref{C:lem:p}(a), we have $p>0$ on $[0,\infty)$. Lemma~\ref{C:lem:escape} with $a=b=0$ gives
$y'>0$ and $y\to\infty$, Lemma~\ref{C:lem:blowup} gives $T^*<\infty$ and the rate, and
Lemma~\ref{C:lem:homL}(b) gives the solution of \eqref{eq:max}--\eqref{eq:const}.
\end{proof}

\begin{figure}[tbp]
\centering
\includegraphics{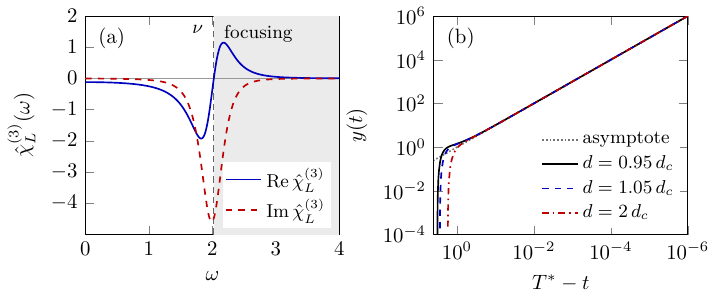}
\caption{The Lorentz-type kernel \eqref{C:eq:lorentzkernel} with $(\Omega,\beta,\kappa)=(2,0.3,1)$.
(a)~Real and imaginary parts of $\hat\chi^{(3)}_L(\omega)=-\kappa|\hat g(\omega)|^2\hat g(\omega)$
(Lemma~\ref{C:lem:lorentz}). The kernel is Kerr-focusing,
i.e.\ $\operatorname{Re}\hat\chi^{(3)}_L(\omega)>0$, exactly for
$|\omega|>\nu=(\Omega^2+\beta^2)^{1/2}\approx2.022$ (shaded), and
$\operatorname{Im}\hat\chi^{(3)}_L(\omega)<0$ (nonlinear gain) for $\omega>0$.
(b)~Solutions $y$ of \eqref{C:eq:duffing} with $y(0)=y'(0)=0$ for $d/d_c=0.95$, $1.05$ and $2$, where
$d_c\approx1.1256$, against $T^*-t$ (time increases to the right). The blowup times are
$T^*\approx3.2365$, $2.7941$ and $1.7363$, respectively. By Lemma~\ref{C:lem:blowup}, all three
solutions approach $(2/(\Omega\kappa))^{1/2}(T^*-t)^{-1}$ (dotted). The computed solution with
$d=0.95\,d_c$ blows up although the hypothesis $d>d_c$ of Theorem~\ref{C:thm:switch} does not hold.}
\label{fig:lorentz}
\end{figure}

Figure~\ref{fig:lorentz} shows the frequency response of $\chi^{(3)}_L$ and the blowup of
zero-history solutions.

\subsection{Finite-energy blowup}\label{subsec:lorentz-local}

We set $v:=y_t$ and $y:=g*\cE$ (componentwise). Note that
$\partial_t\cD=\varepsilon_0\partial_t\cE-\varepsilon_0\kappa M(y)y_t$ for
$\cD=\varepsilon_0(\cE-\kappa|y|^2y)$. Therefore, the system \eqref{eq:max}--\eqref{eq:const} with
$\chi^{(3)}=\chi^{(3)}_L$ leads to the semilinear system
\begin{equation}\label{C:eq:SL}\tag{$S_L$}
\begin{gathered}
\varepsilon_0\partial_t\cE=\nabla\times\cH+\varepsilon_0\kappa M(y)v,\qquad
\mu_0\partial_t\cH=-\nabla\times\cE,\\
\partial_ty=v,\qquad \partial_tv=-2\beta v-\nu^2y+\Omega\cE .
\end{gathered}
\end{equation}
Its principal part is the vacuum Maxwell operator with speed $c_0$, the memory variables $(y,v)$
have speed $0$, and the nonlinearity is a polynomial of order zero without memory. In the next lemma,
we state the equivalence and the local theory precisely. Its proof is given in
Appendix~\ref{app:lorentz}, where we adapt the proofs of Theorems~\ref{B:thm-lwp}
and~\ref{B:thm-fsp}.

\begin{lemma}[The augmented Lorentz system: local theory, finite speed, constraint]\label{C:lem:SL}
Let $\chi^{(1)}\equiv0$, $\chi^{(3)}=\chi^{(3)}_L$, $s\ge3$, $t_1\in\R$, and
$X^r:=(H^r(\R^3;\R^3))^4$ for $r\in\R$, with elements $U=(\cE,\cH,y,v)$. Put
$\cD:=\varepsilon_0(\cE-\kappa|y|^2y)$.
\begin{enumerate}[label=\textup{(\alph*)}]
\item For every $U_1\in X^s$ there are $T_{\max}\in(t_1,\infty]$ and a unique solution $U$ of
\eqref{C:eq:SL} in $X^{s-1}$ with $U(t_1)=U_1$ in the class
$U\in C([t_1,T_{\max});X^s)\cap C^1([t_1,T_{\max});X^{s-1})$. Every solution in this class on some
$[t_1,T)$ with the same data satisfies $T\le T_{\max}$ and coincides with $U$. Moreover
$U\in C^1(\R^3\times[t_1,T_{\max}))$, and if $T_{\max}<\infty$, then
$\limsup_{t\uparrow T_{\max}}\|\cE(t)\|_{L^\infty}=\infty$.
\item \textup{(}Finite speed of propagation.\textup{)} Let $U,\tilde U\in C^1(\R^3\times[t_1,T);\R^{12})$
satisfy \eqref{C:eq:SL} pointwise, with $U(\cdot,t_1)=\tilde U(\cdot,t_1)$ on $B(x_0,R)$. Then
$U=\tilde U$ on $\{(x,t):\ t_1\le t<T,\ |x-x_0|<R-c_0(t-t_1)\}$. No integrability in $x$ is
required.
\item \textup{(}Constraint; equivalence with \eqref{eq:max}--\eqref{eq:const}.\textup{)} Let $U$
be as in \textup{(a)}, $U_1=(\cE_1,\cH_1,y_1,v_1)$, and suppose that
$\nabla\cdot(\cE_1-\kappa|y_1|^2y_1)=0=\nabla\cdot\cH_1$. Then $\nabla\cdot\cD(t)=0=\nabla\cdot\cH(t)$
for all $t\in[t_1,T_{\max})$. If moreover $\cE_h:\R^3\times(-\infty,t_1)\to\R^3$ is bounded and Borel
measurable with $(g*\cE_h)(\cdot,t_1)=y_1$ and $(g'*\cE_h)(\cdot,t_1)=v_1$ \textup{(}$g'$ as in
Lemma~\ref{C:lem:conv}\textup{)}, then $(\cE,\cH)$, with $\cE:=\cE_h$ for $t<t_1$, is a classical
solution of \eqref{eq:max}--\eqref{eq:const} on $(t_1,T_{\max})$ in the sense of
Definition~\ref{C:def:sol}, with history $\cE_h$ and initial values $(\cE_1,\cH_1)$. On
$[t_1,T_{\max})$ one has $y=g*\cE$ and $v=g'*\cE$, and $\cD$ is the field given by \eqref{eq:const}.
\end{enumerate}
\end{lemma}

\begin{proposition}[Finite-energy blowup for the Lorentz-type kernel]\label{C:rem:local}
Let $\chi^{(1)}\equiv0$, $\chi^{(3)}=\chi^{(3)}_L$, $s\ge3$ and $n\in S^2$. Let $y_{\rm hom}$, with
$e_{\rm hom}:=d+\kappa y_{\rm hom}^3$, homogeneous field $\cE_{\rm hom}:=e_{\rm hom}n$ and blowup time
$T^*$, and an initial time $t_1<T^*$ be given by one of the following two cases:
\begin{enumerate}[label=\textup{(\alph*)}]
\item \textup{(}the eternal solution, localized from a time $t_1$\textup{)} $y_{\rm hom}$ as in
Theorem~\ref{C:thm:eternal} \textup{(}$d\neq d_c$\textup{)}, and any $t_1<T^*$;
\item \textup{(}the switched-on solution\textup{)} $y_{\rm hom}$ as in Theorem~\ref{C:thm:switch}
\textup{(}$d>d_c$\textup{)}, and $t_1:=0$.
\end{enumerate}
Let $R>c_0(T^*-t_1)$, and let $\psi\in C_c^\infty(\R^3)$ satisfy $\psi=1$ on $B(0,R)$ and
$\supp\psi\subset B(0,R_\psi)$. Let the history be $\cE_h(x,s):=\psi(x)e_{\rm hom}(s)n$ for $s<t_1$ in
case \textup{(a)}, and $\cE_h:=0$ in case \textup{(b)}. Take the data
\begin{gather*}
y_1:=\psi\,y_{\rm hom}(t_1)n,\qquad v_1:=\psi\,y_{\rm hom}'(t_1)n,\\
\cE_1:=d\,\nabla\times\big(\tfrac12\psi(x)\,n\times x\big)+\kappa|y_1|^2y_1,\qquad \cH_1:=0,
\end{gather*}
and let $U=(\cE,\cH,y,v)$ be the maximal solution of \eqref{C:eq:SL} given by
Lemma~\ref{C:lem:SL}(a), with $U(t_1)=(\cE_1,\cH_1,y_1,v_1)$. Then:
\begin{enumerate}[label=\textup{(\roman*)}]
\item $(\cE,\cH)$, with $\cE:=\cE_h$ for $t<t_1$, is a classical solution of
\eqref{eq:max}--\eqref{eq:const} on $(t_1,T_{\max})$. For each $t\in[t_1,T_{\max})$ the fields
$\cE(t),\cH(t),\cD(t)$ lie in $H^s$, so they have finite energy, they vanish outside
$B(0,R_\psi+c_0(t-t_1))$, and $\nabla\cdot\cD(t)=\nabla\cdot\cH(t)=0$;
\item $U=\big(\cE_{\rm hom},0,y_{\rm hom}n,y_{\rm hom}'n\big)$ on
$\{(x,t):\ t_1\le t<T_{\max},\ |x|<R-c_0(t-t_1)\}$;
\item $T_{\max}\le T^*$ and $\limsup_{t\uparrow T_{\max}}\|\cE(t)\|_{L^\infty}=\infty$.
\end{enumerate}
\end{proposition}

\begin{proof}
\emph{Data.} As $\nabla\times(n\times x)=n(\nabla\cdot x)-(n\cdot\nabla)x=2n$, the field
$d\,\nabla\times(\frac12\psi\,n\times x)$ is smooth, compactly supported, divergence free, and equal
to $dn$ on $B(0,R)$. Hence $U_1:=(\cE_1,\cH_1,y_1,v_1)\in X^s$, and $U_1$ vanishes outside
$B(0,R_\psi)$. In addition, $\cE_1-\kappa|y_1|^2y_1$ and $\cH_1$ are divergence free, and
$U_1=\big(e_{\rm hom}(t_1)n,0,y_{\rm hom}(t_1)n,y_{\rm hom}'(t_1)n\big)$ on $B(0,R)$.

\emph{History.} In case (b), we have $y_{\rm hom}(0)=y_{\rm hom}'(0)=0$, and hence $y_1=v_1=0$. These
are the values at $t=0$ of $g*0$ and $g'*0$. In case (a), $\cE_h$ is bounded, as $y_{\rm hom}$ is
bounded on $(-\infty,t_1]$. We also have $g*e_{\rm hom}=y_{\rm hom}$ and
$g'*e_{\rm hom}=y_{\rm hom}'$ by Lemmas~\ref{C:lem:homL}(a) and~\ref{C:lem:conv}. We evaluate these
identities at $t_1$, where the convolutions depend only on
$e_{\rm hom}|_{(-\infty,t_1)}$, and obtain $(g*\cE_h)(\cdot,t_1)=y_1$ and
$(g'*\cE_h)(\cdot,t_1)=v_1$.

\emph{(i).} The first assertion and the divergence conditions follow from Lemma~\ref{C:lem:SL}(c),
and the energy is finite, as $H^s\subset L^2$. To prove the assertion on the support, let
$|x|>R_\psi+c_0(t-t_1)$ and $r:=|x|-R_\psi$. Then $U_1=0$ on $B(x,r)$, and
Lemma~\ref{C:lem:SL}(b), applied to $U$ and the zero solution, gives $U(x,t)=0$. Hence we also have
$\cD(x,t)=0$.

\emph{(ii).} The function $U_{\rm hom}:=\big(e_{\rm hom}n,0,y_{\rm hom}n,y_{\rm hom}'n\big)$ is a
classical solution of \eqref{C:eq:SL} on $\R^3\times[t_1,T^*)$. In fact, by $M(\eta n)n=3\eta^2n$, the
first equation reads $e_{\rm hom}'=3\kappa y_{\rm hom}^2y_{\rm hom}'$, the second equation is $0=0$,
the third equation is trivial, and the fourth equation is \eqref{C:eq:duffing}. As
$U_{\rm hom}(t_1)=U_1$ on $B(0,R)$, Lemma~\ref{C:lem:SL}(b) gives
$U=U_{\rm hom}$ on the cone for $t<\min\{T_{\max},T^*\}$.

\emph{(iii).} Suppose that $T_{\max}>T^*$. Then $[t_1,T^*]$ is a compact subset of $[t_1,T_{\max})$,
and hence $\|\cE(t)\|_\infty\le C\|\cE(t)\|_{H^s}$ is bounded for $t\in[t_1,T^*]$. However, for
$t_1\le t<T^*$ the point $(0,t)$ lies in the cone, as $R-c_0(t-t_1)>R-c_0(T^*-t_1)>0$. By (ii), we
then have $|\cE(0,t)|=|e_{\rm hom}(t)|\to\infty$ as $t\uparrow T^*$, which is a contradiction. Thus
$T_{\max}\le T^*<\infty$, (ii) holds as stated, and Lemma~\ref{C:lem:SL}(a) gives
$\limsup_{t\uparrow T_{\max}}\|\cE(t)\|_\infty=\infty$.
\end{proof}

\begin{remark}[Scope of Proposition~\ref{C:rem:local}]\label{thm:lorentz-scope}
As in Remark~\ref{B:rem-main}, we do not show that $T_{\max}=T^*$. A priori, the solution could blow
up earlier outside the cone. If $T_{\max}=T^*$, then by (ii) we have
$|\cE|=|e_{\rm hom}(t)|\to\infty$ uniformly on $B(0,R-c_0(T^*-t_1))$, at the rate of
Theorems~\ref{C:thm:eternal} and~\ref{C:thm:switch}. In case (a), the localized solution solves the
initial--history problem from the time $t_1$, but it is not an eternal solution. In fact, the history
$\psi e_{\rm hom}n$ does not satisfy \eqref{eq:max} for $s<t_1$, as
$\nabla\times\cE_h=e_{\rm hom}(s)\,\nabla\psi\times n\neq0$ wherever $e_{\rm hom}(s)\neq0$ and
$\nabla\psi$ is not parallel to $n$, and no magnetic history is prescribed.
\end{remark}

\subsection{Interpretation and robustness}\label{subsec:lorentz-interp}

\begin{remark}[Static response, activity, robustness]\label{C:rem:interp}\leavevmode
\begin{enumerate}[label=\textup{(\roman*)},leftmargin=*]
\item \emph{The static response.} The time-harmonic analysis of \cite{DH24} uses
$\hat\chi^{(3)}$ only at the frequency triples of (3b), which are formed from $\pm\omega$. The
homogeneous blowup is a non-oscillatory, low-frequency phenomenon, and it is governed by the static
coefficient $\hat\chi^{(3)}_L(0,0,0)=-\kappa\Omega^3/\nu^6<0$, which is softening. The kernel with the
opposite overall sign, $+\kappa\,g\otimes g\otimes g$, is focusing below resonance and defocusing
above. For this kernel, the
homogeneous equation is the hardening Duffing equation $y''+2\beta y'+\nu^2y=\Omega(d-\kappa y^3)$.
Its Lyapunov function $\frac12y'^2+\frac12\nu^2y^2-\Omega dy+\frac14\Omega\kappa y^4$ has the
derivative $-2\beta y'^2$, and hence all solutions of this equation are global and bounded forward in
time. Therefore, the sign of $\operatorname{Re}\hat\chi_{\rm SPM}$ at the operating frequency neither
implies nor excludes homogeneous blowup. The example shows that the Kerr coefficient at the operating
frequency is irrelevant to this mechanism, which is governed by activity
\textup{(}item (ii)\textup{)} and by the static coefficient. It does not show that
quasi-monochromatic data with a carrier frequency
$|\omega|>\nu$, at which $\chi^{(3)}_L$ is Kerr-focusing, blow up. In addition, just above $\nu$ the
response of $\chi^{(3)}_L$ is dominated by gain (Section~\ref{subsec:lorentz-kernel}).
\item \emph{Activity.} The kernel $\chi^{(3)}_L$ is not passive. For $y\in C_c^\infty(\R;\R^3)$, we set
$\cE:=(y''+2\beta y'+\nu^2y)/\Omega$, so that $g*\cE=y$ by the uniqueness argument in the proof of
Lemma~\ref{C:lem:homL}(a), and $\cD=\varepsilon_0(\cE-\kappa|y|^2y)$. Using
$y\cdot M(y)y'=\frac34(|y|^4)'$ and $y''\cdot M(y)y'=\frac12(y'\cdot M(y)y')'-3(y\cdot y')|y'|^2$ (by
\eqref{eq:sign-Mtz}), we find
\[
\int_{\R}\cE\cdot\cD'\,dt=-\frac{\varepsilon_0\kappa}{\Omega}\int_{\R}\big(2\beta\,y'\cdot M(y)y'-3(y\cdot y')|y'|^2\big)\,dt .
\]
For $y(t)=\phi(t/L)n$ with $\phi\in C_c^\infty(\R)\setminus\{0\}$, this equals
$-\frac{\varepsilon_0\kappa}{\Omega}\big(\frac{6\beta}{L}\int\phi^2\phi'^2-\frac3{L^2}\int\phi\phi'^3\big)$,
which is negative for large $L$. In both blowup mechanisms of this paper, the cubic response is
active. Whether a passive kernel without a Dirac part can produce finite-time blowup remains open.
\item \emph{Robustness.} The blowup conditions are open in the data. In
Lemmas~\ref{C:lem:escape} and~\ref{C:lem:blowup}, we can take any $(a,b)$ with $b\ge0$ and $p>0$ on
$[a,\infty)$. The condition $d>d_c$ in Theorem~\ref{C:thm:switch} is sufficient, and the computations
in Appendix~\ref{app:numerics} indicate that, owing to the inertia of the oscillator, it is not
necessary. An instantaneous linear susceptibility $\chi^{(1)}=\chi_\infty\delta_0$ with
$1+\chi_\infty>0$, as for the homogeneous dielectrics of \cite[p.~3]{DH24}, only rescales constants.
As in Remark~\ref{B:rem-K1}(i), the law then has the form \eqref{eq:const} with $\varepsilon_0$ and
$\kappa$ replaced by $\varepsilon_0(1+\chi_\infty)$ and $\kappa/(1+\chi_\infty)$, and $c_0$ becomes
$c_0(1+\chi_\infty)^{-1/2}$. Consequently, the results of this section hold with these constants. For
$\cD=\varepsilon_0dn$, the homogeneous equation and $\cE=(d+\kappa y^3)n$ hold with
$(d,\kappa)/(1+\chi_\infty)$ in place of $(d,\kappa)$. We do not treat retarded linear kernels such as
the Drude and Lorentz laws here.
\end{enumerate}
\end{remark}

\begin{remark}[The anharmonic-oscillator model]\label{rem:lorentz-oscillator}
In the classical model of a centrosymmetric medium \cite[\S1.4.3]{Boyd2008}, the polarization is
$\cP=-Nq\,x$. Here the displacement $x$ of the bound charges (density $N$, charge $-q$, mass $m$)
satisfies $x''+2\beta x'+\omega_0^2x-b|x|^2x=-\frac qm\cE$ with $\beta,\omega_0>0$ and $b>0$, i.e.\ with
a softening restoring force. For
spatially homogeneous fields, \eqref{eq:max} implies that $\cD=\varepsilon_0\cE+\cP$ is constant, say
$\cD=D_0n$ with $n\in S^2$, so that $\cE=(D_0n+Nq\,x)/\varepsilon_0$. Then $x=-u\,n$ with $u$ real
solves the oscillator equation if and only if
\[
u''+2\beta u'+(\omega_0^2+\omega_p^2)\,u=\frac{q}{m\varepsilon_0}D_0+b\,u^3,\qquad
\omega_p^2:=\frac{Nq^2}{m\varepsilon_0}.
\]
This damped softening Duffing equation with constant forcing has the form \eqref{C:eq:duffing}, with
$\nu^2=\omega_0^2+\omega_p^2$ and with $b$ and $qD_0/(m\varepsilon_0)$ in place of $\Omega\kappa$ and
$\Omega d$. In Lemmas~\ref{C:lem:p}--\ref{C:lem:blowup}, we use only this form. Hence the solution with
$u(0)=u'(0)=0$ blows up in finite time if $qD_0/(m\varepsilon_0)>2\nu^3/(3\sqrt{3b})$, i.e.\ if the
forcing exceeds the largest restoring force of the softening spring. The static third-order
susceptibility of this model is positive \cite[(1.4.52)]{Boyd2008}. Therefore, this blowup is caused
by the softening spring and not by the sign of the static cubic coefficient. The model itself is not a
cubic Volterra law of the form \eqref{eq:const}, and such a law arises from it only as the
third-order truncation of its response \cite[\S1.4.3]{Boyd2008}. Its potential
$\frac12m\omega_0^2|x|^2-\frac14mb|x|^4$ is unbounded below, and the model is excluded by the
hypotheses of \cite{JolyMetivierRauch1996}. We do not treat this model here. We expect that the
localization of Section~\ref{subsec:lorentz-local} also applies to it.
\end{remark}
\section{Discussion and open problems}\label{sec:disc}

\subsection{Relation to the time-harmonic theory}\label{subsec:disc-harmonic}
The surface plasmon polaritons of \cite{DH24} are TM fields
$(\cE,\cH,\cD)=(E,H,D)\mathrm e^{-\mathrm i\omega t}+\text{c.c.}$, where $E$ and $H$ are of the form (5)
in \cite{DH24}. These fields solve the time-harmonic problem (3a)--(3b) in \cite{DH24}, i.e.\
\eqref{eq:max}--\eqref{eq:const} with the third harmonics neglected. Our results concern the full
time-dependent problem with $x$-independent kernels. We show that global solvability fails for some
smooth, compactly supported data if $\chi^{(3)}$ is the active kernel \eqref{B:eq-K3} and $\chi^{(1)}$
satisfies \textup{(K1)}, in particular for the Drude kernel corresponding to (8) in \cite{DH24}
(see Theorem~\ref{B:thm-main}). The same holds if $\chi^{(1)}\equiv0$ and $\chi^{(3)}=\chi^{(3)}_L$
(see Proposition~\ref{C:rem:local}). Both cubic kernels are real, causal and integrable functions, and
their transforms satisfy the simplifying assumption of \cite{DH24} exactly (see
Proposition~\ref{B:prop-chi3hat} and Lemma~\ref{C:lem:lorentz}). For these kernels, the ordering of the
frequency arguments in (3b) of \cite{DH24} plays no role (see Remark~\ref{B:rem-3b}). The time-harmonic
hypotheses do not require passivity, while passivity excludes the mechanism (see
Section~\ref{sec:sign} and Remark~\ref{rem:general-passivity}). The singular
solutions arise from large, quasi-static data, and they do
not contradict the existence of time-harmonic surface plasmon polaritons, breathers
\cite{OhremReichel2025,OhremReichel2026,Ohrem2026} or polychromatic waves \cite{DohnalHanischHe2025}.
Whether the surface plasmon polaritons of \cite{DH24} persist or are stable under the time-dependent
dynamics is a separate question, which we do not address in this paper.

\subsection{Instantaneous versus retarded laws}\label{subsec:disc-kerr}
For the instantaneous Kerr law $\cD=\varepsilon_0(\varepsilon_r+\chi_3|\cE|^2)\cE$, the nonlinearity
appears in the principal part, i.e.\
$\partial_t\cD=\varepsilon_0(\varepsilon_rI+\chi_3M(\cE))\partial_t\cE$. The
system is quasilinear with field-dependent characteristic speeds, and smooth plane waves form shocks at
the explicit time $T^*$ of Theorem~\ref{A:thmA}, while $\cE$, $\cH$ and $\cD$ stay bounded
(see Appendix~\ref{sec:kerr}). For the genuinely retarded kernels of this paper, the augmented
systems \eqref{B:eq-A}, \eqref{C:eq:Ssigma} and \eqref{C:eq:SL} are semilinear with the fixed
characteristic speeds $c_0$ and $0$ (see Sections~\ref{subsec:cauchy-aug}, \ref{subsec:lorentz-local}
and~\ref{subsec:mechanisms}). The $H^s$-solutions of \eqref{B:eq-A} and \eqref{C:eq:SL} can break
down only by amplitude blowup (see Theorem~\ref{B:thm-lwp}(b) and Lemma~\ref{C:lem:SL}(a)), and the
singular solutions of this paper are amplitude blowups of the constitutive response. The two phenomena
are related by a singular limit. As $\gamma\to\infty$, \eqref{B:eq-K3} tends formally to the
instantaneous defocusing law $\cD=\varepsilon_0(1-\kappa|\cE|^2)\cE$. This law loses hyperbolicity
when $|\cE|^2$ reaches $1/(3\kappa)$, and its plane waves of smaller amplitude form shocks. For finite
$\gamma$, hyperbolicity cannot be lost, and $H^s$-solutions can break down only by amplitude blowup
(see Remark~\ref{B:rem-interp}). Such a blowup occurs for the large data of Theorem~\ref{B:thm-main},
and it is also observed numerically for small planar pulses (see
Appendix~\ref{subsec:numerics-planar}). Retardation can also prevent
shocks, as for the Kerr--Debye law in one dimension (see Section~\ref{subsec:mechanisms}). Therefore,
shock formation under the instantaneous law gives little information on genuinely retarded kernels.

\subsection{Other kernel classes}\label{subsec:mechanisms}\label{C:sec:C3}
The factorized kernels $\chi^{(3)}_\sigma$ and $\chi^{(3)}_L$ lead to the semilinear systems
\eqref{C:eq:Ssigma} and \eqref{C:eq:SL}, as the time derivative of the cubic polarization is a
causal operator of order zero in $\cE$. More precisely, this derivative is
$\sigma\varepsilon_0\kappa\gamma M(y)(\cE-y)$ with $y=k_\gamma*\cE$ for $\chi^{(3)}_\sigma$, and it is
$-\varepsilon_0\kappa M(y)\partial_ty$ with $y=g*\cE$ and $\partial_ty=g'*\cE$ for $\chi^{(3)}_L$. We
now consider real, causal and integrable kernels such that the derivative along the diagonal,
$(\partial_{\tau_1}+\partial_{\tau_2}+\partial_{\tau_3})\chi^{(3)}$, is a finite measure.
For such kernels, we expect that the time derivative of the cubic polarization is also a causal
operator of order zero, so that the local theory of Section~\ref{sec:cauchy} with its $L^\infty$ blowup
criterion can be extended. We do not study this extension here.

\emph{Kernels with a Dirac factor.} Such kernels do not satisfy the hypothesis of \cite{DH24} that the
kernels are functions. A Dirac factor in the slot $\tau_1$ of the free vector, as in the retarded Kerr
laws, leads to quasilinear systems (see Section~\ref{subsec:disc-kerr}). The Kerr--Debye law
$\chi^{(3)}(\tau)=\frac{\chi_3}{T_R}\,\delta(\tau_1)\delta(\tau_2-\tau_3)\mathrm e^{-\tau_2/T_R}\mathbf 1_{\tau_2\ge0}$,
$T_R>0$, gives $\cD=\varepsilon_0(1+\chi_{\rm KD})\cE$ with $T_R\partial_t\chi_{\rm KD}+\chi_{\rm KD}=\chi_3|\cE|^2$.
The corresponding system is quasilinear, but totally linearly degenerate, and the computation of
Proposition~\ref{C:prop:energy} gives
\[
\frac{d}{dt}\int\Big[\frac{\varepsilon_0}2(1+\chi_{\rm KD})|\cE|^2+\frac{\varepsilon_0}{4\chi_3}\chi_{\rm KD}^2+\frac{\mu_0}2|\cH|^2\Big]dx
=-\frac{\varepsilon_0T_R}{2\chi_3}\int(\partial_t\chi_{\rm KD})^2\,dx .
\]
For $\chi_3>0$, the law is passive. In one space dimension, this structure yields global smooth
solutions for all $H^2$ data with nonnegative initial $\chi_{\rm KD}$ \cite{CarbouHanouzetNatalini2009},
without shock formation \cite{CarbouHanouzet2006CRAS}, and Theorem~\ref{C:thm:1D} is the analogous
statement for $\chi^{(3)}_{+1}$. For $\chi_3<0$ (defocusing), the stored-energy term and the
dissipation term both change sign. To show this, we consider a field $\cE\in C^1([0,t];\R^3)$ at a
point, with zero history. By using an integration by parts together with
$T_R\chi_{\rm KD}'+\chi_{\rm KD}=\chi_3|\cE|^2$ and
$\chi_{\rm KD}(0)=0$, we obtain that the work done on the Kerr--Debye polarization
$\cP_{\rm KD}:=\varepsilon_0\chi_{\rm KD}\cE$ is
\[
\int_0^t\cE\cdot\cP_{\rm KD}'\,ds=\frac{\varepsilon_0}2\chi_{\rm KD}(t)|\cE(t)|^2
+\frac{\varepsilon_0}{2\chi_3}\Big(T_R\int_0^t(\chi_{\rm KD}')^2\,ds+\frac12\chi_{\rm KD}(t)^2\Big).
\]
For $\chi_3<0$, we have $\chi_{\rm KD}\le0$, so that both terms are nonpositive, and
$\chi_{\rm KD}(t)<0$ unless $\cE\equiv0$ on $[0,t]$. Hence the defocusing Kerr--Debye law is active, in
accordance with the dichotomy of Section~\ref{sec:sign}. This law also has the static curve
$\cD/\varepsilon_0=v-|\chi_3|v^3$ of \eqref{B:eq-K3} and the same spatially homogeneous runaway. For
$\cH\equiv0$ and
$\cD\equiv\varepsilon_0d\,a$ with $|a|=1$ and zero history, the function $w:=1+\chi_{\rm KD}$ satisfies
$\cE=d\,a/w$ and $T_Rw'=1-w-|\chi_3|d^2/w^2$, $w(0)=1$. For $w>0$, the right-hand side is at most
$1-\frac32(2|\chi_3|d^2)^{1/3}$, which is negative if $|\chi_3|d^2>\frac4{27}$. In this case, $w$
decreases to $0$ in finite time and $|\cE|\to\infty$. This is the same threshold as in
Theorem~\ref{B:thm-sharp} with $\kappa=|\chi_3|$ (see also \cite{HaynesTurner2007} for an ordinary
differential equation derived from the Maxwell--Debye equations). The localization of this runaway
would require a quasilinear local theory with finite speed of propagation, which we do not study here.
The instantaneous Kerr law is the limit $T_R\to0$ (respectively $\gamma\to\infty$ for
$\chi^{(3)}_\sigma$), and shocks appear again in this limit.

\subsection{Open problems}\label{subsec:disc-open}
\begin{enumerate}[label=(\arabic*),leftmargin=*]
\item \emph{Passive kernels in two and three dimensions.} For $\chi^{(3)}_{+1}$, global existence for
large data in two or three space dimensions is open (see Remark~\ref{C:rem:open}). By
Corollary~\ref{C:cor:noball}, a singularity would have to concentrate. The first cases to study are the
two-dimensional transverse electric geometry, for which the passive Kerr--Debye law has global smooth
solutions of an initial--boundary value problem \cite{CarbouHanouzet2009JHDE}, and the TM geometry (5)
of \cite{DH24} with $k\neq0$. More generally, it is open whether a passive kernel without a Dirac part
can produce finite-time blowup.
\item \emph{Blowup time, location and stability.} It is open whether the localized solution of
Theorem~\ref{B:thm-main} breaks down at $T_{\rm hom}$, at the center, with the profile
$\kappa^{-1/2}(2\gamma(T_{\max}-t))^{-3/2}$. This question concerns the stability of ODE-type blowup
under inhomogeneous perturbations, which is studied for wave equations in
\cite{MerleZaag2003,MerleZaag2005,MerleZaag2007,DonningerSchoerkhuber2012,DonningerSchoerkhuber2014,Speck2020}.
For the system of this paper, one has to take into account the memory field, the divergence constraint
and the two characteristic speeds $c_0$ and $0$. The planar computations of
Appendix~\ref{app:numerics} indicate
$T_{\max}=T_{\rm hom}$ for planar analogues of the data of Theorem~\ref{B:thm-main}. The same questions
arise for the Lorentz-type kernel (see Remark~\ref{thm:lorentz-scope}) and for $T_{\max}=T^*$ in
Theorem~\ref{A:thmA}(d) (see Remark~\ref{A:rem-scope}).
\item \emph{Thresholds and small data.} Theorem~\ref{B:thm-homblow} gives a sufficient condition for
homogeneous blowup with Drude memory. Numerically, the thresholds of \eqref{B:eq-V} for Drude kernels
lie between $1.6$ and $30$ times $e_{\rm crit}(0)$. They are below the sufficient condition by factors
between $2.5$ and $6.4$, and above them the sign of the blowup can alternate (see
Appendix~\ref{app:numerics}). Sharp thresholds, which may be obtained by using the theory of nonlinear
Volterra equations \cite{RobertsLasseigneOlmstead1993,Roberts1998,Brunner2017}, are open, and so is
global existence for small data. In planar geometry, the computations indicate that small pulses also
blow up. Gaussian pulses split into counter-propagating halves, which are amplified by the active
medium and blow up at times roughly proportional to the inverse squared amplitude, as the gain
accumulates along characteristics. Carrier pulses with amplitude below $e_{\rm crit}(0)$ also blow up
(see Appendices~\ref{subsec:numerics-planar} and~\ref{subsec:numerics-pulses}). \emph{Conjecture: for
$\chi^{(3)}=\chi^{(3)}_{-1}$ and $\chi^{(1)}\equiv0$, every planar, transversely polarized solution with
zero history and nonzero data $(\cE_0,\cH_0)\in H^1(\R;\R^2)^2$ blows up in finite time, whereas in
three space dimensions the dispersive decay of the free Maxwell field may make the cubic gain
integrable in time, so that small data lead to global solutions, as for instantaneous Kerr-type laws
\cite{Racke2015}.} Note that finite energy is needed here, as spatially homogeneous data with
$0<|e_0|\le e_{\rm crit}(0)$ give global solutions (see Theorem~\ref{B:thm-sharp}).
\item \emph{Interfaces and layered media.} The surface plasmon polaritons of \cite{DH24} are located
at interfaces, where the kernels depend on $x$, for example at the interface between a Drude metal and
a dielectric. In our local theory and in the localization, we assume that the kernels are independent
of $x$. The extension to piecewise homogeneous media and the construction of singular solutions which
concentrate at an interface are open. We refer to
\cite{DohnalIonescuTiraWaurick2024}, \cite{SchnaubeltSpitz2022} and \cite{BrownDohnalPlumWood2025} for
retarded nonlinear polarizations, instantaneous laws and the linear spectral problem at interfaces,
respectively.
\item \emph{The anharmonic oscillator.} For the Maxwell--Lorentz model with the textbook softening
oscillator \cite[\S1.4.3]{Boyd2008}, spatially homogeneous fields blow up for a large constant electric
displacement (see Remark~\ref{rem:lorentz-oscillator}). This model is not a cubic Volterra law, and it
does not satisfy the hypotheses of \cite{JolyMetivierRauch1996}. We expect that the localization of
Section~\ref{subsec:lorentz-local} also applies to this model and yields finite-energy blowup. We do
not treat this model here.
\end{enumerate}

\appendix
\section{Proofs of auxiliary lemmas}\label{app:cauchy}

This appendix contains the proofs of Lemmas~\ref{B:lem-examples}, \ref{B:lem-leibniz},
\ref{B:lem-group}, \ref{B:lem-duhamel} and~\ref{B:lem-moser} and of Remark~\ref{B:rem-K1}(ii).

\begin{proof}[Proof of Lemma~\ref{B:lem-examples} and Remark~\ref{B:rem-K1}(ii)]
All three kernels are $C^\infty$ on $[0,\infty)$. Hence \textup{(K1)} holds, and the stated values of
$\chi_1(0)$ and $\chi_1'$ are immediate. As \textup{(K1)} is a linear condition, finite sums are
admissible.

(a) Let $\operatorname{Im}\omega>\max\{0,-\gamma_D\}$. Then
$\int_0^\infty\mathrm{e}^{\mathrm{i}\omega\tau}\,d\tau=\mathrm{i}/\omega$. As
$\operatorname{Re}(\gamma_D-\mathrm{i}\omega)=\gamma_D+\operatorname{Im}\omega>0$, we also have
$\int_0^\infty\mathrm{e}^{-(\gamma_D-\mathrm{i}\omega)\tau}\,d\tau=1/(\gamma_D-\mathrm{i}\omega)$.
Hence, for $\gamma_D\ne0$, we obtain
\[
\hat\chi_1(\omega)=\frac{\omega_p^2}{\gamma_D}\Big(\frac{\mathrm{i}}{\omega}-\frac{1}{\gamma_D-\mathrm{i}\omega}\Big)
=\frac{\omega_p^2}{\gamma_D}\cdot\frac{\mathrm{i}\gamma_D}{\omega(\gamma_D-\mathrm{i}\omega)}
=-\frac{\omega_p^2}{\omega^2+\mathrm{i}\gamma_D\omega}.
\]
For $\gamma_D=0$, the identity $\int_0^\infty\tau\mathrm{e}^{-p\tau}\,d\tau=p^{-2}$ with
$p=-\mathrm{i}\omega$, $\operatorname{Re}p=\operatorname{Im}\omega>0$, gives
$\hat\chi_1(\omega)=-\omega_p^2/\omega^2$.

For Remark~\ref{B:rem-K1}(ii), we first let $\gamma_D\ge0$. The poles of \eqref{eq:prelim-drude} are
$0$ and $-\mathrm{i}\gamma_D$. Hence the right-hand side of \eqref{eq:prelim-drude} is continuous on
$\{\operatorname{Im}\omega\ge0\}\setminus\{0\}$, which gives the boundary values. In addition, we have
$\chi_1\notin L^1(\R)$, as $\chi_1(\tau)\to\omega_p^2/\gamma_D$ for $\gamma_D>0$ and
$\chi_1(\tau)=\omega_p^2\tau$ for $\gamma_D=0$. For $\gamma_D>0$, we have
$\chi_1=\frac{\omega_p^2}{\gamma_D}\big(\mathbf 1_{[0,\infty)}-\mathbf 1_{[0,\infty)}\mathrm{e}^{-\gamma_D\cdot}\big)$.
The second function has the smooth transform $1/(\gamma_D-\mathrm{i}\omega)$, and the transform of
$\mathbf 1_{[0,\infty)}$ in $\mathcal S'(\R)$ is
$\lim_{\eta\downarrow0}\mathrm{i}/(\omega+\mathrm{i}\eta)=\pi\delta_0+\mathrm{i}\,\mathrm{p.v.}(1/\omega)$
by the Sokhotski--Plemelj formula. As
$\frac{\omega_p^2}{\gamma_D}\big(\frac{\mathrm{i}}{\omega}-\frac{1}{\gamma_D-\mathrm{i}\omega}\big)$
equals \eqref{eq:prelim-drude} for $\omega\ne0$, this gives the transform in $\mathcal S'(\R)$. For
$\gamma_D<0$, we have
$|\chi_1(\tau)|=\frac{\omega_p^2}{|\gamma_D|}(\mathrm{e}^{|\gamma_D|\tau}-1)$. Hence
$\int_0^\infty|\chi_1(\tau)|\mathrm{e}^{-(\operatorname{Im}\omega)\tau}\,d\tau<\infty$ if and only if
$\operatorname{Im}\omega>|\gamma_D|$, and
$\omega^2+\mathrm{i}\gamma_D\omega=\omega(\omega-\mathrm{i}|\gamma_D|)$ vanishes at
$\mathrm{i}|\gamma_D|$.

(b) We have $\int_0^\infty\frac{\Delta\chi}{\tau_D}\mathrm{e}^{-(1/\tau_D-\mathrm{i}\omega)\tau}\,d\tau
=\frac{\Delta\chi/\tau_D}{1/\tau_D-\mathrm{i}\omega}=\frac{\Delta\chi}{1-\mathrm{i}\omega\tau_D}$ for
$\operatorname{Im}\omega>-1/\tau_D$.

(c) By using
$\sin(\Omega_L\tau)=(\mathrm{e}^{\mathrm{i}\Omega_L\tau}-\mathrm{e}^{-\mathrm{i}\Omega_L\tau})/(2\mathrm{i})$
and $\operatorname{Re}(\gamma_L/2-\mathrm{i}\omega\mp\mathrm{i}\Omega_L)=\gamma_L/2+\operatorname{Im}\omega>0$,
we obtain
\[
\int_0^\infty\mathrm{e}^{-\gamma_L\tau/2}\sin(\Omega_L\tau)\mathrm{e}^{\mathrm{i}\omega\tau}\,d\tau
=\frac{1}{2\mathrm{i}}\Big(\frac{1}{\gamma_L/2-\mathrm{i}(\omega+\Omega_L)}
-\frac{1}{\gamma_L/2-\mathrm{i}(\omega-\Omega_L)}\Big),
\]
which equals $\Omega_L/\big((\gamma_L/2-\mathrm{i}\omega)^2+\Omega_L^2\big)
=\Omega_L/(\omega_0^2-\omega^2-\mathrm{i}\gamma_L\omega)$.
\end{proof}

\begin{proof}[Proof of Lemma~\ref{B:lem-leibniz}]
The map $r\mapsto h(r)f(t-r)$ is strongly measurable with integrable norm. Hence
$(h\star f)(t)=\int_0^th(r)f(t-r)\,dr$ is a Bochner integral, and the norm bound follows. For
$0\le t_1<t_2\le T$, we have
\[
(h\star f)(t_2)-(h\star f)(t_1)=\int_{t_1}^{t_2}h(r)f(t_2-r)\,dr+\int_0^{t_1}h(r)\big[f(t_2-r)-f(t_1-r)\big]\,dr .
\]
The norm of the right-hand side is at most
$\|h\|_{L^1(t_1,t_2)}\max\|f\|+\|h\|_{L^1(0,T)}\,\varpi_f(t_2-t_1)$, where $\varpi_f$ is the modulus of
uniform continuity of $f$. This bound tends to $0$ as $t_2-t_1\to0$. We now insert
$\chi_1(\tau)=\chi_1(0)+\int_0^\tau\chi_1'(r)\,dr$ and get
\[
(\chi_1\star f)(t)=\chi_1(0)\int_0^tf(\sigma)\,d\sigma+\int_0^t\Big(\int_0^{t-s}\chi_1'(r)\,dr\Big)f(s)\,ds .
\]
In the double integral, we substitute $r=\sigma-s$, $\sigma\in[s,t]$, and apply Fubini's theorem on
the triangle $\{0\le s\le\sigma\le t\}$. The integrand $(\sigma,s)\mapsto\chi_1'(\sigma-s)f(s)$ is
Bochner integrable, as the integral of its norm is at most $\|\chi_1'\|_{L^1(0,t)}\int_0^t\|f\|$. This
gives
$\int_0^t\int_0^\sigma\chi_1'(\sigma-s)f(s)\,ds\,d\sigma=\int_0^t(\chi_1'\star f)(\sigma)\,d\sigma$, and
hence $(\chi_1\star f)(t)=\int_0^t\big[\chi_1(0)f(\sigma)+(\chi_1'\star f)(\sigma)\big]\,d\sigma$. The
integrand is continuous by the first part, and the fundamental theorem of calculus gives the claim.
\end{proof}

\begin{proof}[Proof of Lemma~\ref{B:lem-group}]
(a) Let $\langle V,W\rangle_w:=\varepsilon_0V_1\cdot\overline{W_1}+\mu_0V_2\cdot\overline{W_2}
+\varepsilon_0V_3\cdot\overline{W_3}$. As $(\xi\times a)\cdot b=-a\cdot(\xi\times b)$ for $a,b\in\C^3$
and real $\xi$, both $\langle\mathfrak m(\xi)V,W\rangle_w$ and $-\langle V,\mathfrak m(\xi)W\rangle_w$
are equal to $\mathrm{i}(\xi\times V_2)\cdot\overline{W_1}-\mathrm{i}(\xi\times V_1)\cdot\overline{W_2}$.
Hence $\mathfrak m(\xi)$ is skew-Hermitian with respect to $\langle\cdot,\cdot\rangle_w$, and
$\mathrm{e}^{t\mathfrak m(\xi)}$ is unitary with respect to $|\cdot|_w$. This gives
$\|G(t)U\|_r=\|U\|_r$, and the group law follows from that of matrix exponentials. The entries of
$\mathfrak m(\xi)$ are linear in $\mathrm{i}\xi$, so that
$\mathfrak m(-\xi)=\overline{\mathfrak m(\xi)}$. Hence $\mathcal FU(-\xi)=\overline{\mathcal FU(\xi)}$
implies the same identity for $\mathcal F(G(t)U)$, i.e.\ $G(t)$ preserves real-valued fields.

(b) We have $\|G(t)U-G(t_0)U\|_r^2=(2\pi)^{-3}\int\langle\xi\rangle^{2r}
\big|(\mathrm{e}^{(t-t_0)\mathfrak m}-I)\mathrm{e}^{t_0\mathfrak m}\mathcal FU\big|_w^2\,d\xi\to0$ by dominated
convergence, as the integrand is at most $4\langle\xi\rangle^{2r}|\mathcal FU|_w^2$.

(c) We have $|\mathfrak m(\xi)V|_w^2=\varepsilon_0^{-1}|\xi\times V_2|^2+\mu_0^{-1}|\xi\times V_1|^2
\le c_0^2|\xi|^2\big(\mu_0|V_2|^2+\varepsilon_0|V_1|^2\big)\le c_0^2|\xi|^2|V|_w^2$, where we use
$\varepsilon_0^{-1}=c_0^2\mu_0$ and $\mu_0^{-1}=c_0^2\varepsilon_0$. Furthermore, the vector
$h^{-1}(\mathrm{e}^{h\mathfrak m}-I)V-\mathfrak mV=h^{-1}\int_0^h(\mathrm{e}^{\sigma\mathfrak m}-I)\mathfrak mV\,d\sigma$
has $|\cdot|_w$-norm at most $2c_0|\xi||V|_w$ and tends to $0$ pointwise as $h\to0$. As
$\langle\xi\rangle^{2(r-1)}|\xi|^2\le\langle\xi\rangle^{2r}$, dominated convergence gives
$(G(h)U-U)/h\to\mathfrak MU$ in $X^{r-1}$. Together with the group law, (a) and (b) applied to
$\mathfrak MU\in X^{r-1}$, and the commutation of Fourier multipliers, this proves (c).
\end{proof}

\begin{proof}[Proof of Lemma~\ref{B:lem-duhamel}]
This is the standard theory of the inhomogeneous Cauchy problem \cite[Ch.~4, \S4.2]{Pazy1983}, and we
give the short argument. By Lemma~\ref{B:lem-group}(a),(b), the map $\tau\mapsto G(-\tau)Q(\tau)$ is
continuous into $X^r$. Hence $w(t):=\int_0^tG(-\tau)Q(\tau)\,d\tau\in C^1([0,T];X^r)$, and
$v(t):=G(t)w(t)=\int_0^tG(t-\tau)Q(\tau)\,d\tau$ is continuous in $X^r$. For $h\ne0$, we have
\[
\frac{v(t+h)-v(t)}{h}=G(t+h)\frac{w(t+h)-w(t)}{h}+\frac{G(t+h)-G(t)}{h}\,w(t),
\]
and as $h\to0$ the right-hand side tends to $Q(t)+\mathfrak Mv(t)$ in $X^{r-1}$. Here we use isometry
and strong continuity for the first term and Lemma~\ref{B:lem-group}(c) for the second term. The
limit is continuous in $X^{r-1}$, and Lemma~\ref{B:lem-group}(c) applies to $G(\cdot)U_0$. For
uniqueness, let $Z:=V-U$, so that $Z'=\mathfrak MZ$ and $Z(0)=0$, and set
$p(\tau):=G(-\tau)Z(\tau)$. As above, we obtain
$p'(\tau)=G(-\tau)\big(Z'(\tau)-\mathfrak MZ(\tau)\big)=0$ in $X^{r-1}$, where we use
$Z(\tau)\in X^r$ for the second term. Hence $p\equiv p(0)=0$ and $Z\equiv0$.
\end{proof}

\begin{proof}[Proof of Lemma~\ref{B:lem-moser}]
The estimate (P2) is the Kato--Ponce inequality \cite{KatoPonce1988}. For integer $s$, it is the
classical Moser estimate obtained from the Gagliardo--Nirenberg inequalities (see, for example,
\cite{KlainermanMajda1981}, \cite{TaylorPDE3}). The estimate (P1) follows from (P2) and
$H^s\hookrightarrow L^\infty$. We obtain the trilinear bound by applying (P2) twice componentwise and
using $\|gh\|_\infty\le\|g\|_\infty\|h\|_\infty$. For \eqref{B:eq-FLip}, we write
$F(\cE,y)=\kappa\gamma\big[\mathsf B(y,y,\cE-y)+2\mathsf B(y,\cE-y,y)\big]$, use the telescoping
identity
$\mathsf B(a,b,c)-\mathsf B(\tilde a,\tilde b,\tilde c)=\mathsf B(a-\tilde a,b,c)+\mathsf B(\tilde a,b-\tilde b,c)
+\mathsf B(\tilde a,\tilde b,c-\tilde c)$, and apply (P1). For \eqref{B:eq-Ftame}, we bound every
$L^\infty$ factor ($y$ or $\cE-y$) by $\|\cE\|_\infty+\|y\|_\infty$, and every $H^s$ factor by
$\|\cE\|_{H^s}+\|y\|_{H^s}$.
\end{proof}
\section{Local theory for the planar and the Lorentz systems}\label{app:lorentz}

This appendix contains the local theory for the planar system \eqref{C:eq:S1D}, which we use in the
proof of Theorem~\ref{C:thm:1D}, and for the augmented Lorentz system \eqref{C:eq:SL}
(Lemma~\ref{C:lem:SL}).

\subsection{The planar system}\label{subsec:app-lorentz-planar}

\begin{lemma}[Local theory for the planar system]\label{thm:app-lorentz-planar}
Let $X:=L^2(\R;\R^2)^3$ with the inner product
$\langle U,\tilde U\rangle_X:=\varepsilon_0\langle\cE,\tilde\cE\rangle+\mu_0\langle\cH,\tilde\cH\rangle+\langle y,\tilde y\rangle$
for $U=(\cE,\cH,y)$, and let $Y_k:=H^k(\R;\R^2)^3$ with
$\|U\|_{Y_k}^2:=\sum_{j\le k}\|\partial_x^jU\|_X^2$. Write \eqref{C:eq:S1D} as $U_t=AU+F(U)$ with
\begin{gather*}
AU:=\big(\varepsilon_0^{-1}J\partial_x\cH,\,-\mu_0^{-1}J\partial_x\cE,\,0\big),\\
F(U):=\big(-\kappa\gamma M(y)(\cE-y),\,0,\,\gamma(\cE-y)\big).
\end{gather*}
\begin{enumerate}[label=\textup{(\alph*)}]
\item For every $U_0\in Y_1$ there are $T_{\max}=T_{\max}(U_0)\in(0,\infty]$ and
$U\in C([0,T_{\max});Y_1)\cap C^1([0,T_{\max});X)$ with $U(0)=U_0$ and $U_t=AU+F(U)$ in $X$ on
$[0,T_{\max})$. For every $T<T_{\max}$, $U|_{[0,T]}$ is the only function in
$C([0,T];Y_1)\cap C^1([0,T];X)$ with these properties on $[0,T]$. If $T_{\max}<\infty$, then
$\|U(t)\|_{Y_1}\to\infty$ as $t\uparrow T_{\max}$.
\item Let $T<T_{\max}(U_0)$. There is $r>0$ such that $T_{\max}(V_0)>T$ for every $V_0\in Y_1$ with
$\|V_0-U_0\|_{Y_1}<r$, and the corresponding solutions satisfy $\max_{[0,T]}\|V-U\|_{Y_1}\to0$ as
$V_0\to U_0$ in $Y_1$.
\item If $U_0\in H^2(\R;\R^2)^3$, then $U\in C^1([0,T_{\max});Y_1)$. With $z:=y_t$ one has
$\cE_t,\cH_t\in C([0,T_{\max});H^1)\cap C^1([0,T_{\max});L^2)$, $y,z\in C^1([0,T_{\max});H^1)$,
$z_t=\gamma(\cE_t-z)\in C([0,T_{\max});H^1)$, and, in $C([0,T_{\max});L^2)$,
\[
\varepsilon_0\cE_{tt}=J\partial_x\cH_t-\varepsilon_0\kappa\big(M(y)z_t+M_tz\big),\qquad
\mu_0\cH_{tt}=-J\partial_x\cE_t ,
\]
where $M_t=\frac{d}{dt}M(y)$ is given by \eqref{C:eq:Mt}.
\end{enumerate}
\end{lemma}

\begin{proof}
\emph{Functional setting.} In Fourier variables, $A$ is multiplication by $\mathrm i\xi\mathcal A$,
where the block matrix $\mathcal A$ has the entries $\varepsilon_0^{-1}J$ in position $(1,2)$ and
$-\mu_0^{-1}J$ in position $(2,1)$. With the weight
$\mathcal W:=\operatorname{diag}(\varepsilon_0I,\mu_0I,I)$ of $\langle\cdot,\cdot\rangle_X$, the matrix
$\mathcal W\,\mathrm i\xi\mathcal A$ has the blocks $\mathrm i\xi J$ in position $(1,2)$ and
$-\mathrm i\xi J$ in position $(2,1)$ and vanishes elsewhere. As $J^\top=-J$, we have
$(\mathrm i\xi J)^*=\mathrm i\xi J$, so that $\mathcal W\,\mathrm i\xi\mathcal A$ is skew-Hermitian for
every $\xi$. Hence $A$ with its maximal domain $H^1\times H^1\times L^2$ is skew-adjoint on $X$ and
generates a unitary $C_0$-group $S(t)$ by Stone's theorem \cite[Sect.~1.10]{Pazy1983}. As $A$ commutes
with $\partial_x$, $S(t)$ restricts to a $C_0$-group of isometries on each $Y_k$, with generator $A$ on
the domain $H^{k+1}\times H^{k+1}\times H^k$. Recall that $H^1(\R)$ is a Banach algebra. Hence
$F:Y_1\to Y_1$ is a cubic polynomial map, and it is therefore $C^\infty$ and Lipschitz on bounded sets.
In addition, $A:Y_1\to X$ is bounded.

(a) By the theory of locally Lipschitz perturbations of generators \cite[Thm.~6.1.4]{Pazy1983},
there is a unique mild solution $U\in C([0,T_{\max});Y_1)$,
$U(t)=S(t)U_0+\int_0^tS(t-s)F(U(s))\,ds$, with $T_{\max}=\infty$ or $\|U(t)\|_{Y_1}\to\infty$ as
$t\uparrow T_{\max}$. Let $A_X$ denote $A$ with its domain $D(A_X)=H^1\times H^1\times L^2\supset Y_1$
in $X$, and fix $T<T_{\max}$. The forcing $f:=F(U)\in C([0,T];X)$ takes values in $D(A_X)$, and
$A_Xf\in C([0,T];X)$, as $F(U)\in C([0,T];Y_1)$ and $A:Y_1\to X$ is bounded. We also have
$U_0\in D(A_X)$. By \cite[Cor.~4.2.6]{Pazy1983}, the mild solution is a classical solution in $X$, i.e.\
$U$ is continuously differentiable in $X$ on $(0,T)$ with $U_t=AU+F(U)$. As
$AU+F(U)\in C([0,T];X)$, the derivative extends continuously to $[0,T]$. Hence
$U\in C^1([0,T_{\max});X)$. Conversely, let $V\in C([0,T];Y_1)\cap C^1([0,T];X)$ satisfy
$V_t=AV+F(V)$ in $X$ and $V(0)=U_0$. For $0\le s\le t$, we have $V(s)\in D(A_X)$. Hence
$s\mapsto S(t-s)V(s)$ is differentiable in $X$ with the continuous derivative
$S(t-s)\big(V'(s)-A_XV(s)\big)=S(t-s)F(V(s))$, as in the uniqueness part of
Lemma~\ref{B:lem-duhamel}. Integrating over $[0,t]$, we obtain the Duhamel formula in $X$, and hence
in $Y_1$. By the uniqueness of mild solutions, we get $V=U$ on $[0,T]$.

(b) Let $\rho:=1+\max_{[0,T]}\|U\|_{Y_1}$, let $L$ be a Lipschitz constant of $F$ on the ball of
radius $\rho$ in $Y_1$, and let $\|V_0-U_0\|_{Y_1}<r:=\frac12\mathrm e^{-LT}$. Let $\tau$ be the supremum
of all $t<\min\{T,T_{\max}(V_0)\}$ with $\|V\|_{Y_1}\le\rho$ on $[0,t]$. Then $\tau>0$, as
$\|V_0\|_{Y_1}<\rho$. On $[0,\tau)$, the Duhamel formula and the isometry of $S(t)$ give
$\|V(t)-U(t)\|_{Y_1}\le\|V_0-U_0\|_{Y_1}+L\int_0^t\|V-U\|_{Y_1}$. By Gronwall's inequality, we obtain
$\|V(t)-U(t)\|_{Y_1}\le\mathrm e^{LT}\|V_0-U_0\|_{Y_1}<\frac12$ and $\|V(t)\|_{Y_1}<\rho-\frac12$. By
continuity, $\tau=\min\{T,T_{\max}(V_0)\}$. If $T_{\max}(V_0)\le T$, then $V$ would be bounded in
$Y_1$ on $[0,T_{\max}(V_0))$, which contradicts (a). Hence $T_{\max}(V_0)>T$, and
$\max_{[0,T]}\|V-U\|_{Y_1}\le\mathrm e^{LT}\|V_0-U_0\|_{Y_1}$.

(c) If $U_0\in H^2(\R;\R^2)^3$, then $U_0$ lies in the domain of the generator on $Y_1$. As
$F\in C^1(Y_1;Y_1)$, we obtain $U\in C^1([0,T_{\max});Y_1)$ by \cite[Thm.~6.1.5]{Pazy1983}. Then
$AU\in C^1([0,T_{\max});X)$, as $A:Y_1\to X$ is bounded, and $F(U)\in C^1([0,T_{\max});Y_1)$. Hence
$V:=U_t=AU+F(U)\in C([0,T_{\max});Y_1)\cap C^1([0,T_{\max});X)$ with $V_t=AV+F'(U)V$. The first
component of $F'(U)V$ is
$-\kappa\gamma\big[M_t(\cE-y)+M(y)(\cE_t-y_t)\big]=-\kappa\big[M_tz+M(y)z_t\big]$, by
$\gamma(\cE-y)=z$ and $\gamma(\cE_t-z)=z_t$. This gives the equation for $\cE_{tt}$, and the equation
for $\cH_{tt}$ is the second component. In addition, we have $y,z\in C^1([0,T_{\max});H^1)$ and
$z_t=\gamma(\cE_t-z)\in C([0,T_{\max});H^1)$.
\end{proof}

\subsection{Proof of Lemma~\ref{C:lem:SL}}\label{subsec:app-lorentz-SL}

\emph{(a)} On $X^r$, we use the norm
$\|U\|_r^2:=(2\pi)^{-3}\int\langle\xi\rangle^{2r}|\widehat U(\xi)|_w^2\,d\xi$ with the weight
$|V|_w^2:=\varepsilon_0|V_\cE|^2+\mu_0|V_\cH|^2+\varepsilon_0|V_y|^2+\varepsilon_0|V_v|^2$. This is the
norm used for Lemma~\ref{B:lem-group} with one more component. Let
$\mathfrak MU:=(\varepsilon_0^{-1}\nabla\times\cH,-\mu_0^{-1}\nabla\times\cE,0,0)$ and
\[
\mathcal N_L(U):=\big(\kappa M(y)v,\ 0,\ v,\ -2\beta v-\nu^2y+\Omega\cE\big),
\]
so that \eqref{C:eq:SL} reads $U'=\mathfrak MU+\mathcal N_L(U)$. The free group of
Lemma~\ref{B:lem-group} acts as the identity on $(y,v)$, and Lemmas~\ref{B:lem-group}
and~\ref{B:lem-duhamel} hold verbatim on $X^r$. Hence a function in $C([t_1,T];X^s)$ is a solution in
the class of (a) if and only if it satisfies the Duhamel formula. The map $\mathcal N_L$ has no memory.
Its linear part $(0,0,v,-2\beta v-\nu^2y+\Omega\cE)$ is bounded on $X^s$ with norm at most
$C(1+2\beta+\nu^2+\Omega)$, where $C$ depends only on $\varepsilon_0,\mu_0$. By
Lemma~\ref{B:lem-moser}, applied as for \eqref{B:eq-FLip} and \eqref{B:eq-Ftame}, the cubic term
$\kappa M(y)v=\kappa\big[\mathsf B(y,y,v)+2\mathsf B(y,v,y)\big]$ is Lipschitz on bounded subsets of
$(H^s)^2$ and satisfies
\[
\|\kappa M(y)v\|_{H^s}\le C\kappa\big(\|y\|_\infty+\|v\|_\infty\big)^2\big(\|y\|_{H^s}+\|v\|_{H^s}\big).
\]
Hence $\mathcal N_L$ is locally Lipschitz on $X^s$. By \cite[Thm.~6.1.4]{Pazy1983}, or by the
contraction, Gronwall and continuation arguments of the proof of Theorem~\ref{B:thm-lwp}, we obtain the
maximal solution, its uniqueness in the stated class, and $\sup_{[t_1,T_{\max})}\|U(t)\|_{X^s}=\infty$
if $T_{\max}<\infty$. The classical regularity follows from $H^s\hookrightarrow C^1_b$ and
$H^{s-1}\hookrightarrow C_b$, as in the proof of Theorem~\ref{B:thm-equiv}.

\emph{$L^\infty$ criterion.} This step replaces the bound for the filtered field in the proof of
Theorem~\ref{B:thm-lwp}(b). Suppose that $T_{\max}<\infty$ and
$A_0:=\sup_{[t_1,T_{\max})}\|\cE(t)\|_\infty<\infty$. By the last two components of \eqref{C:eq:SL}, we
have $y,v\in C^1([t_1,T_{\max});H^s)$, and point evaluation is continuous on $H^s$. Hence, for each
$x$, the vector $Y:=\Omega^{-1}(v+\beta y)+\mathrm iy\in\C^3$ satisfies
$Y_t=(-\beta+\mathrm i\Omega)Y+\cE$ (use $\nu^2=\Omega^2+\beta^2$), and therefore
\[
Y(x,t)=\mathrm e^{(-\beta+\mathrm i\Omega)(t-t_1)}Y(x,t_1)+\int_{t_1}^t\mathrm e^{(-\beta+\mathrm i\Omega)(t-\tau)}\cE(x,\tau)\,d\tau,
\]
so that $|Y(x,t)|\le\|Y(t_1)\|_\infty+A_0/\beta$. As $y=\operatorname{Im}Y$ and
$v=\Omega\operatorname{Re}Y-\beta\operatorname{Im}Y$, we have $|y|+|v|\le(1+\nu)|Y|$. Hence
$A_1:=\sup_{[t_1,T_{\max})}(\|\cE\|_\infty+\|y\|_\infty+\|v\|_\infty)<\infty$. By using the Duhamel
formula, the isometry of the group and the two bounds above, we obtain
\[
\|U(t)\|_{X^s}\le\|U_1\|_{X^s}+C\big(1+2\beta+\nu^2+\Omega+\kappa A_1^2\big)\int_{t_1}^t\|U(\tau)\|_{X^s}\,d\tau ,
\]
so $\|U(t)\|_{X^s}$ is bounded on $[t_1,T_{\max})$ by Gronwall's inequality, which contradicts the
alternative. Hence $\sup_{[t_1,T_{\max})}\|\cE(t)\|_\infty=\infty$. As $\|\cE(t)\|_\infty\le
C\|\cE(t)\|_{H^s}$ is bounded on every compact subinterval of $[t_1,T_{\max})$, it follows that
$\limsup_{t\uparrow T_{\max}}\|\cE(t)\|_\infty=\infty$.

\emph{(b)} We argue as in the proof of Theorem~\ref{B:thm-fsp}, without the memory term. Fix
$t_2<\min\{T,t_1+R/c_0\}$. The truncated cone
$\overline K:=\{(x,t):t_1\le t\le t_2,\ |x-x_0|\le R-c_0(t-t_1)\}$ is compact, so that
$m:=\max_{\overline K}\max\{|y|,|v|,|\tilde y|,|\tilde v|\}<\infty$. Let $(e,h,w,u):=U-\tilde U$ and
$\theta:=\frac12(\varepsilon_0|e|^2+\mu_0|h|^2+\varepsilon_0|w|^2+\varepsilon_0|u|^2)\in C^1$. From
\eqref{C:eq:SL} and $\nabla\cdot(e\times h)=h\cdot\nabla\times e-e\cdot\nabla\times h$, we obtain
\[
\partial_t\theta+\nabla\cdot(e\times h)=\varepsilon_0\Big[\kappa\,e\cdot\big(M(y)v-M(\tilde y)\tilde v\big)
+w\cdot u+u\cdot(-2\beta u-\nu^2w+\Omega e)\Big].
\]
On $\overline K$, \eqref{C:eq:M} and
$|M(y)-M(\tilde y)|\le\big||y|^2-|\tilde y|^2\big|+2|y\otimes y-\tilde y\otimes\tilde y|\le6m|w|$ give
$|M(y)v-M(\tilde y)\tilde v|\le|M(y)u|+|(M(y)-M(\tilde y))\tilde v|\le3m^2|u|+6m^2|w|$. By using
$ab\le\frac12(a^2+b^2)$, we see that the right-hand side is at most $2L_m\theta$, where
$L_m:=\frac92\kappa m^2+\frac12(1+\nu^2+\Omega)$. Integrate over
$K_t:=\{(x,\tau):t_1<\tau<t,\ |x-x_0|<R-c_0(\tau-t_1)\}$, $t\le t_2$, and apply the divergence theorem
as in the proof of Proposition~\ref{C:prop:cone}. The lateral contribution is nonnegative, as
$|e\times h|\le c_0(\frac{\varepsilon_0}{2}|e|^2+\frac{\mu_0}{2}|h|^2)\le c_0\theta$. With
$\Theta(t):=\int_{|x-x_0|<R-c_0(t-t_1)}\theta(x,t)\,dx$ and $\Theta(t_1)=0$, this gives
$\Theta(t)\le2L_m\int_{t_1}^t\Theta(\tau)\,d\tau$, and hence $\Theta\equiv0$ on $[t_1,t_2]$ by
Gronwall's inequality. As $\theta\ge0$ is continuous, we have $U=\tilde U$ on the open cone up to time
$t_2$, and $t_2$ was arbitrary.

\emph{(c)} For $s\ge3$, the spaces $H^s$ and $H^{s-1}$ are algebras. Hence
$\cD=\varepsilon_0(\cE-\kappa\mathsf B(y,y,y))\in C([t_1,T_{\max});H^s)\cap C^1([t_1,T_{\max});H^{s-1})$,
with $\partial_t\cD=\varepsilon_0\cE_t-\varepsilon_0\kappa M(y)y_t=\varepsilon_0\cE_t-\varepsilon_0\kappa M(y)v=\nabla\times\cH$
by the first and third equations of \eqref{C:eq:SL}. Therefore, $\partial_t\nabla\cdot\cD=0$ in
$H^{s-2}$, and $\nabla\cdot\cD(t)=\nabla\cdot\cD(t_1)=0$. Similarly,
$\partial_t\nabla\cdot\cH=-\mu_0^{-1}\nabla\cdot\nabla\times\cE=0$, so that $\nabla\cdot\cH(t)=0$.

Now fix $x$. As $\cE_h$ is bounded and $\cE\in C([t_1,t];C_b)$ for $t<T_{\max}$, the extended
function $\cE(x,\cdot)$ is bounded on $(-\infty,t]$ for each $t<T_{\max}$ and continuous on
$[t_1,T_{\max})$. By Lemma~\ref{C:lem:conv}, $\tilde y:=g*\cE(x,\cdot)$ lies in $C^2([t_1,T_{\max}))$,
with $\tilde y'=g'*\cE(x,\cdot)$ and $\tilde y''+2\beta\tilde y'+\nu^2\tilde y=\Omega\cE(x,\cdot)$ on
$[t_1,T_{\max})$. At $t=t_1$, the convolutions involve only $\cE_h$, so that $\tilde y(t_1)=y_1(x)$ and
$\tilde y'(t_1)=v_1(x)$. The pair $(y,v)(x,\cdot)$ is $C^1$ on $[t_1,T_{\max})$ and solves the same
linear system $y'=v$, $v'=-2\beta v-\nu^2y+\Omega\cE$ with the same initial values. By uniqueness for
linear ordinary differential equations, we have $y=\tilde y=g*\cE$ and $v=\tilde y'=g'*\cE$. The cubic
term of \eqref{eq:const} at $(x,t)$ converges absolutely, as it is bounded by
$\varepsilon_0\kappa\big(\|g\|_{L^1}\sup_{s\le t}|\cE(x,s)|\big)^3$. By the Fubini argument of
Lemma~\ref{C:lem:reduction}(a), with $g$ in place of $k_\gamma$ and $\sigma\kappa$ replaced by
$-\kappa$, this term is equal to $-\varepsilon_0\kappa|y|^2y$. Hence the field of \eqref{eq:const} is
$\cD$ on $[t_1,T_{\max})$. We further have $\cE,\cH\in C^1(\R^3\times[t_1,T_{\max}))$ by (a) and $\cD\in
C^1(\R^3\times[t_1,T_{\max}))$ by the same embedding argument. The equations
$\partial_t\cD=\nabla\times\cH$ and $\mu_0\partial_t\cH=-\nabla\times\cE$ hold pointwise, and the
divergence conditions were shown above. This is Definition~\ref{C:def:sol} with $t_0=t_1$.\qed
\section{The instantaneous Kerr law: shock formation}\label{sec:kerr}\label{A:sec}\label{app:kerr}

If both kernels in \eqref{eq:const} are Dirac measures, then \eqref{eq:const} is the instantaneous
Kerr law $\cD=\varepsilon_0(\varepsilon_r+\chi_3|\cE|^2)\cE$ and the system is quasilinear. In this
case, smooth plane waves form \emph{shocks}, i.e.\ the fields stay bounded while their gradients blow
up. The retarded systems of Sections~\ref{sec:explicit}--\ref{sec:lorentz} are semilinear (see
Theorems~\ref{B:thm-equiv} and~\ref{B:thm-lwp}), and their singular solutions are amplitude blowups
(Section~\ref{subsec:disc-kerr}).
Shock formation in one dimension is classical \cite{Lax1964,John1974}, also for nonlinear dielectrics
\cite{Bloom1986,ChristodoulouPerez2016}. We follow D'Ancona, Nicaise and Schnaubelt~\cite{DAncona2018}
in using simple waves \cite[\S1.4]{Majda1984}, a divergence-free cutoff and local uniqueness on cones.
Remark~\ref{A:rem-DNS} lists the points in which we sharpen their results.

\subsection{Setting and results}\label{subsec:kerr-model}\label{A:sub0}\label{subsec:kerr-results}\label{A:sub1}
For $J=[0,T)$ or $J=[0,T]$, we denote by $C^1(\R^n\times J)$ the set of all $u\in C(\R^n\times J)$
which are $C^1$ in the interior and have first derivatives that extend continuously to
$\R^n\times J$. We write $\partial_j:=\partial_{x_j}$. For constants $\varepsilon_r>0$ and
$\chi_3\in\R\setminus\{0\}$, we assume that
\begin{equation}\label{eq:kerr-K}\tag{K}
\chi^{(1)}(x,\cdot)=(\varepsilon_r-1)\,\delta_0,\qquad
\chi^{(3)}(x,\cdot)=\chi_3\,\delta_0\otimes\delta_0\otimes\delta_0\qquad(x\in\R^3),
\end{equation}
where $\delta_0$ is the Dirac measure at $0\in\R$. The integrals in \eqref{eq:const} are then
integrals against these measures in the variables $\tau_i=t-s_i$. Let
$\mathcal N(\cE):=\varepsilon_0(\varepsilon_r+\chi_3|\cE|^2)\cE$ and $f(E):=\varepsilon_rE+\chi_3E^3$
($\cE\in\R^3$, $E\in\R$). The symmetric matrix $D\mathcal N(\cE)=\varepsilon_0(\varepsilon_rI_3
+\chi_3M(\cE))$, $M(w)=|w|^2I_3+2\,w\otimes w$, has the eigenvalues
$\varepsilon_0(\varepsilon_r+\chi_3|\cE|^2)$ (twice) and $\varepsilon_0(\varepsilon_r+3\chi_3|\cE|^2)$
(eigenvector $\cE$ if $\cE\neq0$).

\begin{lemma}[Meaning of \eqref{eq:const} under \eqref{eq:kerr-K}]\label{A:lem-K}
Assume \eqref{eq:kerr-K}. \textup{(i)} The kernels are causal. \textup{(ii)} For every field $\cE$,
\eqref{eq:const} is equivalent to $\cD=\mathcal N(\cE)$ pointwise; no past history enters, and the
Cauchy problem at $t=0$ is meaningful. \textup{(iii)} $\hat\chi^{(1)}\equiv\varepsilon_r-1$ and
$\hat\chi^{(3)}\equiv\chi_3$ at all real frequencies: \eqref{eq:kerr-K} is the homogeneous
non-dispersive case of real constants in \cite[p.~3]{DH24} and satisfies the symmetry assumption of
\cite[p.~2]{DH24}. \textup{(iv)} For $\cE=E\mathrm{e}^{-\mathrm{i}\omega t}+\overline E
\mathrm{e}^{\mathrm{i}\omega t}$, $E\in\C^3$, the $\mathrm{e}^{-\mathrm{i}\omega t}$-component of
$\mathcal N(\cE)$ is $\varepsilon_0\varepsilon_rE+\varepsilon_0\chi_3(2|E|^2E+(E\cdot E)\overline E)$,
which is (3b) in \cite{DH24} with these constants.
\end{lemma}

\begin{proof}
Note that the kernels are supported in $\{0\}$ and $\{(0,0,0)\}$, that integration against $\delta_0$
is evaluation at $0$, and that $\int\mathrm{e}^{\mathrm{i}\omega\tau}\delta_0(d\tau)=1$. These facts
give (i)--(iii). To prove (iv), we
multiply $|\cE|^2=(E\cdot E)\mathrm{e}^{-2\mathrm{i}\omega t}+2|E|^2+(\overline E\cdot\overline E)
\mathrm{e}^{2\mathrm{i}\omega t}$ by $\cE$ and collect the terms with $\mathrm{e}^{-\mathrm{i}\omega t}$.
As all three values of $\hat\chi^{(3)}$ in (3b) of \cite{DH24} are equal to $\chi_3$, their ordering
plays no role (cf.\ Remark~\ref{B:rem-3b}).
\end{proof}

\begin{remark}[Dirac kernels and \cite{DH24}]\label{A:rem-K}
Note that the kernels in \cite{DH24} are functions. Hence \eqref{eq:kerr-K} does not satisfy the
hypotheses of that paper literally. These Dirac kernels are the canonical time-domain realization of
the constant case of that paper, but not the only one. In fact, constant transforms imply
\eqref{eq:kerr-K}, and by the Riemann--Lebesgue lemma no integrable kernel has a nonzero constant
transform, not even along $(-\omega,\omega,\omega)$. However, we can add to $\chi^{(3)}$ the real,
smooth, causal kernel
$-(\partial_{\tau_1}+\partial_{\tau_2})(\partial_{\tau_2}+\partial_{\tau_3})G$, where $0\neq
G\in C_c^\infty((0,\infty)^3)$ is real, without changing any value of $\hat\chi^{(3)}$ at the frequency
triples $(-\omega,\omega,\omega)$, $(\omega,-\omega,\omega)$, $(\omega,\omega,-\omega)$ of (3b) in
\cite{DH24}, as the transform of this kernel is $(\omega_1+\omega_2)(\omega_2+\omega_3)\hat G$.
\end{remark}

Let $E_c:=+\infty$ if $\chi_3>0$, $E_c:=(\varepsilon_r/(3|\chi_3|))^{1/2}$ if $\chi_3<0$, and
$I_c:=(-E_c,E_c)$. For $\chi_3<0$, the matrix $D\mathcal N(\cE)$ is positive definite, and the model
is hyperbolic, only for $|\cE|<E_c$. On $I_c$, we have $f'>0$. On this interval, the speed
$c(E):=(\varepsilon_0\mu_0f'(E))^{-1/2}
=c_0(\varepsilon_r+3\chi_3E^2)^{-1/2}$ and the differential admittance
$a(E):=(\varepsilon_0f'(E)/\mu_0)^{1/2}$ are even, positive and $C^\infty$, and we have
$c'(E)=-3c_0\chi_3E\,(\varepsilon_r+3\chi_3E^2)^{-3/2}$. Furthermore, the function
$\Phi(E):=\int_0^Ea(\zeta)\,d\zeta$ is $C^\infty$, odd and increasing, and
\begin{equation}\label{A:id}
a(E)c(E)=\mu_0^{-1},\qquad \varepsilon_0f'(E)\,c(E)=a(E).
\end{equation}
Let $c_{\max}:=c(0)=(\varepsilon_0\mu_0\varepsilon_r)^{-1/2}$. If $\chi_3>0$, then $0<c(E)\le c_{\max}$
for all $E\in\R$.

\begin{definition}[Classical solutions]\label{A:def-sol}
Assume \eqref{eq:kerr-K} and let $0<T\le\infty$. A \emph{classical solution of
\eqref{eq:max}--\eqref{eq:const}} on $\R^3\times[0,T)$ is a pair
$(\cE,\cH)\in C^1(\R^3\times[0,T);\R^6)$ such that, with $\cD:=\mathcal N(\cE)$ \textup(which is
\eqref{eq:const} by Lemma~\ref{A:lem-K}\textup), $\partial_t\cD=\nabla\times\cH$ and
$\mu_0\partial_t\cH=-\nabla\times\cE$ \textup(called \textup{(Ev)}\textup) and
$\nabla\cdot\cD=\nabla\cdot\cH=0$ hold pointwise. A \emph{classical solution} of
\begin{equation}\label{A:1D}\tag{1D}
\varepsilon_0\,\partial_tf(E)+\partial_xH=0,\qquad \mu_0\,\partial_tH+\partial_xE=0
\end{equation}
on $\R\times[0,T)$ is a pair $(E,H)\in C^1(\R\times[0,T);\R^2)$ satisfying \eqref{A:1D} pointwise.
\emph{Blowup} of a classical solution means that its first derivatives become unbounded in finite
time, so that it cannot be continued as a classical solution.
\end{definition}

\begin{theorem}[Shock formation for the instantaneous Kerr law]\label{A:thmA}
Assume \eqref{eq:kerr-K}.
\begin{enumerate}[label=\textup{(\alph*)},leftmargin=*,topsep=2pt,itemsep=1pt]
\item \textbf{Plane waves.} Let $0<T\le\infty$ and $E,H\in C^1(\R\times[0,T))$. Then
$\cE(x,t):=(0,E(x_1,t),0)$, $\cH(x,t):=(0,0,H(x_1,t))$ define a classical solution of
\eqref{eq:max}--\eqref{eq:const} on $\R^3\times[0,T)$ if and only if $(E,H)$ is a classical solution
of \eqref{A:1D}; the divergence conditions hold identically for such fields, which are of the TM
form \textup{(5)} in \cite{DH24} with $k=0$ and $u_1=0$, but real and not time-harmonic. If $E$ takes
values in $I_c$, then \eqref{A:1D} is strictly hyperbolic with characteristic speeds $\pm c(E)$, and
the Riemann invariants $z_\pm:=\Phi(E)\pm H$ satisfy $\partial_tz_\pm\pm c(E)\,\partial_xz_\pm=0$.
\item \textbf{Shock formation.} Let $E_0\in C_c^\infty(\R)$, $E_0\not\equiv0$,
$\Gamma_0:=\|E_0\|_\infty$, and if $\chi_3<0$ assume $\Gamma_0<E_c$, i.e.\
$3|\chi_3|\Gamma_0^2<\varepsilon_r$. Let $H_0:=\Phi\circ E_0$ and $g:=c\circ E_0$.
\begin{enumerate}[label=\textup{(b\arabic*)},leftmargin=*,nosep]
\item $H_0\in C_c^\infty(\R)$,
$-g'=3c_0\chi_3E_0E_0'\,(\varepsilon_r+3\chi_3E_0^2)^{-3/2}$, and $m:=\max_{\R}(-g')$ exists, with
$0<m<\infty$. Put $T^*:=1/m$ and fix a maximizer $\xi^*$. Then $\chi_3E_0(\xi^*)E_0'(\xi^*)>0$.
\item For $t\in[0,T^*)$, $X(\cdot,t):\xi\mapsto\xi+g(\xi)t$ is a $C^\infty$-diffeomorphism of $\R$
onto $\R$, and $\partial_\xi X(\xi,t)=1+g'(\xi)t\ge1-t/T^*>0$. For $t>T^*$, $X(\cdot,t)$ is not
injective.
\item $E(x,t):=E_0\big(X(\cdot,t)^{-1}(x)\big)$ and $H:=\Phi(E)$ define a classical solution
$(E,H)\in C^\infty(\R\times[0,T^*))$ of \eqref{A:1D} with $(E,H)(\cdot,0)=(E_0,H_0)$. It is a
right-moving simple wave: $\partial_tE+c(E)\partial_xE=0$, $z_-\equiv0$, $z_+=2\Phi(E)$; and
$E(\cdot,t),H(\cdot,t)\in C_c^\infty(\R)$ for $t\in[0,T^*)$.
\item $\|E(\cdot,t)\|_\infty=\|E_0\|_\infty$ and $\|H(\cdot,t)\|_\infty=\|H_0\|_\infty$ for
$t\in[0,T^*)$.
\item $\partial_xE(X(\xi,t),t)=E_0'(\xi)/(1+g'(\xi)t)$ for $(\xi,t)\in\R\times[0,T^*)$, and
$|E_0'(\xi^*)|T^*/(T^*-t)=|\partial_xE(X(\xi^*,t),t)|\le\|\partial_xE(\cdot,t)\|_\infty
\le\|E_0'\|_\infty T^*/(T^*-t)$ for $0\le t<T^*$. The gradient blows up along $x=X(\xi^*,t)$, at
the point $x^*:=\xi^*+g(\xi^*)T^*$.
\item \textup($L^2$ blowup.\textup) For every $r>0$ there is $c_r>0$, depending only on $r$, $E_0$,
$\varepsilon_0$, $\mu_0$, $\varepsilon_r$ and $\chi_3$, such that
\begin{equation}\label{A:L2loc}
\int_{|x-X(\xi^*,t)|<r}|\partial_xE(x,t)|^2\,dx\ \ge\ c_r^2\,(T^*-t)^{-1/2}\qquad(0\le t<T^*);
\end{equation}
in particular, $\|\partial_xE(\cdot,t)\|_{L^2(\R)}\ge c_r(T^*-t)^{-1/4}$. Moreover, for $0\le t<T^*$,
$\|\partial_xE(\cdot,t)\|_{L^2}\le\|E_0'\|_{L^2}(T^*/(T^*-t))^{1/2}$.
\end{enumerate}
The bounds of \textup{(b5)} and the lower bounds of \textup{(b6)} also hold, up to positive factors
depending only on $\Gamma_0$, $\varepsilon_0$, $\mu_0$, $\varepsilon_r$ and $\chi_3$, for
$\partial_tE=-c(E)\partial_xE$ and $\partial_xH=a(E)\partial_xE$.
\item \textbf{Uniqueness and lifespan.} Let $0<T\le\infty$, and let $(E,H)$ and $(\tilde E,\tilde H)$
be classical solutions of \eqref{A:1D} on $\R\times[0,T)$ with
$(E,H)(\cdot,0)=(\tilde E,\tilde H)(\cdot,0)$. If $\chi_3<0$, assume
$\Gamma:=\sup_{\R\times[0,T)}|E|<E_c$ \textup(no assumption on $\tilde E$, and none at all if
$\chi_3>0$\textup). Then $(E,H)=(\tilde E,\tilde H)$. Consequently, in the situation of \textup{(b)},
the solution of \textup{(b3)} is the only classical solution of \eqref{A:1D} on $\R\times[0,T^*)$ with
data $(E_0,H_0)$, and for no $T>T^*$ is there a classical solution on $\R\times[0,T)$ with these data:
$T^*$ is the lifespan of the maximal classical solution.
\item \textbf{Finite-energy blowup in three dimensions \textup($\chi_3>0$\textup).} Let $\chi_3>0$, let
$E_0$, $(E,H)$, $T^*$ and $\xi^*$ be as in \textup{(b)}, $\supp E_0\subset[-L,L]$, and
$R:=L+2c_{\max}T^*+1$. There exist $\cE_0,\cH_0\in C_c^\infty(\R^3;\R^3)$ with
$\nabla\cdot\mathcal N(\cE_0)=0=\nabla\cdot\cH_0$ and
$(\cE_0,\cH_0)(x)=\big((0,E_0(x_1),0),(0,0,H_0(x_1))\big)$ for $|x|<R+1$, such that the maximal
solution $U=(\cE,\cH)\in C([0,T_{\max});H^3(\R^3))\cap C^1([0,T_{\max});H^2(\R^3))$ of
\textup{(Ev)} with $U(0)=U_0:=(\cE_0,\cH_0)$, which exists by \cite[Theorem~2.1]{Majda1984}
\textup(Section~\ref{subsec:kerr-3d}\textup), has the following properties.
\begin{enumerate}[label=\textup{(d\arabic*)},leftmargin=*,nosep]
\item $U$ is a classical solution of \eqref{eq:max}--\eqref{eq:const} on $\R^3\times[0,T_{\max})$,
divergence conditions included; it is the only classical solution on $\R^3\times[0,T)$ with data
$U_0$, for every $T\le T_{\max}$; and its energy $\mathcal W(t):=\int_{\R^3}\big[\varepsilon_0
\big(\frac{\varepsilon_r}2|\cE|^2+\frac{3\chi_3}4|\cE|^4\big)+\frac{\mu_0}2|\cH|^2\big]\,dx$ is finite
and constant on $[0,T_{\max})$.
\item $U(x,t)=\big((0,E(x_1,t),0),(0,0,H(x_1,t))\big)$ whenever $0\le t<\min(T_{\max},T^*)$ and
$|x|\le R-c_{\max}t$.
\item $T_{\max}\le T^*<\infty$.
\item $\sup_{0\le t<T_{\max}}\|\nabla_xU(t)\|_{L^\infty(\R^3)}=\infty$, while
$\sup_{0\le t<T_{\max}}\|U(t)\|_{L^2}<\infty$. If $T_{\max}=T^*$, then moreover
$\|\nabla_xU(t)\|_{L^\infty}\ge|E_0'(\xi^*)|\,T^*/(T^*-t)$ for $0\le t<T^*$.
\item If $\supp U_0\subset B_{R_0}(0)$, then $\supp U(\cdot,t)\subset\overline{B_{R_0+c_{\max}t}(0)}$
for $t<T_{\max}$, and for no $T'>T_{\max}$ is there a classical solution of
\eqref{eq:max}--\eqref{eq:const} on $\R^3\times[0,T')$ with data $U_0$.
\item \textup($L^2$ blowup of the curl if $T_{\max}=T^*$.\textup) Let
$H(\mathrm{curl}):=\{\phi\in L^2(\R^3;\R^3):\nabla\times\phi\in L^2\}$ with the graph norm. If
$T_{\max}=T^*$, then, with $c_r$ from \textup{(b6)} for $r=2^{-1/2}$ and
$a(0)=(\varepsilon_0\varepsilon_r/\mu_0)^{1/2}$, for $0\le t<T^*$ we have
$\|\nabla\times\cE(t)\|_{L^2(\R^3)}\ge(\pi/2)^{1/2}c_r(T^*-t)^{-1/4}$ and
$\|\nabla\times\cH(t)\|_{L^2(\R^3)}\ge a(0)(\pi/2)^{1/2}c_r(T^*-t)^{-1/4}$; in particular, $U$ has no
extension to a map in $C([0,T^*];H(\mathrm{curl})\times H(\mathrm{curl}))$.
\end{enumerate}
\end{enumerate}
\end{theorem}

\begin{corollary}[The plane-wave singularity in three dimensions]\label{A:cor-noext}
Assume \eqref{eq:kerr-K} and the hypotheses of Theorem~\textup{\ref{A:thmA}(b)}, for either sign of
$\chi_3$. Then for no $T'>T^*$ is there a classical solution $(\tilde\cE,\tilde\cH)$ of
\eqref{eq:max}--\eqref{eq:const} on $\R^3\times[0,T')$ with $\tilde\cE(x,0)=(0,E_0(x_1),0)$ and
$\tilde\cH(x,0)=(0,0,H_0(x_1))$.
\end{corollary}

\begin{remark}[Relation to \cite{DAncona2018}]\label{A:rem-DNS}
D'Ancona, Nicaise and Schnaubelt~\cite{DAncona2018} study Maxwell's equations where $\cD$ is a scalar
function of $\cE$ times $\cE$, mainly $\cD=(1+a|\cE|^2)\cE$ with $a>0$. After rescaling, (Ev) and
\eqref{A:1D} are their systems, the latter with $b=f$ in their notation. Their Assumption~1.1
\textup(in particular, $b''/(2b'^{3/2})$ attains its global maximum at some $w_0>0$ and is positive on
$(0,w_0]$\textup) holds for $b=f$ with $w_0=(\varepsilon_r/(6\chi_3))^{1/2}$ if $\chi_3>0$, and fails if
$\chi_3<0$. Under this assumption, they prove that $\|\partial_xu(t)\|_{L^2(\R)}$ blows up in finite
time for compactly supported $C^1$ data with an electric component that has its maximal positive slope
where it equals $w_0$ \cite[Theorem~1.2]{DAncona2018}. They also prove the $L^2$ blowup of
$\nabla\times\cE$ for plane waves on a cube \cite[Theorem~1.3]{DAncona2018}. On $\R^3$ and under growth
conditions satisfied by the Kerr law, they prove that there are compactly supported divergence-free
$C^1$ data for which the local $C^1$ solution has no global continuation in
$C([0,\infty);H(\mathrm{curl})^2)$ with $\nabla\times B$ bounded on $[0,T]\times\R^3$ for each $T$
\cite[Theorem~1.4]{DAncona2018}. Together with the local theory of Section~\ref{subsec:kerr-3d}, the
$C^\infty$ version of the last result gives the qualitative content of (d3)--(d4), as a global $H^3$
solution satisfies $\nabla\times\cH\in
C([0,T];H^2)\subset L^\infty$. For the cubic law, Theorem~\ref{A:thmA} sharpens these results in the
following points. (i) Every nontrivial $E_0\in C_c^\infty(\R)$ blows up at the explicit time $T^*$, the
exact one-dimensional lifespan, with the pointwise rate $(T^*-t)^{-1}$ and the $L^2$ rate
$(T^*-t)^{-1/4}$, optimal for nondegenerate data (Remark~\ref{thm:kerr-optimal}). (ii) Uniqueness and
non-continuation hold among all classical solutions (see (c), (d1), (d5) and
Corollary~\ref{A:cor-noext}), without a bound on $\nabla\times\cH$. (iii) In three dimensions, we have
$T_{\max}\le T^*$, where $R$ is given by the largest characteristic speed $c_{\max}$, while
\cite{DAncona2018} use the cone slope $\sqrt6/\eta$ with a lower bound $\eta$ of their symmetrizer. In
addition, (d5) bounds the support. (iv) The defocusing case $\chi_3<0$ is included in one dimension
and in Corollary~\ref{A:cor-noext}. Conversely, \cite{DAncona2018} exclude continuation among
$H(\mathrm{curl})$-valued solutions which need not be $C^1$ and have bounded $\nabla\times B$, prove the
unconditional $L^2$ blowup of the curl on a cube, and treat general laws satisfying their
Assumption~1.1, including saturating ones. On $\R^3$, we obtain the $L^2$ blowup of $\nabla\times\cE$
only if $T_{\max}=T^*$ (see (d6)).
\end{remark}

\begin{remark}[Scope of Theorem~\ref{A:thmA}(d)]\label{A:rem-scope}
We assert neither the boundedness of $U$ nor the identity $T_{\max}=T^*$, as the non-planar part of the
data outside $B_R(0)$ might create an earlier singularity. To decide this, one needs the stability of
plane-wave shocks under non-planar perturbations (cf.\ \cite{SpeckHolzegelLukWong2016} for quasilinear
wave equations). For $\chi_3<0$, (d) would need
$|\cD_0|<\varepsilon_0f(E_c)=\frac23\varepsilon_0\varepsilon_rE_c$, and the loss of hyperbolicity
would be a further continuation alternative. We do not study this case here. Note that
Corollary~\ref{A:cor-noext} holds for both signs. We also do not study weak entropy solutions beyond
$T_{\max}$.
\end{remark}

\subsection{Proofs in one space dimension}\label{subsec:kerr-1d}\label{A:sub2}
\emph{Proof of Theorem~\textup{\ref{A:thmA}(a)--(c)}.} (a) Here we have
$\nabla\times\cH=(0,-\partial_1H,0)$, $\nabla\times\cE=(0,0,\partial_1E)$ and
$\mathcal N(\cE)=(0,\varepsilon_0f(E),0)$. Hence (Ev) is \eqref{A:1D}, and
$\nabla\cdot\mathcal N(\cE)=0=\nabla\cdot\cH$. In our coordinates, (5) of
\cite{DH24} has the fields $(\mu_0u_1,\mu_0u_2,0)^T\mathrm{e}^{\mathrm{i}kx_2}$,
$(0,0,u_3)^T\mathrm{e}^{\mathrm{i}kx_2}$ with $u_j=u_j(x_1)$. For $E\in I_c$, \eqref{A:1D} reads
$\partial_tE=-\partial_xH/(\varepsilon_0f'(E))$, $\partial_tH=-\partial_xE/\mu_0$, with the speeds
$\pm(\varepsilon_0\mu_0f'(E))^{-1/2}=\pm c(E)$. By using \eqref{A:id}, we obtain
$(\partial_t\pm c\,\partial_x)\Phi(E)=a(\partial_tE\pm c\,\partial_xE)
=-c\,\partial_xH\pm\mu_0^{-1}\partial_xE=\mp(\partial_t\pm c\,\partial_x)H$.

(b1)--(b5) Let $\supp E_0\subset[-L,L]$. As $E_0(\R)\subset[-\Gamma_0,\Gamma_0]\subset I_c$, the
functions $H_0=\Phi\circ E_0$ and $g=c\circ E_0$ are $C^\infty$, and we have $H_0=0$ and $g=c_{\max}$
outside $[-L,L]$.
(b1) The formula follows from the formula for $c'$. As $\chi_3\neq0$, we have $g\neq c_{\max}$ wherever
$E_0\neq0$. Hence $\psi:=g-c_{\max}\in C_c^\infty(\R)\setminus\{0\}$, and $-\psi'=-g'$ attains a
maximum $m$. We have $m>0$, since otherwise $\psi$ would be nondecreasing with compact support and
hence zero. At a maximizer, the formula gives $\chi_3E_0E_0'>0$.
(b2) For $-\tau_0<t<T^*$, where $\tau_0:=(1+\|g'\|_\infty)^{-1}$, we have
$\partial_\xi X=1+g'(\xi)t>0$ \textup($\ge1-t/T^*$ if $t\ge0$\textup) and
$|X(\xi,t)-\xi|\le\|g\|_\infty|t|$. Hence $\Psi(\xi,t):=(X(\xi,t),t)$ is a bijective local, and hence
global, $C^\infty$-diffeomorphism of $\Omega:=\R\times(-\tau_0,T^*)$ onto itself. We write
$\Psi^{-1}(x,t)=:(\xi(x,t),t)$. For $t>T^*$, we have $\partial_\xi X(\xi^*,t)=1-mt<0$, while
$X(\pm\infty,t)=\pm\infty$. Hence $X(\cdot,t)$ is not injective.
(b3) The functions $E=E_0\circ\xi$, with values in $[-\Gamma_0,\Gamma_0]$, and $H=\Phi(E)$ are
$C^\infty$ on $\Omega$. We differentiate $E(X(\xi,t),t)=E_0(\xi)$ in $t$, use
$g(\xi)=c(E(X(\xi,t),t))$, and obtain $\partial_tE+c(E)\partial_xE=0$. By \eqref{A:id}, we then have
$\mu_0\partial_tH+\partial_xE=(1-\mu_0ac)\partial_xE=0$ and
$\varepsilon_0f'(E)\partial_tE+\partial_xH=(a-\varepsilon_0f'c)\partial_xE=0$. Hence $(E,H)$ solves
\eqref{A:1D} with data $(E_0,H_0)$, and we have $z_-=0$ and $z_+=2\Phi(E)$. The solution moves to the
right as $c>0$, and $E(\cdot,t)$, $H(\cdot,t)$ vanish outside $X([-L,L],t)$.
(b4) $E(\cdot,t)$ has the range of $E_0$, and $|H|=\Phi(|E|)$.
(b5) Differentiate $E(X(\xi,t),t)=E_0(\xi)$ in $\xi$, and use $1+g'(\xi)t\ge(T^*-t)/T^*$, with equality
at $\xi^*$, and the surjectivity of $X(\cdot,t)$. The final assertion of (b) holds as $c$ and $a$ are
bounded above and below by positive constants on $[-\Gamma_0,\Gamma_0]$.

(b6) Fix $t\in[0,T^*)$, and let $\lambda:=1-t/T^*\in(0,1]$ and $\vartheta:=g'+m\ge0$, so that
$1+g'(\xi)t=\lambda+t\vartheta(\xi)$. By (b2) and (b5), we use the substitution $x=X(\xi,t)$ and
obtain, for every measurable $S\subset\R$,
\begin{equation}\label{eq:kerr-subst}
\int_{X(S,t)}|\partial_xE(x,t)|^2\,dx=\int_S\frac{E_0'(\xi)^2}{\lambda+t\vartheta(\xi)}\,d\xi .
\end{equation}
For $S=\R$, this gives the upper bound. As $\vartheta(\xi^*)=\vartheta'(\xi^*)=0$ and
$g-c_{\max}\in C_c^\infty(\R)$, Taylor's formula gives $\vartheta(\xi)\le C_3(\xi-\xi^*)^2$ with
$C_3:=1+\frac12\|g'''\|_\infty$. Take $\delta_1\in(0,1]$ with $E_0'(\xi)^2\ge\frac12E_0'(\xi^*)^2$ for
$|\xi-\xi^*|\le\delta_1$, and set $\delta_r:=\min\{\delta_1,r/(1+\|g'\|_\infty T^*)\}$ and
$S:=\{|\xi-\xi^*|<\delta_r\}$. As $0<\partial_\xi X\le1+\|g'\|_\infty T^*$, we have
$X(S,t)\subset\{|x-X(\xi^*,t)|<r\}$. Hence \eqref{eq:kerr-subst} with $\alpha:=T^*C_3$ and
$\lambda\le1$ yields
$\int_{|x-X(\xi^*,t)|<r}|\partial_xE|^2\,dx\ge\frac12E_0'(\xi^*)^2\int_{-\delta_r}^{\delta_r}
\frac{d\eta}{\lambda+\alpha\eta^2}\ge E_0'(\xi^*)^2\arctan(\delta_r\sqrt\alpha)/\sqrt{\alpha\lambda}$.
This is \eqref{A:L2loc} with $c_r^2:=E_0'(\xi^*)^2C_3^{-1/2}\arctan\big(\delta_r(T^*C_3)^{1/2}\big)$,
as $\lambda^{-1/2}=(T^*)^{1/2}(T^*-t)^{-1/2}$.

(c) For $(x_0,t_0)\in\R\times(0,T)$, the plane-wave fields of $(E,H)$ and $(\tilde E,\tilde H)$ are
$C^1$ on $\R^3\times[0,t_0]$ and satisfy (Ev) by (a), with $\sup|\cE|\le\Gamma<E_c$ if $\chi_3<0$.
Hence Lemma~\ref{A:lem-dod} \textup(with center $(x_0,0,0)$, $t_1:=t_0$ and $R:=c_*t_0+1$\textup) gives
$(E,H)=(\tilde E,\tilde H)$ at $(x_0,t_0)$. In the situation of (b), we have $\sup|E|=\Gamma_0<E_c$
for the solution of (b3). This solution is therefore the only one on $\R\times[0,T^*)$. By (a), a
classical solution with data $(E_0,H_0)$ on $\R\times[0,T)$, $T>T^*$, would contradict
Corollary~\ref{A:cor-noext}. We prove this corollary in Section~\ref{subsec:kerr-3d} by using (a),
(b3)--(b5) and Lemma~\ref{A:lem-dod}.\qed

\begin{remark}[Optimality of the exponent $1/4$]\label{thm:kerr-optimal}
If $\xi^*$ is the only maximizer of $-g'$ and $g'''(\xi^*)>0$, then
$\|\partial_xE(\cdot,t)\|_{L^2}\le C(T^*-t)^{-1/4}$ for $0\le t<T^*$ and some $C$. Hence the exponent
$1/4$ in Theorem~\ref{A:thmA}(b6) is optimal. In fact, we have
$\vartheta\ge\frac14g'''(\xi^*)(\xi-\xi^*)^2$ near
$\xi^*$, $\vartheta>0$ elsewhere and $\vartheta=m$ outside $[-L,L]$. Hence
$\vartheta\ge c_\vartheta\min\{(\xi-\xi^*)^2,1\}$ with $c_\vartheta>0$. For $t\ge T^*/2$,
\eqref{eq:kerr-subst} with $S=\R$ gives $\|\partial_xE(\cdot,t)\|_{L^2}^2\le\pi\|E_0'\|_\infty^2
(2/(c_\vartheta(T^*-t)))^{1/2}+2\|E_0'\|_{L^2}^2/(c_\vartheta T^*)$, and for $t\le T^*/2$ the upper
bound of (b6) is at most $2\|E_0'\|_{L^2}^2$. Both bounds are $\le C^2(T^*-t)^{-1/2}$, as
$(T^*)^{1/2}(T^*-t)^{-1/2}\ge1$.
\end{remark}

\subsection{Proofs in three space dimensions}\label{subsec:kerr-3d}\label{A:sub6}\label{A:sub5}
Let $(K_j)_{ik}:=\epsilon_{ijk}$, so that $\sum_jK_j\partial_jV=\nabla\times V$,
$\sum_j\nu_jK_jw=\nu\times w$ and $K_j^T=-K_j$. We set $A_0(U):=\operatorname{diag}(D\mathcal N(\cE),
\mu_0I_3)$ and define the symmetric matrices
$A_j:=\left(\begin{smallmatrix}0&-K_j\\K_j&0\end{smallmatrix}\right)$. Then $U=(\cE,\cH)\in C^1$
satisfies \textup{(Ev)} if and only if $A_0(U)\partial_tU+\sum_{j=1}^3A_j\partial_jU=0$, as
$\partial_t\mathcal N(\cE)=D\mathcal N(\cE)\partial_t\cE$. If $\chi_3>0$, then
$D\mathcal N(\cE)\ge\varepsilon_0\varepsilon_rI_3$. Hence $A_0(U)\ge\alpha I_6$ with
$\alpha:=\min(\varepsilon_0\varepsilon_r,\mu_0)$, and $\mathcal N$ is a $C^\infty$-diffeomorphism of
$\R^3$ by the inverse function theorem, as it maps each ray from $0$ onto itself,
$|\mathcal N(\cE)|=\varepsilon_0f(|\cE|)$ and $f'\ge\varepsilon_r$. For $k_*>0$, symmetric
$S\ge k_*I_3$, $\nu\in\mathbb S^2$ and $\mathbf a,\mathbf b\in\R^3$, we have
\begin{equation}\label{A:speed}
|2\nu\cdot(\mathbf a\times\mathbf b)|\le2|\mathbf a||\mathbf b|\le(\varepsilon_0\mu_0k_*)^{-1/2}
\big(\varepsilon_0\,\mathbf a\cdot S\mathbf a+\mu_0|\mathbf b|^2\big).
\end{equation}
Note that $v^TA(\nu)v=2\nu\cdot(\mathbf a\times\mathbf b)$ for $v=(\mathbf a,\mathbf b)$ and
$A(\nu):=\sum_j\nu_jA_j$. Hence \eqref{A:speed} with $S=D\mathcal N(\cE)/\varepsilon_0$ shows that all
characteristic speeds are bounded by $c_{\max}$ if $\chi_3>0$, with equality for $\cE=0$.

\begin{lemma}[Domain of dependence for classical solutions]\label{A:lem-dod}
Assume \eqref{eq:kerr-K}. Let $x_0\in\R^3$, $R,t_1>0$, and let $U=(\cE,\cH)$,
$\tilde U=(\tilde\cE,\tilde\cH)\in C^1(\R^3\times[0,t_1];\R^6)$ satisfy \textup{(Ev)}, with
$\Gamma:=\sup_{\R^3\times[0,t_1]}|\cE|<E_c$ if $\chi_3<0$. Let $k_*:=\varepsilon_r$, $E_\Gamma:=\infty$ if
$\chi_3>0$, and $E_\Gamma:=(\Gamma+E_c)/2$, $k_*:=\varepsilon_r-3|\chi_3|E_\Gamma^2$ if $\chi_3<0$; let
$c_*:=(\varepsilon_0\mu_0k_*)^{-1/2}$ and $c_*t_1<R$. If $U=\tilde U$ on $\overline{B_R(x_0)}\times\{0\}$,
then $U=\tilde U$ on $\Lambda:=\{(x,t):0\le t\le t_1,\ |x-x_0|\le R-c_* t\}$.
\end{lemma}

\begin{proof}
Let $e:=\tilde\cE-\cE$, $h:=\tilde\cH-\cH$, $B(t):=\{x:|x-x_0|<R-c_* t\}$ and
$Q:=\int_0^1D\mathcal N(\cE+\theta e)\,d\theta$. Then $\mathcal N(\tilde\cE)-\mathcal N(\cE)=Qe$, and
hence $\partial_t(Qe)=\nabla\times h$ and $\mu_0\partial_th=-\nabla\times e$. The matrix $Q$ is
symmetric and $C^1$, with $Q\ge\varepsilon_0k_*I_3$ wherever $|\cE|,|\tilde\cE|\le E_\Gamma$
\textup(as then $|\cE+\theta e|\le E_\Gamma$\textup). In addition, $\rho:=e\cdot Qe+\mu_0|h|^2$
satisfies $\partial_t\rho=-e\cdot(\partial_tQ)e+2\nabla\cdot(h\times e)$. Let $\tau^*$ be the largest
$\tau\in[0,t_1]$ with $|\tilde\cE|\le E_\Gamma$ on $\Lambda_\tau:=\Lambda\cap\{t\le\tau\}$. This number
exists by continuity, as $|\tilde\cE|=|\cE|<E_\Gamma$ on $\Lambda_0$. On $[0,\tau^*]$, by the
divergence theorem, $\mathcal F(t):=\int_{B(t)}\rho\,dx$ satisfies
$\mathcal F'(t)=-\int_{B(t)}e\cdot(\partial_tQ)e\,dx+\int_{\partial B(t)}(2(h\times e)\cdot\nu-c_*\rho)\,dS
\le(\ell/(\varepsilon_0k_*))\mathcal F(t)$, with the outer unit normal $\nu$ and
$\ell:=\max_\Lambda|\partial_tQ|<\infty$. Here the boundary integral is nonpositive by \eqref{A:speed}
with $S:=Q/\varepsilon_0$, $\mathbf a=e$, $\mathbf b=h$. As $\mathcal F(0)=0$, Gronwall's inequality and
$\rho\ge\min(\varepsilon_0k_*,\mu_0)(|e|^2+|h|^2)$ give $(e,h)=0$ on $\Lambda_{\tau^*}$. If $\tau^*<t_1$
\textup(so $\chi_3<0$\textup), then $|\tilde\cE|=|\cE|\le\Gamma$ on $\Lambda\cap\{t=\tau^*\}$. Note that
$\tilde\cE$ is uniformly continuous on the compact set $\Lambda$, and the sections of this set shrink
as $t$ grows. Hence $|\tilde\cE|\le E_\Gamma$ on $\Lambda_{\tau^*+\eta}$ for some
$\eta\in(0,t_1-\tau^*]$, which contradicts the choice of $\tau^*$.
\end{proof}

\emph{Local theory.} Let $\chi_3>0$. As $s=3>\frac32+1$ and $A_0\ge\alpha I_6$, by
\cite[Theorem~2.1]{Majda1984} \textup(see also \cite{Kato1975,BenzoniGavageSerre2007}\textup) every
$U_0\in H^3(\R^3;\R^6)$ has a unique maximal solution $U\in C([0,T_{\max});H^3)\cap
C^1([0,T_{\max});H^2)$, $T_{\max}\in(0,\infty]$, of $A_0(U)\partial_tU+\sum_jA_j\partial_jU=0$ with
$U(0)=U_0$. By \cite[Theorem~2.2]{Majda1984} and $\partial_tU=-A_0(U)^{-1}\sum_jA_j\partial_jU$, we have
$\sup_{t<T_{\max}}\|U(t)\|_{W^{1,\infty}}=\infty$ if $T_{\max}<\infty$.

\begin{proof}[Proof of Corollary~\ref{A:cor-noext} and Theorem~\ref{A:thmA}\textup{(d)}]
For the solution $(E,H)$ of (b3), $U^{\rm pw}(x,t):=\big((0,E(x_1,t),0),(0,0,H(x_1,t))\big)$ is a
classical solution of \eqref{eq:max}--\eqref{eq:const} on $\R^3\times[0,T^*)$ by (a), with
$\sup|\cE^{\rm pw}|=\Gamma_0$. Set $\mathbf x^*(t):=(X(\xi^*,t),0,0)$. By (b5), we have
\begin{equation}\label{A:blowpw}
\partial_1\cE^{\rm pw}_2(\mathbf x^*(t),t)=E_0'(\xi^*)\,T^*/(T^*-t)\qquad(0\le t<T^*).
\end{equation}
\emph{Corollary~\ref{A:cor-noext}.} Let $\tilde U$ be such a solution on $\R^3\times[0,T')$, $T'>T^*$.
For $(x_0,t_0)\in\R^3\times(0,T^*)$, we apply Lemma~\ref{A:lem-dod} on $[0,t_0]$ with center $x_0$ and
$R:=c_*t_0+1$ to $U^{\rm pw}$ in the role of $U$ (if $\chi_3<0$, then $\Gamma=\Gamma_0<E_c$) and to
$\tilde U$. As the data of these two solutions coincide everywhere, we obtain $\tilde U=U^{\rm pw}$ at
$(x_0,t_0)$. The function $t\mapsto\partial_1\tilde\cE_2(\mathbf x^*(t),t)$ is continuous on $[0,T^*]$
and hence bounded. This contradicts \eqref{A:blowpw}.

\emph{Theorem~\ref{A:thmA}\textup{(d)}.} Let $\chi_3>0$. Then $c_*=c_{\max}$ in Lemma~\ref{A:lem-dod},
and $0<g\le c_{\max}$. \emph{Data} \textup(as in \cite{DAncona2018}\textup). Let
$F(\zeta):=\int_{-\infty}^{\zeta}\varepsilon_0f(E_0)$ and $G(\zeta):=\int_{-\infty}^{\zeta}H_0$, and let
$\varphi\in C_c^\infty(\R^3)$ be equal to $1$ on $B_{R+1}(0)$. Then the fields
$\cD_0:=\nabla\times\big(\varphi\,(0,0,-F(x_1))\big)$,
$\cH_0:=\nabla\times\big(\varphi\,(0,G(x_1),0)\big)$ and $\cE_0:=\mathcal N^{-1}\circ\cD_0$ are in
$C_c^\infty$, and $\cD_0$ and $\cH_0$ are divergence free. Furthermore, we have
$(\cE_0,\cH_0)=\big((0,E_0(x_1),0),(0,0,H_0(x_1))\big)$ on $B_{R+1}(0)$, as
$\nabla\times(0,0,V(x_1))=(0,-V',0)$, $\nabla\times(0,V(x_1),0)=(0,0,V')$ and
$\mathcal N((0,E,0))=(0,\varepsilon_0f(E),0)$. Let $U$ be the maximal $H^3$ solution with $U(0)=U_0$.

(d1) As $H^3\hookrightarrow C^1_b$ and $H^2\hookrightarrow C_b$, we have
$U\in C^1(\R^3\times[0,T_{\max}))$, and (Ev) holds pointwise. As
$\partial_t\nabla\cdot\mathcal N(\cE)=\nabla\cdot\nabla\times\cH=0$ in $\mathcal D'$, the continuous
function $\nabla\cdot\mathcal N(\cE)$ stays $0$. The same holds for $\nabla\cdot\cH$. The integrand
$w\ge\frac12\alpha|U|^2$ of $\mathcal W$ is integrable, as $U(t)\in L^2\cap L^\infty$. We have
$\partial_tw=\cE\cdot D\mathcal N(\cE)\partial_t\cE+\mu_0\cH\cdot\partial_t\cH=-\nabla\cdot(\cE\times\cH)$,
as $D\mathcal N(\cE)\cE=\varepsilon_0(\varepsilon_r+3\chi_3|\cE|^2)\cE$. As $\cE\times\cH\in
C([0,t_1];W^{1,1})$ for $t_1<T_{\max}$, the energy $\mathcal W$ is constant. Uniqueness follows from
Lemma~\ref{A:lem-dod} on $[0,t_0]$, $t_0<T$, with $R=c_{\max}t_0+1$.
(d2) For $t_1<\min(T_{\max},T^*)$, $U$ and $U^{\rm pw}$ are $C^1$ on $\R^3\times[0,t_1]$, solve (Ev)
and coincide at $t=0$ on $\overline{B_R(0)}$, and we have $c_{\max}t_1<R$. Hence Lemma~\ref{A:lem-dod}
gives $U=U^{\rm pw}$ on $\{0\le t\le t_1,\ |x|\le R-c_{\max}t\}$. As $\xi^*\in[-L,L]$
\textup($E_0'(\xi^*)\neq0$\textup) and $0<g\le c_{\max}$, we have
$|X(\xi^*,t)|+c_{\max}t\le L+2c_{\max}T^*=R-1$ for $t\le T^*$. Hence $U=U^{\rm pw}$ on
$B_1(\mathbf x^*(t))$, and \eqref{A:blowpw} holds for $U$ in place of $U^{\rm pw}$, for
$0\le t<\min(T_{\max},T^*)$.
(d3) If $T_{\max}>T^*$, then $U\in C^1(\R^3\times[0,T^*])$, and $\partial_1\cE_2(\mathbf x^*(t),t)$
would be bounded on $[0,T^*)$, which contradicts (d2).
(d4) By (d1), we have $C_0:=\sup_t\|U(t)\|_{L^2}\le(2\mathcal W(0)/\alpha)^{1/2}$. If $T_{\max}=T^*$,
use (d2). If $T_{\max}<T^*$, then $\sup_t\|U(t)\|_{W^{1,\infty}}=\infty$ by the local theory. If
$C_1:=\sup_t\|\nabla_xU(t)\|_{L^\infty}$ were finite, then we would have $|U(\cdot,t)|\ge Y/2$ on
$B_\rho(x_0)$ for $Y:=|U(x_0,t)|$ and $\rho:=Y/(2C_1+2)$. Hence $C_0^2\ge\pi Y^5/(24(C_1+1)^3)$, and
$U$ would be bounded in $W^{1,\infty}$.
(d5) For $t_0<T_{\max}$ and $|x_0|>R_0+c_{\max}t_0$, we apply Lemma~\ref{A:lem-dod} to $U$ and the zero
solution, with center $x_0$ and radius $|x_0|-R_0$, and obtain $U(x_0,t_0)=0$. A classical solution
$\tilde U$ with data $U_0$ on $\R^3\times[0,T')$, $T'>T_{\max}$, would equal $U$ on
$\R^3\times[0,T_{\max})$ by (d1) and vanish likewise outside $\overline{B_{R_0+c_{\max}t}(0)}$. As
$\nabla_x\tilde U$ is continuous on the compact set $\overline{B_{R_0+c_{\max}T_{\max}}(0)}\times
[0,T_{\max}]$, the norm $\|\nabla_xU(t)\|_{L^\infty}$ would be bounded, which contradicts (d4).
(d6) Let $T_{\max}=T^*$, $t<T^*$ and $r:=2^{-1/2}$. As $U=U^{\rm pw}$ on $B_1(\mathbf x^*(t))$, the
proof of (a) gives $\nabla\times\cE=(0,0,\partial_xE(x_1,t))$ and
$\nabla\times\cH=(0,-\partial_xH(x_1,t),0)$ there. This ball contains the set
$Z(t):=\{x:|x_1-X(\xi^*,t)|<r,\ x_2^2+x_3^2<\frac12\}$, and the cross sections of this set have area
$\pi/2$. Hence \eqref{A:L2loc} gives
$\|\nabla\times\cE(t)\|_{L^2}^2\ge\int_{Z(t)}|\partial_xE(x_1,t)|^2\,dx
\ge\frac\pi2c_r^2(T^*-t)^{-1/2}$. The same argument applies to $\nabla\times\cH$, as
$|\partial_xH|=a(E)|\partial_xE|\ge a(0)|\partial_xE|$. If $U$ had an extension in
$C([0,T^*];H(\mathrm{curl})^2)$, then $\|\nabla\times\cE(t)\|_{L^2}$ would be bounded on $[0,T^*]$.
\end{proof}

\section{Numerical illustrations}\label{app:numerics}

In this appendix, we collect computations which illustrate the results of
Sections~\ref{sec:explicit}--\ref{sec:lorentz} and indicate how far some sufficient conditions are
from being necessary. None of these computations is used in a proof. We use double precision, the
units $\varepsilon_0=\mu_0=1$ (so that $c_0=1$), and $\kappa=\gamma=1$ unless stated otherwise. We
integrate ordinary differential equations by the adaptive embedded Runge--Kutta pair of Dormand and
Prince of orders $5$ and $4$ with relative tolerance $10^{-12}$, and we evaluate integrals in closed
form or by adaptive Gauss--Kronrod quadrature. We solve planar problems by Strang splitting with time
step equal to the mesh size. The Maxwell part is solved exactly, by shifting the characteristic
variables $E\pm H$ by one cell, and the local equations are solved by the classical fourth-order
Runge--Kutta method. We obtain a blowup time by integrating until the blowing-up component reaches a
large threshold ($10^8$ for ordinary differential equations, $10^3$ or $10^4$ for $\sup_x|E|$ in
planar problems) and adding the leading term of the remaining time given by the blowup rate. The
programs were written with the assistance of Claude (see the declaration on generative AI), and the
figures were drawn with pgfplots from the computed data.

\subsection{Homogeneous blowup for the cubic kernel \texorpdfstring{\eqref{B:eq-K3}}{(K3)}}
\label{subsec:numerics-hom}

\emph{Threshold and blowup time.} For $\chi_1\equiv0$, by scaling, $\gamma T_{\mathrm{hom}}$ depends
only on $e_0/e_{\mathrm{crit}}(0)$ (see Figure~\ref{fig:blowup-times}). Near the threshold, it
behaves like $\pi\big((3\kappa)^{1/2}(e_0-e_{\mathrm{crit}}(0))\big)^{-1/2}$ (ratio $0.990$ at
$e_0=1.001\,e_{\mathrm{crit}}(0)$). For large $e_0$, it approaches the blowup time
$\frac{2\pi}{3\sqrt3}\gamma^{-1}\kappa^{-1/3}e_0^{-2/3}$ of $y'=\gamma(\kappa y^3+e_0)$ (ratio
$1.006$ at $e_0=1000\,e_{\mathrm{crit}}(0)$). This time is half the explicit bound of
Theorem~\ref{B:thm-homblow}(c).

\emph{Drude dispersion.} For the Drude kernel of Lemma~\ref{B:lem-examples}(a), the functions
$u:=\chi_1\star e$ and $w:=u'=\chi_1'\star e$ satisfy $u'=w$, $w'=\omega_p^2e-\gamma_Dw$ and
$u(0)=w(0)=0$ (see Remark~\ref{B:rem-K1}(iii)). Hence \eqref{B:eq-V} is equivalent to
\begin{equation}\label{eq:numerics-drude}
y'=\gamma(e-y),\qquad u'=w,\qquad w'=\omega_p^2e-\gamma_Dw,\qquad e:=e_0-u+\kappa y^3,
\end{equation}
with zero initial values. For $\omega_p=\gamma_D=1$ and $T_0=1$, we have $\Lambda(T_0)=1$, and
\eqref{B:eq-e0cond} holds for $e_0=4$, $6$, $10$. In these cases, we obtain
$T_{\mathrm{hom}}=0.5695$, $0.4136$, $0.2826$, respectively. These values are below
$T_1=0.6722$, $0.4657$, $0.3062$ of Theorem~\ref{B:thm-homblow} and the explicit bound
$0.9597$, $0.7324$, $0.5210$ of Theorem~\ref{B:thm-homblow}(c).

For smaller amplitudes, \eqref{B:eq-e0cond} fails, and the conclusions of
Theorem~\ref{B:thm-homblow} may fail as well. For the six kernels $(\omega_p,\gamma_D)=(0.3,0.1)$,
$(1,0.1)$, $(1,0.5)$, $(1,1)$, $(3,0.3)$ and $(10,1)$, we locate by bisection the boundary between
bounded solutions on $[0,400]$ and blowup at $e_0/e_{\mathrm{crit}}(0)=1.640$, $1.797$, $3.254$,
$3.259$, $5.496$ and $30.03$, respectively. The smallest $e_0$ for which \eqref{B:eq-e0cond} holds
with some $T_0$ exceeds these thresholds by factors between $2.5$ and $6.4$. Below the threshold, the
solutions converge to the equilibrium $(y,u,w)=(0,e_0,0)$ of \eqref{eq:numerics-drude}, i.e.\ the
field is screened by the Drude current, while $\cD=\varepsilon_0e_0a$ stays fixed. Just above the
threshold, windows of blowup to $+\infty$ and to $-\infty$ alternate, up to $11$ times in our scans of
$600$ logarithmically spaced amplitudes. For $\omega_p=\gamma_D=1$, they alternate only within
$0.7\%$ above the threshold.

\emph{Localization in planar geometry.} For $\cE=E(x_1,t)e_2$, $\cH=H(x_1,t)e_3$ and $y=Y(x_1,t)e_2$,
the system \eqref{B:eq-A} with the Drude kernel becomes, with $x=x_1$ and $W:=\chi_1'\star E$,
\begin{gather*}
E_t=-H_x-W+3\kappa\gamma Y^2(E-Y),\qquad H_t=-E_x,\\
Y_t=\gamma(E-Y),\qquad W_t=\omega_p^2E-\gamma_DW.
\end{gather*}
As a planar analogue of the data of Theorem~\ref{B:thm-main}, we take $E(x,0)=e_0\varphi(x)$,
$H=Y=W=0$, with an even $\varphi\in C_c^\infty(\R)$ that equals $1$ on $[-1,1]$, vanishes outside
$(-2,2)$ and is monotone in between. Then $E(x,t)=e(t)$ for $|x|<1-t$, for the exact and the discrete
solution. For $\omega_p=\gamma_D=1$, $e_0=4$, $6$, $10$ and mesh sizes $10^{-3}$ and $5\cdot10^{-4}$,
the computed $\|E(\cdot,t)\|_{L^\infty}$ equals $e(t)$ up to $t=0.999\,T_{\mathrm{hom}}$, where it
exceeds $2\cdot10^4$, and $|E(x,t)|\le0.98\,e(t)$ for $|x|-t>1.2$. Hence the computed solution breaks
down at $T_{\mathrm{hom}}$, inside the light cone. In general, whether $T_{\max}=T_{\mathrm{hom}}$
holds is open (see Remark~\ref{B:rem-main}).

\subsection{Passive and active Debye kernels in planar geometry}\label{subsec:numerics-planar}
We apply the same scheme to \eqref{C:eq:S1D} and to the corresponding system for $\sigma=-1$. For
linearly polarized fields, the local equations are $E_t=-3\sigma\kappa\gamma Y^2(E-Y)$,
$Y_t=\gamma(E-Y)$. We take Gaussian data $E(x,0)=A\mathrm{e}^{-x^2}$, $H(x,0)=Y(x,0)=0$. The mesh
sizes $2\cdot10^{-3}$ and $10^{-3}$ give the same digits. For $\sigma=+1$, the energy
$W_+=\int e_+\,dx$ of \eqref{C:eq:localenergy} decreases in every time step, from $5.640$ to $2.395$
on $[0,10]$ for $A=3$ and from $62.67$ to $14.41$ for $A=10$, and
$\|E(\cdot,10)\|_{L^\infty}=0.535$ and $0.993$, respectively. This is in accordance with
Theorem~\ref{C:thm:1D}. For $\sigma=-1$, the solution with $A=3$ blows up at the center at
$t\approx0.787$. Smaller amplitudes do not prevent blowup in this geometry. For $A=1$, $0.7$ and
$0.5$, the pulse splits into two counter-propagating halves, which are amplified by the active medium
and blow up near $x=\pm t$ at $t\approx10.53$, $23.01$ and $46.50$, respectively (mesh sizes
$4\cdot10^{-3}$ and $2\cdot10^{-3}$ agree to within $0.005$). Hence $A^2t\approx10.5$, $11.3$ and
$11.6$. Note that, in one space dimension, a traveling pulse does not decay, and the gain accumulates
along it.

\subsection{Carrier pulses}\label{subsec:numerics-pulses}
Oscillatory data below the homogeneous threshold blow up as well. For $\sigma=-1$, we take the
right-moving carrier pulses $E(x,0)=H(x,0)=A\mathrm{e}^{-x^2/100}\cos(kx)$, $Y(x,0)=0$, with
$A=0.3<e_{\mathrm{crit}}(0)\approx0.385$ (see Theorem~\ref{B:thm-sharp}). The computed amplitude grows
as the pulse propagates, and the solution blows up at $t\approx26.17$ for
$k=0.577\approx3^{-1/2}$, where $|\operatorname{Im}\hat\chi^{(3)}(c_0k)|$ is largest. Note that the
mean power gain of Proposition~\ref{B:prop-chi3hat}(d) is proportional to
$\omega|\operatorname{Im}\hat\chi^{(3)}(\omega)|$ and is largest at $c_0k=\gamma$. The solution blows
up at $t\approx63.26$ for $k=2$. The mesh sizes $10^{-2}$, $5\cdot10^{-3}$ and, for $k=2$,
$2.5\cdot10^{-3}$ agree to within $0.01$. For $\sigma=+1$, the same data are damped. The energy $W_+$
decreases in every time step, from $0.564$ to $0.246$ for $k=0.577$ and to $0.284$ for $k=2$ at
$t=200$, where $\|E(\cdot,t)\|_{L^\infty}=0.15$ and $0.28$, respectively. These computations are
numerical evidence only.

\subsection{The Lorentz-type kernel}\label{subsec:numerics-lorentz}
For $(\Omega,\beta,\kappa)=(2,0.3,1)$ in \eqref{C:eq:lorentzkernel}, we have $\nu=2.0224$ and
$d_c=1.1256$ (see Figure~\ref{fig:lorentz}). The zero-history solutions of \eqref{C:eq:duffing} blow
up at $T^*=2.7941$ and $1.7363$ for $d/d_c=1.05$ and $2$, respectively, at the rate of
Theorem~\ref{C:thm:switch}. The computations indicate that the condition $d>d_c$ of
Theorem~\ref{C:thm:switch} is not necessary.
Among $601$ equally spaced values $d/d_c\in[0.3,3]$, the zero-history solution blows up before
$t=400$ exactly above a single transition point, which we locate by bisection at $d=0.8454\,d_c$.
Between this point and $d_c$, the solution overshoots the saddle equilibrium $y_+$ owing to its
inertia and then blows up, for $d=0.95\,d_c$ at $T^*=3.2365$. Below the transition, it stays bounded.


\makeatletter
\def\@biblabel#1{\@defaultbiblabelstyle{#1}}\def\bibsetup{}%
\makeatother
\providecommand{\bysame}{\leavevmode\hbox to3em{\hrulefill}\thinspace}
\providecommand{\MR}{\relax\ifhmode\unskip\space\fi MR }
\providecommand{\MRhref}[2]{%
  \href{http://www.ams.org/mathscinet-getitem?mr=#1}{#2}
}
\providecommand{\href}[2]{#2}

\end{document}